\documentclass[opre,nonblindrev]{informs3}

\OneAndAHalfSpacedXI

\RequirePackage[numbers]{natbib}
\RequirePackage[colorlinks,citecolor=blue,linkcolor=blue,urlcolor=blue,hypertexnames=false]{hyperref}
\RequirePackage{graphicx}
\usepackage{float}
\usepackage{caption}
\usepackage{pdfpages}
\usepackage{empheq}
\usepackage[T1]{fontenc}
\usepackage{algorithm}
\usepackage{algpseudocode}
\usepackage{booktabs}
\usepackage{xcolor}
\usepackage{ulem}
\usepackage{enumitem}
\usepackage{titletoc}

\newcommand{\norm}[1]{\left\lVert #1 \right\rVert}
\newcommand{\floor}[1]{\left\lfloor #1 \right\rfloor}
\newcommand\abs[1]{\left|#1\right|}
\def\indic#1{\mathbb{I}\left({#1}\right)}
\def\E{\mathbb{E}}
\def\P{\mathbb{P}}

{
  \theoremstyle{THkey}
  \newtheorem{theorem*}{Theorem}
  \newtheorem{lemma*}{Lemma}
}

\usepackage{natbib}
 \bibpunct[, ]{(}{)}{,}{a}{}{,}%
 \def\bibfont{\small}%
\TheoremsNumberedThrough     
\ECRepeatTheorems

\EquationsNumberedThrough    

\begin{document}



\RUNTITLE{Statistical Inference for Markov Chains with Known Structure}

\TITLE{Statistical Inference for Markov Chains with Known Structure}

\ARTICLEAUTHORS{%
\AUTHOR{Lin Fan}
\AFF{Kellogg School of Management, Northwestern University, Evanston, IL 60208, \EMAIL{lin.fan@kellogg.northwestern.edu}} 
\AUTHOR{Peter W. Glynn}
\AFF{Department of Management Science and Engineering, Stanford University, Stanford, CA 94305, \EMAIL{glynn@stanford.edu}}
} 

\ABSTRACT{
In many applications of Markov chains, such as in queueing, inventory, and control systems, the recursive dynamics of the chain are known except for the ``driving noise'' distribution. Given $n$ iid driving noise samples and modeling the unknown driving noise distribution nonparametrically, we study estimation and inference for equilibrium and non-equilibrium expectations of the chain. Viewing such performance measures as functionals of the driving noise distribution, we characterize how errors in estimating the driving noise distribution propagate through the chain's recursive dynamics on a general state space and over an infinite horizon to the performance measure of interest. For the functionals, we derive influence functions that characterize the minimum asymptotic variance achievable by regular estimators. We then study plug-in estimation, where the unknown population driving noise distribution is replaced by its empirical counterpart as the input to the functional, i.e., the chain is driven by the empirical driving noise distribution. On an infinite state space, plug-in estimation can be inconsistent for both equilibrium and non-equilibrium expectations because the bounded support or the discreteness of the empirical driving noise distribution can yield long-run behavior different from that of the population chain. Notably, for equilibrium expectations, the empirically-driven chain need not inherit the recurrence properties of the population chain and may even lack an equilibrium distribution. We provide sufficient conditions, including ``uniform'' versions of Lyapunov drift conditions that control both the population and empirical dynamics, under which plug-in estimation is consistent, asymptotically normal at the canonical $\sqrt{n}$ rate, and statistically efficient. To support inference, we also provide conditions ensuring consistent plug-in estimation of asymptotic variance.
}


\HISTORY{current version -- December 23, 2026}

\maketitle
%




\section{Introduction} \label{introduction_section} 

In principle, a Markov chain $X = (X_k : k \ge 0)$ taking values in a general state space $\mathcal{S}$ (under mild regularity conditions) can always be expressed as a stochastic recursion:
\begin{align}
    X_{k+1} = r(X_k,Z_{k+1}), \quad k \ge 0, \label{formalstochasticrecursion}
\end{align}
where $r : \mathcal{S} \times \mathcal{Z} \to \mathcal{S}$ is a deterministic \textit{recursive map}, and the $Z_k$'s are $\mathcal{Z}$-valued \textit{driving noise} variables, drawn iid from a \textit{driving noise distribution} $\mu$ (Proposition 11.6 of \cite{kallenberg_2021}).
In many real-world applications, $r$ is known, while $\mu$ is unknown; however, we observe an iid sample $Z_1,\dots,Z_n$ from $\mu$.
For such a setup, we refer to the chain as an $(r,\mu)$-\textit{SKUD} (``structure known, unknown distribution'') chain.

When Markov chain models are used in operations problems, they are often of SKUD type.
Examples include queueing systems, inventory and distribution systems,
and linear and nonlinear state-space and control models.
In these engineered systems, the recursive map $r$ is generally known:
the system design and operating policies determine the next state from
the current state and the realized driving inputs.
In queueing systems, $r$ encodes the network topology, service discipline, and routing rules governing the evolution of workloads, queue lengths, and waiting times.
In inventory and distribution systems, $r$ encodes the network topology, ordering policies, and fulfillment policies governing the evolution of on-hand inventory, pipeline orders, and backorders.
The driving noise distribution $\mu$, however, is typically unknown; it governs inputs such as interarrival times and service requirements in queueing systems, and demand and lead times in inventory and distribution systems.
In practice, realizations of $Z_k$ are often recorded during operation, providing historical data about $\mu$, although some observations may be censored.
(As examples of recent work leveraging SKUD-like models, \citep{madeka_etal2022}, \cite{alvo_etal2023}, \cite{maggiar_etal2025} and \cite{xie_etal2026} develop deep reinforcement learning (RL) policies for large-scale inventory control.)

To evaluate and improve the operation of systems modeled as SKUD chains, we are interested in estimation and inference for various infinite horizon performance measures including equilibrium expectations, as well as non-equilibrium expectations such as exit probabilities, expected hitting times for a set of interest, and expected infinite horizon discounted rewards, among others.
Such performance measures for SKUD chains are \textit{(statistical) functionals} $\psi : \mathcal{M} \to \mathbb{R}$ evaluated at the unknown driving noise distribution $\mu \in \mathcal{M}$, i.e., $\psi(\mu)$, where $\mathcal{M}$ is a class of probability distributions.
Note that for a given $\nu$, $\psi(\nu)$ can be computed to any desired accuracy by simulating and averaging over sufficiently many trajectories of the chain in accordance with $\psi(\cdot)$, via sampling driving noise from $\nu$ and evolving the chain using the known $r$.

The overarching goal of this paper is to characterize how uncertainty about the input driving noise distribution $\mu$ propagates through the chain and the functional $\psi(\cdot)$ to the output equilibrium or non-equilibrium performance measure $\psi(\mu)$.
In the stochastic simulation literature, this is known as \textit{input uncertainty quantification}.
Previous works in this literature (which go beyond Markovian systems) focus primarily on parametric models for the input distributions or on finite horizon performance measures with nonparametric models for the input distributions \citep{song_etal2014,lam_2016,corlu_etal2020,barton_etal2022}.
In the SKUD setting, we study input uncertainty quantification for \textit{general infinite horizon performance measures} with a \textit{nonparametric model} $\mathcal{M}$ for $\mu$.

Given the above setup, the most natural and fundamental estimation approach is the (nonparametric) \textit{plug-in estimator} $\psi(\mu_n)$, where the \textit{empirical driving noise distribution} $\mu_n = n^{-1} \sum_{i=1}^n \delta_{Z_i}$ is ``plugged in'' to $\psi(\cdot)$.
As an illustration of our contributions, we first consider the most basic question: \textit{Is the plug-in estimator $\psi(\mu_n)$ well-defined and consistent for $\psi(\mu)$?}
Although in the literature it is often assumed that plug-in is consistent, which is true in more benign settings, consistency can fail in the \textit{infinite state space and infinite horizon} settings considered in this paper.
This can be seen from the following simple example.

\vspace{3mm}

\begin{example} \label{simple_inconsistency_example}
    Consider an $(r,\mu)$-SKUD chain with discrete state space $\mathcal{S} = \mathbb{N}$.
    The recursive map is:
\begin{subequations}
\begin{empheq}[left={ \qquad \qquad \qquad \qquad \qquad \qquad 
r(x,z) = \empheqlbrace}]{align}
& x + 1 & z \le x \,\, \qquad \qquad \qquad \qquad \qquad \qquad \qquad \nonumber \\
& 0 & z > x, \qquad \qquad \qquad \qquad \qquad \qquad \qquad \nonumber
\end{empheq}
\end{subequations}
and the discrete population driving noise distribution $\mu$ is supported on $\mathbb{N}$ with probabilities:
\begin{align}
    \mu(\{z\}) = c(\beta)/(z+1)^\beta, \qquad z \in \mathbb{N}, \nonumber
\end{align}
with exponent $\beta > 1$ and normalizing constant $c(\beta) > 0$.
\end{example}

\vspace{3mm}

In Example \ref{simple_inconsistency_example}, a heavy-tailed driving noise distribution is needed in order for the chain's state to reset to zero from large states with sufficiently positive probability so that the chain is stable.
Suppose we wish to estimate the equilibrium expectation $\psi(\mu) := \sum_{\mathbb{N}} x \cdot \pi_\mu(\{x\})$, where $\pi_\mu$ is the equilibrium distribution (if it exists) of the population chain (driven by $\mu$).
For $\beta \in (1,2)$, the population chain is positive recurrent and $\psi(\mu)< \infty$.
However, because $\mu_n$ always has finite support, the corresponding ``empirically-driven'' chain (driven by $\mu_n$, for any sample size $n$ such that $\mu_n(\{0\}) > 0$) will be transient, eventually escaping to infinity once the chain's state exceeds the rightmost support of $\mu_n$.
So, plug-in is inconsistent in this setting.

Even when plug-in is consistent, quantifying input uncertainty by constructing confidence intervals for $\psi(\mu)$ can be challenging.
Just as plug-in can be inconsistent, approaches like the bootstrap can also be inconsistent for confidence interval construction.
Moreover, the computational cost of such approaches can be prohibitive.

This paper develops a general theory to address these issues. 
Our main contributions are summarized in the following points.

1) We develop a statistical efficiency theory to characterize the optimal (minimum achievable) asymptotic variance for estimation of equilibrium and non-equilibrium performance measures in the SKUD setting.
We provide verifiable Lyapunov (drift) conditions under which these performance measures are directionally differentiable with respect to suitably smooth parameterized perturbations of $\mu$ (i.e., pathwise differentiable with respect to parametric sub-models containing $\mu$), which ensures the existence of the \textit{(efficient) influence function} $\dot{\psi}_\mu$. 
Then, from semiparametric efficiency theory, statistically efficient estimators for $\psi(\mu)$ are consistent and satisfy a central limit theorem (CLT) with canonical $\sqrt{n}$ rate of convergence and optimal asymptotic variance equal to $\mu$-square integral of $\dot{\psi}_\mu$. 
For the performance measures of interest, we derive explicit expressions for $\dot{\psi}_\mu$, which can be used to construct consistent estimators of the optimal asymptotic variance.

2) We show how several fundamental issues affect plug-in estimation of both equilibrium and non-equilibrium expectations.
Inconsistency can arise for both types of performance measures when the state space and the time horizon are infinite.
As we saw in Example \ref{simple_inconsistency_example} above, inconsistency can arise from the inability of $\mu_n$ to approximate the tail properties of $\mu$.
Inconsistency can also arise when $\mu$ is continuous and the dynamics are sensitive to the discreteness of $\mu_n$.
The difference in both cases can cause the corresponding population and empirically-driven chains to have substantially different behavior over long time horizons.
Furthermore, the functionals corresponding to equilibrium and non-equilibrium performance measures can be highly nonlinear, being directionally differentiable as in the influence function theory, yet discontinuous because of plug-in estimator inconsistency.
Regarding equilibrium behavior, we expect the plug-in estimator to be well-behaved when the empirically-driven chain inherits the same recurrence structure as that of the population chain.
A significant complication in continuous state space is that the property of Harris recurrence of a population chain is rarely inherited by the corresponding empirically-driven chain; see Section \ref{continuous-plug-in-section}.
In general, the empirically-driven chain is Harris recurrent only when the population chain is a Harris chain with an accessible atom.

3) We provide verifiable conditions under which plug-in estimators for both types of performance measures are consistent, satisfy CLTs and are statistically efficient.
For equilibrium expectations, we work with Harris chains with an accessible atom and also chains with continuity properties.
The continuity properties ensure that the empirically-driven chain has desirable equilibrium behavior in the absence of $\varphi$-irreducibility.
For both equilibrium and non-equilibrium performance measures, we use ``uniform'' versions of Lyapunov conditions that are satisfied by both the corresponding population and empirically-driven chains, which ensures desirable behavior and precludes inconsistency.
Then, we develop CLTs for plug-in estimators of both types of performance measures, which have optimal asymptotic variance in accordance with our statistical efficiency theory.
To enable statistical inference, we provide conditions under which plug-in estimation of asymptotic variance is consistent, leveraging our explicit expressions for the influence functions $\dot{\psi}_\mu$.
We also develop simulation procedures to compute the plug-in estimates of performance measures together with plug-in estimates of their asymptotic variances.

The rest of the paper is structured as follows. 
We discuss statistical and computational advantages of SKUD in Section \ref{alternative_approaches} and survey related work in Section \ref{related_work}.
In Section \ref{statistical_efficiency_overview}, we provide a brief overview of the nonparametric/semiparametric efficiency theory, including influence functions, used to study statistically efficient estimation of performance measures within the SKUD framework.
Then, we describe the main modeling ideas, notation and terminology used throughout the paper in Section \ref{model_conventions}.
For equilibrium expectations, we develop influence function theory in Section \ref{equilibrium-influence-function-section} and then study plug-in estimation in discrete state space in Section \ref{discrete-plug-in-section} and general state space in Section \ref{continuous-plug-in-section}.
For non-equilibrium expectations, we develop influence function theory in Section \ref{influence_function_nonequilibrium} and then study plug-in estimation in Section \ref{clt_nonequilibrium}.
We conclude the paper with examples of SKUD systems in Section \ref{four_skud_examples}, computational procedures for plug-in estimation of equilibrium and non-equilibrium expectations together with their asymptotic variances in Section \ref{computational}, and numerical experiments in Section \ref{numerical}.
All proofs and additional supporting theory are deferred to the Appendices.

\subsection{Comparison to Alternative Approaches} \label{alternative_approaches}

The SKUD approach offers substantial advantages, both statistically and computationally, compared to the baseline of working with a general nonparametric Markov chain model with only state transition data.
For such a baseline, the natural approach for a broad range of performance measures is to compute an estimate of the nonparametric transition kernel and then use it to compute an estimate of the performance measure.
Regarding statistical advantages, knowing $r$ in the SKUD framework, there is more information contained in $n$ iid driving noise samples compared to (without SKUD) simply observing a trajectory of $n$ state transitions from the population chain.
In particular, a single driving noise observation $z$ provides information globally via $x \to r(x,z)$ about transitions from all states $x \in \mathcal{S}$, whereas (without SKUD) a single state transition observation $x' \to x''$ only provides information locally about transitions from state $x'$ or nearby states.
Regarding computational advantages, the SKUD simulation approach described previously is typically computationally tractable, even for high-dimensional state spaces.
To simulate a SKUD chain, we can simply re-sample driving noise variables from the iid collection $Z_1,\dots,Z_n$, or more generally sample from some estimated driving noise distribution $\widehat{\mu}$, and then evolve the chain using the known $r$.
However, without SKUD, we would generally simulate a chain by sampling from an estimated nonparametric transition kernel $\widehat{P}$ in each time step, which can be computationally challenging because generating $X_{k+1}$ from $\widehat{P}(X_{k+1} \in \cdot \mid X_k)$ can require an updated variate generation scheme for each time step $k$.

Compared to SKUD, the aforementioned baseline of estimating performance measures for general nonparametric Markov chain models with only state transition data often results in sub-$\sqrt{n}$ rate CLTs (where $n$ is the number of observed transitions).
Indeed, in continuous state spaces, the convergence rates for nonparametric estimation of transition kernels degrade significantly with increasing state space dimension \citep{akakpo_etal2011,sart_2014,loffler_etal2021}.
For example, for estimating a transition density in the $L^2$ Sobolev space of smoothness $s$ with the $d$-dimensional torus as the state space, the $L^2$ minimax rate is $n^{-s/(2s + 2d)}$ \citep{loffler_etal2021}.
In general, this causes the estimation of performance measures to suffer slower rates as well.
Moreover, as we will see later in the paper, SKUD can still offer significant statistical efficiency gains even when $\sqrt{n}$ rates are naturally achievable, e.g., when estimating equilibrium expectations using the time-average estimator or when estimating non-equilibrium expectations in finite state spaces.

\subsection{Related Work} \label{related_work}

Our work is related to existing literature on statistical inference for stochastic models with evolution driven by samples from observed data.
First, \cite{grubel_etal1992}, \cite{pitts_1994a} and \cite{conti_1999} study smoothness properties and estimation of the equilibrium waiting time distribution (and related quantities) of the G/G/1 (and Geo/G/1) queue as statistical functionals with nonparametric input distributions.
In \cite{frees_1986}, \cite{grubel_etal1993}, \cite{pitts_1994b}, \cite{politis_etal2000} and \cite{politis_2003}, a similar approach is taken for renewal function and ruin probability functionals.
Each of these works is specialized to a particular estimand for a particular model.
Our theory here, which is developed for a wide range of statistical functionals for general state space Markov chain models, is significantly broader in scope.
There is also a growing literature on many aspects of statistical inference for queueing systems; see \cite{asanjarani_etal2021} for a recent comprehensive review.

Our work is also related to a line of work in the time series literature.
\cite{schick_etal2004}, \cite{schick_etal2007} and \cite{schick_etal2008} study stationary density and expectation estimation for linear processes with nonparametric innovation distribution.
They rely on convolution structure of linear processes to construct estimators using estimated innovation densities, and develop CLTs for the estimators with the canonical $\sqrt{n}$ convergence rate.
Because of the explicit reliance on the convolution structure of linear processes, these works cannot be readily extended beyond linear processes.
\cite{kim_etal2015} and \cite{truquet_2019} study stationary density estimation in nonlinear autoregressive models with nonparametric innovation distribution.
They construct stationary density estimators using estimated innovation densities, and develop CLTs for the estimators that are valid uniformly on compact subsets and have the canonical $\sqrt{n}$ convergence rate.
Whereas these works allow for unknown finite-dimensional parameters in their recursive map representations, their methodology and theory are all developed for special models and types of stationary expectations.
Of these works, all but \cite{schick_etal2004} develop estimation methodology that involves plug-in of estimated innovation/residual densities.
Moreover, only the methodology in \cite{schick_etal2004} is (outside of special cases) semiparametrically efficient.

As noted earlier, our work is closely related to the literature on input uncertainty quantification in stochastic simulation, as reviewed in \cite{song_etal2014,lam_2016,corlu_etal2020,barton_etal2022}. 
(See also Chapter 3.9 of \cite{asmussen_etal2007}.) 
Many of the reviewed works in the stochastic simulation literature focus on understanding the impact of uncertainty in parametric input models, from both frequentist and Bayesian perspectives.
However, there is comparatively less work on input uncertainty quantification for nonparametric input models, with existing work focusing primarily on settings involving finite horizon expectations, and recent work focusing on aspects such as computationally efficient sampling procedures to support inference \citep{cheng_etal1997,barton_etal1993,barton_etal2001,song_etal2015,yi_etal2017,glynn_etal2018,lam_etal2019,lam_etal2020,xie_etal2021,lam_etal2022,lam_2023,song_etal2024,chen_etal2024}.

Some of our differentiability theory pertaining to influence functions builds on the theory in \cite{rhee_etal2023}, which provides a framework for establishing differentiability (i.e., sensitivity analysis) of performance measures for parametric Markov chain models with general state space.
As discussed in \cite{rhee_etal2023}, there is also a separate literature on sensitivity analysis and estimation of performance measures for such parametric Markov chain models.

There are also several recent works that study the impact of nonparametric driving noise distributional uncertainty in discrete-time stochastic optimal control settings. 
These works focus on finite horizon and/or bounded cost, whereas we allow for much more general models and performance measures, but do not pursue the optimal control aspect.
\cite{shapiro_etal2021} studies the sample-average approximation (SAA) approach (which is a plug-in approach) for solving infinite horizon, discounted stochastic optimal control problems with bounded costs.
In particular, they develop a CLT for the estimated optimal value function.
\cite{zhang_etal2024} develops a U-statistic-based approach for estimation and inference for finite horizon, periodic-review stochastic inventory control when the demand distribution is unknown and modeled nonparametrically, and historical demand data is available.
Specifically, they characterize how demand distributional uncertainty propagates through empirical dynamic programming recursions, and they develop a CLT for the estimated $(s,S)$ policy.
More recently, \cite{milz_etal2025} studies the SAA approach to solving finite horizon stochastic optimal control problems with Lipschitz continuous recursive map representations and state space, action space and space of driving noise realizations that are all compact.
They characterize how driving noise distributional uncertainty propagates through empirical dynamic programming recursions, and they develop a CLT for the estimated optimal value function.
In a related continuous-time matching setting, \cite{liu_etal2025} studies how estimation errors in arrival rates and nonparametric patience time distributions propagate through a data-driven fluid approximation. 
They develop finite sample bounds on optimal value gaps and establish $\epsilon$-asymptotic optimality of an estimate-then-match policy with high probability as arrival rates grow large.

Our work is also related to RL approaches that exploit known deterministic transition structure to improve sample efficiency.
\cite{wei_etal2023} studies sample-efficient RL for ``mixed systems'', in which the state consists of a stochastic component and a pseudo-stochastic component whose transition is deterministic given the current state, action, and next stochastic state.
They exploit this structure to augment observed transitions across
pseudo-stochastic states, and establish sample-complexity guarantees for
fitted Q-iteration, showing that adequate data coverage is needed only for the stochastic component, with applications to queueing networks.
A separate related line of work focuses on exogenous MDPs \citep{efroni_etal2022,sinclair_etal2023,wan_etal2024}, which study how
exogenous driving noise (unaffected by actions) can lead to improved sample efficiency in RL settings, focusing on finite horizon settings with finitely many states and actions.
These recent works on exogenous MDPs follow a long line of literature from the control theory and operations research communities, which recognized the usefulness of stochastic recursion representation structures and driving noise exogeneity in MDPs \citep{powell_2022}.

\section{Preliminaries} \label{model_background}

\subsection{Overview of Statistical Efficiency Theory} \label{statistical_efficiency_overview}

In this section, we provide an overview of statistical efficiency theory for nonparametric estimation of statistical functionals.
Suppose we have a nonparametric model $\mathcal{M}$, which is a collection of probability distributions on a measurable space $(\mathcal{Z},\mathcal{B}_{\mathcal{Z}})$.
Given a sample $Z_1,\dots,Z_n \overset{\text{iid}}{\sim} \mu$, from an unknown distribution $\mu \in \mathcal{M}$, and for a functional $\psi : \mathcal{M} \to \mathbb{R}$ of interest, the goal is estimation and inference for $\psi(\mu)$ with minimum asymptotic variance.
In this nonparametric setting, there is a lower bound on the asymptotic variance of consistent estimators, which is analogous to Cram\'{e}r-Rao asymptotic lower bounds in parametric settings. 
(See Chapter 6.2 of \cite{lehmann_etal1998} or Chapter 8 of \cite{vandervaart_1998}; see also Remark \ref{convolution_cramer_rao_connection} towards the end of this section.)
Below, we sketch the ideas behind the lower bound in the nonparametric setting, with the formal guarantee provided by the \hyperref[convolutiontheorem]{Convolution Theorem}, and we highlight the fundamental role of the influence function.
We closely follow the discussion of these topics found in Chapter 25 of \cite{vandervaart_1998}.

The study of statistical efficiency for nonparametric models can be reduced to the study of efficiency for suitably smooth parametric sub-models.
Corresponding to each bounded score (measurable and $\mu$-mean zero) function $g : \mathcal{Z} \to \mathbb{R}$, it suffices to consider a one-dimensional sub-model $\mu_{g,\epsilon}$ parameterized by $\epsilon \ge 0$ such that $\mu_{g,0} = \mu$ and for all $z \in \mathcal{Z}$,
\begin{align}
    \frac{d}{d\epsilon} \log \frac{d \mu_{g,\epsilon}}{d \mu}(z) \biggr|_{\epsilon = 0} = g(z). \nonumber
\end{align}
One simple and convenient choice of parametric sub-model with the requisite smoothness is:
\begin{align}
\mu_{g,\epsilon}(dz) := (1 + \epsilon g(z))\mu(dz), \quad \epsilon \in [0,\| g \|_\infty^{-1}), \label{submodelparam}
\end{align}
for each $g \in L^\infty_0(\mu)$, where
\begin{align}
    L^\infty_0(\mu) := \{ \text{bounded measurable functions } h : \mathcal{Z} \to \mathbb{R} \, : \, \mu h = 0 \}. \label{score_functions_g}
\end{align}
Here, we denote $\| s \|_\infty := \sup_{z \in \mathcal{Z}} \abs{s(z)}$ and $\nu s := \int_{z \in \mathcal{Z}} s(z) \nu(dz)$ for a measurable function $s : \mathcal{Z} \to \mathbb{R}$ and a measure $\nu$ on $\mathcal{Z}$.
Note that the restriction $\epsilon \in [0,\| g \|_\infty^{-1})$ ensures that $\mu_{g,\epsilon}$ is always a proper distribution.

The optimal asymptotic variance for estimating $\psi(\mu)$ is characterized by the so-called \textit{(efficient) influence function} $\dot{\psi}_\mu : \mathcal{Z} \to \mathbb{R}$, which is a certain functional derivative of $\psi$ at $\mu$.
To identify the unique $\dot{\psi}_\mu$, it suffices to establish:
\begin{align}
\lim_{\epsilon \downarrow 0} \frac{\psi(\mu_{g,\epsilon}) - \psi(\mu)}{\epsilon} = \mu(\dot{\psi}_\mu \, g)
\label{directional_derivative_influence_function}
\end{align}
for a collection of scores $g \in L^\infty_0(\mu)$ that is dense in
\begin{align}
    L_0^2(\mu) := \{ \text{measurable functions } h : \mathcal{Z} \to \mathbb{R} \, : \, \mu h = 0, \, \mu h^2 < \infty \}, \nonumber
\end{align}
with respect to the norm $h \mapsto (\mu h^2)^{1/2}$.
The left side of (\ref{directional_derivative_influence_function}) is a directional derivative corresponding to perturbations of $\mu$ in the ``direction'' $g$, which is a continuous linear functional of $g$.
The existence and uniqueness of the influence function $\dot{\psi}_\mu \in L_0^2(\mu)$ on the right side of (\ref{directional_derivative_influence_function}) follows from the Riesz Representation Theorem.

In great generality, $\mu \dot{\psi}_\mu^2$ is the minimum asymptotic variance that can be achieved by estimators.
Consistent estimators with asymptotic variance $\mu \dot{\psi}_\mu^2$ are called \textit{statistically efficient}.
To rigorously establish the optimality theory, pathological phenomena are avoided by restricting consideration to the class of \textit{regular estimators}.
In our current context, an estimator sequence $\theta_n = \theta_n(Z_1,\dots,Z_n)$ is regular at $\mu$ for estimating $\psi(\mu)$ if there exists some fixed limiting distribution $\mathcal{T}$ such that for each $g \in L^\infty_0(\mu)$,
\begin{align}
    \sqrt{n}\left( \theta_n - \psi(\mu_{g,1/\sqrt{n}}) \right) \overset{\mu_{g,1/\sqrt{n}}}{\Longrightarrow} \mathcal{T} \label{regular}
\end{align}
as $n \to \infty$, where $\overset{\mu_{g,1/\sqrt{n}}}{\Longrightarrow}$ denotes convergence in distribution with $Z_1,\dots,Z_n \overset{\text{iid}}{\sim} \mu_{g,1/\sqrt{n}}$ for each $n$.
(In other words, the convergence in distribution is uniform locally near $\mu$, with respect to perturbations of size $1/\sqrt{n}$.)
The following theorem, typically called the Convolution Theorem (see Theorem 25.20 of \cite{vandervaart_1998}), establishes that the minimum asymptotic variance achievable by regular estimators is $\mu \dot{\psi}_\mu^2$.
We use $\ast$ to denote the convolution between two distributions.

\vspace{3mm}

\begin{theorem*}[Convolution Theorem] \label{convolutiontheorem}
Suppose the functional $\psi$ has influence function $\dot{\psi}_\mu$ at $\mu$ and $\mu \dot{\psi}_\mu^2 < \infty$.
Let $\theta_n$ be any estimator sequence that is regular at $\mu$ for estimating $\psi(\mu)$ such that
\begin{align}
    \sqrt{n}\left( \theta_n - \psi(\mu) \right) \overset{\mu}{\Rightarrow} \mathcal{T}. \label{convolution_limit}
\end{align}
Then, the limiting distribution $\mathcal{T} = N(0,\mu \dot{\psi}_\mu^2) \ast \mathcal{D}$, for some distribution $\mathcal{D}$.
\end{theorem*}

\vspace{3mm}

In the Convolution Theorem, if $\mathcal{D} = \delta_0$ (the point-mass distribution at zero), then the regular estimator sequence $\theta_n$ is statistically efficient, with asymptotic variance $\mu \dot{\psi}_\mu^2$.
Because $\mathcal{T}$ and $\mathcal{D}$ have the same mean, if $\mathcal{D}$ has a non-zero mean, then $\theta_n$ is biased on the $\sqrt{n}$ scale for estimating $\psi(\mu)$.
Because the variance of $\mathcal{T}$ is $\mu \dot{\psi}_\mu^2$ plus the variance of $\mathcal{D}$, if $\mathcal{D}$ has positive variance, then $\theta_n$ is not statistically efficient.

For estimators that achieve the minimum asymptotic variance $\mu \dot{\psi}_\mu^2$, i.e., statistically efficient estimators, the following Lemma (see Lemma 25.23 of \cite{vandervaart_1998}) characterizes when they are regular.
(We use $o_{\,\P}(1)$ to denote a sequence of real-valued random variables converging to zero in probability.)
In this paper, we will always develop central limit theorems of the form in (\ref{linear_expansion}), which ensures regularity.

\vspace{3mm}

\begin{lemma*}[Regularity Lemma] \label{regularitylemma}
Suppose the functional $\psi$ has influence function $\dot{\psi}_\mu$ at $\mu$ and $\mu \dot{\psi}_\mu^2 < \infty$.
Then, an estimator sequence $\theta_n$ is regular at $\mu$ for estimating $\psi(\mu)$ with limiting distribution $\mathcal{T} = N(0,\mu \dot{\psi}_\mu^2)$ in (\ref{convolution_limit}) if and only if it satisfies the following CLT expansion under $\mu$:
\begin{align}
    \sqrt{n}\left( \theta_n - \psi(\mu) \right) = \frac{1}{\sqrt{n}} \sum_{i=1}^n \dot{\psi}_\mu(Z_i) + o_{\,\P}(1). \label{linear_expansion}
\end{align}
\end{lemma*}

\vspace{3mm}

\begin{remark} \label{convolution_cramer_rao_connection}
    As mentioned above, the Convolution Theorem directly generalizes the Cram\'{e}r-Rao lower bound on asymptotic variance for parametric models. 
    Specifically, for the one-dimensional parametric sub-model in (\ref{submodelparam})-(\ref{score_functions_g}), with $\mu_{g,0} = \mu$ as the true population distribution, the Cram\'{e}r-Rao lower bound is 
    \begin{align}
        \frac{\bigl(\frac{d}{d\epsilon} \psi(\mu_{g,\epsilon}) |_{\epsilon = 0}\bigr)^2}{\mu g^2} = \frac{(\mu(\dot{\psi}_\mu g))^2}{\mu g^2}. \label{cramer_rao_lower_bound}
    \end{align}
    Taking the supremum of (\ref{cramer_rao_lower_bound}) over a collection of $g \in L^\infty_0(\mu)$ that is dense in $L_0^2(\mu)$, for which (\ref{directional_derivative_influence_function}) holds (i.e., $\frac{d}{d\epsilon} \psi(\mu_{g,\epsilon}) |_{\epsilon = 0}$ is well-defined), yields $\mu \dot{\psi}_\mu^2$.
    So, the $\mu \dot{\psi}_\mu^2$ lower bound on asymptotic variance implied by the Convolution Theorem arises as a worst-case Cram\'{e}r-Rao lower bound over all parametric sub-models of the form in (\ref{submodelparam})-(\ref{score_functions_g}).
\end{remark}

\vspace{1mm}

\subsection{Model and Conventions} \label{model_conventions}

Throughout the paper, we work with Markov chains evolving on a state space $\mathcal{S}$ that is a complete, separable metric space, equipped with the Borel $\sigma$-algebra $\mathcal{B}_{\mathcal{S}}$, i.e., $(\mathcal{S}, \mathcal{B}_{\mathcal{S}})$ is a standard Borel space.
On standard Borel spaces, any Markov chain can be represented as a stochastic recursion (Proposition 11.6 of \cite{kallenberg_2021}).
For an $(r,\mu)$-SKUD chain as defined in the Introduction, the distribution $\mu$ is defined on a measurable space $(\mathcal{Z},\mathcal{B}_{\mathcal{Z}})$ (with set $\mathcal{Z}$ and $\sigma$-algebra $\mathcal{B}_{\mathcal{Z}}$), and the recursive map $r : \mathcal{S} \times \mathcal{Z} \to \mathcal{S}$ is a measurable function.
Note that the $(r,\mu)$-SKUD chain representation in (\ref{formalstochasticrecursion}) is not unique, but there is typically a natural choice of $r$ and $\mu$ in each application setting.

Since the recursive map $r$ is known and fixed, in general throughout the paper, we will not explicitly indicate it in our notation unless needed for clarity.
On the other hand, for an $(r,\mu)$-SKUD chain, we will repeatedly consider the \textit{population chain} driven by $\mu$, a \textit{perturbed population chain} driven by $\mu_{g,\epsilon}$ (with $\mu_{g,\epsilon}(dz) = (1+\epsilon g(z)) \mu(dz)$ and $g \in L^\infty_0(\mu)$, as defined in (\ref{submodelparam})-(\ref{score_functions_g})), and the \textit{empirically-driven chain} driven by $\mu_n = n^{-1} \sum_{i=1}^n \delta_{Z_i}$ (with a fixed sample size $n$ and $Z_i \overset{\text{iid}}{\sim} \mu$).
Correspondingly, we will refer to $\mu$, $\mu_{g,\epsilon}$, and $\mu_n$ as the \textit{population driving noise distribution}, a \textit{perturbed population driving noise distribution}, and the \textit{empirical driving noise distribution}, respectively.
Note that for any expectation performance measure (with corresponding functional $\psi(\cdot)$, as described in the Introduction), the quantities $\psi(\mu)$, $\psi(\mu_{g,\epsilon})$, and $\psi(\mu_n)$ are the performance measure evaluated for the population chain, a perturbed population chain, and the empirically-driven chain, respectively.

Notationally, for a chain (with any recursive map $r$) driven by $\nu$, we use $P_\nu$ to denote its transition kernel and $\pi_\nu$ its equilibrium distribution (provided it exists).
When we wish to emphasize that expectations and probabilities are taken with respect to driving noise distribution $\nu$, we write $\E^\nu$ and $\P^\nu$ for the expectation and probability operators, respectively.
For a measurable space $(\mathcal{D},\mathcal{B}_\mathcal{D})$ (with set $\mathcal{D}$ and $\sigma$-algebra $\mathcal{B}_\mathcal{D}$), 
a kernel $Q : \mathcal{D} \times \mathcal{B}_\mathcal{D} \to [0,\infty)$, and a function $h : \mathcal{D} \to \mathbb{R}$, we use the notation:
\begin{align}
    Qh(x) = \int h(y) Q(x,dy), \quad x \in \mathcal{D}. \nonumber
\end{align}
For a function $v : \mathcal{D} \to [1,\infty)$ and measure $\eta : \mathcal{B}_\mathcal{D} \to [0,\infty)$, we denote:
\begin{align}
    \norm{h}_v & = \sup_{x \in \mathcal{D}} \abs{h(x)} / v(x) \nonumber \\
    \norm{Q}_v & = \sup_{h \; : \; \norm{h}_v < \infty} \norm{Q h}_v / \norm{h}_v \nonumber \\
    \norm{\eta}_v & = \sup_{h \; : \; \norm{h}_v < \infty} \abs{\eta h} / \norm{h}_v. \nonumber 
\end{align}
Also, we use $\mathcal{L}_v$ to denote the space of kernels $Q$ satisfying $\norm{Q}_v < \infty$.
For driving noise $Z_{i_1},Z_{i_2},\dots,Z_{i_k}$ with indices $i_1,i_2,\dots,i_k$, we write $(r_{i_k} \circ r_{i_{k-1}} \circ \dots \circ r_{i_1})(x)$ to denote the recursive mappings $r(\cdot,Z_{i_1}), r(\cdot,Z_{i_2}), \dots, r(\cdot,Z_{i_k})$ applied in order, with initial state $x$.

In this paper, we consider non-equilibrium expectations of the form (where the chain $X$ is driven by $\nu$):
\begin{align}
u(x,\nu) := \E_{x}^\nu \left[ \sum_{i=0}^T e^{\sum_{j=0}^{i-1} -\alpha(X_j)} f(X_i) \right], \label{value_function}
\end{align}
for a given function $f : \mathcal{S} \to \mathbb{R}$, stopping time $T = \inf\{k \ge 0 : X_k \in C^c\}$ for some ``target'' set $C^c \subset \mathcal{S}$, and (state-dependent) discount rate $\alpha : C \to [0,\infty)$.
We will write $u(\nu)$ without specifying a particular initial state $x$ when it is to be interpreted as a function over all possible initial states in $\mathcal{S}$.
This formulation is general enough to encompass a broad range of non-equilibrium performance measures, including expected infinite horizon discounted rewards, expected hitting times, exit probabilities, etc.
A useful equivalent way of expressing (\ref{value_function}) is
\begin{align}
    u(x,\nu) = \sum_{i=0}^\infty K_\nu^i \widetilde{f}_\nu(x), \label{value_function_operator}
\end{align}
where for a given function $f$ and $x \in C$,
\begin{align}
    \widetilde{f}_\nu(x) = f(x) + \widetilde{K}_\nu f(x), \label{f_tilde_nu}
\end{align} 
with
\begin{align}
K_\nu(x,dy) & = e^{-\alpha(x)} P_\nu(x,dy) \indic{y \in C} \label{k_nu} \\
\widetilde{K}_\nu(x,dy) & = e^{-\alpha(x)} P_\nu(x,dy) \indic{y \in C^c}. \label{k_tilde_nu}
\end{align}

\section{Equilibrium Expectations} \label{equilibrium_expectations}

In this section, we develop the theory for equilibrium expectations.
We begin by describing the influence function theory in full generality on general state spaces in Section \ref{equilibrium-influence-function-section}.
For the plug-in theory, we first consider the simpler setting of discrete state space in Section \ref{discrete-plug-in-section}, where interesting phenomena like inconsistency are already present and can be more directly elucidated.
We then consider continuous state spaces in Section \ref{continuous-plug-in-section}, where we expose and develop solutions for additional challenges facing plug-in estimation.

\subsection{Influence Functions for Equilibrium Expectations} \label{equilibrium-influence-function-section}

\subsubsection{Influence Functions for General Markov Chains} \label{influence_function_harris_chain}

We first provide a brief informal sketch of the influence function theory for general Markov chains.
We require the existence of an equilibrium distribution $\pi_{\mu_{g,\epsilon}}$ for the perturbed population chain corresponding to each $\mu_{g,\epsilon}$ (for $\epsilon > 0$ sufficiently small).
Under standard regularity conditions, $\pi_{\mu_{g,\epsilon}}$ will also be unique, and there will exist a solution $\hat{f}_{\mu_{g,\epsilon}}$ to the Poisson equation corresponding to $f$ and the perturbed population chain:
\begin{align}
f(x) - \pi_{\mu_{g,\epsilon}} f = \hat{f}_{\mu_{g,\epsilon}}(x) - P_{\mu_{g,\epsilon}} \hat{f}_{\mu_{g,\epsilon}}(x). \label{Poisson_equation_perturbed}
\end{align}
Applying $\pi_\mu$ to both sides of (\ref{Poisson_equation_perturbed}) and re-arranging, we obtain:
\begin{align}
\pi_{\mu_{g,\epsilon}} f - \pi_\mu f = \pi_\mu \bigl( P_{\mu_{g,\epsilon}} - P_\mu \bigr) \hat{f}_{\mu_{g,\epsilon}}. \nonumber
\end{align}
Because $P_{\mu_{g,\epsilon}}(x,dy) - P_{\mu}(x,dy) = \epsilon \int_{\mathcal{Z}} \indic{r(x,z) \in dy} g(z) \mu(dz)$, we have
\begin{align}
    \frac{\pi_{\mu_{g,\epsilon}} f - \pi_{\mu} f}{\epsilon} & = \pi_\mu \frac{P_{\mu_{g,\epsilon}} - P_\mu}{\epsilon} \hat{f}_{\mu_{g,\epsilon}} \nonumber \\
    & = \int_{\mathcal{S}} \int_{\mathcal{Z}} \hat{f}_{\mu_{g,\epsilon}}(r(x,z)) g(z) \mu(dz) \pi_\mu(dx). \label{key_perturbed_equilibrium_3} 
\end{align}
As $\epsilon \downarrow 0$, under convergence $\hat{f}_{\mu_{g,\epsilon}} \to \hat{f}_\mu$ and suitable regularity, the right side of (\ref{key_perturbed_equilibrium_3}) converges to 
\begin{align}
    \int_{\mathcal{Z}} \int_{\mathcal{S}} \hat{f}_\mu(r(x,z)) \pi_{\mu}(dx) g(z) \mu(dz). \label{key_perturbed_equilibrium_limit}
\end{align}
From our discussion in Section \ref{statistical_efficiency_overview} leading to (\ref{directional_derivative_influence_function}), under square integrability, the ($\mu$-mean zero) influence function is
\begin{align}
\dot{\psi}_\mu(z) = \int_{\mathcal{S}} \hat{f}_\mu(r(x,z)) \pi_\mu(dx) - \pi_\mu \hat{f}_\mu. \label{ifee}
\end{align}

\vspace{1mm}

\begin{remark} \label{Poisson_equation_solution}
    For a driving noise distribution $\nu$, we will generally use a solution $\hat{f}_\nu$ to the Poisson equation
    \begin{align}
        f(x) - \pi_\nu f = \hat{f}_\nu(x) - P_\nu \hat{f}_\nu(x) \label{Poisson_equation}
    \end{align}
    of the form:
    \begin{align}
        \hat{f}_\nu(x) = \sum_{k=0}^\infty P_\nu^k \overline{f}(x), \label{Poisson_equation_solution_1}
    \end{align}
    where $\overline{f} = f - \pi_\nu f$.
    When the population chain (driven by $\nu$) has a unique equilibrium distribution $\pi_\nu$, $\hat{f}_\nu$ in (\ref{Poisson_equation_solution_1}) is the unique solution to (\ref{Poisson_equation}) up to additive constants ($\pi_\nu$-almost everywhere, under standard integrability conditions implied by our theoretical conditions); see Proposition 1.1 of \cite{glynn_etal1996}.
    Note that additive constants do not affect the influence function $\dot{\psi}_\nu$ in (\ref{ifee}), which is centered to be $\nu$-mean zero.
    
    When the chain has an accessible atom $A$ (which includes chains on discrete state spaces), we will use the more explicit representation:
    \begin{align}
        \hat{f}_\nu(x) = \E_x^\nu\left[ \sum_{k=0}^{\sigma_A} \overline{f}(X_k) \right], \label{Poisson_equation_solution_2}
    \end{align}
    where $\sigma_A = \inf\{k \ge 0 : X_k \in A\}$ is the first hitting time of $A$; see \cite{glynn_etal1996} and Chapter 17.4.1 of \cite{meyn_etal2009}.
    For recent studies of further aspects of solutions to the Poisson equation (in countable state spaces), see \cite{glynn_etal2023} and \cite{glynn_etal2026}.
\end{remark}

\vspace{3mm}

In Theorem \ref{T1}, we develop the formal theory for the above sketch.
Condition \hyperref[A1]{A1} ensures that the population chain is $f$-regular (see Chapter 14 of \cite{meyn_etal2009}), and \hyperref[A1p]{A1'} ensures that perturbed population chain is also $f$-regular.
(We use $[\; \cdot \;]_+$ and $[\; \cdot \;]_-$ to denote the positive and negative parts of a real number.)
Recall that for an $f$-regular chain, we have the existence and uniqueness of an equilibrium distribution, a finite bound on the equilibrium expectation for $f$, and the existence of and a finite bound on the solution to the corresponding Poisson equation (Theorem 2.3 of \cite{glynn_etal1996}).
Condition \hyperref[A2]{A2}, together with \hyperref[A1]{A1} and \hyperref[A1p]{A1'}, ensure the convergence of the right side of (\ref{key_perturbed_equilibrium_3}) to (\ref{key_perturbed_equilibrium_limit}) as $\epsilon \downarrow 0$, as well as the $\mu$-square integrability of the influence function $\dot{\psi}_\mu$.
The proof of Theorem \ref{T1} is provided in Appendix \ref{appendix11}.

\vspace{3mm}

\begin{theorem} \label{T1}
Let $X$ be an $(r,\mu)$-SKUD chain.
Suppose there exist a small set $B \subset \mathcal{S}$, functions $v_0 : \mathcal{S} \to [1,\infty)$ and $v_1 : \mathcal{S} \to [1,\infty)$ bounded on $B$, and a constant $b > 0$, such that for a given function $f : \mathcal{S} \to \mathbb{R}$, the following conditions hold. \vspace{1mm}
\begin{enumerate}
\item[A1] \label{A1} \hspace{2mm} $P_\mu v_0(x) \le v_{0}(x) - (\abs{f(x)} + 1) + b \indic{x \in B}$ \vspace{3mm}
\item[A1'] \label{A1p} \hspace{2mm} $\underset{x \in B^c}{\sup} \dfrac{\E^{   \mu   }\bigl[[v_0(r(x,Z)) - v_0(x)]_+\bigr]}{\abs{f(x)} + 1} < \infty$ \vspace{3mm}
\item[A2] \label{A2} \hspace{2mm} $P_\mu v_1(x) \le v_{1}(x) - v_0^2(x) + b$ \vspace{1mm}
\end{enumerate}
Then, $X$ is positive Harris-recurrent with equilibrium distribution $\pi_\mu$, and $\pi_\mu f$ is finite.
Moreover, the influence function $\dot{\psi}_\mu$ for the estimation of $\pi_\mu f$ is given by (\ref{ifee}), and $\mu \dot{\psi}_\mu^2 < \infty$.
\end{theorem}

\vspace{3mm}

In Theorem \ref{T1}, \hyperref[A1]{A1} and \hyperref[A2]{A2} are standard conditions for the population chain, which guarantee the existence of the equilibrium distribution as well as existence of and suitable $\mu$-square-integrability of solutions to the Poisson equation.
However, the following Example \ref{random-walk-example} and Proposition \ref{random-walk-proposition} show that some additional regularity beyond \hyperref[A1]{A1} and \hyperref[A2]{A2} is required to control the behavior of the perturbed population chain, when driven by $\mu_{g,\epsilon}$ for any $g$ outside of a co-dimension one subspace of $L^\infty_0(\mu)$ and any $\epsilon > 0$ sufficiently small.
The proof of Proposition \ref{random-walk-proposition} is provided in Appendix \ref{additional_proofs_counterexamples_structure}.

\vspace{3mm}

\begin{example} \label{random-walk-example}
    The state space of the $(r,\mu)$-SKUD chain is $\mathcal{S} = \mathbb{Z}$, and the recursive map is:
\begin{subequations}
\begin{empheq}[left={ \qquad \qquad \qquad \qquad \qquad \qquad \quad 
r(x,z) = \empheqlbrace}]{align}
& x + 1 & \quad z \le p_x \,\, \qquad \qquad \qquad \qquad \qquad \qquad \qquad \nonumber \\
& x - 1 & \quad z > p_x, \qquad \qquad \qquad \qquad \qquad \qquad \qquad \nonumber
\end{empheq}
\end{subequations}
where
\begin{align}
    p_x = \frac{1}{2} - \frac{2 \, \textnormal{sgn}(x)}{\abs{x} + 4}, \nonumber
\end{align} 
and the driving noise distribution $\mu = \textnormal{Uniform}[0,1]$.
(Note that $\textnormal{sgn}(0) = 0$ and $p_x = 1 - p_{-x}$ for all $x \in \mathbb{Z}$.)
\end{example}

\vspace{3mm}

\begin{proposition} \label{random-walk-proposition}
    In Example \ref{random-walk-example}, for any bounded $f : \mathbb{R} \to \mathbb{R}$, \hyperref[A1]{A1} and \hyperref[A2]{A2} hold.
    However, \hyperref[A1p]{A1'} does not, and there exists a hyperplane $\mathcal{H} := \{ g \in L^\infty_0(\mu) : \int_0^{1/2} g(z) dz = 0 \}$ of $L^\infty_0(\mu)$ such that the perturbed population chain driven by $\mu_{g,\epsilon}$, for any $g \in (L^\infty_0(\mu) \setminus \mathcal{H})$ and $\epsilon \in (0,\|g\|_\infty^{-1})$, is transient.
    Thus, in a strong sense, the influence function for any equilibrium expectation functional at $\mu$ cannot be defined as described in Section \ref{statistical_efficiency_overview}.
    Consequently, an extra condition like \hyperref[A1p]{A1'} is needed for the conclusions of Theorem \ref{T1} to hold.
\end{proposition}

\vspace{3mm}

For Harris chains that are geometrically-regular (for reference, see Chapter 15 of \cite{meyn_etal2009}), we formulate conditions in Proposition \ref{T2} that are simpler than those in Theorem \ref{T1}.
Here, \hyperref[A3]{A3} ensures geometric regularity for both the population and perturbed population chains; \hyperref[A3]{A3} implies stronger regularity than the combination of \hyperref[A1]{A1} and \hyperref[A1p]{A1'}.
Accordingly, \hyperref[A3]{A3} ensures the existence of the influence function $\dot{\psi}_\mu$, and \hyperref[A2]{A2} from Theorem \ref{T1} ensures that it is $\mu$-square-integrable.
The proof of Proposition \ref{T2} is provided in Appendix \ref{additional_proofs_influence_function}.

\vspace{3mm}

\begin{proposition} \label{T2}
Let $X$ be an $(r,\mu)$-SKUD chain.
Suppose there exist a small set $B \subset \mathcal{S}$, a function $v_0 : \mathcal{S} \to [1,\infty)$, and constants $\gamma \in (0,1)$ and $b > 0$ such that
\vspace{1mm}
\begin{enumerate}
\item[A3] \label{A3} \hspace{2mm} $P_\mu v_0(x) \le \gamma v_0(x) + b \indic{x \in B}$. \vspace{1mm}
\end{enumerate}
Suppose there also exists a function $v_1 : \mathcal{S} \to [1,\infty)$ for which \hyperref[A2]{A2} holds with the $v_0$ here.
Then, for any function $f : \mathcal{S} \to \mathbb{R}$ with $\norm{f}_{v_0} < \infty$, the conclusions of Theorem \ref{T1} hold.
\end{proposition}

\vspace{3mm}

\begin{remark} \label{remark0}
From the \hyperref[convolutiontheorem]{Convolution Theorem}, the minimum possible asymptotic variance among regular estimators of $\pi_\mu f$ is given by $\mu\dot{\psi}_\mu^2$.
Knowledge of the recursive map $r$ and access to a sample (say) of size $n$ from the driving noise distribution $\mu$ provides an asymptotic variance reduction in estimating $\pi_\mu f$ compared to a time average of $f$ over $n$ state transitions of the population chain (without exploiting the SKUD property).
Define $D(x,z) := \hat{f}_\mu(r(x,z)) - P_\mu \hat{f}_\mu(x)$, so that $\dot{\psi}_\mu(z) = \E^{\pi_\mu}[D(X,z)]$.
Then, using Jensen's inequality,
\begin{align}
    \mu\dot{\psi}_\mu^2 = \E^{   \mu   }\left[ \E^{\pi_\mu}[D(X,Z) \mid Z]^2 \right] \le \E^{   \mu   }\left[ \E^{\pi_\mu}\left[D(X,Z)^2 \right] \right], \nonumber
\end{align}
where the right-most term is the asymptotic variance in the Markov chain CLT corresponding to a time average of $f$ over state transitions of the population chain; see Theorem 21.2.5 of \cite{douc_etal2018}.
\end{remark}

\vspace{1mm}

\subsubsection{Influence Functions for Chains with Continuity Properties} \label{influence_function_continuity}

In this section, we derive influence functions for equilibrium expectations for chains under continuity conditions.
This is different from our theory for Harris chains, which does not utilize the underlying topological structure of the state space or the continuity of the recursive map.

We develop influence function theory for contractive chains in Theorem \ref{T7} below, assuming $(\mathcal{S},d)$ is a complete separable metric space.
For contractive chains, see Chapter 20 of \cite{douc_etal2018}.
We say that $\widetilde{d}$ is an $(\mathcal{S},d^p)$-\textit{semimetric} if $\widetilde{d} : \mathcal{S} \times \mathcal{S} \to [0,\infty)$ is symmetric, lower-semicontinuous, and satisfies $\widetilde{d}(x,y) = 0$ if and only if $x = y$, and $d^p(x,y) \le \widetilde{d}(x,y)$ for some $p \ge 1$ and all $x, y \in \mathcal{S}$. 
For $\widetilde{d}$ satisfying such properties (which includes the original metric $d$), we use $\textnormal{Lip}(\mathcal{S},\widetilde{d})$ to denote the set of functions $h : \mathcal{S} \to \mathbb{R}$ such that 
\begin{align}
     \norm{h}_{\textnormal{Lip}(\mathcal{S},\widetilde{d})} := \sup_{x \ne y} \frac{\abs{h(x) - h(y)}}{\widetilde{d}(x,y)} < \infty. \label{Lipschitz_norm_definition}
\end{align}

\vspace{1mm}

\begin{remark}
    Note that $\widetilde{d}$ may not be a true metric as it need not satisfy the triangle inequality.
    The option to use semimetrics $\widetilde{d}$ provides additional flexibility to modify the metric $d$ so that more functions satisfy the Lipschitz continuity condition in (\ref{Lipschitz_norm_definition}).
    As an example, let $\mathcal{S} = \mathbb{R}$, $d(x,y) = \abs{x-y}$ and $h(x) = \abs{x}^a$ for any $a \ge 1$.
    For $\widetilde{d}(x,y) := d(x,y)(1 + \abs{x}^{a-1} + \abs{y}^{a-1})$, we have $\norm{h}_{\textnormal{Lip}(\mathcal{S},\widetilde{d})} < a$, whereas $\norm{h}_{\textnormal{Lip}(\mathcal{S},d)} = \infty$.
    This capability provided by semimetrics is important for handling, e.g., higher moments in equilibrium for contractive chains.
\end{remark}

\vspace{3mm}

The development of Theorem \ref{T7} is similar to that of Theorem \ref{T1}, as sketched in Section \ref{influence_function_harris_chain}.
Condition \hyperref[A4]{A4} ensures that both the population and perturbed population chains are contractive on average.
Similar to Proposition \ref{T2}, the strict contraction in \hyperref[A4]{A4} allows it to hold for both chains.
Together, \hyperref[A4]{A4}, \hyperref[A4p]{A4'} and \hyperref[A5]{A5} ensure that each chain possesses a unique equilibrium distribution, despite the possible lack of irreducibility.
These conditions, together with $\widetilde{d}(x,y) \le v_0(x) + v_0(y)$, also ensure finiteness of equilibrium expectations for $f \in \textnormal{Lip}(\mathcal{S},\widetilde{d})$ for both chains (see Chapter 20 of \cite{douc_etal2018}).
Additionally, these conditions ensure the existence of and a bound on a solution $\hat{f}_{\mu_{g,\epsilon}}$ to the Poisson equation in (\ref{Poisson_equation_perturbed}) for the perturbed population chain (Proposition 21.2.3 of \cite{douc_etal2018}).
Condition \hyperref[A2]{A2} from Theorem \ref{T1}, together with the conditions below, ensure the convergence of the right side of (\ref{key_perturbed_equilibrium_3}) to (\ref{key_perturbed_equilibrium_limit}) as $\epsilon \downarrow 0$, as well as the $\mu$-square integrability of the influence function $\dot{\psi}_\mu$.
The proof of Theorem \ref{T7} is provided in Appendix \ref{appendix101}.

\vspace{3mm}

\begin{theorem} \label{T7}
Let $X$ be an $(r,\mu)$-SKUD chain on a complete separable metric space $(\mathcal{S},d)$.
Suppose there exist an $(\mathcal{S},d^p)$-semimetric $\widetilde{d}$ and a function $v_0 : \mathcal{S} \to [1,\infty)$ satisfying $\widetilde{d}(x,y) \le v_0(x) + v_0(y)$ for all $x,y \in \mathcal{S}$, a function $v_1 : \mathcal{S} \to [1,\infty)$ and a constant $b > 0$, such that the following conditions hold, along with \hyperref[A2]{A2} from Theorem \ref{T1}. \vspace{3mm}
\begin{enumerate}
\item[A4] \label{A4} \hspace{2mm} $\underset{x \ne y}{\sup} \dfrac{\E^{   \mu   }[\widetilde{d}(r(x,Z),r(y,Z))]}{\widetilde{d}(x,y)} < 1$ \vspace{3mm}
\item[A4'] \label{A4p} \hspace{2mm} $\E^{   \mu   }[\widetilde{d}(x',r(x',Z))] < \infty$, \, for some $x' \in \mathcal{S}$ \vspace{3mm}
\item[A5] \label{A5} \hspace{2mm} $\underset{x \ne y}{\sup} \dfrac{\E^{   \mu   }[d^p(r(x,Z),r(y,Z))]}{d^p(x,y)} < \infty$ \vspace{3mm}
\end{enumerate}
Then, $X$ has a unique equilibrium distribution $\pi_\mu$, and for any function $f \in \textnormal{Lip}(\mathcal{S},\widetilde{d})$, $\pi_\mu f$ is finite.
Moreover, the influence function $\dot{\psi}_\mu$ for the estimation of $\pi_\mu f$ is given by (\ref{ifee}), and $\mu \dot{\psi}_\mu^2 < \infty$.
\end{theorem}

\vspace{1mm}

\subsection{Plug-in Estimation of Equilibrium Expectations in Discrete State Space} \label{discrete-plug-in-section}

In this section, we study plug-in estimation of equilibrium expectations in discrete state spaces, establishing consistency and a CLT.
The CLT here builds on the influence function theory from Section \ref{influence_function_harris_chain}.

As we saw in Example \ref{simple_inconsistency_example} from the Introduction, plug-in estimation can be inconsistent even in the simpler discrete state space setting.
In Proposition \ref{simple_inconsistency_example_recurrence_classification} below, we formally characterize the theoretical properties of the chain from that example.
We first provide a recurrence classification.
We then show that when the population chain is positive recurrent, the functional that is the first moment equilibrium expectation evaluated at $\mu$ is finite and its corresponding influence function exists and is $\mu$-square integrable.
Thus, interestingly, the functional is discontinuous (plug-in is inconsistent) with respect to the topology of total variation on the space of probability measures, yet directionally differentiable (the influence function exists).
Given that the total variation topology is a strong topology, this suggests that the functional can be highly sensitive to perturbations of the input driving noise distribution.
(Note that here, the discrete nature of the population driving noise distribution $\mu$ allows $\mu_n$ to converge in total variation to $\mu$, a.s. as $n \to \infty$.)
The proof of Proposition \ref{simple_inconsistency_example_recurrence_classification} is provided in Appendix \ref{additional_proofs_counterexamples_structure}. 

\vspace{3mm}

\begin{proposition} \label{simple_inconsistency_example_recurrence_classification}
    In Example \ref{simple_inconsistency_example}, the population chain is positive recurrent for $\beta \in (1,2)$, null recurrent for $\beta = 2$, and transient for $\beta > 2$.
    Moreover, for $\beta \in (1,2)$ and $f(x) = x$, we have for the population chain: $\pi_\mu f$ is finite, the influence function $\dot{\psi}_\mu$ for $\pi_\mu f$ exists with the expression in (\ref{ifee}), and $\mu \dot{\psi}_\mu^2 < \infty$.
    
    However, for any $\beta > 1$, if $\mu_n(\{0\}) > 0$, then the empirically-driven chain is transient with $X_k \to \infty$ a.s. as $k \to \infty$.
\end{proposition}

\vspace{3mm}

\begin{remark}
    If $\mu$ has finite support, then a.s. for $n$ sufficiently large, $\mu_n$ will have the same finite support, with only different support probabilities.
    Then, the issues discussed above regarding the discrepancy between the population and empirically-driven chains and the inconsistency of plug-in estimation vanish under mild regularity conditions on the population chain.
\end{remark}

\vspace{3mm}

From Example \ref{simple_inconsistency_example} and Proposition \ref{simple_inconsistency_example_recurrence_classification}, we see that in order to establish consistency (and additionally, CLTs) for plug-in estimators of equilibrium expectations, we need more control over the dynamics of the population (and empirically-driven) chain than that used to develop the influence function theory.
As previously mentioned, we will use ``uniform'' versions of Lyapunov conditions, which are well-suited for analysis in the SKUD framework and are explained in the following Remark \ref{remark_uniform_lyapunov_equilibrium}.
These uniform Lyapunov conditions are stronger than classical Lyapunov conditions, but they are aligned with how one typically verifies the classical Lyapunov conditions for many applications involving, e.g., queueing, inventory and state space models.
(Note that these uniform Lyapunov conditions are only used for our plug-in estimator theory; classical Lyapunov conditions are used for our influence function theory.)

\vspace{3mm}

\begin{remark} \label{remark_uniform_lyapunov_equilibrium}
Classically, Lyapunov conditions used for stability and equilibrium analysis of Markov chains (see \cite{meyn_etal2009} and \cite{douc_etal2018}) have the form:
\begin{align}
    P_\mu v(x) \le v(x) - w(x), \label{generic_lyapunov_form_equilibrium_0}
\end{align}
for $x \in B^c$ (outside of some ``central'' set $B \subset \mathcal{S}$), and some functions $v : \mathcal{S} \to [1,\infty)$ and $w : \mathcal{S} \to [1,\infty)$,
which is equivalent to (re-defining $w$ by multiplicative scaling):
\begin{align}
   \sup_{x \in B^c} \E^{   \mu   }\left[ \frac{v(r(x,Z)) - v(x)}{w(x)} \right] < 0. \label{generic_lyapunov_form_equilibrium}
\end{align}
We will assume stronger uniform Lyapunov conditions of the form:
\begin{align}
    \E^{   \mu   }\left[ \sup_{x \in B^c} \frac{v(r(x,Z)) - v(x)}{w(x)} \right] < 0, \label{generic_uniform_lyapunov_form_equilibrium}
\end{align}
i.e., there exists a function $h : \mathcal{Z} \to \mathbb{R}$ such that
\begin{align}
    \sup_{x \in B^c} \frac{v(r(x,z)) - v(x)}{w(x)} \le h(z) \label{heuristic_lyapunov_analysis_equilibrium}
\end{align}
for $\mu$-a.e. (almost every) $z$, and $\E^{   \mu   }[h(Z)] < 0$.
The benefit of the stronger form is that by the strong law of large numbers (SLLN), a.s. for $n$ sufficiently large,
\begin{align}
     \E^{   \mu_n   }\left[ \sup_{x \in B^c} \frac{v(r(x,Z)) - v(x)}{w(x)} \right] \le \E^{   \mu_n   }[h(Z)] < 0, \nonumber
\end{align}
and thus,
\begin{align}
    \sup_{x \in B^c} \E^{   \mu_n   }\left[ \frac{v(r(x,Z)) - v(x)}{w(x)} \right] < 0, \label{final_lyapunov_equilibrium}
\end{align}
which is the same condition as in (\ref{generic_lyapunov_form_equilibrium}), but with $\mu_n$ in the place of $\mu$.
\end{remark}

\vspace{3mm}

In Proposition \ref{countable-consistency} below, we establish consistency of plug-in estimators of equilibrium expectations for discrete state space chains.
Recall that a function $q : \mathcal{S} \to \mathbb{R}$ is \textit{coercive} if there exists a sequence of compact sets $C_j \subset \mathcal{S}$ such that $C_j \uparrow \mathcal{S}$ and $\lim_{j \to \infty} \bigl(\inf_{x \in C_j^c} q(x)\bigr) = \infty$.
(In the discrete state space setting, compact is replaced by finite.)
Irreducibility and \hyperref[B1]{B1} ensure the existence, uniqueness and tightness of equilibrium distributions $\pi_\mu$ and $\pi_{\mu_n}$ for both the population and empirically-driven chains.
From this, we have that $\pi_{\mu_n}$ converges to $\pi_\mu$ in total variation, a.s. as $n \to \infty$.
Then, consistency follows from the uniform integrability provided by \hyperref[B1]{B1} with $\abs{f}^a + 1$, $a > 1$ in the place of $q$.
The proof of Proposition \ref{countable-consistency} is provided in Appendix \ref{additional_proofs_consistency_clt}.

\vspace{3mm}

\begin{proposition} \label{countable-consistency}
Let $X$ be an $(r,\mu)$-SKUD chain that is irreducible on a discrete state space $\mathcal{S}$.
Suppose there exist a finite set $L \subset \mathcal{S}$, a function $v_2 : \mathcal{S} \to [1,\infty)$, and a coercive function $q : \mathcal{S} \to [1,\infty)$ such that the following condition holds.
\vspace{3mm} 
\begin{enumerate}
\item[B1] \label{B1} \hspace{2mm} $\E^{   \mu   } \Biggl[ \underset{x \in L^c}{\sup} \; \dfrac{v_2(r(x,Z)) - v_2(x)}{q(x)} \Biggr] < 0, \quad \E^{   \mu   }\Biggl[ \underset{x \in L}{\max} \; v_2(r(x,Z)) \Biggr] < \infty$ \vspace{3mm}
\end{enumerate}
For a given function $f : \mathcal{S} \to \mathbb{R}$, suppose also that \hyperref[B1]{B1} holds with $\abs{f}^a + 1$, for some $a > 1$, in the place of $q$ (allowing for different $L$ and $v_2$).

Then, $X$ has a unique equilibrium distribution $\pi_\mu$, and $\pi_\mu f$ is finite.
Also, a.s. for $n$ sufficiently large, the empirically-driven chain has a unique equilibrium distribution $\pi_{\mu_n}$.
Moreover, $\pi_{\mu_n}$ converges to $\pi_\mu$ in total variation and $\pi_{\mu_n} f \to \pi_\mu f$, a.s. as $n \to \infty$.
\end{proposition}

\vspace{3mm}

We now discuss CLTs for plug-in estimators of equilibrium expectations, starting with the following high-level sketch.
Suppose there exists a unique equilibrium distribution $\pi_{\mu_n}$ for the empirically-driven chain corresponding to each $\mu_n$ (a.s. for $n$ sufficiently large).
We start with the Poisson equation in (\ref{Poisson_equation}) for the population chain (with $\nu = \mu$) and apply $\pi_{\mu_n}$ to both sides to obtain:
\begin{align}
\pi_{\mu_n} f - \pi_\mu f = \pi_{\mu_n}\bigl( P_{\mu_n} - P_\mu \bigr) \hat{f}_\mu, \nonumber
\end{align}
where $P_{\mu_n}(x,dy) = n^{-1} \sum_{i=1}^n \indic{r(x,Z_i) \in dy}$.
The key property to show is
\begin{align}
    \sqrt{n} \, \pi_{\mu_n} \left( P_{\mu_n} - P_{\mu} \right) \hat{f}_\mu = \sqrt{n} \, \pi_{\mu} \left( P_{\mu_n} - P_{\mu} \right) \hat{f}_\mu + o_{\,\P}(1), \label{key_clt_equilibrium}
\end{align}
i.e., as $n \to \infty$, we can replace $\pi_{\mu_n}$ by $\pi_{\mu}$.
Then, from the dominant term on the right side of (\ref{key_clt_equilibrium}), with influence function $\dot{\psi}_\mu$ as expressed in (\ref{ifee}) and under the condition that $\mu \dot{\psi}_{\mu}^2 < \infty$, the CLT with asymptotic variance $\mu \dot{\psi}_{\mu}^2$ follows directly from:
\begin{align}
    \sqrt{n} \, \pi_{\mu} \left( P_{\mu_n} - P_{\mu} \right) \hat{f}_\mu & = \sqrt{n} \frac{1}{n} \sum_{i=1}^n \left( \int \hat{f}_\mu(r(x,Z_i)) \pi_{\mu}(dx) - \pi_{\mu} \hat{f}_\mu \right) \nonumber \\
    & = \frac{1}{\sqrt{n}} \sum_{i=1}^n \dot{\psi}_{\mu}(Z_i). \nonumber
\end{align}

In Theorem \ref{countable-clt} below, we build on the setup of the consistency result in Proposition \ref{countable-consistency} and develop a CLT for plug-in estimation of equilibrium expectations based on the above sketch.
Here, we have the properties provided by \hyperref[B1]{B1} in Proposition \ref{countable-consistency} with $w$ in the place of $q$, noting that \hyperref[B3]{B3} implies $w$ is coercive.
Condition \hyperref[B2]{B2} ensures the finiteness of $\pi_\mu f$ and $\pi_{\mu_n} f$, as well as the existence of and a bound on the solution $\hat{f}_\mu$ to the Poisson equation in (\ref{Poisson_equation}) for the population chain (with $\nu = \mu$).
With these aspects in place, the key property in (\ref{key_clt_equilibrium}) follows from \hyperref[B3]{B3} and the bound on $\hat{f}_\mu$.
These conditions are sufficient for Theorem \ref{T1} to hold, which ensures that $\dot{\psi}_\mu$ in (\ref{ifee}) is the influence function and is $\mu$-square integrable, i.e., the CLT asymptotic variance is finite.
The proof of Theorem \ref{countable-clt} is provided in Appendix \ref{proof-countable-clt}. 

\vspace{3mm}

\begin{theorem} \label{countable-clt}
Let $X$ be an $(r,\mu)$-SKUD chain that is irreducible on a discrete state space $\mathcal{S}$.
For a given function $f : \mathcal{S} \to \mathbb{R}$, suppose there exist a finite set $B \subset \mathcal{S}$, a function $v_3 : \mathcal{S} \to [1,\infty)$, and a function $w : \mathcal{S} \to [1,\infty)$ such that \hyperref[B1]{B1} in Proposition \ref{countable-consistency} holds with $w$ in the place of $q$, along with the following conditions.
\vspace{3mm}
\begin{enumerate}
\item[B2] \label{B2} \hspace{2mm} $\E^{   \mu   } \Biggl[ \underset{x \in B^c}{\sup} \; \dfrac{v_3(r(x,Z)) - v_3(x)}{\abs{f(x)} + 1} \Biggr] < 0, \quad \E^{   \mu   }\Biggl[ \underset{x \in B}{\max} \; v_3(r(x,Z)) \Biggr] < \infty$ \vspace{3mm}
\item[B3] \label{B3} \hspace{2mm} $\sum_{x \in \mathcal{S}} \dfrac{P_\mu v_3^2(x)}{w^2(x)} < \infty$ \vspace{3mm}
\end{enumerate}

Then, the conclusions of Theorem \ref{T1} hold, with influence function $\dot{\psi}_\mu$ given by (\ref{ifee}) and satisfying $\mu \dot{\psi}_\mu^2 < \infty$.
Also, a.s. for $n$ sufficiently large, the empirically-driven chain has a unique equilibrium distribution $\pi_{\mu_n}$.
Moreover, the plug-in estimator $\pi_{\mu_n} f$ for estimating $\pi_\mu f$ satisfies the CLT expansion
\begin{align*}
\sqrt{n} \left( \pi_{\mu_n} f - \pi_\mu f \right) = \frac{1}{\sqrt{n}} \sum_{i=1}^n \dot{\psi}_\mu(Z_i) + o_{\,\P}(1).
\end{align*}
Thus, $\pi_{\mu_n} f$ is statistically efficient and regular.
\end{theorem}

\vspace{1mm}

\subsection{Plug-in Estimation of Equilibrium Expectations in Continuous State Space} \label{continuous-plug-in-section}

When the state space is continuous, plug-in estimation of equilibrium expectations faces further fundamental challenges.
In Proposition \ref{dichotomy} below, we establish a dichotomy that applies to all empirically-driven chains, which has implications for the estimation task at hand.
The proof of Proposition \ref{dichotomy} is provided in Appendix \ref{additional_proofs_counterexamples_structure}.

\vspace{3mm}

\begin{proposition} \label{dichotomy}
For any population chain (driven by $\mu$), the corresponding empirically-driven chain (driven by $\mu_n$, with any fixed sample size $n$) has exactly one of the following two properties: (i) it possesses an accessible atom, or (ii) it is not $\varphi$-irreducible for any measure $\varphi$.
\end{proposition}

\vspace{3mm}

In case (i), we naturally focus on settings where the population chain is a positive recurrent Harris chain with an accessible atom, and the empirically-driven chain inherits these properties.
We develop this theory in Section \ref{clt_atomic}.

In case (ii), we focus on settings where neither the population chain nor the empirically-driven chain has an accessible atom.
Even when the population chain has a unique equilibrium distribution in this case, analysis of the empirically-driven chain may be problematic because Proposition \ref{dichotomy} says that it will not be $\varphi$-irreducible, and thus may not have an equilibrium distribution.
As a remedy, we assume that the population chain has suitable continuity properties that the empirically-driven chain inherits.
This endows the empirically-driven chain with the existence (and also uniqueness in some settings) of $\pi_{\mu_n}$, almost surely (a.s.) for $n$ sufficiently large.
See Section \ref{clt_continuity} for this theory.

In continuous state space settings, there are also additional causes of inconsistency for plug-in estimation of equilibrium (and non-equilibrium) expectations.
In Example \ref{specific_inconsistency_example} below, the recursive map $r$ is sensitive to discreteness of the driving noise distribution that is plugged in.
The discrepancy between the continuous $\mu$ and discrete $\mu_n$ causes their respective chains to have very different behavior when starting in states with large $Y$-component values.
Plug-in is inconsistent here even though both the population and empirically-driven chains are $\varphi$-irreducible.

\vspace{3mm}

\begin{example} \label{specific_inconsistency_example}
Let $X = (X_k : k \ge 0)$ be an $(r,\mu)$-SKUD chain, with $X_k = (Y_k,Z_k)$ and state space $\mathcal{S} = \{2^{2^j} : j \ge 0 \} \times [0,1]$.
The $Y$ component evolves as follows, and $Z_k \overset{\textnormal{iid}}{\sim} \mu := \textnormal{Uniform}[0,1]$.
\begin{subequations}
\begin{empheq}[left={Y_{k+1}=\empheqlbrace}]{align}
& 2 \hspace{16mm} | Z_{k+1} - Z_k | > \frac{1}{4 Y_k^2} \label{reset} \\
& Y_k^2 \hspace{13.2mm} | Z_{k+1} - Z_k | \le \frac{1}{4 Y_k^2} \label{jump}
\end{empheq}
\end{subequations}
\end{example}

\vspace{3mm}

As established in Proposition \ref{prop11}, the population chain, its equilibrium expectation, and its influence function are all well-behaved because large transitions via (\ref{jump}) are balanced by correspondingly small probabilities.
However, for a fixed sample size of $n$, the empirically-driven chain will always transition via (\ref{jump}) with probability at least $n^{-1}$ because ties can occur among $Z_k$ and $Z_{k+1}$.
For $\ell$ large, the probability of $\ell$ transitions via (\ref{jump}) ($\ge n^{-\ell}$) cannot counteract the large state after such transitions ($\ge 2^{2^\ell}$), and so the plug-in equilibrium expectation estimate will be infinite.
Thus, the functional here is discontinuous (plug-in is inconsistent) with respect to the topology of weak convergence on the space of probability measures, yet directionally differentiable (influence function exists).
The proof of Proposition \ref{prop11} is provided in Appendix \ref{additional_proofs_counterexamples_structure}.

\vspace{3mm}

\begin{proposition} \label{prop11}
In Example \ref{specific_inconsistency_example}, for $f(y,z) = y$, we have for the population chain: $\pi_\mu f$ is finite, the influence function $\dot{\psi}_\mu$ for $\pi_\mu f$ exists with the expression in (\ref{ifee}), and $\mu \dot{\psi}_\mu^2 < \infty$.
However, for the empirically-driven chain, we have $\pi_{\mu_n} f = \infty$ a.s. for any $n \ge 2$.
\end{proposition}

\vspace{3mm}

The inconsistency mechanism in Example \ref{specific_inconsistency_example} readily generalizes to other settings including non-equilibrium expectations.
A basic recipe is given in the following Example \ref{general_inconsistency_example}.
When $\mu$ is a continuous distribution, the population chain only evolves according to (\ref{transition1}).
However, in each time period, with probability $n^{-1}$, there is a tie between consecutive driving noise variables $Z_k$ and $Z_{k+1}$, in which case the empirically-driven chain transitions via (\ref{transition2}).
The difference between the $r_1$ and $r_2$ recursive maps can result in the population chain and empirically-driven chain having substantially different behavior over long time horizons.

\vspace{3mm}

\begin{example} \label{general_inconsistency_example}
Let $X = (X_k : k \ge 0)$ be an $(r,\mu)$-SKUD chain, with $X_k = (Y_k,Z_k)$ and state space $\mathcal{S} = \mathcal{Y} \times \mathcal{Z}$.
The $Y$ component evolves according to:
\begin{subequations}
\begin{empheq}[left={\qquad \qquad \qquad \qquad \qquad Y_{k+1}=\empheqlbrace}]{align}
& r_1(Y_k,Z_{k+1}) & Z_k \ne Z_{k+1} \,\, \qquad \qquad \qquad \qquad \quad \label{transition1} \\
& r_2(Y_k,Z_{k+1}) & Z_k = Z_{k+1}, \qquad \qquad \qquad \qquad \quad \label{transition2}
\end{empheq}
\end{subequations}
where $r_1$ and $r_2$ are different recursive maps, and $Z_k \overset{\textnormal{iid}}{\sim} \mu$, which is a continuous distribution.
\end{example}

\vspace{1mm}

\subsubsection{Plug-in Estimation for Chains with an Atom} \label{clt_atomic}

In this section, we work in the setting of case (i) (associated with Proposition \ref{dichotomy}), where the population chain is a Harris chain with an accessible (strong) atom, and the empirically-driven chain inherits these properties.
We develop a CLT for plug-in estimation of equilibrium expectations, and an accompanying consistency result for plug-in estimation of asymptotic variance.
The CLT here builds on the influence function theory from Section \ref{influence_function_harris_chain}.

We use the following definition for an accessible strong atom, which is convenient for our SKUD setting.
It is a slightly stronger version of the usual definition of accessible atom from Chapter 5 of \cite{meyn_etal2009}, but the difference is generally inconsequential in applications.

\vspace{3mm}

\begin{definition} \label{strong_atom}
    An $(r,\mu)$-SKUD chain $X$ on a state space $\mathcal{S}$ is said to possess a \textbf{strong atom} $A$ if there exists a mapping $\overline{r} : \mathcal{Z} \to \mathcal{S}$ such that for $\mu$-almost every $z$, $r(x,z) = \overline{r}(z)$ for every $x \in A$.
    If $\sum_{k=1}^\infty P_\mu^k(x,A) > 0$ for all $x \in \mathcal{S}$, then the strong atom $A$ is \textbf{accessible}.
\end{definition}

\vspace{3mm}

\begin{remark} \label{strong_atom_remark}
    For an irreducible $(r,\mu)$-SKUD chain on a countable state space, every state is an accessible strong atom, as in Definition \ref{strong_atom}.
    In particular, this covers various inventory systems; see, e.g., the examples in Sections \ref{inventory_backordering} and \ref{inventory_lost_sales}.
\end{remark}

\vspace{3mm}

We establish the CLT in Theorem \ref{T5} below directly using the following decomposition.
\begin{align}
    \sqrt{n} (\pi_{\mu_n} f - \pi_\mu f) = \sqrt{n} (\pi_{\mu_n} f - V_n) + \sqrt{n} (V_n - U_n) + \sqrt{n} (U_n - \pi_\mu f) \label{u-v-statistic-equilibrium-decomposition}
\end{align}
In (\ref{u-v-statistic-equilibrium-decomposition}), we use a regenerative cycle representation of the plug-in estimator $\pi_{\mu_n} f$ and truncate it at a time horizon $m_n = o(\sqrt{n})$ (with $m_n \to \infty$ as $n \to \infty$), which results in the V-statistic $V_n$ with kernel order $m_n$.
Condition \hyperref[C1]{C1} is a uniform Lyapunov condition (as discussed in Remark \ref{remark_uniform_lyapunov_equilibrium} above), which together with \hyperref[C1p]{C1'}, ensures a suitable polynomial rate of convergence to equilibrium (Theorem 3.6 of \cite{jarner_etal2002}) for both the population and empirically-driven chains, so that $\sqrt{n} (\pi_{\mu_n} f - V_n) = o_{\, \P}(1)$.
(The purpose of \hyperref[C1p]{C1'} is to help make the verification of \hyperref[C1]{C1} easier; \hyperref[C1p]{C1'} is unnecessary if \hyperref[C1]{C1} holds with $A$ replacing $B$.)
Corresponding to $V_n$, $U_n$ is a U-statistic with kernel order $m_n$, and \hyperref[C2]{C2} ensures that $\sqrt{n} (V_n - U_n) = o_{\, \P}(1)$.
Then, the desired CLT is derived from the behavior of $\sqrt{n} (U_n - \pi_\mu f)$ (see Lemma \ref{prop3} in Appendix \ref{tech-u}), and Theorem \ref{T1} ensures that $\dot{\psi}_\mu$ in (\ref{ifee}) is the influence function and is $\mu$-square integrable, i.e., the CLT asymptotic variance is finite.
The proof of Theorem \ref{T5} is provided in Appendix \ref{appendix13}.

\vspace{3mm}

\begin{theorem} \label{T5}
Let $X$ be an $(r,\mu)$-SKUD chain with a strong atom $A$.
Suppose there exist a set $B \subset \mathcal{S}$, a function $v_2 : \mathcal{S} \to [1,\infty)$ bounded on $A \cup B$, an integer $t \ge 1$, and constants $\beta \in (1/2,1)$ and $\beta' \in (0, 2 \beta - 1)$ or $\beta = \beta' = 1$, such that the following conditions hold.
\vspace{3mm} 
\begin{enumerate}
\item[C1] \label{C1} \hspace{2mm} $\E^{   \mu   } \Biggl[ \underset{x \in B^c}{\sup} \; \dfrac{v_2(r(x,Z)) - v_2(x)}{v_2^\beta(x)} \Biggr] < 0, \quad \E^{   \mu   }\Biggl[ \underset{x \in B}{\sup} \; v_2(r(x,Z)) \Biggr] < \infty$ \vspace{3mm}
\item[C1'] \label{C1p} \hspace{2mm} $\E^{   \mu   } \biggl[ \underset{x \in B}{\inf} \; \indic{(r_t \circ r_{t-1} \circ \dots \circ r_1)(x) \in A}  \biggr] > 0$ \vspace{3mm}
\item[C2] \label{C2} \hspace{2mm} $\E^{   \mu   } \Biggl[ \biggl( \underset{x \in \mathcal{S}}{\sup} \; \dfrac{v_2(r(x,Z))}{v_2(x)} \biggr)^{2\beta' + 1 - \beta} \Biggr] < \infty$ \vspace{3mm}
\end{enumerate}
Let $f : \mathcal{S} \to \mathbb{R}$ be any function with $\norm{f}_{v_2^{\beta'}} < \infty$.
Suppose also that \hyperref[A1]{A1}, \hyperref[A1p]{A1'} and \hyperref[A2]{A2} in Theorem \ref{T1} hold for the $f$ here.
(Note: if \hyperref[C1]{C1} holds with $v_2 = v_0$, then \hyperref[C1]{C1} replaces \hyperref[A1]{A1} and \hyperref[A1p]{A1'}.) 

Then, the conclusions of Theorem \ref{T1} hold, with influence function $\dot{\psi}_\mu$ given by (\ref{ifee}) and satisfying $\mu \dot{\psi}_\mu^2 < \infty$.
Also, a.s. for $n$ sufficiently large, the empirically-driven chain has an accessible strong atom $A$ and a unique equilibrium distribution $\pi_{\mu_n}$.
Moreover, the plug-in estimator $\pi_{\mu_n} f$ for estimating $\pi_\mu f$ satisfies the CLT expansion
\begin{align*}
\sqrt{n} \left( \pi_{\mu_n} f - \pi_\mu f \right) = \frac{1}{\sqrt{n}} \sum_{i=1}^n \dot{\psi}_\mu(Z_i) + o_{\,\P}(1).
\end{align*}
Thus, $\pi_{\mu_n} f$ is statistically efficient and regular.
\end{theorem}

\vspace{3mm}

\begin{remark}
    For estimating equilibrium expectations for the G/G/1 queue waiting time chain, we can compare Theorem \ref{T5} to the results of \cite{pitts_1994a}, which focuses on non-parametric plug-in estimation of the equilibrium waiting time distribution of the G/G/1 queue.
    The results of \cite{pitts_1994a} apply to equilibrium expectations $\pi_\mu f$, where $f : [0,\infty) \to \mathbb{R}$ has bounded variation on its domain.
    Specifically, Theorem 4.3 and Theorem 5.3 of \cite{pitts_1994a} can be used to establish the CLT, along with statistical efficiency and regularity, for the corresponding plug-in estimator $\pi_{\mu_n} f$.
    \cite{pitts_1994a} requires finite $4 + \epsilon$ moments (for some $\epsilon > 0$) for both the population interarrival and service time distributions, continuity of their CDFs, and also stability of the population chain, i.e., the population mean service time is less than the population mean interarrival time.
    By contrast, in such settings, our Theorem \ref{T5} only requires a finite third moment of the population service time distribution and stability of the population chain.
\end{remark}

\vspace{3mm}

Given the setup of Theorem \ref{T5}, Proposition \ref{prop1} below assumes \hyperref[C2p]{C2'}, which is a slightly stronger version of \hyperref[C2]{C2} (and replaces \hyperref[C2]{C2}), to ensure that the plug-in estimator of $\mu \dot{\psi}_\mu^2$ is consistent.
The proof of Proposition \ref{prop1} is provided in Appendix \ref{appendix18}.

In Sections \ref{single_server_queue}-\ref{inventory_lost_sales}, we consider applications of Theorem \ref{T5} and Proposition \ref{prop1} to the G/G/1 queue waiting time process, as well as the $(s,S)$ inventory system with backordering and lost sales.
We also provide Algorithm \ref{alg1} (discussed in Section \ref{computational}), which is a Monte Carlo procedure for approximating the equilibrium expectation plug-in estimator of Theorem \ref{T5}, together with the corresponding asymptotic variance plug-in estimator of Proposition \ref{prop1}.

\vspace{3mm}

\begin{proposition} \label{prop1}
Under the conditions of Theorem \ref{T5}, with the following condition replacing \hyperref[C2]{C2}, the plug-in estimator $\mu_n \dot{\psi}_{\mu_n}^2$ is consistent for the asymptotic variance $\mu \dot{\psi}_\mu^2$. \vspace{3mm}
\begin{enumerate}
\item[C2'] \label{C2p} \hspace{2mm} $\E^{   \mu   } \Biggl[ \biggl( \underset{x \in \mathcal{S}}{\sup} \; \dfrac{v_2(r(x,Z))}{v_2(x)} \biggr)^{2(\beta' + 1 - \beta)} \Biggr] < \infty$ \vspace{3mm}
\end{enumerate}
\end{proposition}

\vspace{1mm}

\subsubsection{Plug-in Estimation for Chains with Continuity Properties} \label{clt_continuity}

In this section, we work in the setting of case (ii) (associated with Proposition \ref{dichotomy}), where both the population and empirically-driven chains do not have accessible atoms, and thus the empirically-driven chain is not $\varphi$-irreducible.
As mentioned previously, for analytic tractability without $\varphi$-irreducibility, we assume the population chain satisfies continuity properties, which is then inherited by the empirically-driven chain and ensures that it has an equilibrium distribution.
We establish consistency and CLTs for plug-in estimation of equilibrium expectations, and an accompanying consistency result for plug-in estimation of asymptotic variance.
The CLTs here build on the influence function theory from Sections \ref{influence_function_harris_chain} and \ref{influence_function_continuity}.

In Proposition \ref{general-consistency} below, we establish consistency of plug-in estimation of equilibrium expectations when the population chain is a Harris chain with a recursive map $r$ that is continuous in the state component, which implies that it is also a (weak) Feller chain.
Condition \hyperref[D1]{D1} with a small set $B$ ensures that the population chain is positive Harris recurrent.
The continuity of $r$ and \hyperref[D2]{D2} ensure the existence and tightness (as a sequence indexed by $n$) of equilibrium distributions $\pi_{\mu_n}$ for the empirically-driven chain.
(Although the $\pi_{\mu_n}$ may not be unique, $\pi_{\mu_n}$ must be close to $\pi_\mu$ in the weak topology, a.s. for $n$ sufficiently large.
Computationally, it suffices to approximate $\pi_{\mu_n} f$ by taking the time-average of a sufficiently long simulated trajectory of the empirically-driven chain.)
Consistency follows from the uniform integrability provided by \hyperref[D2]{D2} with $\abs{f}^a + 1$, $a > 1$ in the place of $q$.
The proof of Proposition \ref{general-consistency} is provided in Appendix \ref{additional_proofs_consistency_clt}. 

\vspace{3mm}

\begin{proposition} \label{general-consistency}
Let $X$ be an $(r,\mu)$-SKUD chain, where $r$ is continuous in the state component.
Suppose there exist a small set $B \subset \mathcal{S}$, a compact set $L \subset \mathcal{S}$, functions $v_2 : \mathcal{S} \to [1,\infty)$ and $v_3 : \mathcal{S} \to [1,\infty)$, a coercive function $q : \mathcal{S} \to [1,\infty)$ that is bounded on $L$, and a constant $b > 0$ such that the following conditions hold.
\vspace{1mm} 
\begin{enumerate}
\item[D1] \label{D1} \hspace{2mm} $P_\mu v_2(x) \le v_2(x) - 1 + b \indic{x \in B}$ \vspace{3mm}
\item[D2] \label{D2} \hspace{2mm} $\E^{   \mu   } \Biggl[ \underset{x \in L^c}{\sup} \; \dfrac{v_3(r(x,Z)) - v_3(x)}{q(x)} \Biggr] < 0, \quad \E^{   \mu   }\Biggl[ \underset{x \in L}{\sup} \; v_3(r(x,Z)) \Biggr] < \infty$ \vspace{3mm}
\end{enumerate}
Let $f : \mathcal{S} \to \mathbb{R}$ be a continuous function, and suppose also that \hyperref[D2]{D2} holds with $\abs{f(x)}^a + 1$, for some $a > 1$, in the place of $q(x)$ (allowing for different $L$ and $v_3$).

Then, $X$ is positive Harris-recurrent with equilibrium distribution $\pi_\mu$, and $\pi_\mu f$ is finite.
Also, a.s. for $n$ sufficiently large, the empirically-driven chain has an equilibrium distribution $\pi_{\mu_n}$.
Moreover, for any sequence of such equilibrium distributions, we have $\pi_{\mu_n} \Rightarrow \pi_\mu$ and $\pi_{\mu_n} f \to \pi_\mu f$, a.s. as $n \to \infty$.
\end{proposition}

\vspace{3mm}

In Theorem \ref{general-clt} below, we build on the setup of the consistency result in Proposition \ref{general-consistency} and develop a CLT for plug-in estimation of equilibrium expectations.
We follow the CLT sketch from Section \ref{discrete-plug-in-section}, where the key is to establish (\ref{key_clt_equilibrium}).
For this, we take a ``weighted empirical process'' approach and work with $C_0(\mathcal{S})$, which is the space of continuous functions $h : \mathcal{S} \to \mathbb{R}$ such that $\{ x \in \mathcal{S} : \abs{h(x)} \ge a \}$ is compact for every $a > 0$.
We equip $C_0(\mathcal{S})$ with the supremum norm: $\|h\|_\infty = \sup_{x \in \mathcal{S}} \abs{h(x)}$.
Under \hyperref[D3]{D3} with some continuous weight function $w$, to establish (\ref{key_clt_equilibrium}), it suffices to control the $\pi_{\mu_n} w$ and $\pi_\mu w$, which can be done via \hyperref[D2]{D2} with $w$ in the place of $q$.
As before, Theorem \ref{T1} ensures that $\dot{\psi}_\mu$ in (\ref{ifee}) is the influence function and is $\mu$-square integrable, i.e., the CLT asymptotic variance is finite.
The proof of Theorem \ref{general-clt} is provided in Appendix \ref{proof-general-clt}.

\vspace{3mm}

\begin{theorem} \label{general-clt}
Let $X$ be an $(r,\mu)$-SKUD chain, where $r$ is continuous in the state component.
For a given function $f : \mathcal{S} \to \mathbb{R}$, suppose that \hyperref[A1]{A1}, \hyperref[A1p]{A1'} and \hyperref[A2]{A2} in Theorem \ref{T1} hold for a small set $B \subset \mathcal{S}$.
Suppose also that \hyperref[D2]{D2} in Proposition \ref{general-consistency} holds for a coercive function $q : \mathcal{S} \to [1,\infty)$ and a compact set $L \subset \mathcal{S}$ with $q$ bounded on $L$, and that $\| f \|_q < \infty$.
Additionally, suppose that there exists a continuous function $w : \mathcal{S} \to [1,\infty)$ satisfying the following condition, as well as \hyperref[D2]{D2} with $w$ in the place of $q$ (allowing for different $L$ and $v_3$).
\vspace{2mm} 
\begin{enumerate}
\item[D3] \label{D3} \hspace{2mm} $\bigl\{ \sqrt{n} (P_{\mu_n} - P_\mu)\hat{f}_\mu(x)/w(x) : x \in \mathcal{S} \bigr\}$ \, is asymptotically tight in $C_0(\mathcal{S})$ \vspace{2mm}
\end{enumerate}

Then, the conclusions of Theorem \ref{T1} hold, with influence function $\dot{\psi}_\mu$ given by (\ref{ifee}) and satisfying $\mu \dot{\psi}_\mu^2 < \infty$.
Also, a.s. for $n$ sufficiently large, the empirically-driven chain has an equilibrium distribution $\pi_{\mu_n}$, and for any sequence of such equilibrium distributions the plug-in estimator $\pi_{\mu_n} f$ for estimating $\pi_\mu f$ satisfies the CLT expansion
\begin{align*}
\sqrt{n} \left( \pi_{\mu_n} f - \pi_\mu f \right) = \frac{1}{\sqrt{n}} \sum_{i=1}^n \dot{\psi}_\mu(Z_i) + o_{\,\P}(1).
\end{align*}
Thus, $\pi_{\mu_n} f$ is statistically efficient and regular.
\end{theorem}

\vspace{3mm}

In Proposition \ref{euclidean-clt}, we specialize Theorem \ref{general-clt} to the Euclidean state space setting, under Lipschitz continuity in the state component of the recursive map $r$ and Lipschitz continuity and polynomial growth of the function $f$.
We can readily verify \hyperref[D3]{D3} for this setup by performing explicit entropy integral calculations.
The proof of Proposition \ref{euclidean-clt} is provided in Appendix \ref{euclidean-clt-proof}. 

\vspace{3mm}

\begin{proposition} \label{euclidean-clt}
Let $X$ be an $(r,\mu)$-SKUD chain with closed state space $\mathcal{S} \subset \mathbb{R}^m$ and $(\mathcal{S},d^p)$-semimetrics $\widetilde{d}_q(x,y) := d(x,y)(v^{q-1}(x) + v^{q-1}(y))$ for $q \ge 1$, where $d(x,y) := \| x - y \|$ and $v(x) := 1 + \| x \|$.  
Suppose there exists a compact small set $B \subset \mathcal{S}$ and constants $c \ge 0$, $\delta > 0$, $a \ge \max(1,c)$, $b > 2c + 3\delta$ and $\eta > 0$ such that for a given function $f \in \textnormal{Lip}(\mathcal{S},\widetilde{d}_a)$ with $\| f \|_{v^c} < \infty$, the following conditions hold.
\vspace{3mm} 
\begin{enumerate}
\item[D4] \label{D4} \hspace{2mm} $\underset{x \ne y}{\sup} \dfrac{\widetilde{d}_a(r(x,z),r(y,z))}{\widetilde{d}_a(x,y)} \le \kappa(z)$ \,\, $\mu$-a.e. $z$, \quad $\E^{   \mu   }[\kappa^\eta(Z)] < \infty$ \vspace{3mm}
\item[D5] \label{D5} \hspace{2mm} $\E^{   \mu   } \Biggl[ \underset{x \in B^c}{\sup} \; \dfrac{v^b(r(x,Z)) - v^b(x)}{v^{b-\delta}(x)} \Biggr] < 0, \quad \E^{   \mu   }\Biggl[ \underset{x \in B}{\sup} \; v^b(r(x,Z)) \Biggr] < \infty$ \vspace{3mm}
\end{enumerate}
Then, the conclusions of Theorem \ref{general-clt} hold.
\end{proposition}

\vspace{3mm}

Under general contractive dynamics (not specialized to Euclidean state spaces), we develop a CLT for plug-in estimation of equilibrium expectations in Theorem \ref{T8} below.
The contractive structure provided by \hyperref[D6]{D6} and \hyperref[D7]{D7} naturally ensure geometric rates of convergence to equilibrium for both the population and empirically-driven chains, which together with \hyperref[D8]{D8}, is sufficient to be able to apply the U- and V-statistic approximation approach with the decomposition in (\ref{u-v-statistic-equilibrium-decomposition}).
These conditions suffice for Theorem \ref{T7} to hold, which ensures that $\dot{\psi}_\mu$ in (\ref{ifee}) is the influence function and is $\mu$-square integrable, i.e., the CLT asymptotic variance is finite.
The proof of Theorem \ref{T8} is provided in Appendix \ref{appendix102}.

\vspace{3mm}

\begin{theorem} \label{T8}
Let $X$ be an $(r,\mu)$-SKUD chain on a complete separable metric space $(\mathcal{S},d)$.
Suppose there exist an $(\mathcal{S},d^p)$-semimetric $\widetilde{d}$ and a function $v_0 : \mathcal{S} \to [1,\infty)$ satisfying $\widetilde{d}(x,y) \le v_0(x) + v_0(y)$ for all $x,y \in \mathcal{S}$, a function $v_1 : \mathcal{S} \to [1,\infty)$ and a constant $b > 0$, such that the following conditions hold, along with \hyperref[A4p]{A4'}. 
\vspace{3mm}
\begin{enumerate}
\item[D6] \label{D6} \hspace{2mm} $\underset{x \ne y}{\sup} \dfrac{\widetilde{d}(r(x,z),r(y,z))}{\widetilde{d}(x,y)} \le \kappa(z)$ \,\, $\mu$-a.e. $z$, \quad $\E^{   \mu   }[\kappa(Z)] < 1$ \vspace{3mm}
\item[D7] \label{D7} \hspace{2mm} $\E^{   \mu   }\left[ \underset{x \ne y}{\sup} \dfrac{d^p(r(x,Z),r(y,Z))}{d^p(x,y)} \right] < \infty$ \vspace{3mm}
\item[D8] \label{D8} \hspace{2mm} $\E^{   \mu   }\left[ \underset{x \, : \, v_0^2(x) > b}{\sup} \dfrac{v_1(r(x,Z)) - v_1(x)}{v_0^2(x)} \right] < 0$, \quad $\E^{   \mu   }\left[ \underset{x \, : \, v_0^2(x) \le b}{\sup} v_1(r(x,Z)) \right] < \infty$ \vspace{3mm}
\end{enumerate}

Then, for any function $f \in \textnormal{Lip}(\mathcal{S},\widetilde{d})$, the conclusions of Theorem \ref{T7} hold, with influence function $\dot{\psi}_\mu$ given by (\ref{ifee}) and satisfying $\mu \dot{\psi}_\mu^2 < \infty$.
Also, a.s. for $n$ sufficiently large, the empirically-driven chain has a unique equilibrium distribution $\pi_{\mu_n}$.
Moreover, the plug-in estimator $\pi_{\mu_n} f$ for estimating $\pi_\mu f$ satisfies the CLT expansion
\begin{align*}
\sqrt{n} \left( \pi_{\mu_n} f - \pi_\mu f \right) = \frac{1}{\sqrt{n}} \sum_{i=1}^n \dot{\psi}_\mu(Z_i) + o_{\,\P}(1).
\end{align*}
Thus, $\pi_{\mu_n} f$ is statistically efficient and regular.
\end{theorem}

\vspace{3mm}

Under the setup of Theorem \ref{T8}, Proposition \ref{prop0} below ensures that the plug-in estimator of $\mu \dot{\psi}_\mu^2$ is consistent.
The proof of Proposition \ref{prop0} is provided in Appendix \ref{appendix18}.

In Section \ref{random_yield}, we consider an application (and extension) of Theorem \ref{T8} and Proposition \ref{prop0} to production/inventory systems with random yield.
We also provide Algorithm \ref{alg2} (discussed in Section \ref{computational}), which is a Monte Carlo procedure for approximating the equilibrium expectation plug-in estimator of Theorem \ref{T8}, together with the corresponding asymptotic variance plug-in estimator of Proposition \ref{prop0}.

\vspace{3mm}

\begin{proposition} \label{prop0}
Under the conditions of Theorem \ref{T8} and $\E^{   \mu   }[\kappa^2(Z)] < \infty$, the plug-in estimator $\mu_n \dot{\psi}_{\mu_n}^2$ for the asymptotic variance $\mu \dot{\psi}_\mu^2$ is consistent.
\end{proposition}

\vspace{1mm}

\section{Non-equilibrium Expectations} \label{nonequilibrium_expectations}

This section develops the non-equilibrium counterpart to the equilibrium expectation theory in Section \ref{equilibrium_expectations}.
We formally discuss the theory for non-equilibrium expectations, including influence functions in Section \ref{influence_function_nonequilibrium}, and plug-in estimator CLTs together with consistent plug-in estimation of CLT asymptotic variance in Section \ref{clt_nonequilibrium}.
Recall that we focus on the general form of non-equilibrium expectations in (\ref{value_function}) and equivalently in (\ref{value_function_operator}).

\subsection{Influence Functions for Non-equilibrium Expectations} \label{influence_function_nonequilibrium}

In this section, we derive influence functions for non-equilibrium expectations.
We provide general Lyapunov conditions in Theorem \ref{T3}.
Together, \hyperref[E1]{E1} and \hyperref[E1p]{E1'} ensure that the non-equilibrium expectation is well-defined for the population chain (driven by $\mu$) and perturbed population chain (driven by $\mu_{g,\epsilon}$, with $\epsilon > 0$ sufficiently small).
To preclude issues in taking directional derivatives to define influence functions (recall Example \ref{random-walk-example} and Proposition \ref{random-walk-proposition}), additional regularity beyond \hyperref[E1]{E1} is needed in Theorem \ref{T3} (\hyperref[E1p]{E1'} is sufficient), just as \hyperref[A1p]{A1'} is needed in Theorem \ref{T1}.
Condition \hyperref[E2]{E2} ensures that the influence function is $\mu$-square integrable, in addition to providing other regularity.
The proof of Theorem \ref{T3} is provided in Appendix \ref{appendix12}.

\vspace{3mm}

\begin{theorem} \label{T3}
Let $X$ be an $(r,\mu)$-SKUD chain.
Suppose there exist functions $v_0 : C \to [1,\infty)$ and $v_1 : C \to [1,\infty)$, such that for a given function $f : \mathcal{S} \to \mathbb{R}$, $\norm{\widetilde{K}_\mu f^2}_{v_0^2} < \infty$ and the following conditions hold for all $x \in C$. \vspace{1mm}
\begin{enumerate}
\item[E1] \label{E1} \hspace{2mm} $K_\mu v_0(x) \le v_0(x) - (\abs{f(x)} + \widetilde{K}_\mu \abs{f}(x))$ \vspace{3mm}
\item[E1'] \label{E1p} \hspace{2mm} $\underset{x \in C}{\sup} \dfrac{\E^{   \mu   }\bigl[[K_{\delta_Z} v_0(x) - v_0(x)]_+\bigr]}{\abs{f(x)} + \widetilde{K}_\mu \abs{f}(x)} < \infty$ \vspace{3mm}
\item[E2] \label{E2} \hspace{2mm} $K_\mu v_1(x) \le v_1(x) - v_0^2(x)$ \vspace{1mm}
\end{enumerate}
Then, for any initial state $x_0 \in C$, $u(x_0,\mu)$ is finite.
Moreover, the influence function $\dot{\psi}_\mu$ for the estimation of $u(x_0,\mu)$ is given by
\begin{align}
\dot{\psi}_\mu(z) = \sum_{i=0}^\infty \left( K_\mu^i \biggl[ (K_{\delta_z} - K_\mu) \sum_{j=0}^\infty K_\mu^j \widetilde{f}_\mu + (\widetilde{K}_{\delta_z} - \widetilde{K}_\mu)f \biggr] \right) (x_0), \label{ifnee}
\end{align}
and $\mu \dot{\psi}_\mu^2 < \infty$.
\end{theorem}

\vspace{3mm}

By taking an operator-theoretic approach for the influence function theory for non-equilibrium expectations, we formulate conditions in Proposition \ref{T4} that are simpler than those in Theorem \ref{T3}.
(This is analogous to the simplifications provided by geometrically-regular chains in Proposition \ref{T2} compared to general $f$-regular chains in Theorem \ref{T1}.)
The proof of Proposition \ref{T4} is provided in Appendix \ref{additional_proofs_influence_function}.

\vspace{3mm}

\begin{proposition} \label{T4}
Let $X$ be an $(r,\mu)$-SKUD chain.
Suppose there exist a function $v_0 : C \to [1,\infty)$ and an integer $\ell \ge 1$ such that \vspace{1mm}
\begin{enumerate}
\item[E3] \label{E3} \hspace{2mm} $\norm{K_\mu}_{v_0} < \infty, \quad \norm{K_\mu^{\ell}}_{v_0} < 1$. \vspace{1mm}
\end{enumerate}
Suppose there also exists a function $v_1 : C \to [1,\infty)$ such that \hyperref[E2]{E2} holds with the $v_0$ here.
Then, for any function $f : \mathcal{S} \to \mathbb{R}$ satisfying $\norm{\widetilde{f}_\mu}_{v_0} < \infty$ and $\norm{\widetilde{K}_\mu f^2}_{v_0^2} < \infty$, the conclusions of Theorem \ref{T3} hold.
\end{proposition}

\vspace{1mm}

\subsection{Plug-in Estimation of Non-equilibrium Expectations} \label{clt_nonequilibrium}

In this section, we develop a CLT for plug-in estimators of non-equilibrium expectations and an accompanying consistency result for plug-in estimators of asymptotic variance.
The results here build on the influence function theory from Section \ref{influence_function_nonequilibrium}.

Similar to the equilibrium expectation setting, here we will also use uniform Lyapunov conditions to control the behavior of both the population and empirically-driven chains in order to establish CLTs for plug-in estimators and consistency of plug-in estimators of asymptotic variance.
We briefly discuss such conditions for non-equilibrium expectations in the following remark.

Moreover, as before, (stronger) uniform Lyapunov conditions of the form in (\ref{generic_uniform_lyapunov_form_nonequilibrium}) are used for our plug-in estimator theory, but only classical Lyapunov conditions of the form in (\ref{generic_lyapunov_form_nonequilibrium_0}) or (\ref{generic_lyapunov_form_nonequilibrium}) are used for our influence function theory.

\vspace{3mm}

\begin{remark} \label{remark_uniform_lyapunov_nonequilibrium}
For the population chain, we have classical Lyapunov conditions of the form (recall the definition in (\ref{k_nu}) of $K_\nu$ for generic driving noise distribution $\nu$):
\begin{align}
    K_\mu v(x) \le v(x) - w(x), \label{generic_lyapunov_form_nonequilibrium_0}
\end{align}
for $x \in C$ (inside some continuation region $C \subset \mathcal{S}$), and some functions $v : \mathcal{S} \to [1,\infty)$ and $w : \mathcal{S} \to [1,\infty)$,
which is equivalent to (re-defining $w$ by multiplicative scaling):
\begin{align}
   \sup_{x \in C} \E^{   \mu   }\left[ \frac{K_{\delta_Z}v(x) - v(x)}{w(x)} \right] < 0. \label{generic_lyapunov_form_nonequilibrium}
\end{align}
(In (\ref{generic_lyapunov_form_nonequilibrium}), $\delta_Z$ is the point mass distribution on $Z$, and the expectation is taken with $Z \sim \mu$.)
As in the case of equilibrium expectations, here we will assume stronger uniform Lyapunov conditions of the form:
\begin{align}
    \E^{   \mu   } \left[ \sup_{x \in C} \dfrac{K_{\delta_Z} v(x) - v(x)}{w(x)} \right] < 0, \label{generic_uniform_lyapunov_form_nonequilibrium}
\end{align}
which ensures (\ref{generic_lyapunov_form_nonequilibrium}) holds with $\mu_n$ in the place of $\mu$, a.s. for $n$ sufficiently large.
\end{remark}

\vspace{3mm}

Similar to the development of Theorems \ref{T5} and \ref{T8} in the equilibrium setting, we establish the CLT in Theorem \ref{T6} below directly using the following decomposition.
\begin{align}
    \sqrt{n} (u(x_0,\mu_n) - u(x_0,\mu)) = \sqrt{n} (u(x_0,\mu_n) - V_n) + \sqrt{n} (V_n - U_n) + \sqrt{n} (U_n - u(x_0,\mu)) \label{u-v-statistic-non-equilibrium-decomposition}
\end{align}
In (\ref{u-v-statistic-non-equilibrium-decomposition}), we truncate $u(x_0,\mu_n)$ at a time horizon $m_n = o(\sqrt{n})$ (with $m_n \to \infty$ as $n \to \infty$), which results in the V-statistic $V_n$ with kernel order $m_n$.
Condition \hyperref[F1]{F1} is a uniform Lyapunov condition (as discussed in Remark \ref{remark_uniform_lyapunov_nonequilibrium} above) that ensures the tail of the sums in both $u(x_0,\mu)$ and $u(x_0,\mu_n)$ (as defined in (\ref{value_function})-(\ref{value_function_operator})) decay at a suitable polynomial rate (see Lemma \ref{P1} in Appendix \ref{appendix5}), so that $\sqrt{n} (u(x_0,\mu_n) - V_n) = o_{\, \P}(1)$.
Corresponding to $V_n$, $U_n$ is a U-statistic with kernel order $m_n$, and \hyperref[F2]{F2} ensures that $\sqrt{n} (V_n - U_n) = o_{\, \P}(1)$.
Then, the desired CLT is derived from the behavior of $\sqrt{n} (U_n - u(x_0,\mu))$ (see Lemma \ref{prop3} in Appendix \ref{tech-u}), and Theorem \ref{T3} ensures that $\dot{\psi}_\mu$ in (\ref{ifnee}) is the influence function and is $\mu$-square integrable, i.e., the CLT asymptotic variance is finite.
The proof of Theorem \ref{T6} is provided in Appendix \ref{appendix14}.

\vspace{3mm}

\begin{theorem} \label{T6}
Let $X$ be an $(r,\mu)$-SKUD chain.
Suppose there exist a function $v_2 : C \to [1,\infty)$ and constants $\beta \in (1/2,1)$ and $\beta' \in (0, 2 \beta - 1)$ or $\beta = \beta' = 1$, such that the following conditions hold. \vspace{3mm}
\begin{enumerate}
\item[F1] \label{F1} \hspace{2mm} $\E^{   \mu   } \Biggl[ \underset{x \in C}{\sup} \; \dfrac{K_{\delta_Z} v_2(x) - v_2(x)}{v_2^\beta(x)} \Biggr] < 0, \quad \E^{   \mu   } \Biggl[ \underset{x \in C}{\sup} \; \dfrac{\widetilde{K}_{\delta_Z}\abs{f}(x)}{v_2^{\beta'}(x)} \Biggr] < \infty$
\vspace{3mm}
\item[F2] \label{F2} \hspace{2mm} $\E^{   \mu   } \Biggl[ \biggl( \underset{x \in C}{\sup} \; \dfrac{K_{\delta_Z} v_2(x)}{v_2(x)} \biggr)^{2(\beta' + 1 - \beta)} \Biggr] < \infty$
\vspace{3mm}
\end{enumerate}
Let $f : \mathcal{S} \to \mathbb{R}$ be any function with $\norm{f}_{v_2^{\beta'}} < \infty$.
Suppose also that \hyperref[E1]{E1}, \hyperref[E1p]{E1'} and \hyperref[E2]{E2} in Theorem \ref{T3} hold for the $f$ here, and that $\norm{\widetilde{K}_\mu f^2}_{v_0^2} < \infty$.
(Note: if \hyperref[F1]{F1} holds with $v_2 = v_0$, then \hyperref[F1]{F1} replaces \hyperref[E1]{E1} and \hyperref[E1p]{E1'}.)

Then, the conclusions of Theorem \ref{T3} hold, with influence function $\dot{\psi}_\mu$ given by (\ref{ifnee}) and satisfying $\mu \dot{\psi}_\mu^2 < \infty$.
Moreover, the plug-in estimator $u(x_0,\mu_n)$ for estimating $u(x_0,\mu)$ satisfies the CLT expansion
\begin{align*}
\sqrt{n} \left( u(x_0,\mu_n) - u(x_0,\mu) \right) = \frac{1}{\sqrt{n}} \sum_{i=1}^n \dot{\psi}_\mu(Z_i) + o_{\,\P}(1).
\end{align*}
Thus, $u(x_0,\mu_n)$ is statistically efficient and regular.
\end{theorem}

\vspace{3mm}

Given the setup of Theorem \ref{T6}, Proposition \ref{prop2} below assumes additional integrability of the terminal reward in \hyperref[F3]{F3} to ensure that the plug-in estimator of $\mu \dot{\psi}_\mu^2$ is consistent.
The proof of Proposition \ref{prop2} is provided in Appendix \ref{appendix18}.

We also provide Algorithm \ref{alg3} (discussed in Section \ref{computational}), which is a Monte Carlo procedure for approximating the non-equilibrium expectation plug-in estimator of Theorem \ref{T6}, together with the corresponding asymptotic variance plug-in estimator of Proposition \ref{prop2}.

\vspace{3mm}

\begin{proposition} \label{prop2}
Under the conditions of Theorem \ref{T6} and the following additional condition, the plug-in estimator $\mu_n \dot{\psi}_{\mu_n}^2$ is consistent for the asymptotic variance $\mu \dot{\psi}_\mu^2$. \vspace{3mm}
\begin{enumerate}
\item[F3] \label{F3} \hspace{2mm} $\E^{   \mu   } \Biggl[ \left( \underset{x \in C}{\sup} \; \dfrac{\widetilde{K}_{\delta_Z}\abs{f}(x)}{v_2^{\beta'}(x)} \right)^2 \Biggr] < \infty$ \vspace{3mm}
\end{enumerate}
\end{proposition}

\vspace{1mm}

\section{Examples, Computational Procedures, and Numerical Results} \label{examples_numerical}

In this section, we first discuss examples of SKUD chain settings where our methodology can be applied.
We discuss a queueing example in Section \ref{single_server_queue}, two inventory management examples in Sections \ref{inventory_backordering} and \ref{inventory_lost_sales}, a production/inventory management example with random yield in Section \ref{random_yield}, and policy evaluation for general controlled Markov chains in Section \ref{state_space_systems}.
Then, in Section \ref{computational}, we provide Monte Carlo procedures for approximating plug-in estimators for equilibrium and non-equilibrium expectations, and also plug-in estimators for their corresponding asymptotic variances.
Lastly, we illustrate our methodology using numerical experiments in Section \ref{numerical}.
In these examples, for estimating equilibrium expectations, recall also the statistical efficiency gains of plug-in estimation compared to the time-average of an observed trajectory of state transitions, as discussed in Remark \ref{remark0}.

Before discussing the examples, we highlight in the following remark a special case of the statistical theory developed in the paper thus far, where the population driving noise distribution is a product distribution.
Such product structure is natural in many operations settings, and we will use it in the queueing example in Section \ref{single_server_queue} and in the production/inventory management example with random yield in Section \ref{random_yield}.

\vspace{3mm}

\begin{remark} \label{product_influence_function_remark}
The theory developed so far in the paper concerns general population driving noise distributions $\mu$.
The statistical theory has a special form when $\mu$ is a product of $k \ge 2$ distributions, denoted $\mu = \mu^{(1)} \otimes \cdots \otimes \mu^{(k)}$, with $\mathcal{Z} = \mathcal{Z}_1 \times \cdots \times \mathcal{Z}_k$.
In this case, we denote the resulting influence function using $\widetilde{\psi}_\mu$, and it has the form:
\begin{align}
    \widetilde{\psi}_\mu(z) = \sum_{j=1}^k \int_{\mathcal{Z}_{(-j)}} \dot{\psi}_\mu(z'_1,\dots,z'_{j-1},z_j,z'_{j+1},\dots,z'_k) \prod_{i \ne j} \mu^{(i)}(dz'_i), \label{product_influence_function_general}
\end{align}
where $\dot{\psi}_\mu$ is the usual influence function for general $\mu$ (without assuming the product structure), $z = (z_1,\dots,z_k)$, and $\mathcal{Z}_{(-j)} := \mathcal{Z}_1 \times \cdots \times \mathcal{Z}_{j-1} \times \mathcal{Z}_{j+1} \times \cdots \times \mathcal{Z}_k$ (i.e., $\mathcal{Z}$ without the $j$-th component space).
As an example, for an equilibrium expectation $\pi_\mu f$,
\begin{align}
    \widetilde{\psi}_\mu(z) = \sum_{j=1}^k \left( \int_{\mathcal{Z}_{(-j)}} \int_{\mathcal{S}} \hat{f}_\mu\Bigl(r\bigl(x,(z'_1,\dots,z'_{j-1},z_j,z'_{j+1},\dots,z'_k)\bigr)\Bigr) \pi_\mu(dx) \prod_{i \ne j} \mu^{(i)}(dz'_i) - \pi_\mu \hat{f}_\mu \right). \label{product_influence_function_equilibrium}
\end{align}

When $\mu$ has product structure, the minimum asymptotic variance of regular estimators (as in the Convolution Theorem from Section \ref{statistical_efficiency_overview}), is $\mu \widetilde{\psi}_\mu^2$.
Note that $\mu \widetilde{\psi}_\mu^2 \le \mu \dot{\psi}_\mu^2$ because of the product structure of $\mu$.

Under the $k$-product structure of $\mu$, the iid driving noise observations from each of the $k$ marginal distributions $\mu^{(1)},\dots,\mu^{(k)}$ is treated separately.
In particular, the U- and V-statistic kernels need to be adapted from one-sample kernels to $k$-sample kernels, i.e., without averaging or permuting driving noise observations across different $k$.
Otherwise, all of the previously developed theory, including uniform Lyapunov conditions, plug-in estimator and U-/V-statistic equivalencies, etc., continue to be sufficient for obtaining the desired theoretical conclusions.
\end{remark}

\vspace{1mm}

\subsection{Examples} \label{four_skud_examples}

\subsubsection{Single-server Queue Waiting Time} \label{single_server_queue}

Consider the waiting time chain $W = (W_k : k \ge 0)$ of the $G/G/1$ queue, with state space $\mathcal{S} = [0,\infty)$.
The dynamics, including the recursive map $r$, are given by the Lindley recursion:
\begin{align}
    W_{k+1} = \left[ W_k + S_k - T_{k+1} \right]_+ \label{lindley}
\end{align}
The driving noise is $Z_{k+1} = (S_k,T_{k+1}) \overset{\text{iid}}{\sim} \mu = \mu^S \otimes \mu^T$ ($S_k$ and $T_{k+1}$ are independent).
Here, $S_k$ is the service time of customer $k$ drawn iid from a general distribution $\mu^S$ on $(0,\infty)$, and $T_{k+1}$ is the interarrival time between customers $k$ and $k+1$ drawn iid from a general distribution $\mu^T$ on $(0,\infty)$.

We have the following proposition, which leverages Theorem \ref{T1}, Theorem \ref{T5} and Proposition \ref{prop1}.
The proof is provided in Appendix \ref{appendix19}.
Corresponding to the population driving noise distribution $\mu = \mu^S \otimes \mu^T$, the empirical driving noise distribution is $\mu_n = \mu^S_n \otimes \mu^T_n$, which is the product of the empirical distributions for service time and interarrival time (assuming equal sample size $n$ for both).
Our intent here is to cover estimation of $\pi_\mu f$ for $f(x) = x$, which as an unbounded function, is not covered by \cite{pitts_1994a}.

\vspace{3mm}

\begin{proposition} \label{prop_single_server_queue_inference}
Suppose that
\begin{align}
    \E^{\mu}[S] < \E^{\mu}[T] < \infty,
    \qquad
    \E^{\mu}[S^p] < \infty
    \label{queue_moment_conditions}
\end{align}
for some real number $p > 5$.
Then, the population $W$ chain is positive Harris-recurrent with equilibrium distribution $\pi_\mu$, $\pi_\mu f$ is finite for $f(x)=x$, and the influence function $\widetilde{\psi}_\mu$ for the estimation of $\pi_\mu f$ is given by (\ref{product_influence_function_equilibrium}) with $k = 2$ and $\mu \widetilde{\psi}_\mu^2 < \infty$.
Moreover, a.s. for $n$ sufficiently large, the empirically-driven $W$ chain has a unique equilibrium distribution $\pi_{\mu_n}$, and the plug-in estimator $\pi_{\mu_n} f$ for estimating $\pi_\mu f$ satisfies the CLT expansion
\begin{align*}
\sqrt{n} \left( \pi_{\mu_n} f - \pi_\mu f \right) = \frac{1}{\sqrt{n}} \sum_{i=1}^n \widetilde{\psi}_\mu(Z_i) + o_{\,\P}(1),
\end{align*}
and thus, $\pi_{\mu_n} f$ is statistically efficient and regular.
Furthermore, the plug-in estimator $\mu_n \widetilde{\psi}_{\mu_n}^2$ for the asymptotic variance $\mu \widetilde{\psi}_\mu^2$ is consistent.
\end{proposition}

\vspace{3mm}

\begin{remark}
    Regarding (\ref{queue_moment_conditions}), we note that it is necessary to have at least finite fourth moments of the population service time distribution in order to establish a CLT for the plug-in estimator of the equilibrium expected waiting time of the $G/G/1$ queue.
    Specifically, with $f(x) = x$, the existence of a well-defined solution $\hat{f}_\mu$ to the corresponding Poisson equation requires finite second moments, and $\mu$-square-integrability of the influence function requires suitable $\mu$-square-integrability of $\hat{f}_\mu$, and hence finite fourth moments.

    Proposition \ref{prop_single_server_queue_inference} can be improved so that only $p > 4$ finite moments of the population service time distribution are needed.
    However, the conditions of the influence function theory in Theorem \ref{T1} would need to be refined; we aim for simplicity and ease of verifiability and do not pursue such a refinement here.
    (Theorem \ref{T5} and Proposition \ref{prop1} do not need to be refined.)
\end{remark}

\vspace{1mm}

\subsubsection{Inventory Model with Backordering} \label{inventory_backordering}

Consider a periodic review, single-product inventory control problem with backordering, a review period of $1$, a deterministic positive integer-valued lead time $L$, and a fixed ordering cost $c_f \ge 0$.
At the end of time period $k$, $I^P_k$ denotes the \textit{inventory position} and $I_k$ denotes the \textit{inventory level}.
(Here, $I_k$ can be negative in the event of a stockout with outstanding backorders.)
An order of $a(I^P_{k-1})$ inventory is placed in time period $k$ (before that period's demand $D_k$ is realized), which arrives at the start of time period $k+L$.
The demands $D_k$ are non-negative integer-valued random variables drawn iid from an unknown driving noise distribution $\mu$, modeled nonparametrically.
We consider an $(s,S)$ policy, where for some fixed integers $s < S$,
\begin{align}
    a(x) = \begin{cases}
        0 & \quad x > s \\
        S - x & \quad x \le s.
    \end{cases}
    \nonumber
\end{align}
We then have the resulting Markov chain $X = (X_k : k \ge 0)$, with $X_k = (I_k, (A_{1,k},\dots,A_{L,k}))$, where
\begin{align}
    I_{k+1} & = I_k + A_{1,k} - D_{k+1} \nonumber \\
    A_{\ell,k+1} & = A_{\ell+1,k}, \qquad \ell = 1,\dots,L-1 \nonumber \\
    A_{L,k+1} & = a\left( I_k + \sum_{\ell=1}^L A_{\ell,k} \right). \nonumber
\end{align}
At the end of period $k$, $A_{\ell,k}$ denotes the outstanding order scheduled to arrive at the start of period $k+\ell$, for $\ell = 1,\dots,L$.
In particular, $A_{L,k}$ is the order placed in period $k$.
For the fixed ordering cost $c_f \ge 0$, per-unit procurement cost $c_p \ge 0$, and per-unit overage and underage costs $c_o, c_u \ge 0$, one performance measure of interest is the long-run average expected combined cost, which can be expressed as:
\begin{align}
    \lim_{m \to \infty} \frac{1}{m} \sum_{k=L+1}^{L+m} \E^\mu\Bigl[ c_f\indic{A_{L,k} > 0} + c_p A_{L,k} + c_o [I_k]_+ + c_u [I_k]_- \Bigr]. \label{equilibrium_inventory_cost_1}
\end{align}
We have the following proposition, which leverages Theorem \ref{T1}, Theorem \ref{T5} and Proposition \ref{prop1}.
The proof is provided in Appendix \ref{appendix19}.

\vspace{3mm}

\begin{proposition} \label{prop_inventory_backordering_inference}
Suppose that $\E^\mu[D^2] < \infty$ and $\P^\mu(D \ge S - s) > 0$.
Then, the population $X$ chain is positive Harris recurrent with equilibrium distribution $\pi_\mu$, $\pi_\mu f$ equal to (\ref{equilibrium_inventory_cost_1}) is finite, and the influence function for the estimation of $\pi_\mu f$ is given by (\ref{ifee}) with $\mu \dot{\psi}_\mu^2 < \infty$.
Moreover, a.s. for $n$ sufficiently large, the empirically-driven $X$ chain has a unique equilibrium distribution $\pi_{\mu_n}$, and the plug-in estimator $\pi_{\mu_n} f$ for estimating $\pi_\mu f$ satisfies the CLT expansion
\begin{align*}
\sqrt{n} \left( \pi_{\mu_n} f - \pi_\mu f \right) = \frac{1}{\sqrt{n}} \sum_{i=1}^n \dot{\psi}_\mu(Z_i) + o_{\,\P}(1),
\end{align*}
and thus, $\pi_{\mu_n} f$ is statistically efficient and regular.
Furthermore, the plug-in estimator $\mu_n \dot{\psi}_{\mu_n}^2$ for the asymptotic variance $\mu \dot{\psi}_\mu^2$ is consistent.
\end{proposition}

\vspace{1mm}

\subsubsection{Inventory Model with Lost Sales} \label{inventory_lost_sales}

We can also consider a lost-sales version of the above inventory model with backordering.
In the lost-sales setting, unmet demand is simply lost, not backordered.
Moreover, here the ordering policy $a(\cdot)$ can have a general form, not just that of an $(s,S)$ policy, as in the model with backordering (Section \ref{inventory_backordering}).
We keep all other aspects of the model the same as in the model with backordering.
The Markov chain is $X = (X_k : k \ge 0)$, with $X_k = (I_k,\widetilde{I}_k,(A_{1,k},\dots,A_{L,k}))$, where
\begin{align}
    I_{k+1} & = [I_{k} + A_{1,k} - D_{k+1}]_+ \label{lost_sales_dynamics} \\
    \widetilde{I}_{k+1} & = I_{k} + A_{1,k} - D_{k+1} \nonumber \\
    A_{\ell,k+1} & = A_{\ell+1,k}, \qquad \ell = 1,\dots,L-1 \nonumber \\
    A_{L,k+1} & = a\left( I_k, (A_{1,k},\dots,A_{L,k}) \right). \nonumber
\end{align}
Here, $I_k$ is the inventory level at the end of time period $k$, which is always non-negative as unmet demand is lost.
For cost accounting, we also keep track of $\widetilde{I}_k$ as part of the state, though the ordering policy $a(\cdot)$ does not observe or use $\widetilde{I}_k$.
As in the model with backordering (Section \ref{inventory_backordering}), at the end of period $k$, $A_{\ell,k}$ denotes the outstanding order scheduled to arrive at the start of period $k+\ell$, for $\ell = 1,\dots,L$.
In particular, $A_{L,k}$ is the order placed in period $k$.
(Each period's order is placed prior to the period's demand realization.)
The long-run average expected combined cost performance measure from (\ref{equilibrium_inventory_cost_1}) then becomes:
\begin{align}
    \lim_{m \to \infty} \frac{1}{m} \sum_{k=L+1}^{L+m} \E^\mu\Bigl[ c_f\indic{A_{L,k} > 0} + c_p A_{L,k} + c_o I_k + c_u [\widetilde{I}_k]_- \Bigr]. \label{equilibrium_inventory_cost_2}
\end{align}

A particularly simple and often effective policy in such settings is the constant-order policy, where a constant order of $\overline{a} > 0$ is placed in each time period.
Then, the system in (\ref{lost_sales_dynamics}) evolves in the same way as the waiting time of a $G/G/1$ queue (recall (\ref{lindley})), with $A_{1,k-1} = \overline{a}$ (constant for all $k$) playing the role of the service time, and $D_k$ playing the role of the interarrival time.

\subsubsection{Production/Inventory Systems with Random Yield} \label{random_yield}

Another interesting class of models to consider is production/inventory control systems with random yield.
Here, we consider a periodic review, single-product version of such a system with backordering, a review period of 1, and a lead time of 1.
Our Markov chain of interest is $I = (I_k : k \ge 0)$, where $I_k$ is the inventory level at the end of time period $k$, which evolves according to:
\begin{align}
    I_k = I_{k-1} + Y_k a(I_{k-1}) - D_k, \label{random_yield_dynamics}
\end{align}
with driving noise $Z_k = (Y_k,D_k) \overset{\text{iid}}{\sim} \mu = \mu^Y \otimes \mu^D$ ($Y_k$ and $D_k$ are independent).
Here, $Y_k$ is the random yield proportion for the production level $a(I_{k-1})$ that is ordered for period $k$.
We assume the $Y_k$ take values in $[\delta,1]$ for some fixed $\delta \in (0,1)$, and the demands $D_k$ take values in $[0,\infty)$ with $\P^\mu(D > 0) > 0$.
For the ordering policy, we use the well-known Linear Inflation Rule (LIR):
\begin{align}
    a(x) = \beta [\theta - x]_+, \label{linear_inflation_rule}
\end{align}
with fixed parameters $(\beta,\theta)$, where $\beta > 0$ is the inflation factor (typically chosen to be $\ge 1/\E[Y_k]$; see \cite{bollapragada_etal1999} and \cite{huh_etal2010}), and $\theta \in \mathbb{R}$ is the target inventory level.

Altogether, the dynamics in (\ref{random_yield_dynamics}) with the LIR ordering policy in (\ref{linear_inflation_rule}) can be expressed as:
\begin{align}
    I_k = \begin{cases}
        I_{k-1} - D_k & \quad I_{k-1} > \theta \\
        (1 - Y_k \beta) I_{k-1} + Y_k \beta \theta - D_k & \quad I_{k-1} \le \theta. 
    \end{cases}
    \label{random_yield_contractive}
\end{align}
For simplicity, we assume $\beta \in [1,2)$, so that there exists $\epsilon \in (0,1)$ such that $1 - Y_k \beta \in [-1 + \epsilon,1 - \epsilon]$ a.s.  This ensures that (\ref{random_yield_contractive}) is a locally contractive chain on the set $(-\infty,\theta]$, in addition to other convenient properties.
Like in the examples of Sections \ref{inventory_backordering} and \ref{inventory_lost_sales}, our performance measure of interest here is a long-run average expected cost, expressed as:
\begin{align}
    \lim_{m \to \infty} \frac{1}{m} \sum_{k=1}^m \E^\mu\bigl[ c_o [I_k]_+ + c_u [I_k]_- \bigr], \label{equilibrium_inventory_cost_3}
\end{align}
where $c_o, c_u \ge 0$ are per-unit overage and underage costs.

In Proposition \ref{random_yield_proposition_simple}, we provide a simple sufficient condition to ensure that the SKUD methodology is applicable in production/inventory control systems with random yield.
Here, corresponding to the population driving noise distribution $\mu = \mu^Y \otimes \mu^D$, the empirical driving noise distribution is $\mu_n = \mu^Y_n \otimes \mu^D_n$, which is the product of the empirical distributions for yield and demand (assuming equal sample size $n$ for both).
Proposition \ref{random_yield_proposition_simple} is established using a more general formulation in Proposition \ref{random_yield_proposition}, found in Appendix \ref{appendix19}.
Because the chains in this section are locally contractive, not globally contractive, Theorem \ref{T8} and Proposition \ref{prop0} do not automatically apply and need to be adapted.
The proofs are provided in Appendix \ref{appendix19}.

\vspace{3mm}

\begin{proposition} \label{random_yield_proposition_simple}
Suppose there exists $\eta > 0$ such that $\E^\mu[e^{\eta D}] < \infty$.
Then, the population $I$ chain has a unique equilibrium distribution $\pi_\mu$, $\pi_\mu f$ is finite for $f(x) = c_o [x]_+ + c_u [x]_-$ (as in (\ref{equilibrium_inventory_cost_3})), and the influence function $\widetilde{\psi}_\mu$ for the estimation of $\pi_\mu f$ is given by (\ref{product_influence_function_equilibrium}) with $k = 2$ and $\mu \widetilde{\psi}_\mu^2 < \infty$.
Moreover, a.s. for $n$ sufficiently large, the empirically-driven $I$ chain has a unique equilibrium distribution $\pi_{\mu_n}$, and the plug-in estimator $\pi_{\mu_n} f$ for estimating $\pi_\mu f$ satisfies the CLT expansion
\begin{align*}
\sqrt{n} \left( \pi_{\mu_n} f - \pi_\mu f \right) = \frac{1}{\sqrt{n}} \sum_{i=1}^n \widetilde{\psi}_\mu(Z_i) + o_{\,\P}(1),
\end{align*}
and thus, $\pi_{\mu_n} f$ is statistically efficient and regular.
Furthermore, the plug-in estimator $\mu_n \widetilde{\psi}_{\mu_n}^2$ for the asymptotic variance $\mu \widetilde{\psi}_\mu^2$ is consistent.
\end{proposition}

\vspace{1mm}

\subsubsection{Policy Evaluation for General Controlled Markov Chains} \label{state_space_systems}

We can generalize the policy evaluation examples for inventory control in Sections \ref{inventory_backordering} and \ref{inventory_lost_sales} above, and use our SKUD chain methodology for policy evaluation of general controlled Markov chains $X = (X_k : k \ge 0)$ expressed as: 
\begin{align}
    X_{k+1} = r(X_k,a(X_k,\zeta_{k+1}),Z_{k+1}), \label{controlled_SKUD_chain}
\end{align}
with some Markovian control policy of interest $a$, which is a function of the current state $X_k$ and (possibly) an exogenous iid random variable $\zeta_{k+1}$ used for randomization purposes.
In (\ref{controlled_SKUD_chain}), the (known) recursive map $r$ takes the control $a(X_k,\zeta_{k+1})$ as an additional input, and the driving noise variables $Z_k$ are iid from an (unknown) driving noise distribution $\mu$.
Our SKUD chain methodology can then be applied in this setting.
(Note that the distribution of the exogenous iid $\zeta_k$ used for control randomization is known and is not part of the driving noise distribution $\mu$; our theory can directly accommodate this additional randomness without special treatment.) 

In the settings described above, performance measures of interest include equilibrium expectations $\pi_\mu f$ for suitable functions $f$.
We can also consider non-equilibrium expectations, for example, of the form:
\begin{align}
    u(x) = \E_x\left[\sum_{k=0}^T e^{-\alpha k} f(X_k,a(X_k,\zeta_{k+1}))\right], \nonumber
\end{align}
for some function $f$ and stopping time $T$, similar to the form in (\ref{value_function}).

\vspace{3mm}

\begin{remark}
    Notably, our methodology applies to controlled linear and nonlinear state space models with additive noise of the form:
    \begin{align}
        X_{k+1} = q(X_k, a(X_k,\zeta_{k+1})) + Z_{k+1}, \nonumber
    \end{align}
    where $q$ is a known function and $a$ is a fixed Markovian control policy. 
    Thus, for a candidate policy $a$, the methodology supports estimation and inference for suitable equilibrium and non-equilibrium performance measures.

\end{remark}

\vspace{1mm}

\subsection{Computational Implementation} \label{computational}

Algorithms \ref{alg1}, \ref{alg2} and \ref{alg3}, which are found in Appendix \ref{algorithmic_implementation}, provide simulation procedures for approximating the plug-in estimators of the performance measures, together with the corresponding plug-in estimators of their asymptotic variances. 
In each case, the unknown driving noise distribution $\mu$ is replaced by the empirical distribution $\mu_n$, and the empirically-driven chain is simulated by drawing iid samples from $\mu_n$ and evolving using $r$. 
The performance measures are approximated by averaging suitable trajectories: Algorithms \ref{alg1} and \ref{alg2} (for equilibrium expectations) use long-run time averages, and Algorithm \ref{alg3} (for non-equilibrium expectations) averages independently simulated trajectories of the non-equilibrium dynamics.

The asymptotic variance estimators are based on Monte Carlo approximations of the empirical influence function $\dot{\psi}_{\mu_n}(\cdot)$ (with $\mu_n$ in the place of $\mu$). 
A subsample $\widetilde{Z}_1,\ldots,\widetilde{Z}_s$ is used to approximate the outer average of $\dot{\psi}_{\mu_n}^2(\cdot)$ with respect to $\mu_n$. 
For each $\widetilde{Z}_i$, the algorithms approximate the effect of a $\widetilde{Z}_i$ driving noise insertion on the performance measure by constructing two conditionally iid inner estimates $F_1(\widetilde{Z}_i)$ and $F_2(\widetilde{Z}_i)$.
Essentially, each $F_j(\cdot)$ is an uncentered approximation of $\dot{\psi}_{\mu_n}(\cdot)$.
Then, $\mu_n \dot{\psi}_{\mu_n}^2$ is approximated by taking the averaged products $s^{-1} \sum_{i=1}^s F_1(\widetilde{Z}_i) F_2(\widetilde{Z}_i)$ and applying the appropriate centering correction.
Using two independent inner estimates avoids bias from squaring a single inner estimate.

For each of the algorithms, the $F_j(\widetilde{Z}_i)$ are constructed by averaging over trajectories constructed as follows.
In both Algorithms \ref{alg1} and \ref{alg2}, $\widetilde{Z}_i$ is inserted at a randomly selected time in a long trajectory, where the chain is approximately in equilibrium.
In Algorithm \ref{alg1}, after the $\widetilde{Z}_i$ insertion, a trajectory is simulated until the next return to $A$, and the function of interest $f$, centered by the estimated equilibrium expectation of $f$, is evaluated over the trajectory starting at the insertion time.
In Algorithm \ref{alg2}, two coupled trajectories are simulated starting at the insertion time, with one using the $\widetilde{Z}_i$ and another using a generic iid sample from $\mu_n$. 
From then on, the two trajectories are simulated with common driving noise, and the difference in the function $f$ evaluated over the two trajectories is taken, which has low variance due to the strong coupling between the trajectories.
Then, a randomized horizon truncation with suitable probability weighting (developed in \cite{glynn_etal2014}) is used to provide an unbiased estimate of the infinite horizon effect.
Algorithms \ref{alg1} and \ref{alg2} are based on different representations of solutions to the Poisson equation, with Algorithm \ref{alg1} based on the representation in (\ref{Poisson_equation_solution_2}) and Algorithm \ref{alg2} based on the representation in (\ref{Poisson_equation_solution_1}).
In Algorithm \ref{alg3}, $\widetilde{Z}_i$ is inserted at a random time sampled from the normalized discounted weights along a non-equilibrium trajectory, with inverse probability weighting used to account for the random insertion time.
After the $\widetilde{Z}_i$ insertion, a trajectory is simulated in accordance with the non-equilibrium dynamics, and the function of interest $f$ is evaluated over the trajectory with the appropriate discounting.

\vspace{3mm}

\begin{remark} \label{product_algorithm_remark}
    When the driving noise has independent components (with population driving noise distribution of the form $\mu = \mu^{(1)} \otimes \cdots \otimes \mu^{(k)}$, as in Remark \ref{product_influence_function_remark}), Algorithms \ref{alg1}, \ref{alg2} and \ref{alg3} are modified as follows.
    We use the product empirical driving noise distribution $\mu_n = \mu_n^{(1)} \otimes \cdots \otimes \mu_n^{(k)}$, assuming for simplicity equal sample sizes for the independent components.
    The procedure for computing the point estimates remains the same.
    However, for computing the asymptotic variances, we draw separate driving noise subsamples $\{\widetilde{Z}_1^{(j)},\dots,\widetilde{Z}_s^{(j)}\}$ for each of the independent components $j=1,\dots,k$.
    For each component $j$, at the labeled ``key insertion step'', we follow the same procedure as in the algorithms, but insert only a component $j$ subsample from $\{\widetilde{Z}_1^{(j)},\dots,\widetilde{Z}_s^{(j)}\}$, while inserting an independent fresh sample drawn from $\mu_n^{(1)},\dots,\mu_n^{(j-1)},\mu_n^{(j+1)},\dots,\mu_n^{(k)}$ for each of the other components.
    Then, following the procedure to completion yields an estimate of the contribution of component $j$ to the asymptotic variance.
    The final asymptotic variance estimate is obtained by summing the estimated contributions for $j=1,\dots,k$.
    
    Note: In Algorithm \ref{alg2}, when generating $Y^m_1$ and $\widetilde{X}^m_1$ at the labeled ``key insertion step'', use common driving noise in all components except for the particular component $j$ corresponding to the insertion of interest for $Y^m_1$.
    For that component $j$, insert a subsample from $\{\widetilde{Z}_1^{(j)},\dots,\widetilde{Z}_s^{(j)}\}$ when generating $Y^m_1$, and insert an independent fresh sample from $\mu_n^{(j)}$ when generating $\widetilde{X}^m_1$.
\end{remark}

\vspace{3mm}

\begin{remark} \label{remark_nla}
    If the state space $\mathcal{S}$ of the $(r,\mu)$-SKUD chain is finite and not ``too large'', then plug-in estimation of performance measures and their corresponding asymptotic variances can alternatively be handled by numerical linear algebra computations.
    The transition matrix is $P_{\mu_n}(x,y) = n^{-1} \sum_{i=1}^n \indic{r(x,Z_i) = y}$.
    In the case of equilibrium expectations, for example, the equilibrium distribution $\pi_{\mu_n}$ and a solution to the Poisson equation $\hat{f}_{\mu_n}$ corresponding to the empirically-driven chain can be solved for via:
    \begin{align}
        & \pi_{\mu_n} = \pi_{\mu_n} P_{\mu_n} \nonumber \\
        & \hat{f}_{\mu_n} - P_{\mu_n} \hat{f}_{\mu_n} = f - \pi_{\mu_n} f, \nonumber
    \end{align}
    which involves the equilibrium expectation plug-in estimator $\pi_{\mu_n} f = \sum_{x \in \mathcal{S}} \pi_{\mu_n}(x) f(x)$. 
    The plug-in asymptotic variance estimator is
    \begin{align}
        \mu_n \dot{\psi}_{\mu_n}^2 = \frac{1}{n} \sum_{i=1}^n \left( \sum_{x \in \mathcal{S}} \pi_{\mu_n}(x) \hat{f}_{\mu_n}(r(x,Z_i)) \right)^2 - (\pi_{\mu_n} \hat{f}_{\mu_n})^2. \nonumber
    \end{align}
    Non-equilibrium expectations can be handled analogously by numerical linear algebra computations.
\end{remark}

\vspace{1mm}

\subsection{Numerical Experiments} \label{numerical}

Here, we present simulation results for the $G/G/1$ queue waiting time chain from Section \ref{single_server_queue} and the random yield production/inventory system from Section \ref{random_yield}.
For estimating equilibrium expectations, we compare the plug-in approach with $n$ driving noise samples to the time-average estimator with trajectory length $n$, which is a natural benchmark with the canonical $\sqrt{n}$ rate of convergence.
In all cases, plug-in yields significantly narrower confidence interval (CI) widths and/or higher (correct) coverage probabilities compared to the time-average estimator, thus reflecting the statistical efficiency gains provided by the SKUD framework.

\begin{table}[h]
\centering
\caption{$G/G/1$ queue: CIs for equilibrium expected waiting time for different traffic intensities $\rho$. Driving noise sample size $n=25{,}000$ is used throughout.}
\label{tab:queue-rho}
\begingroup
\footnotesize
\renewcommand{\arraystretch}{1.08}
\begin{tabular*}{\textwidth}{@{\extracolsep{\fill}}l*{4}{r}@{}}
\toprule
traffic intensity $\rho$ & $0.6$ & $0.7$ & $0.8$ & $0.9$ \\
\midrule
true equilibrium expected waiting time
    & 0.205 & 0.321 & 0.551 & 1.248 \\
\addlinespace[0.35em]
\multicolumn{5}{@{}l}{\textit{95\% CI half-width}} \\
\quad plug-in
    & 0.017 & 0.031 & 0.073 & 0.305 \\
\quad time-average (batch means, $5$ batches)
    & 0.028 & 0.054 & 0.127 & 0.474 \\
\quad time-average (batch means, $10$ batches)
    & 0.024 & 0.045 & 0.104 & 0.385 \\
\quad time-average (batch means, $25$ batches)
    & 0.022 & 0.041 & 0.094 & 0.323 \\
\quad time-average (regenerative)
    & 0.021 & 0.040 & 0.092 & 0.341 \\
\addlinespace[0.35em]
\multicolumn{5}{@{}l}{\textit{95\% CI coverage probability}} \\
\quad plug-in
    & 0.942 & 0.942 & 0.948 & 0.940 \\
\quad time-average (batch means, $5$ batches)
    & 0.946 & 0.939 & 0.914 & 0.892 \\
\quad time-average (batch means, $10$ batches)
    & 0.938 & 0.935 & 0.917 & 0.863 \\
\quad time-average (batch means, $25$ batches)
    & 0.926 & 0.927 & 0.903 & 0.844 \\
\quad time-average (regenerative)
    & 0.935 & 0.925 & 0.901 & 0.837 \\
\bottomrule
\end{tabular*}
\endgroup
\end{table}

\begin{table}[h]
\centering
\caption{$G/G/1$ queue: CIs for equilibrium expected waiting time for different driving noise sample sizes $n$. Traffic intensity $\rho=0.8$ is used throughout.}
\label{tab:queue-n}
\begingroup
\footnotesize
\renewcommand{\arraystretch}{1.08}
\begin{tabular*}{\textwidth}{@{\extracolsep{\fill}}l*{4}{r}@{}}
\toprule
driving noise sample size $n$ & $2{,}000$ & $5{,}000$ & $10{,}000$ & $25{,}000$ \\
\midrule
true equilibrium expected waiting time
    & \multicolumn{4}{c}{0.551} \\
\addlinespace[0.35em]
\multicolumn{5}{@{}l}{\textit{95\% CI half-width}} \\
\quad plug-in
    & 0.284 & 0.168 & 0.117 & 0.073 \\
\quad time-average (batch means, $5$ batches)
    & 0.347 & 0.246 & 0.195 & 0.127 \\
\quad time-average (batch means, $10$ batches)
    & 0.265 & 0.199 & 0.156 & 0.104 \\
\quad time-average (batch means, $25$ batches)
    & 0.199 & 0.165 & 0.136 & 0.094 \\
    \quad time-average (regenerative)
    & 0.239 & 0.177 & 0.138 & 0.092 \\
\addlinespace[0.35em]
\multicolumn{5}{@{}l}{\textit{95\% CI coverage probability}} \\
\quad plug-in
    & 0.932 & 0.942 & 0.944 & 0.948 \\
\quad time-average (batch means, $5$ batches)
    & 0.843 & 0.877 & 0.926 & 0.914 \\
\quad time-average (batch means, $10$ batches)
    & 0.804 & 0.856 & 0.907 & 0.917 \\
\quad time-average (batch means, $25$ batches)
    & 0.740 & 0.833 & 0.889 & 0.903 \\
\quad time-average (regenerative)
    & 0.753 & 0.837 & 0.885 & 0.901 \\
\bottomrule
\end{tabular*}
\endgroup
\end{table}

\begin{table}[h]
\centering
\caption{Random yield production/inventory system: CIs for equilibrium expected cost for different target inventory levels $\theta$. Driving noise sample size $n=5{,}000$ is used throughout.}
\label{tab:random-yield-theta}
\begingroup
\footnotesize
\renewcommand{\arraystretch}{1.08}
\begin{tabular*}{\textwidth}{@{\extracolsep{\fill}}l*{6}{r}@{}}
\toprule
target inventory level $\theta$ & $5$ & $6$ & $7$ & $8$ & $9$ & $10$ \\
\midrule
true equilibrium expected cost
    & 5.915 & 4.478 & 3.891 & 3.952 & 4.447 & 5.200 \\
\addlinespace[0.35em]
\multicolumn{7}{@{}l}{\textit{95\% CI half-width}} \\
\quad plug-in
    & 0.198 & 0.137 & 0.082 & 0.047 & 0.042 & 0.051 \\
\quad time-average (batch means, $5$ batches)
    & 0.307 & 0.234 & 0.165 & 0.116 & 0.093 & 0.088 \\
\quad time-average (batch means, $10$ batches)
    & 0.257 & 0.195 & 0.139 & 0.098 & 0.078 & 0.073 \\
\quad time-average (batch means, $25$ batches)
    & 0.241 & 0.183 & 0.130 & 0.091 & 0.072 & 0.068 \\
\addlinespace[0.35em]
\multicolumn{7}{@{}l}{\textit{95\% CI coverage probability}} \\
\quad plug-in
    & 0.954 & 0.959 & 0.951 & 0.952 & 0.954 & 0.940 \\
\quad time-average (batch means, $5$ batches)
    & 0.956 & 0.959 & 0.951 & 0.952 & 0.956 & 0.959 \\
\quad time-average (batch means, $10$ batches)
    & 0.957 & 0.959 & 0.951 & 0.953 & 0.940 & 0.947 \\
\quad time-average (batch means, $25$ batches)
    & 0.949 & 0.959 & 0.958 & 0.945 & 0.944 & 0.939 \\
\bottomrule
\end{tabular*}
\endgroup
\end{table}

\begin{table}[h]
\centering
\caption{Random yield production/inventory system: CIs for equilibrium expected cost for different driving noise sample sizes $n$. Target inventory level $\theta=8$ is used throughout.}
\label{tab:random-yield-n}
\begingroup
\footnotesize
\renewcommand{\arraystretch}{1.08}
\begin{tabular*}{\textwidth}{@{\extracolsep{\fill}}l*{4}{r}@{}}
\toprule
driving noise sample size $n$ & $500$ & $1{,}000$ & $2{,}000$ & $5{,}000$ \\
\midrule
true equilibrium expected cost
    & \multicolumn{4}{c}{3.952} \\
\addlinespace[0.35em]
\multicolumn{5}{@{}l}{\textit{95\% CI half-width}} \\
\quad plug-in
    & 0.150 & 0.105 & 0.075 & 0.047 \\
\quad time-average (batch means, $5$ batches)
    & 0.364 & 0.257 & 0.185 & 0.116 \\
\quad time-average (batch means, $10$ batches)
    & 0.306 & 0.219 & 0.157 & 0.098 \\
\quad time-average (batch means, $25$ batches)
    & 0.282 & 0.203 & 0.145 & 0.091 \\
\addlinespace[0.35em]
\multicolumn{5}{@{}l}{\textit{95\% CI coverage probability}} \\
\quad plug-in
    & 0.948 & 0.940 & 0.955 & 0.952 \\
\quad time-average (batch means, $5$ batches)
    & 0.956 & 0.957 & 0.952 & 0.952 \\
\quad time-average (batch means, $10$ batches)
    & 0.949 & 0.956 & 0.954 & 0.953 \\
\quad time-average (batch means, $25$ batches)
    & 0.942 & 0.958 & 0.956 & 0.945 \\
\bottomrule
\end{tabular*}
\endgroup
\end{table}

In Tables \ref{tab:queue-rho} and \ref{tab:queue-n}, we illustrate the performance of the plug-in methodology in Algorithm \ref{alg1} applied to the $G/G/1$ queue setting.
The performance is compared to that of the time-average estimator using the regenerative method and batch means for constructing CIs; see Chapters IV.4 and IV.5 of \cite{asmussen_etal2007}.
We use Pareto Type II (i.e., Lomax) distributions with shape parameter $5.5$ for both the interarrival time and service time distributions (which are independent).
The scale parameters for interarrival times and service times are $0.4/\rho$ (where $\rho \in (0,1)$ is the traffic intensity) and $0.4$, respectively.
Note that this satisfies the conditions in (\ref{queue_moment_conditions}) in Proposition \ref{prop_single_server_queue_inference}.
The true equilibrium expected waiting times are computed using single simulated trajectories with $10^9$ freshly sampled interarrival and service times.
In Algorithm \ref{alg1}, we use $s = 10^4 \wedge n$, $L = 10^6$, $M = 10^3$ and $h = 10^4$.
Average CI half-widths and empirical coverage probabilities are computed using $10^3$ independent replications.

In Tables \ref{tab:random-yield-theta} and \ref{tab:random-yield-n}, we illustrate the performance of the plug-in methodology in Algorithm \ref{alg2} applied to the random yield production/inventory system.
The performance is compared to that of the time-average estimator using batch means for constructing CIs.
We use a $\text{Uniform}[0.25,1]$ distribution for random yield proportion and independently a Gamma distribution with shape parameter $10$ and scale parameter $1/2$ for demand, which satisfies the condition in Proposition \ref{random_yield_proposition_simple}.
The true equilibrium expected costs, with $c_o = 1$ and $c_u = 5$, are computed using single simulated trajectories with $10^9$ freshly sampled random yield proportions and demands.
For illustration purposes, we set the inflation factor $\beta = 1/\E^\mu[Y] = 1.6$ (in the LIR as described in Section \ref{random_yield}).
We focus on estimating the equilibrium expected cost for a variety of target inventory levels $\theta$, which (for fixed $\beta$) is a convex function of $\theta$ (Lemma 2 of \cite{huh_etal2010}).
In Algorithm \ref{alg2}, we use $s = n$, $h = 10^4$, $H = 10^6$, $M = 10^3$ and $\eta = 2$.
Average CI half-widths and empirical coverage probabilities are computed using $10^3$ independent replications.

\bibliographystyle{informs2014} 
\bibliography{references} 

\newpage

\begin{APPENDICES}

\OneAndAHalfSpacedXI

\startcontents[appendix]
\printcontents[appendix]{l}{1}{
  \section*{Appendix Contents}
  \setcounter{tocdepth}{2}
}

\newpage

\raggedbottom

\section{Algorithm Pseudo-code} \label{algorithmic_implementation}

\begin{algorithm}[H]
\caption{Plug-in Estimation for Equilibrium Expectations of Harris Chains with Atom} \label{alg1}
\vspace{2mm}
\hspace{2.5mm} \textbf{input:} $s \le n$, $L \in \mathbb{Z}_+$, $M \in \mathbb{Z}_+$, $h \in \mathbb{Z}_+$ \vspace{-3mm} \\ \vspace{-1mm}
\hrulefill
\begin{algorithmic}
\State set $X_0 \in A$, $\tau_0 = 0$
\State generate $X_k = r(X_{k-1},Z_k)$ by sampling driving noise $Z_k \overset{\text{iid}}{\sim} \mu_n$ until the $L$-th return to $A$
\State \Return \\
\hspace{12mm} $\widehat{\pi_{\mu_n} f} = \tau_L^{-1} \sum_{k=1}^{\tau_L} f(X_k)$ \\ \vspace{1mm}
\hspace{12mm} state trajectory: $X_1,X_2, \dots, X_{\tau_L}$, and return times to $A$: $\tau_1,\tau_2,\dots,\tau_L$ \\ \vspace{-2mm}
\hrulefill
\State set $\overline{f}(x) = f(x) - \widehat{\pi_{\mu_n} f}$
\State draw a driving noise subsample $\{\widetilde{Z}_1,\dots,\widetilde{Z}_s\} \subset \{Z_1,\dots,Z_n\}$
\For{$i = 1,\dots,s$}
    \For{$j = 1,2$}
        \For{$m = 1,\dots,M$}
            \State generate $V^m$ iid uniformly from $\{h,h+1,\dots,\tau_L - h\}$ \hspace{3mm} ($h$ provides equilibrium burn-in)
            \State set $Y^m_1 = r(X_{V^m},\widetilde{Z}_i)$ \\
            \hspace{29mm} (\textbf{key insertion step}: follow Remark \ref{product_algorithm_remark} when $\mu$ and $\mu_n$ have product form)
            \State for $k \ge 2$: generate $Y^m_k = r(Y^m_{k-1},Z^m_k)$ with $Z^m_k \overset{\text{iid}}{\sim} \mu_n$ until reaching $A$ \\
            \hspace{76mm} at time $\tau^m = \inf\{k \ge 1 : Y^m_k \in A\}$
        \EndFor
        \State \Return \\
    \hspace{22mm} $F_j(\widetilde{Z}_i) = M^{-1} \sum_{m=1}^M \sum_{k=1}^{\tau^m} \overline{f}(Y^m_k)$
    \EndFor
\EndFor
\State \Return \\ 
\hspace{12mm} $\widehat{\mu_n \dot{\psi}_{\mu_n}^2} = \left( s^{-1} \sum_{i=1}^s F_1(\widetilde{Z}_i) F_2(\widetilde{Z}_i) \right) - \left( s^{-1} \sum_{i=1}^s F_1(\widetilde{Z}_i) \right) \left( s^{-1} \sum_{i=1}^s F_2(\widetilde{Z}_i) \right)$ 
\end{algorithmic}
\end{algorithm}

\newpage

\begin{algorithm}[H]
\caption{Plug-in Estimation for Equilibrium Expectations of Contractive Chains} \label{alg2}
\vspace{2mm}
\hspace{2.5mm} \textbf{input:} $s \le n$, $h \in \mathbb{Z}_+$, $H \in \mathbb{Z}_+$, $M \in \mathbb{Z}_+$, $\eta > 1$ \vspace{-3mm} \\ \vspace{-1mm}
\hrulefill
\begin{algorithmic}
\State set $X'_0 = x_0$
\State generate $X'_k = r(X'_{k-1},Z_k)$ by sampling driving noise $Z_k \overset{\text{iid}}{\sim} \mu_n$ until time $h+H$
\State set $X_k = X'_{h+k}$ for $k \ge 1$ \hspace{3mm} ($h$ provides equilibrium burn-in)
\State \Return \\
\hspace{12mm} $\widehat{\pi_{\mu_n} f} = H^{-1} \sum_{k = 1}^{H} f(X_k)$ \\ \vspace{1mm}
\hspace{12mm} state trajectory: $X_1,X_2, \dots, X_H$ \\ \vspace{-2mm}
\hrulefill
\State draw a driving noise subsample $\{\widetilde{Z}_1,\dots,\widetilde{Z}_s\} \subset \{Z_1,\dots,Z_n\}$
\State let $p = (p_k : k \ge 1)$ be the distribution such that $\sum_{k \ge \ell} p_k = \ell^{-\eta}$ for $\ell \ge 1$
\For{$i = 1,\dots,s$}
    \For{$j = 1,2$}
        \For{$m = 1,\dots,M$}
            \State generate $V^m$ iid uniformly from $\{1,2,\dots,H-1\}$ 
            \State generate $N^m \overset{\text{iid}}{\sim} p$
            \State set $Y^m_1 = r(X_{V^m},\widetilde{Z}_i)$ and $\widetilde{X}^m_1 = X_{V^m + 1}$ \\
            \hspace{29mm} (\textbf{key insertion step}: follow Remark \ref{product_algorithm_remark} when $\mu$ and $\mu_n$ have product form)
            \State for $k = 2,\dots,N^m$: generate $Y^m_k = r(Y^m_{k-1},Z^m_k)$ and $\widetilde{X}^m_k = r(\widetilde{X}^m_{k-1},Z^m_k)$ with $Z^m_k \overset{\text{iid}}{\sim} \mu_n$
        \EndFor
        \State \Return \\
    \hspace{22mm} $F_j(\widetilde{Z}_i) = M^{-1} \sum_{m=1}^M \sum_{k=1}^{N^m} k^{\eta} \left( f(Y^m_k) - f(\widetilde{X}^m_k) \right)$
    \EndFor
\EndFor
\State \Return \\
\hspace{12mm} $\widehat{\mu_n \dot{\psi}_{\mu_n}^2} = \left( s^{-1} \sum_{i=1}^s F_1(\widetilde{Z}_i) F_2(\widetilde{Z}_i) \right) - \left( s^{-1} \sum_{i=1}^s F_1(\widetilde{Z}_i) \right)\left( s^{-1} \sum_{i=1}^s F_2(\widetilde{Z}_i) \right)$ 
\end{algorithmic}
\end{algorithm}

\newpage

\begin{algorithm}[H]
\caption{Plug-in Estimation for Non-equilibrium Expectations} \label{alg3}
\vspace{2mm}
\hspace{2.5mm} \textbf{input:} $s \le n$, $L \in \mathbb{Z}_+$, $M \in \mathbb{Z}_+$, $H \in \mathbb{Z}_+ \cup \{\infty\}$ \vspace{-3mm} \\ \vspace{-1mm}
\hrulefill
\begin{algorithmic}
\For{$\ell = 1,\dots,L$}
    \State set $X_0^\ell = x_0 \in C$
    \State generate $X_k^\ell = r(X_{k-1}^\ell,Z_k^\ell)$ by sampling driving noise $Z_k^\ell \overset{\text{iid}}{\sim} \mu_n$ until hitting $C^c$ or until time $H$ \\
    \hspace{97.5mm} at time $T^\ell = \inf\{k \ge 0 : X_k^\ell \in C^c\} \wedge H$
\EndFor
\State \Return \\
\hspace{12mm} $\widehat{u_x(\mu_n)} = L^{-1} \sum_{\ell=1}^L \sum_{k=0}^{T^\ell} e^{-\sum_{k'=0}^{k-1} \alpha(X^\ell_{k'})} f(X^\ell_k)$ \\ \vspace{1mm}
\hspace{12mm} for $\ell=1,\dots,L$: \, state trajectory $X_0^\ell, X_1^\ell, \dots, X^\ell_{T^\ell}$ \\ \vspace{1mm}
\hspace{12mm} distribution $q^\ell = (q^\ell_k : k \ge 0)$ with $q^\ell_k = w^\ell_k/\sum_{k'} w^\ell_{k'}$, where $w^\ell_k = e^{-\sum_{k'=0}^{k-1} \alpha(X^\ell_{k'})} \indic{k < T^\ell}$ \\ \vspace{-2mm}
\hrulefill
\State draw a driving noise subsample $\{\widetilde{Z}_1,\dots,\widetilde{Z}_s\} \subset \{Z_1,\dots,Z_n\}$
\State for $m = 1,\dots,M$, given state trajectory $\widetilde{X}^m_0,\widetilde{X}^m_1,\dots,\widetilde{X}^m_{\widetilde{T}^m}$ and distribution $\widetilde{q}^m = (\widetilde{q}^m_k : k \ge 0)$
\For{$i = 1,\dots,s$}
    \For{$j = 1,2$}
        \For{$m = 1,\dots,M$}
            \State generate $V^m \overset{\text{iid}}{\sim} \widetilde{q}^m$
            \State set $Y^m_k = \widetilde{X}^m_k$ for $k = 0,1,\dots,V^m$
            \State set $Y^m_{V^m + 1} = r(\widetilde{X}^m_{V^m},\widetilde{Z}_i)$ \\
            \hspace{29mm} (\textbf{key insertion step}: follow Remark \ref{product_algorithm_remark} when $\mu$ and $\mu_n$ have product form)
            \State for $k \ge V^m + 2$: generate $Y^m_k = r(Y^m_{k-1},Z^m_k)$ with $Z_k^m \overset{\text{iid}}{\sim} \mu_n$ until reaching $C^c$ or \\ 
            \hspace{54mm} horizon $H$ at time $T^m = \inf\{ k \ge V^m+1 : Y^m_k \in C^c\} \wedge H$
        \EndFor
        \State \Return \\
    \hspace{22mm} $F_j(\widetilde{Z}_i) = M^{-1} \sum_{m=1}^M (\widetilde{q}^m_{V^m})^{-1} \sum_{k=V^m+1}^{T^m} e^{-\sum_{k'=0}^{k-1} \alpha(Y^m_{k'})} f(Y^m_k)$
    \EndFor
\EndFor
\State \Return \\
\hspace{12mm} $\widehat{\mu_n \dot{\psi}_{\mu_n}^2} = \left( s^{-1} \sum_{i=1}^s F_1(\widetilde{Z}_i) F_2(\widetilde{Z}_i) \right) - \left( s^{-1} \sum_{i=1}^s F_1(\widetilde{Z}_i) \right) \left( s^{-1} \sum_{i=1}^s F_2(\widetilde{Z}_i) \right)$
\end{algorithmic}
\end{algorithm}

\flushbottom

\section{Proofs of Main Results}

\subsection{Proof of Theorem \ref{T1}} \label{appendix11}

Let $\mu_{g,\epsilon}(dz) = (1+\epsilon g(z)) \mu(dz)$ as in (\ref{submodelparam}), with $\epsilon \in [0,\| g \|_\infty^{-1})$ and $g \in L^\infty_0(\mu)$ as in (\ref{score_functions_g}).
As notational shorthand, for the perturbed population chain, we will write $P_\epsilon = P_{\mu_{g,\epsilon}}$, $\pi_\epsilon = \pi_{\mu_{g,\epsilon}}$, $\hat{f}_\epsilon = \hat{f}_{\mu_{g,\epsilon}}$.
For the population chain, we will write $P = P_\mu$, $\pi = \pi_\mu$, $\hat{f} = \hat{f}_\mu$.

First of all, if a minorization condition associated with small set $B$ holds for $P$, then it also holds for $P_\epsilon$ with $\epsilon \in [0,\| g \|_\infty^{-1})$.
To see this, suppose that there exist $\lambda \in (0,1)$, an integer $\ell \ge 1$ and a probability measure $\nu$ such that for all $x \in B$,
\begin{align}
P^{\ell}(x,dy) \ge \lambda \nu(dy). \nonumber
\end{align}
Then,
\begin{align}
P^{\ell}_\epsilon(x,dy) \ge (1 - \epsilon \|g\|_\infty)^{\ell} P^{\ell}(x,dy) \ge (1 - \epsilon \|g\|_\infty)^{\ell} \lambda \nu(dy). \nonumber
\end{align}

Next, we show that for $\epsilon \in (0,\| g \|_\infty^{-1})$ sufficiently small, the perturbed population chain satisfies similar Lyapunov drift conditions as the population chain.
Uniformly in $x \in B^c$, we have for $\epsilon \in [0,\| g \|_\infty^{-1})$:
\begin{align}
& v_0(x) - P_\epsilon v_0(x) \nonumber \\
& = \E^{   \mu   }\Bigl[ (1 + \epsilon g(Z))\bigl[v_0(x) - v_0(r(x,Z))\bigr]_+ - (1 + \epsilon g(Z))\bigl[v_0(x) - v_0(r(x,Z))\bigr]_- \Bigr] \label{mean_zero_score_function_1} \\
& \ge \E^{   \mu   }\Bigl[ (1 - \epsilon \|g\|_\infty)\bigl[v_0(x) - v_0(r(x,Z))\bigr]_+ - (1 - \epsilon \|g\|_\infty + 2 \epsilon \|g\|_\infty)\bigl[v_0(x) - v_0(r(x,Z))\bigr]_- \Bigr] \nonumber \\
& = (1 - \epsilon \|g\|_\infty)\bigl(v_0(x) - Pv_0(x)\bigr) - 2 \epsilon \|g\|_\infty \, \E^{   \mu   } \bigl[[v_0(r(x,Z)) - v_0(x)]_+\bigr] \nonumber \\
& \ge (1 - \epsilon \|g\|_\infty)(\abs{f(x)} + 1) - 2 \epsilon \|g\|_\infty \, \sup_{y \in B^c} \frac{\E^{   \mu   } \bigl[[v_0(r(y,Z)) - v_0(y)]_+\bigr]}{\abs{f(y)} + 1} \cdot (\abs{f(x)} + 1) \nonumber \\
& \ge \frac{1}{2} (\abs{f(x)} + 1), \label{lb1}
\end{align}
where (\ref{mean_zero_score_function_1}) uses the fact that $\mu g = 0$, and (\ref{lb1}) follows from using \hyperref[A1p]{A1'} and taking $\epsilon \in (0,\| g \|_\infty^{-1})$ to be sufficiently small.
Since $v_0$ is bounded on $B$, corresponding to \hyperref[A1]{A1}, we have for some $b' > 0$:
\begin{align}
P_\epsilon v_0(x) \le v_0(x) - \frac{1}{2} (\abs{f(x)} + 1) + b' \indic{x \in B} \nonumber
\end{align}
for all $x \in \mathcal{S}$ and $\epsilon \in (0,\| g \|_\infty^{-1})$ sufficiently small.
Without loss of generality, after harmlessly re-scaling Lyapunov functions by multiplicative factors and re-defining constants, we can work with the notationally simpler condition:
\begin{align}
& P_\epsilon v_0(x) \le v_0(x) - (\abs{f(x)} + 1) + b \indic{x \in B}. \label{A3'}
\end{align}

Putting the above facts together, by Theorem 14.0.1 of \cite{meyn_etal2009}, for sufficiently small $\epsilon \in (0,\| g \|_\infty^{-1})$, the perturbed population chain with transition kernel $P_\epsilon$ is positive Harris-recurrent with equilibrium distribution $\pi_\epsilon$, and $\abs{\pi_\epsilon f} < \infty$.
From \hyperref[A1]{A1}, the same holds for the population chain, with equilibrium distribution $\pi$, and $\abs{\pi f} < \infty$.
Also, from \hyperref[A2]{A2}, we have $\pi v_0^2 < \infty$.
Moreover, from (\ref{A3'}) with small set $B$, Theorem 2.3 of \cite{glynn_etal1996} ensures that there is a solution $\hat{f}_\epsilon$ to the Poisson equation for the perturbed population chain:
\begin{align}
f(x) - \pi_\epsilon f = \hat{f}_\epsilon(x) - P_\epsilon \hat{f}_\epsilon(x). \label{perturbed_population_Poisson_equation_T1_proof}
\end{align}
Furthermore, the proof of Theorem 2.3 of \cite{glynn_etal1996} covers our setting of interest: there exists a constant $c > 0$ such that for all $\epsilon \in (0,\| g \|_\infty^{-1})$ sufficiently small, we have $\abs{\hat{f}_\epsilon(x)} \le c v_0(x)$ for all $x \in \mathcal{S}$.
We can center $\hat{f}_\epsilon$ to satisfy $\pi \hat{f}_\epsilon = 0$, modifying the constant $c > 0$ as needed.

We then have
\begin{align}
\frac{\psi(\mu_{g,\epsilon}) - \psi(\mu)}{\epsilon} = \frac{\pi_\epsilon f - \pi f}{\epsilon} = \pi \frac{(P_\epsilon - P)\hat{f}_\epsilon}{\epsilon} = \pi G \hat{f}_\epsilon, \label{ifee0}
\end{align}
where the operator $G$ is defined via:
\begin{align}
G h(x) = \E^{   \mu   }[h(r(x,Z)) g(Z)]. \label{G_operator_definition_T1_proof}
\end{align}
From (\ref{ifee0}), we wish to show that
\begin{align}
    \pi G \hat{f}_\epsilon \to \pi G \hat{f} \label{key_step_T1_proof}
\end{align}
where $\hat{f}$ is a solution to the Poisson equation for the population chain, satisfying for $\pi$-almost every $x \in \mathcal{S}$:
\begin{align}
    f(x) - \pi f = \hat{f}(x) - P \hat{f}(x). \nonumber
\end{align}
Then, because
\begin{align}
    \pi G \hat{f} = \int_{\mathcal{S}} \E^{   \mu   }[\hat{f}(r(x,Z)) g(Z)] \pi(dx) = \E^{   \mu   }\left[\int_{\mathcal{S}} \hat{f}(r(x,Z)) \pi(dx) g(Z)\right], \nonumber
\end{align}
we can identify the influence function $\dot{\psi}_\mu$ to be (\ref{ifee}).
(Note that we can always center $z \mapsto \int_{\mathcal{S}} \hat{f}(r(x,z)) \pi(dx)$ so that $\mu \dot{\psi}_\mu = 0$.)
Furthermore, we have $\hat{f}^2(x) \le c^2 v_0^2(x)$ for some $c > 0$ and all $x \in \mathcal{S}$, from \hyperref[A1]{A1} and Theorem 2.3 of \cite{glynn_etal1996}.
So, using \hyperref[A2]{A2}, we have
\begin{align}
\E^{   \mu   }[\dot{\psi}_\mu^2(Z)] \le \E^{   \mu   }\left[ \int_{\mathcal{S}} \hat{f}^2(r(x,Z)) \pi(dx) \right] \le c^2 \pi v_0^2 < \infty. \nonumber
\end{align}

We now establish (\ref{key_step_T1_proof}).
Note that
\begin{align}
    \abs{\pi_\epsilon f - \pi f} \le \epsilon \int_{\mathcal{S}} \E^{   \mu   }\left[\abs{\hat{f}_\epsilon(r(x,Z)) g(Z)}\right] \pi(dx) \le \epsilon \|g\|_\infty c (\pi v_0^2)^{1/2}, \label{first_convergence_result_T1_proof}
\end{align}
and so $\pi_\epsilon f \to \pi f$ as $\epsilon \downarrow 0$.
Moreover,
\begin{align}
    \hat{f}_\epsilon(x) - P_\epsilon \hat{f}_\epsilon(x) = (I - P) \hat{f}_\epsilon(x) + (P - P_\epsilon) \hat{f}_\epsilon(x) = (I - P) \hat{f}_\epsilon(x) - \epsilon G \hat{f}_\epsilon(x), \label{second_convergence_result_T1_proof}
\end{align}
and the function $\epsilon G \hat{f}_\epsilon(x)$ converges to zero in the $L^2(\pi)$-norm, i.e., $\epsilon (\pi (G \hat{f}_\epsilon)^2)^{1/2} \to 0$, as $\epsilon \downarrow 0$.
Here, $L^2(\pi)$ is the Hilbert space of $\pi$-square-integrable real-valued functions on $\mathcal{S}$.

Because $\hat{f}_\epsilon$ has uniformly bounded $L^2(\pi)$-norm for all $\epsilon \in (0,\| g \|_\infty^{-1})$ sufficiently small, for any sequence of $\epsilon$'s going to zero, there is a subsequence $\hat{f}_{\epsilon_k}$ converging to some $\hat{f}_*$ weakly in $L^2(\pi)$ as $k \to \infty$.
In the present proof, for $h_k, h \in L^2(\pi)$, when we say that $h_k$ converges to $h$ weakly in $L^2(\pi)$ as $k \to \infty$, we mean that $\ell(h_k) \to \ell(h)$ as $k \to \infty$ for every bounded linear functional $\ell$ of $L^2(\pi)$.
(See Chapters 8 and 10 of \cite{lax_2002}, particularly Theorem 7 of Chapter 10.)
Because of the weak convergence in $L^2(\pi)$, we have
\begin{align}
    \pi G \hat{f}_{\epsilon_k} \to \pi G \hat{f}_*. \label{first_conclusion_T1_proof}
\end{align}
Additionally, because $I-P$ is a bounded linear operator on $L^2(\pi)$, we have that
$(I - P) \hat{f}_{\epsilon_k}$ converges to $(I - P) \hat{f}_*$ weakly in $L^2(\pi)$ as $k \to \infty$.
Then, starting with (\ref{perturbed_population_Poisson_equation_T1_proof}), and using this weak convergence in $L^2(\pi)$ result together with the (real-valued and $L^2(\pi)$-norm) convergence results associated with (\ref{first_convergence_result_T1_proof}) and (\ref{second_convergence_result_T1_proof}), we have that $\hat{f}_*$ satisfies for $\pi$-almost every $x \in \mathcal{S}$:
\begin{align}
    f(x) - \pi f = \hat{f}_*(x) - P \hat{f}_*(x). \label{second_conclusion_T1_proof}
\end{align}
To see this, note that because of these convergence results, we have for any $h \in L^2(\pi)$:
\begin{align}
    \pi( (f - \pi f) h) = \lim_{k \to \infty} \pi( (I - P) \hat{f}_{\epsilon_k} h) = \pi( (I - P) \hat{f}_* h). \label{weak_strong_limits}
\end{align}
Choosing $h = (f - \pi f) - (I - P) \hat{f}_*$ and subtracting the two sides of (\ref{weak_strong_limits}) yields $\pi( h^2 ) = 0$, and thus (\ref{second_conclusion_T1_proof}).
Moreover, because $\hat{f}_{\epsilon_k}$ converges to $\hat{f}_*$ weakly in $L^2(\pi)$ as $k \to \infty$, and earlier we chose the solutions $\hat{f}_\epsilon$ to be centered so that $\pi \hat{f}_\epsilon = 0$, we have
\begin{align}
    0 = \lim_{k \to \infty} \pi \hat{f}_{\epsilon_k} = \pi \hat{f}_*. \label{centered_limit_T1_proof}
\end{align}

By Proposition 1.1 of \cite{glynn_etal1996}, the solutions to the Poisson equation in (\ref{second_conclusion_T1_proof}) are unique up to additive constants for $\pi$-almost every $x \in \mathcal{S}$.
So, (\ref{centered_limit_T1_proof}) establishes such uniqueness of $\hat{f}_*$, and the limit $\hat{f}_*$ is the same for all such subsequences $\hat{f}_{\epsilon_k}$.
Thus, the subsequence convergence and limit characterization results in (\ref{first_conclusion_T1_proof}), (\ref{second_conclusion_T1_proof}) and (\ref{centered_limit_T1_proof}) imply that these same results hold for the original $\hat{f}_\epsilon$ with $\epsilon \downarrow 0$. 
This establishes the desired (\ref{key_step_T1_proof}).

\subsection{Proof of Theorem \ref{T7}} \label{appendix101}

The proof is similar to that of Theorem \ref{T1}; we use the same notational conventions from the proof of Theorem \ref{T1}.
Let $\mu_{g,\epsilon}(dz) = (1+\epsilon g(z)) \mu(dz)$ as in (\ref{submodelparam}), with $\epsilon \in [0,\| g \|_\infty^{-1})$ and $g \in L^\infty_0(\mu)$ as in (\ref{score_functions_g}).
Also, as shorthand, we write $\norm{h}_{\textnormal{Lip}} = \norm{h}_{\textnormal{Lip}(\mathcal{S},\widetilde{d})}$.

The current proof can use the same arguments from the proof of Theorem \ref{T1}, starting with (\ref{ifee0}).
However, to get to that point, we need to establish the existence of equilibrium distributions $\pi_\epsilon$ for the perturbed population chain, and that $\abs{\pi_\epsilon f} < \infty$.
We also need to show that $\hat{f}_\epsilon(x) := \sum_{k=0}^\infty P_\epsilon^k \overline{f}_\epsilon(x)$ is a solution to the Poisson equation for the perturbed population chain in (\ref{perturbed_population_Poisson_equation_T1_proof}), where $\overline{f}_\epsilon := f - \pi_\epsilon f$.
Moreover, we need to show there exists a constant $c > 0$ such that for all $\epsilon \in (0,\| g \|_\infty^{-1})$ sufficiently small, $\abs{\hat{f}_\epsilon(x)} \le c v_0(x)$ for all $x \in \mathcal{S}$.

To accomplish these, we show that the corresponding versions of \hyperref[A4]{A4} and \hyperref[A4p]{A4'} are satisfied for the perturbed population chain with $\epsilon \in (0,\| g \|_\infty^{-1})$ sufficiently small:
\begin{align}
    & \sup_{x \ne y} \frac{\E^{   \mu_{g,\epsilon}   }\left[ \widetilde{d}(r(x,Z),r(y,Z)) \right]}{\widetilde{d}(x,y)} < 1 \label{A4''} \\
    & \E^{   \mu_{g,\epsilon}   }\left[ \widetilde{d}(x',r(x',Z)) \right] < \infty \quad \text{for some } x' \in \mathcal{S} \label{A4'''} \\
    & \sup_{x \ne y} \frac{\E^{   \mu_{g,\epsilon}   }\left[ d^p(r(x,Z),r(y,Z)) \right]}{d^p(x,y)} < \infty. \label{A5'}
\end{align}
From \hyperref[A4]{A4}, let $\delta \in (0,1)$ such that for the population chain,
\begin{align}
    \sup_{x \ne y} \frac{\E^{   \mu   }\left[ \widetilde{d}(r(x,Z),r(y,Z)) \right]}{\widetilde{d}(x,y)} \le 1-\delta. \nonumber
\end{align}
Let $\epsilon_0 = \delta \| g \|_\infty^{-1}$.
To verify (\ref{A4''}), let $\epsilon \in [0,\epsilon_0)$ and note that
\begin{align}
    \E^{   \mu_{g,\epsilon}   }\left[ \widetilde{d}(r(x,Z),r(y,Z)) \right] = \E^{   \mu   }\left[ \widetilde{d}(r(x,Z),r(y,Z))(1 + \epsilon g(Z)) \right] \le (1+\delta) \E^{   \mu   }\left[ \widetilde{d}(r(x,Z),r(y,Z)) \right]. \nonumber
\end{align}
Thus,
\begin{align}
    \sup_{x \ne y} \frac{\E^{   \mu_{g,\epsilon}   }\left[ \widetilde{d}(r(x,Z),r(y,Z)) \right]}{\widetilde{d}(x,y)} \le 1-\delta^2. \nonumber
\end{align}
Similarly, it is straightforward to verify (\ref{A4'''}) using \hyperref[A4p]{A4'} and (\ref{A5'}) using \hyperref[A5]{A5}.

With (\ref{A4''}), (\ref{A4'''}) and (\ref{A5'}), Lemma 20.3.2 and Theorem 20.3.4 of \cite{douc_etal2018} ensure the perturbed population chain has a unique equilibrium distribution $\pi_\epsilon$ for all $\epsilon \in [0,\epsilon_0)$. 

We now show that for all $\epsilon \in [0,\epsilon_0)$, $\abs{ \pi_\epsilon f } < \infty$ for $f \in \textnormal{Lip}(\mathcal{S},\widetilde{d})$, which follows directly from (\ref{sufficient_bound_Poisson_equation}) below.
Let $\eta = 1 - \delta^2$, let $M > 0$ be a finite upper bound for (\ref{A4'''}), and let $x' \in \mathcal{S}$ be as specified in \hyperref[A4p]{A4'} and (\ref{A4'''}).
We show that for any $h \in \textnormal{Lip}(\mathcal{S},\widetilde{d})$, 
\begin{align}
    \pi_\epsilon \abs{ h - h(x') } \le M \| h \|_{\textnormal{Lip}}/(1-\eta). \label{sufficient_bound_Poisson_equation}
\end{align}
Define $u_m(x) = \abs{h(x) - h(x')} \wedge m$ for $m > 0$.
Note that $\| u_m \|_{\textnormal{Lip}} \le \| h \|_{\textnormal{Lip}}$.
We then have
\begin{align}
    \abs{P_\epsilon^{k+1} u_m(x') - P_\epsilon^k u_m(x')} \le \eta^k \| h \|_{\textnormal{Lip}} \E^{\mu_{g,\epsilon}}[\widetilde{d}(r(x',Z),x')] \le \eta^k M \| h \|_{\textnormal{Lip}}. \nonumber
\end{align}
So, for all $k \ge 0$ and all $m > 0$, $P_\epsilon^k u_m(x') \le M \| h \|_{\textnormal{Lip}}/(1-\eta)$.
Moreover, we have
\begin{align}
    \abs{\pi_\epsilon u_m - P_\epsilon^k u_m(x')} \le \E^{\pi_\epsilon}\left[ \abs{P_\epsilon^k u_m(X) - P_\epsilon^k u_m(x')} \right] \le \E^{\pi_\epsilon}\left[ (\eta^k \| h \|_{\textnormal{Lip}} \widetilde{d}(X,x')) \wedge m \right], \nonumber
\end{align}
which converges to zero as $k \to \infty$.
Thus, $\pi_\epsilon u_m \le M \| h \|_{\textnormal{Lip}}/(1-\eta)$, and letting $m \uparrow \infty$, we obtain (\ref{sufficient_bound_Poisson_equation}) by the Monotone Convergence Theorem.

Next, we have
\begin{align}
    \abs{P_\epsilon^k \overline{f}_\epsilon(x')} \le \pi_\epsilon \abs{P_\epsilon^k f - P_\epsilon^k f(x')} \le M \| P_\epsilon^k f \|_{\textnormal{Lip}} / (1-\eta) \le M \eta^k \| f \|_{\textnormal{Lip}} / (1-\eta), \label{contractive_Lipschitz_structure}
\end{align}
where the last inequality follows from contractive/Lipschitz structure using Proposition 20.3.3 of \cite{douc_etal2018}.
Then, using (\ref{sufficient_bound_Poisson_equation}) and (\ref{contractive_Lipschitz_structure}),
\begin{align}
    \abs{P_\epsilon^k \overline{f}_\epsilon(x)} \le \eta^k \| f \|_{\textnormal{Lip}} (\widetilde{d}(x,x') + M/(1-\eta)) \le \eta^k \| f \|_{\textnormal{Lip}} (v_0(x) + v_0(x') + M/(1-\eta)). \label{sum_final_Poisson_equation_solution}
\end{align}
Summing over $k \ge 0$ yields the desired bound:
\begin{align}
    \abs{\hat{f}_\epsilon(x)} \le (\| f \|_{\textnormal{Lip}}/(1-\eta)) (v_0(x) + v_0(x') + M/(1-\eta)), \label{sum_final_Poisson_equation_solution_bound}
\end{align}
which holds uniformly for all $\epsilon \in [0,\epsilon_0)$.

Finally, using $v_0 \ge 1$ and \hyperref[A2]{A2}, we have $P v_0(x) \le P v_0^2(x) \le P v_1(x) + b < \infty$ for all $x \in \mathcal{S}$, and so $P_\epsilon v_0(x) \le (1 + \delta) P v_0(x) < \infty$ for all $\epsilon \in [0,\epsilon_0)$ and all $x \in \mathcal{S}$.
Thus, in light of (\ref{sum_final_Poisson_equation_solution}) and (\ref{sum_final_Poisson_equation_solution_bound}), we see that $P_\epsilon \hat{f}_\epsilon(x)$ is finite and well-defined for all $x \in \mathcal{S}$.
Furthermore,
\begin{align}
    P_\epsilon \hat{f}_\epsilon(x) = \sum_{k=1}^\infty P_\epsilon^k \overline{f}_\epsilon(x) = \hat{f}_\epsilon(x) - \overline{f}_\epsilon(x), \nonumber
\end{align}
and so $\hat{f}_\epsilon$ is a solution to the Poisson equation for the perturbed population chain for all $\epsilon \in [0,\epsilon_0)$.

\subsection{Proof of Theorem \ref{countable-clt}} \label{proof-countable-clt}

Since $v_3(x) \ge 1$ for all $x \in \mathcal{S}$, \hyperref[B3]{B3} implies that $w$ is coercive.
As in the proof of Proposition \ref{countable-consistency}, \hyperref[B1]{B1} with the coercive function $w$, together with irreducibility of the population chain, ensure the following.
There exist unique equilibrium distributions $\pi_\mu$ and $\pi_{\mu_n}$ for the population and empirically-driven chains, a.s. for $n$ sufficiently large.
Also, $\pi_\mu w \le b$ and $\pi_{\mu_n} w \le b$ for some fixed $b > 0$, a.s. for $n$ sufficiently large.
Additionally, $\pi_{\mu_n}$ converges to $\pi_\mu$ in total variation, a.s. as $n \to \infty$.
By \hyperref[B2]{B2}, there exist constants $b_1, b_2 > 0$ such that
\begin{align}
P_\nu v_3(x) & \le v_3(x) - b_1 (\abs{f(x)} + 1) + b_2 \indic{x \in B} \nonumber
\end{align}
holds with $\nu = \mu$ and with $\nu = \mu_n$, uniformly for all $x \in \mathcal{S}$, a.s. for $n$ sufficiently large.
This yields $\pi_\mu \abs{f} \le b'$ and $\pi_{\mu_n} \abs{f} \le b'$ for some fixed $b' > 0$, a.s. for $n$ sufficiently large.
Moreover, by Theorem 2.3 of \cite{glynn_etal1996}, there exists a solution $\hat{f}_\mu$ to the Poisson equation in (\ref{Poisson_equation}) for the population chain (with $\nu = \mu$) and a constant $c > 0$ such that $\abs{\hat{f}_\mu(x)} \le c v_3(x)$ for all $x \in \mathcal{S}$.

We follow the proof sketch for the CLT given in Section \ref{discrete-plug-in-section} prior to the statement of Theorem \ref{countable-clt}.
Based on that sketch, the main task is to establish (\ref{key_clt_equilibrium}).
Define $H_n(x):= \sqrt{n} \left( P_{\mu_n} - P_{\mu} \right) \hat{f}_\mu(x)$, and note that 
\begin{align}
    \E[H_n^2(x)] = \E^{\mu}\left[\left(\hat{f}_\mu(r(x,Z)) - P_\mu \hat{f}_\mu(x)\right)^2\right] \le c^2 P_\mu v_3^2(x). \label{second_moment_bound_countable_clt}
\end{align}
For any finite set $F \subset \mathcal{S}$, we have the decomposition:
\begin{align}
    (\pi_{\mu_n} - \pi_\mu)H_n = \sum_{x \in F} (\pi_{\mu_n}(x) - \pi_\mu(x)) H_n(x) + \sum_{x \in F^c} (\pi_{\mu_n}(x) - \pi_\mu(x)) H_n(x). \label{decomposition_countable_clt}
\end{align}
For the first term on the right side of (\ref{decomposition_countable_clt}), we have: $\sum_{x \in F} (\pi_{\mu_n}(x) - \pi_\mu(x)) H_n(x) = o_{\, \P}(1)$ because $\pi_{\mu_n}$ converges to $\pi_\mu$ in total variation, a.s. as $n \to \infty$, and $H_n(x) = O_{\, \P}(1)$ for each $x \in F$ from (\ref{second_moment_bound_countable_clt}).
For the second term on the right side of (\ref{decomposition_countable_clt}), we have, a.s. for $n$ sufficiently large,
\begin{align}
    \abs{\sum_{x \in F^c} (\pi_{\mu_n}(x) - \pi_\mu(x)) H_n(x)} & \le (\pi_{\mu_n} w + \pi_\mu w) \sup_{x \in F^c} \frac{\abs{H_n(x)}}{w(x)} \nonumber \\
    & \le 2b \left( \sum_{x \in F^c} \frac{H_n^2(x)}{w^2(x)} \right)^{1/2}. \label{bound_second_term_decomposition_countable_clt}
\end{align}
Using (\ref{second_moment_bound_countable_clt}) and the summability condition in \hyperref[B3]{B3}, (\ref{bound_second_term_decomposition_countable_clt}) can be made negligible in probability by taking $F \subset \mathcal{S}$ sufficiently large.
Therefore, we have $(\pi_{\mu_n} - \pi_\mu)H_n = o_{\, \P}(1)$, establishing (\ref{key_clt_equilibrium}) as desired.

Then, to see that $\pi_\mu H_n = n^{-1/2} \sum_{i=1}^n \dot{\psi}_\mu(Z_i)$ satisfies the desired CLT, we just need to show that $\mu \dot{\psi}_\mu^2 < \infty$.
For this, define $h_x(z) := \hat{f}_\mu(r(x,z)) - P_\mu \hat{f}_\mu(x)$.
Then, we have
\begin{align}
    (\mu \dot{\psi}_\mu^2)^{1/2} \le \sum_{x \in \mathcal{S}} \pi_\mu(x) (\mu h_x^2)^{1/2} \le \sum_{x \in \mathcal{S}} \pi_\mu(x) c (P_\mu v_3^2(x))^{1/2} \le c \pi_\mu w \left(\sum_{x \in \mathcal{S}} \frac{P_\mu v_3^2(x)}{w^2(x)}\right)^{1/2}, \nonumber
\end{align}
where the first inequality uses the triangle inequality for the $L^2(\mu)$ norm, the second inequality uses (\ref{second_moment_bound_countable_clt}), and the final bound is finite from \hyperref[B3]{B3}.

Therefore, the desired CLT holds.
Note that the influence function theory follows from similar arguments as above using the perturbed population chain in the place of the empirically-driven chain.

\subsection{Proof of Theorem \ref{T5}} \label{appendix13}

Using \hyperref[C1]{C1}, there exist constants $b_0$, $b_1 > 0$ such that
\begin{align}
P_\nu v_2(x) & \le v_2(x) - b_0 v^\beta_2(x) + b_1 \indic{x \in B} \label{uniform2}
\end{align}
holds with $\nu = \mu$ and with $\nu = \mu_n$, uniformly for all $x \in \mathcal{S}$, a.s. for $n$ sufficiently large.
Fix any $x_0 \in A$.
By Theorem 3.6 of \cite{jarner_etal2002}, these conditions, together with the boundedness of $v_2$ and $f$ on $A$, imply that there exist constants $\delta \in (0,1)$ and $\widetilde{b} > 0$ such that
\begin{align}
\E_{x_0}^{\nu} \left[ \sum_{k=1}^{\tau_A} k^{1+\delta} \left(\abs{f(X_k)} + 1\right) \right] \le \widetilde{b} \label{jarner-roberts-main-bound} 
\end{align}
holds with $\nu = \mu$ and with $\nu = \mu_n$ a.s. for $n$ sufficiently large.
For the tail beyond time horizon $m_n = \floor{\sqrt{n}/\log(n)}$,
\begin{align}
\sqrt{n} \E_{x_0}^{\nu} \left[ \sum_{k = m_n + 1}^{\tau_A} (\abs{f(X_k)} + 1) \; ; \; \tau_A > m_n \right] \le \widetilde{b} \frac{\sqrt{n}}{(m_n + 1)^{1+\delta}} = o(1) \label{tailbound1}
\end{align}
holds with $\nu = \mu$ and with $\nu = \mu_n$ a.s. for $n$ sufficiently large.

Defining
\begin{align}
V_n = \E_{x_0}^{\mu_n} \left[ \sum_{k = 1}^{m_n \wedge \tau_A} \begin{bmatrix} f(X_k) \\ 1 \end{bmatrix} \right], \nonumber
\end{align}
we note that $V_n$ is a V-statistic with kernel order $m_n$.
It has a U-statistic counterpart, which we denote by $U_n$, also with kernel order $m_n$.
We now establish a CLT expansion for
\begin{align}
\sqrt{n} \left( V_n - \E_{x_0}^{\mu} \left[ \sum_{k = 1}^{\tau_A} \begin{bmatrix} f(X_k) \\ 1 \end{bmatrix} \right] \right). \label{vclt1}
\end{align}
Since $m_n = \floor{\sqrt{n}/\log(n)}$, by Lemma \ref{u-v-equivalence-equilibrium} in Appendix \ref{appendix4}, 
\begin{align}
\sqrt{n}(V_n - U_n) = o_{\,\P}(1). \nonumber
\end{align}
So, we can establish the CLT expansion for $U_n$, which will then be inherited by $V_n$.
In light of (\ref{tailbound1}) with $\nu = \mu_n$, the CLT expansion is in turn inherited by the plug-in estimator.

For the analysis of $U_n$, we define for each permutation $\rho = (\rho_1,\dots,\rho_n)$ of $[n]$:
\begin{align}
S_{m_n}(\rho) & = \begin{bmatrix} f(r_{\rho_1}(x_0)) \\ 1 \end{bmatrix} + \sum_{k=2}^{m_n} \begin{bmatrix} f((r_{\rho_k} \circ \dots \circ r_{\rho_1})(x_0)) \\ 1 \end{bmatrix} \prod_{j=1}^{k-1} \indic{(r_{\rho_j} \circ \dots \circ r_{\rho_1})(x_0) \in A^c}. \nonumber
\end{align} 
Then, $U_n$ can be expressed as
\begin{align}
U_n = \frac{1}{n!} \sum_\rho S_{m_n}(\rho), \nonumber
\end{align}
where the sum is over all permutations $\rho$ of $[n]$.
We additionally define (with generic driving noise $Z_k \overset{\text{iid}}{\sim} \mu$ and $X_0 = x_0$, $X_{k+1} = r(X_k,Z_{k+1})$):
\begin{align}
S_{m_n} & = \begin{bmatrix} f(X_1) \\ 1 \end{bmatrix} + \sum_{k=2}^{m_n} \begin{bmatrix} f(X_k) \\ 1 \end{bmatrix} \prod_{j=1}^{k-1} \indic{X_j \in A^c} \label{kernel1} \\
S & = \begin{bmatrix} f(X_1) \\ 1 \end{bmatrix} + \sum_{k=2}^\infty \begin{bmatrix} f(X_k) \\ 1 \end{bmatrix} \prod_{j=1}^{k-1} \indic{X_j \in A^c}. \label{kernel2}
\end{align}
When the $j$-th driving noise variable $Z_j$ is set to the value $z$ in $S_{m_n}$ and $S$, we write $S_{m_n}(j,z)$ and $S(j,z)$, respectively.
Furthermore, we denote various expectations using:
\begin{align}
& u_{m_n}(j,z) = \E^\mu[ S_{m_n}(j,z) ], \qquad u_{m_n} = \E^\mu[ S_{m_n} ] \label{kernel4} \\
& u(j,z) = \E^\mu[ S(j,z) ], \qquad \qquad \,\,\, u = \E^\mu[ S ]. \label{kernel6}
\end{align}
Because we are working with vector-valued quantities, we will write using superscript $^{(i)}$ to indicate the $i$-th component (e.g., $u^{(i)}_{m_n}(j,z) = \E^\mu[S^{(i)}_{m_n}(j,z)]$).
To establish the CLT expansion for $U_n$, we establish (\ref{rate}) and (\ref{equivalence}) in Lemma \ref{prop3}.

To establish (\ref{rate}) in Lemma \ref{prop3}, we have from \hyperref[A1]{A1}: $v_0 \ge 1$ and $\sup_{x \in \mathcal{S}} (\abs{f(x)} + 1)/v_0(x) < \infty$.
Moreover, for $i=1,2$, there exists a constant $\kappa > 0$ such that for all $n$,
\begin{align}
    \text{Var}^\mu\left( S^{(i)}_{m_n} \right) \le \kappa, \label{big-o-1-variance-bound-T5}
\end{align}
and thus,
\begin{align}
    \frac{1}{n} m_n^2 \; \text{Var}^\mu\left( S^{(i)}_{m_n} \right) = o(1). \nonumber
\end{align}
In light of (\ref{tailbound1}) with $\nu = \mu$, to establish (\ref{equivalence}) in Lemma \ref{prop3}, it suffices to show that
\begin{align}
\frac{1}{\sqrt{n}} \sum_{i=1}^n \sum_{j=1}^{m_n} \left( u_{m_n}(j,Z_i) - u_{m_n} \right) - \frac{1}{\sqrt{n}} \sum_{i=1}^n \sum_{j=1}^\infty \left( u(j,Z_i) - u \right) = o_{\,\P}(1). \nonumber
\end{align}
Note that
\begin{align}
& \sum_{j=1}^{m_n} \left( u_{m_n}(j,Z) - u_{m_n} - u(j,Z) + u \right) = -\sum_{j=0}^{m_n-1} Q^j_\mu(Q_{\delta_Z} - Q_\mu) Q^{m_n-j-1}_\mu \sum_{i=0}^\infty Q^i_\mu P_\mu \begin{bmatrix} f \\ 1 \end{bmatrix} \label{vectorvalued1} \\
& \sum_{j=m_n+1}^\infty \left( u(j,Z) - u \right) = \sum_{j=m_n}^\infty Q^j_\mu \left( P_{\delta_Z} - P_\mu + (Q_{\delta_Z} - Q_\mu) \sum_{i=0}^\infty Q^i_\mu P_\mu \right) \begin{bmatrix} f \\ 1 \end{bmatrix}, \label{vectorvalued2}
\end{align}
with $Q_\nu(x,dy) = P_\nu(x,dy) \indic{y \in A^c}$ for $\nu = \mu$ and $\nu = \delta_Z$.
(For notational simplicity below, we will generally suppress writing the initial state $x_0 \in A$.)

For the first component involving the function $f$ in (\ref{vectorvalued1})-(\ref{vectorvalued2}), it suffices to establish
\begin{align}
& \E^{   \mu   } \left[ \left( \sum_{j=0}^{m_n-1} Q^j_\mu(Q_{\delta_Z} - Q_\mu) Q^{m_n-j-1}_\mu \sum_{i=0}^\infty Q^i_\mu P_\mu f \right)^2 \right] = o(1) \label{untilm_n} \\
& \E^{   \mu   } \left[ \left( \sum_{j=m_n}^\infty Q^j_\mu \left(P_{\delta_Z} - P_\mu + (Q_{\delta_Z} - Q_\mu) \sum_{i=0}^\infty Q^i_\mu P_\mu \right) f \right)^2 \right] = o(1). \label{beyondm_n}
\end{align}
The same arguments can be applied to derive these conclusions for the second component involving the (constant function) $1$ in (\ref{vectorvalued1})-(\ref{vectorvalued2}), and so we only address the case of the function $f$.
Because $f$ is bounded on $A$, there exists a constant $c > 0$ such that for all $x \in \mathcal{S}$,
\begin{align}
    P_\nu \abs{f}(x) \le Q_\nu \abs{f}(x) + c \label{P_Q_reduction}
\end{align}
with $\nu = \mu$ and $\nu = \delta_Z$.

Using (\ref{P_Q_reduction}), for each $n$, the left side of (\ref{untilm_n}) can be upper bounded by
\begin{align}
2 \E^{   \mu   } \left[ \left( \sum_{j=0}^{m_n-1} Q^j_\mu Q_{\delta_Z} \sum_{i=m_n-j-1}^\infty Q^i_\mu (Q_\mu \abs{f} + c) \right)^2 \right] + 2 \left(m_n \sum_{i=m_n}^\infty Q^i_\mu (Q_\mu \abs{f} + c) \right)^2. \label{pluginvar1}
\end{align}
Because we can straightforwardly handle the terms involving $c$ via a separate analysis, we can ignore $c$ by setting $c = 0$ in (\ref{pluginvar1}) for the remaining analysis below.
Using (\ref{tailbound1}) with $\nu = \mu$, the second term of (\ref{pluginvar1}) vanishes as $n \to \infty$.
And for the first term of (\ref{pluginvar1}), we can upper bound the term inside the expectation via:
\begin{align}
\left( \sum_{j=0}^{m_n-1} Q^j_\mu Q_{\delta_Z} \sum_{i=m_n-j}^\infty Q^i_\mu \abs{f} \right)^2 & \le \left( \sum_{j=0}^\infty Q^j_\mu Q_{\delta_Z} \sum_{i=(m_n-j) \vee 1}^\infty Q^i_\mu \abs{f} \right)^2 \label{plugindct0} \\
& \le \left( \sum_{j=0}^\infty Q^j_\mu Q_{\delta_Z} (v_0 + b') \right)^2 \label{plugindct1} \\
& \le (1+b')^2 \left( \sum_{j=0}^\infty Q^j_\mu Q_{\delta_Z} v_0 \right)^2, \label{plugindct2}
\end{align}
where $b' > 0$ is a fixed constant (depending only on the atom $A$).
To obtain (\ref{plugindct1}), we have used the Comparison Theorem (Proposition 11.3.2 of \cite{meyn_etal2009}) and \hyperref[A1]{A1}.
Define $\widetilde{S} := \sum_{i=0}^\infty Q^i_\mu(x_0,A^c)$.
Note that
\begin{align}
\E^{   \mu   } \left[ \left( \sum_{i=0}^\infty Q^i_\mu Q_{\delta_Z} v_0(x_0) \right)^2 \right] & = \int \left( \int_{A^c} \sum_{i=0}^\infty Q^i_\mu(x_0,dx) v_0(r(x,z)) \indic{r(x,z) \in A^c} \right)^2 \mu(dz) \nonumber \\
& = \widetilde{S}^2 \cdot \int \left( \widetilde{S}^{-1} \int_{A^c} \sum_{i=0}^\infty Q^i_\mu(x_0,dx) v_0(r(x,z)) \indic{r(x,z) \in A^c} \right)^2 \mu(dz) \nonumber \\
& \le \widetilde{S}^2 \cdot \int \left( \widetilde{S}^{-1} \int_{A^c} \sum_{i=0}^\infty Q^i_\mu(x_0,dx) v_0^2(r(x,z)) \right) \mu(dz) \nonumber \\
& = \widetilde{S} \cdot \int_{A^c} \sum_{i=0}^\infty Q^i_\mu(x_0,dx) P_\mu v_0^2(x) < \infty. \label{plugindct3}
\end{align}
To obtain (\ref{plugindct3}), we have used the Comparison Theorem (Proposition 11.3.2 of \cite{meyn_etal2009}) and \hyperref[A2]{A2}.
Since for all $j$ and all $x \in A^c$,
\begin{align}
\sum_{i=(m_n-j) \vee 1}^\infty Q^i_\mu \abs{f}(x) \to 0 \nonumber
\end{align}
as $n \to \infty$, using (\ref{plugindct0}), (\ref{plugindct2}), (\ref{plugindct3}) and the Dominated Convergence Theorem, the first term on the right side of (\ref{pluginvar1}) vanishes as $n \to \infty$.
So, we have established (\ref{untilm_n}).

Using (\ref{P_Q_reduction}), for each $n$, the left side of (\ref{beyondm_n}) can be upper bounded by
\begin{align}
& 4 \E^{   \mu   } \left[ \left( \sum_{j=m_n}^\infty Q^j_\mu (Q_{\delta_Z} \abs{f} + c) \right)^2 \right] + 4 \left( \sum_{j=m_n}^\infty Q^j_\mu (Q_\mu \abs{f} + c) \right)^2 \nonumber \\
& + 4 \E^{   \mu   } \left[ \left( \sum_{j=m_n}^\infty Q^j_\mu Q_{\delta_Z} \sum_{i=0}^\infty Q^i_\mu (Q_\mu \abs{f} + c) \right)^2 \right] + 4 \left( \sum_{j=m_n+1}^\infty Q^j_\mu \sum_{i=0}^\infty Q^i_\mu (Q_\mu \abs{f} + c) \right)^2. \label{pluginvar2p}
\end{align}
Once again, because we can straightforwardly handle the terms involving $c$ via a separate analysis, we can ignore $c$ by setting $c = 0$ in (\ref{pluginvar2p}).
In this case, (\ref{pluginvar2p}) can be upper bounded by
\begin{align}
    & 4 \E^{   \mu   } \left[ \left( \sum_{j=m_n}^\infty Q^j_\mu Q_{\delta_Z} \abs{f} \right)^2 \right] + 4 \left( \sum_{j=m_n+1}^\infty Q^j_\mu \abs{f} \right)^2 \nonumber \\
    & + 4 \E^{   \mu   } \left[ \left( \sum_{j=m_n}^\infty Q^j_\mu Q_{\delta_Z} Q_\mu (v_0 + b') \right)^2 \right] + 4 \left( \sum_{j=m_n+2}^\infty Q^j_\mu (v_0 + b') \right)^2. \label{pluginvar2}
\end{align}
Using (\ref{plugindct3}) together with arguments similar to those above, involving \hyperref[A2]{A2} and the Dominated Convergence Theorem, (\ref{pluginvar2}) can be shown to vanish as $n \to \infty$.
The second term of (\ref{pluginvar2}) can be treated similarly, thereby establishing (\ref{beyondm_n}).

Finally, we apply the delta method with transformation $(y_1,y_2) \mapsto y_1/y_2$ to the CLT expansion for (\ref{vclt1}), along with the form of the influence function $\dot{\psi}_\mu$ in Lemma \ref{P0}.
Then, using the truncation result in (\ref{tailbound1}), the final desired CLT expansion for the plug-in estimator (which has a regenerative cycle ratio form) is established.


\subsection{Proof of Theorem \ref{general-clt}} \label{proof-general-clt}

First, because \hyperref[A1]{A1} holds with a small set $B$, the population chain is a positive-recurrent Harris chain with unique equilibrium distribution $\pi_\mu$ by Theorem 14.0.1 of \cite{meyn_etal2009}.
Also, the population and empirically-driven chains are (weak) Feller chains by continuity of $x \mapsto r(x,z)$.
As in the proof of Proposition \ref{general-consistency}, using \hyperref[D2]{D2} with coercive function $q$ and compact set $L \subset \mathcal{S}$, there exist constants $b_1, b_2 > 0$ such that
\begin{align}
P_\nu v_3(x) & \le v_3(x) - b_1 q(x) + b_2 \indic{x \in L} \nonumber
\end{align}
holds with $\nu = \mu$ and with $\nu = \mu_n$, uniformly for all $x \in \mathcal{S}$, a.s. for $n$ sufficiently large.
Then, as in the proof of Proposition \ref{general-consistency}, we have the following implications.
There exist equilibrium distributions $\pi_\mu$ and $\pi_{\mu_n}$, a.s. for $n$ sufficiently large.
Also, $\pi_\mu q \le b$ and $\pi_{\mu_n} q \le b$ for some fixed $b > 0$, a.s. for $n$ sufficiently large, and $\| f \|_q < \infty$ implies the same for $\pi_\mu f$ and $\pi_{\mu_n} f$, possibly with a different constant $b$.
Additionally, $\pi_{\mu_n} \Rightarrow \pi_\mu$, a.s. as $n \to \infty$.
Moreover, by \hyperref[A1]{A1} and Theorem 2.3 of \cite{glynn_etal1996}, there exists a solution $\hat{f}_\mu$ to the Poisson equation in (\ref{Poisson_equation}) for the population chain (with $\nu = \mu$) and a constant $c > 0$ such that $\abs{\hat{f}_\mu(x)} \le c v_0(x)$ for all $x \in \mathcal{S}$.

As in Proposition \ref{general-consistency}, here the equilibrium distributions $\pi_{\mu_n}$, corresponding to transition kernels $P_{\mu_n}$ and driving noise distributions $\mu_n$ for the empirically-driven chain, may not be unique.
However, this is not an issue for the purposes of estimating equilibrium expectation $\pi_\mu f$.
We only need the ability to compute/approximate $\pi_{\mu_n} f$, and it suffices to simulate long trajectories of the empirically-driven chain and use the time-average estimator.

We follow the proof sketch for the CLT given in Section \ref{discrete-plug-in-section} prior to the statement of Theorem \ref{countable-clt}.
Based on that sketch, the main task is to establish (\ref{key_clt_equilibrium}).
Define $H^w_n := (\sqrt{n} \left( P_{\mu_n} - P_{\mu} \right) \hat{f}_\mu(x)/w(x) : x \in \mathcal{S})$, so that by \hyperref[D3]{D3}, $H^w_n$ is asymptotically tight in $C_0(\mathcal{S})$.
To establish (\ref{key_clt_equilibrium}), we will show that
\begin{align}
    (\pi_{\mu_n} - \pi_\mu)(w H^w_n) = o_{\, \P}(1) \label{weighted_empirical_process_key_clt_equilibrium}
\end{align}
First, we note that for any function $h \in C_c(\mathcal{S})$, the space of continuous functions from $\mathcal{S}$ to $\mathbb{R}$ with compact support, we have
\begin{align}
    (\pi_{\mu_n} - \pi_\mu)(w h) = o_{\, \P}(1) \label{compact_support_transfer}
\end{align}
because $wh$ is bounded and continuous and $\pi_{\mu_n} \Rightarrow \pi_\mu$, a.s. as $n \to \infty$.
Also, (\ref{compact_support_transfer}) holds for $h \in C_0(\mathcal{S})$ because for any $\delta > 0$, there exists $h' \in C_c(\mathcal{S})$ with supremum norm $\| h - h' \|_\infty \le \delta$, and so
\begin{align}
    \abs{(\pi_{\mu_n} - \pi_\mu)(w h)} \le \abs{(\pi_{\mu_n} - \pi_\mu)(w h')} + \delta (\pi_{\mu_n} w + \pi_\mu w), \nonumber
\end{align}
where we recall that $\pi_\mu w$ and $\pi_{\mu_n} w$ are uniformly bounded, a.s. for sufficiently large $n$.
Since $H^w_n$ is asymptotically tight in $C_0(\mathcal{S})$, it suffices to consider a compact set $\mathcal{K} \subset C_0(\mathcal{S})$ (with respect to the supremum norm $\| \cdot \|_\infty$), and a $\delta$-ball covering (with $\delta > 0$) of $\mathcal{K}$ by finitely-many elements $h_1,\dots,h_\ell \in C_0(\mathcal{S})$.
Then,
\begin{align}
    \sup_{h \in \mathcal{K}} \abs{(\pi_{\mu_n} - \pi_\mu)(w h)} \le \max_{i=1,\dots,\ell} \abs{(\pi_{\mu_n} - \pi_\mu)(w h_i)} + \delta (\pi_{\mu_n} w + \pi_\mu w). \nonumber
\end{align}
Therefore, $\sup_{h \in \mathcal{K}} \abs{(\pi_{\mu_n} - \pi_\mu)(w h)} = o_{\, \P}(1)$ for any compact set $\mathcal{K} \subset C_0(\mathcal{S})$, which establishes (\ref{key_clt_equilibrium}).

To conclude the proof, the CLT for $\sqrt{n} \pi_\mu \left( P_{\mu_n} - P_{\mu} \right) \hat{f}_\mu$ follows from the conclusions in Theorem \ref{T1} about the influence function theory, which hold by the assumed conditions \hyperref[A1]{A1}, \hyperref[A1p]{A1'} and \hyperref[A2]{A2}.

\subsection{Proof of Theorem \ref{T8}} \label{appendix102}

Conditions \hyperref[D6]{D6}, \hyperref[D7]{D7} and \hyperref[A4p]{A4'} imply that
\begin{align}
    & \sup_{x \ne y} \frac{\E^{   \nu   }\left[ \widetilde{d}(r(x,Z),r(y,Z)) \right]}{\widetilde{d}(x,y)} < 1 \nonumber \\
    & \sup_{x \ne y} \frac{\E^{   \nu   }\left[ d^p(r(x,Z),r(y,Z)) \right]}{d^p(x,y)} < \infty \nonumber \\
    & \E^{   \nu   }\left[ \widetilde{d}(x',r(x',Z)) \right] < \infty \quad \text{for some } x' \in \mathcal{S} \nonumber
\end{align}
hold with $\nu = \mu$ and with $\nu = \mu_n$, uniformly for all $x \in \mathcal{S}$, a.s. for $n$ sufficiently large.
Additionally, \hyperref[D8]{D8} implies that for some $b_1, b_2 > 0$,
\begin{align}
    P_{\nu} v_1(x) \le v_1(x) - b_1 v_0^2(x) + b_2, \label{A5''n}
\end{align}
holds with $\nu = \mu$ and with $\nu = \mu_n$, uniformly for all $x \in \mathcal{S}$, a.s. for $n$ sufficiently large.
Note that \hyperref[A2]{A2} and \hyperref[A4]{A4} hold for the population chain (possibly with different constants).

From the above conditions, Theorem 20.3.4 of \cite{douc_etal2018} ensures the chain $X$ has a unique equilibrium distribution $\pi$ when driven by $\mu$ and a unique equilibrium distribution $\pi_{\mu_n}$ when driven by $\mu_n$, with $\abs{\pi f} < \infty$ and $\abs{\pi_{\mu_n} f} < \infty$ for any $f \in \textnormal{Lip}(\mathcal{S},\widetilde{d})$, a.s. for $n$ sufficiently large.
Fix any initial state $x_0 \in \mathcal{S}$.
Moreover, using Theorem 20.3.4 of \cite{douc_etal2018}, there exists constants $\gamma \in (0,1)$ and $c > 0$ such that
\begin{align}
    \abs{ P^k_\nu f(x) - \pi_\nu f} \le c (1-\gamma)^k (v_0(x) + \pi_\nu v_0) \label{contractive_roc_plugin}
\end{align}
holds with $\nu = \mu$ and with $\nu = \mu_n$, uniformly for all $x \in \mathcal{S}$, a.s. for $n$ sufficiently large.
Moreover, $\pi_\mu v_0 < \infty$ and $\pi_{\mu_n} v_0 \le b_2/b_1$, a.s. for $n$ sufficiently large.

Let $m_n = \lfloor n^{1/3} / \log(n) \rfloor$.
Summing over all permutations $\rho = (\rho_1,\dots,\rho_n)$ of $[n]$, we have the U-statistic:
\begin{align}
U_n = \frac{1}{n!} \sum_\rho f((r_{\rho_{m_n}} \circ r_{\rho_{m_n - 1}} \circ \dots \circ r_{\rho_1})(x_0)), \nonumber
\end{align}
with $\E[U_n] = P^{m_n}_\mu f(x_0)$.
To obtain the desired CLT expansion for the plug-in estimator $\pi_{\mu_n} f$ of $\pi_\mu f$, we have the decomposition:
\begin{align}
    \sqrt{n}(\pi_{\mu_n} f - \pi_\mu f) & = \sqrt{n}(\pi_{\mu_n} f - P^{m_n}_{\mu_n} f(x_0)) + \sqrt{n}(P^{m_n}_{\mu_n} f(x_0) - U_n) \nonumber \\
    & \quad + \sqrt{n}(U_n - P^{m_n}_\mu f(x_0)) + \sqrt{n}(P^{m_n}_\mu f(x_0) - \pi_\mu f). \label{contractive_decomposition}
\end{align}
For the first and fourth terms on the right side of (\ref{contractive_decomposition}), we have
\begin{align*}
    & \sqrt{n}(\pi_{\mu_n} f - P^{m_n}_{\mu_n} f(x_0)) \overset{\text{$\mu$-a.s.}}{=} o(1) \\
    & \sqrt{n}(P^{m_n}_\mu f(x_0) - \pi_\mu f) = o(1),
\end{align*}
due to (\ref{contractive_roc_plugin}).
For the second term on the right side of (\ref{contractive_decomposition}), we have
\begin{align*}
    \sqrt{n}(P^{m_n}_{\mu_n} f(x_0) - U_n) = o_{\,\P}(1).
\end{align*}
This follows from Lemma \ref{u-v-equivalence-contractive} in Appendix \ref{appendix-contractive} because $P^{m_n}_{\mu_n} f(x_0)$ is a V-statistic with kernel order $m_n = \lfloor n^{1/3} / \log(n) \rfloor$, and $U_n$ is the corresponding U-statistic with the same kernel order.
Thus, the asymptotics of $\sqrt{n}(\pi_{\mu_n} f - \pi_\mu f)$ are determined by those of the third term on the right side of (\ref{contractive_decomposition}), namely, $\sqrt{n}(U_n - P^{m_n}_\mu f(x_0))$, which we analyze using Lemma \ref{prop3} and the ideas in Section \ref{tech-u}.

To show (\ref{rate}) in Lemma \ref{prop3}, note that
\begin{align*}
    \frac{1}{n} m_n^2 \text{Var}^\mu_{x_0}(f(X_{m_n})) & \le \frac{1}{n} m_n^2 P^{m_n}_\mu v_0^2(x_0) \le \frac{1}{n} m_n^2 (v_1(x_0) + m_nb) = o(1),
\end{align*}
where the second inequality follows from \hyperref[A2]{A2} and the Comparison Theorem (Proposition 11.3.2 of \cite{meyn_etal2009}).

Let $P^k_\mu(j,z)$ denote the transition kernel $P^k_\mu$ with the driving noise variable for the $j$-th transition set to the value $z$. 
The H\'{a}jek projection of $U_n$, as defined in (\ref{hajek}), is
\begin{align*}
    \mathring{U}_n = P^{m_n}_\mu f(x_0) + \frac{1}{n} \sum_{i=1}^n \sum_{j=1}^{m_n} \left( P^{m_n}_\mu(j,Z_i) - P^{m_n}_\mu \right)f(x_0).
\end{align*}
So, to show (\ref{equivalence}) in Lemma \ref{prop3}, it suffices to establish that
\begin{align}
    \frac{1}{\sqrt{n}} \sum_{i=1}^n \sum_{j=1}^{m_n} \left( P^{m_n}_\mu(j,Z_i) - P^{m_n}_\mu \right)f(x_0) - \frac{1}{\sqrt{n}} \sum_{i=1}^n \sum_{j=0}^\infty \left( \int P^j_\mu f(r(x,Z_i)) \pi_\mu(dx) - \pi_\mu f \right) = o_{\,\P}(1). \label{asymp-neg-0}
\end{align}
Let $l_n = \lfloor m_n/2 \rfloor$.
The left side of (\ref{asymp-neg-0}) can be expressed as $n^{-1/2} \sum_{i=1}^n g_n(Z_i)$, where
\begin{align}
    g_n(z) & = g_{n,1}(z) + g_{n,2}(z) - g_{n,3} - g_{n,4}(z) \nonumber \\ 
    g_{n,1}(z) & = \sum_{j=1}^{l_n - 1} \left( P^{m_n}_\mu(j,z) - P^{m_n}_\mu \right)f(x_0) \label{sub-1} \\
    g_{n,2}(z) & = \sum_{j=l_n}^{m_n} \left( P^{m_n}_\mu(j,z)f(x_0) - \int P^{m_n-j}_\mu f(r(x,z)) \pi_\mu(dx) \right) \label{sub-2} \\
    g_{n,3} & = (m_n-l_n+1)\left(P^{m_n}_\mu f(x_0) - \pi_\mu f \right) \label{sub-3} \\
    g_{n,4}(z) & = \sum_{j=m_n-l_n+1}^\infty \left( \int P^j_\mu f(r(x,z)) \pi_\mu (dx) - \pi_\mu f \right). \label{sub-4}
\end{align}
Using (\ref{contractive_roc_plugin}), we have 
\begin{align}
    \sqrt{n} \abs{g_{n,3}} \le \sqrt{n} m_n \frac{c v_0(x_0)}{m_n^{3 + \delta}} = o(1). \nonumber
\end{align}
To show (\ref{asymp-neg-0}), it suffices to show $\E^{   \mu   }[g_{n,i}^2(Z)] = o(1)$ for $i=1,4$ and $n^{-1/2} \sum_{i=1}^n g_{n,2}(Z_i) = o_{\, \P}(1)$.

To show $\E^{   \mu   }[g_{n,1}^2(Z)] = o(1)$, note that
\begin{align*}
    \abs{g_{n,1}(Z)} & \le \sum_{j=1}^{l_n-1} \abs{\left( 
P^{l_n-1}_\mu(j,Z) - P^{l_n-1}_\mu \right) P^{m_n-l_n+1}_\mu f(x_0)} \\
& \le c'(1-\gamma)^{m_n-l_n+1} \sum_{j=1}^{l_n-1} \left( P^{l_n-1}_\mu(j,Z) v_0(x_0) + P^{l_n-1}_\mu v_0(x_0) \right).
\end{align*}
for some $c' > 0$ and $\gamma \in (0,1)$, where the second inequality uses \hyperref[D6]{D6}, Proposition 20.3.3 of \cite{douc_etal2018}, and the bound $\widetilde{d}(x,y) \le v_0(x) + v_0(y)$.
Then,
\begin{align*}
    \E^{   \mu   }\left[\left( \sum_{j=1}^{l_n-1} P^{l_n-1}_\mu(j,Z) v_0(x_0) \right)^2\right] \le (l_n-1) \E^{   \mu   }\left[ \sum_{j=1}^{l_n-1} P^{l_n-1}_\mu(j,Z) v_0^2(x_0) \right] = (l_n-1)^2 P^{l_n-1}_\mu v_0^2(x_0).
\end{align*}
Using \hyperref[A2]{A2} and the Comparison Theorem (Proposition 11.3.2 of \cite{meyn_etal2009}), $P^{l_n-1}_\mu v_0^2(x_0) \le v_1(x_0) + (l_n-1)b$, and the same upper bound holds for $P^{l_n-1}_\mu v_0(x_0)$ because $v_0 \ge 1$.
The desired result is thus established.

To show $n^{-1/2} \sum_{i=1}^n g_{n,2}(Z_i) = o_{\, \P}(1)$, note that
\begin{align*}
    \abs{g_{n,2}(Z)} & \le \sum_{j=1}^{m_n-l_n+1} \abs{P^{l_n+j-2}_\mu P_{\delta_Z} P^{m_n-l_n+1-j}_\mu f(x_0) - \pi_\mu P_{\delta_Z} P^{m_n-l_n+1-j}_\mu f} \\
    & \le c'' \kappa(Z) (1-\gamma)^{l_n-1} (v_0(x_0) + \pi_\mu v_0),
\end{align*}
for some $c'' > 0$, where the second inequality uses \hyperref[D6]{D6}, Proposition 20.3.3 and Theorem 20.3.4 of \cite{douc_etal2018}, and the bound $\widetilde{d}(x,y) \le v_0(x) + v_0(y)$.
Since $\E^{   \mu_n   }[\kappa(Z)] < 1$ a.s. for $n$ sufficiently large, and $\sqrt{n} (1-\gamma)^{l_n - 1} \to 0$ as $n \to \infty$, the desired result is established.

Lastly, to show $\E^{   \mu   }[g_{n,4}^2(Z)] = o(1)$, note that uniformly for all $n$ and $z$,
\begin{align*}
    g_{n,4}(z) \le \int \sum_{j=0}^\infty \abs{P^j_\mu f(r(x,z)) - \pi_\mu f} \pi_\mu(dx) \le \widetilde{c} \left(\int v_0(r(x,z)) \pi_\mu(dx) + \pi_\mu v_0 \right),
\end{align*}
for some $\widetilde{c} > 0$, where the second inequality uses (\ref{contractive_roc_plugin}) with $\nu = \mu$.
Since
\begin{align*}
    \E^{   \mu   }\left[\left( \int v_0(r(x,Z)) \pi_\mu(dx) \right)^2\right] \le \pi_\mu v_0^2 < \infty,
\end{align*}
and $\lim_{n \to \infty} g_{n,4}(z) = 0$ for $\mu$-a.e. $z$, the desired result is established by the Dominated Convergence Theorem.

\subsection{Proof of Theorem \ref{T3}} \label{appendix12}

Let $\mu_{g,\epsilon}(dz) = (1+\epsilon g(z)) \mu(dz)$ as in (\ref{submodelparam}), with $\epsilon \in [0,\| g \|_\infty^{-1})$ and $g \in L^\infty_0(\mu)$ as in (\ref{score_functions_g}).
As notational shorthand, for the perturbed population chain, we will write $K_\epsilon = K_{\mu_{g,\epsilon}}$, $\widetilde{K}_\epsilon = \widetilde{K}_{\mu_{g,\epsilon}}$, $\widetilde{f}_\epsilon = \widetilde{f}_{\mu_{g,\epsilon}}$.
For the population chain, we will write $K = K_\mu$, $\widetilde{K} = \widetilde{K}_\mu$, $\widetilde{f} = \widetilde{f}_\mu$.

Next, we show that for $\epsilon \in (0,\| g \|_\infty^{-1})$ sufficiently small, the perturbed population chain satisfies similar Lyapunov drift conditions as the population chain.
Uniformly in $x \in C$, we have for $\epsilon \in (0,\| g \|_\infty^{-1})$:
\begin{align}
& v_0(x) - K_\epsilon v_0(x) \nonumber \\
& = \E^{   \mu   }\Bigl[ (1 + \epsilon g(Z))\bigl[v_0(x) - K_{\delta_Z} v_0(x)\bigr]_+ - (1 + \epsilon g(Z))\bigl[v_0(x) - K_{\delta_Z} v_0(x)\bigr]_- \Bigr] \label{mean_zero_score_function_3} \\
& \ge \E^{   \mu   }\Bigl[ (1 - \epsilon \|g\|_\infty)\bigl[v_0(x) - K_{\delta_Z}v_0(x)\bigr]_+ - (1 - \epsilon \|g\|_\infty + 2 \epsilon \|g\|_\infty)\bigl[v_0(x) - K_{\delta_Z}v_0(x)\bigr]_- \Bigr] \nonumber \\
& = (1 - \epsilon \|g\|_\infty)\bigl(v_0(x) - Kv_0(x)\bigr) - 2 \epsilon \|g\|_\infty \, \E^{   \mu   } \bigl[[K_{\delta_Z}v_0(x) - v_0(x)]_+\bigr] \nonumber \\
& \ge (1 - \epsilon \|g\|_\infty)(\abs{f(x)} + \widetilde{K} \abs{f}(x)) - 2 \epsilon \|g\|_\infty \, \sup_{y \in C} \frac{\E^{   \mu   } \bigl[[K_{\delta_Z}v_0(y) - v_0(y)]_+\bigr]}{\abs{f(y)} + \widetilde{K} \abs{f}(y)} \cdot (\abs{f(x)} + \widetilde{K} \abs{f}(x)) \nonumber \\
& \ge \frac{1}{2} (\abs{f(x)} + \widetilde{K}_\epsilon \abs{f}(x)), \label{lb2}
\end{align}
where (\ref{mean_zero_score_function_3}) uses the fact that $\mu g = 0$, and (\ref{lb2}) follows from using \hyperref[E1p]{E1'} and taking $\epsilon \in (0,\| g \|_\infty^{-1})$ to be sufficiently small.
Without loss of generality, after harmlessly re-scaling Lyapunov functions by multiplicative factors, we can work with the notationally simpler condition:
\begin{align}
K_\epsilon v_0(x) \le v_0(x) - (\abs{f(x)} + \widetilde{K}_\epsilon \abs{f}(x)). \label{BB1}
\end{align}

Throughout the rest of the proof, the statements are valid for all initial states $x \in C$, which we will generally not write for notational simplicity.
Applying the Comparison Theorem (Proposition 11.3.2 of \cite{meyn_etal2009}) to (\ref{BB1}), we have
\begin{align}
\sum_{i=0}^\infty K_\epsilon^i (\abs{f} + \widetilde{K}_\epsilon \abs{f}) \le v_0. \nonumber
\end{align}
Defining
\begin{align}
u_\epsilon(x) = \E_x^{   \mu_{g,\epsilon}   }\left[\sum_{i=0}^T e^{-\sum_{j=0}^{i-1}\alpha(X_j)} f(X_i)\right] \label{ut}
\end{align} 
we have
\begin{align}
\abs{u_\epsilon} = \abs{\sum_{i=0}^\infty K_\epsilon^i \widetilde{f}_\epsilon} \le v_0, \label{ifnee2}
\end{align}
which includes for $\epsilon=0$,
\begin{align}
\abs{u} = \abs{\sum_{i=0}^\infty K^i \widetilde{f}} \le v_0. \label{ifnee3}
\end{align}
Note that
\begin{align}
u_\epsilon - u = K_\epsilon u_\epsilon - K u + \widetilde{f}_\epsilon - \widetilde{f}. \nonumber
\end{align}
Then,
\begin{align}
(I-K) \frac{1}{\epsilon}(u_\epsilon - u) = \frac{1}{\epsilon}(K_\epsilon - K)u_\epsilon + \frac{1}{\epsilon}(\widetilde{f}_\epsilon - \widetilde{f}), \nonumber
\end{align}
and applying $\sum_{i=0}^m K^i$ to both sides, we get
\begin{align}
\frac{1}{\epsilon}(u_\epsilon - u) - \frac{1}{\epsilon} K^{m+1} (u_\epsilon - u) = \sum_{i=0}^m K^i \frac{1}{\epsilon}(K_\epsilon - K)u_\epsilon + \sum_{i=0}^m K^i \frac{1}{\epsilon}(\widetilde{f}_\epsilon - \widetilde{f}). \label{ifnee4}
\end{align}
Note that by (\ref{ifnee2}) and (\ref{ifnee3}),
\begin{align}
\abs{\frac{1}{\epsilon} K^{m+1} (u_\epsilon - u)} & \le 2 \frac{1}{\epsilon} K^{m+1} v_0. \label{ifnee5}
\end{align}
Applying the Comparison Theorem (Proposition 11.3.2 of \cite{meyn_etal2009}) to Assumption \hyperref[E2]{E2}, we have
\begin{align}
\sum_{i=0}^\infty K^i v_0 \le \sum_{i=0}^\infty K^i v_0^2 \le v_1. \nonumber
\end{align}
So, following from (\ref{ifnee5})
\begin{align*}
\lim_{m \to \infty} \frac{1}{\epsilon} K^{m+1} (u_\epsilon - u) = 0. 
\end{align*}
Also, note that 
\begin{align}
\abs{\frac{1}{\epsilon}(K_\epsilon - K)u_\epsilon(x)} & = \abs{e^{-\alpha(x)} \int_C u_\epsilon(y) \E^{   \mu   }\left[g(Z) ; r(x,Z) \in dy \right]} \nonumber \\
& \le e^{-\alpha(x)} \int_C v_0(y) \P^{   \mu   }(r(x,Z) \in dy) \nonumber \\  
& = K v_0(x), \label{ifnee7}
\end{align}
and
\begin{align}
\abs{\frac{1}{\epsilon}(\widetilde{f}_\epsilon - \widetilde{f})(x)} & = \abs{ e^{-\alpha(x)} \E^{   \mu   }\left[ f(r(x,Z)) g(Z) ; r(x,Z) \in C^c \right] } \nonumber \\
& \le e^{-\alpha(x)} \E^{   \mu   }\left[ \abs{f(r(x,Z))} ; r(x,Z) \in C^c \right] \nonumber \\  
& = \widetilde{K} \abs{f}(x). \label{ifnee8}
\end{align}
Using (\ref{ifnee7}) and (\ref{ifnee8}), we then have
\begin{align}
\sum_{i=0}^\infty K^i\left( \abs{\frac{1}{\epsilon}(K_\epsilon - K)u_\epsilon} + \abs{\frac{1}{\epsilon}(\widetilde{f}_\epsilon - \widetilde{f})}\right) & \le \sum_{i=0}^\infty K^i ( K v_0 + \widetilde{K} \abs{f}) \nonumber \\
& \le v_0 + v_1. \label{ifnee9}
\end{align}
So, we have convergence to a finite limit:
\begin{align}
\lim_{m \to \infty} \left(\sum_{i=0}^m \frac{1}{\epsilon} K^i(K_\epsilon - K)u_\epsilon + \sum_{i=0}^m \frac{1}{\epsilon} K^i(\widetilde{f}_\epsilon - \widetilde{f}) \right) & = \sum_{i=0}^\infty K^i \frac{1}{\epsilon}(K_\epsilon - K)u_\epsilon + \sum_{i=0}^\infty K^i \frac{1}{\epsilon}(\widetilde{f}_\epsilon - \widetilde{f}) \label{S2S1E30} \\
& = \sum_{i=0}^\infty K^i G u_\epsilon + \sum_{i=0}^\infty K^i \widetilde{G} f, \label{S2S1E31}
\end{align}
where in (\ref{S2S1E30}) and (\ref{S2S1E31}),
\begin{align}
\frac{1}{\epsilon}(K_\epsilon(x,dy) - K(x,dy)) & = G(x,dy) \nonumber \\
\frac{1}{\epsilon}(\widetilde{f}_\epsilon(x) - \widetilde{f}(x)) & = \widetilde{G} f(x), \nonumber
\end{align}
and
\begin{align}
G(x,dy) & = e^{-\alpha(x)} \E^{   \mu   }[g(Z) ; r(x,Z) \in C, r(x,Z) \in dy]  \label{Gkernel} \\
\widetilde{G}(x,dy) & = e^{-\alpha(x)} \E^{   \mu   }[g(Z) ; r(x,Z) \in C^c, r(x,Z) \in dy]. \label{widetildeGkernel}
\end{align}
Sending $m \to \infty$ in (\ref{ifnee4}) and applying (\ref{ifnee9}) and (\ref{S2S1E31}), we have
\begin{align}
\abs{\frac{1}{\epsilon}(u_\epsilon - u)} & = \abs{\sum_{i=0}^\infty K^i G u_\epsilon + \sum_{i=0}^\infty K^i \widetilde{G} f} \label{S2S1E32} \\
& \le v_0 + v_1, \nonumber
\end{align}
which yields the continuity of $u_\epsilon$:
\begin{align}
\lim_{\epsilon \downarrow 0} u_\epsilon = u. \label{S2S1E33}
\end{align}
Then, using (\ref{ifnee2}), (\ref{S2S1E33}) and the Dominated Convergence Theorem, we have following (\ref{S2S1E31}),
\begin{align}
\lim_{\epsilon \downarrow 0} \left( \sum_{i=0}^\infty K^i G u_\epsilon + \sum_{i=0}^\infty K^i \widetilde{G} f \right) = \sum_{i=0}^\infty K^i G u + \sum_{i=0}^\infty K^i \widetilde{G} f. \label{S2S1E34}
\end{align}
So, putting together (\ref{S2S1E32}) and (\ref{S2S1E34}), we have
\begin{align}
\lim_{\epsilon \downarrow 0} \frac{\psi(\mu_{g,\epsilon}) - \psi(\mu)}{\epsilon} = \lim_{\epsilon \downarrow 0} \frac{u_\epsilon - u}{\epsilon} & = \sum_{i=0}^\infty K^i G u + \sum_{i=0}^\infty K^i \widetilde{G} f \nonumber \\
& = \sum_{i=0}^\infty K^i G \sum_{j=0}^\infty K^j \widetilde{f} + \sum_{i=0}^\infty K^i \widetilde{G} f. \label{S2S1E35}
\end{align}
Using (\ref{S2S1E35}) and the definitions (\ref{Gkernel}) and (\ref{widetildeGkernel}), the influence function $\dot{\psi}_\mu$ can be identified to be (\ref{ifnee}).

Lastly, it is straightforward to see that $\mu \dot{\psi}_\mu = 0$.
To see that $\mu \dot{\psi}_\mu^2 < \infty$, we have the calculations below.
Define $S(x) := \sum_{i=0}^\infty K^i(x,C)$.
Note that $S(x) \ge 1$ for $x \in C$, and also $S(x) < \infty$, which follows from \hyperref[E1]{E1} and the fact that $v_0 \ge 1$.
For the ``continuation value'' term, we have
\begin{align}
& \E^{   \mu   } \left[ \left( \sum_{i=0}^\infty K^i K_{\delta_Z} v_0(x) \right)^2 \right] \nonumber \\
& = \int \left( \int_C \sum_{i=0}^\infty K^i(x,dy) e^{-\alpha(y)} v_0(r(y,z)) \indic{r(y,z) \in C} \right)^2 \mu(dz) \nonumber \\
& = S(x)^2 \cdot \int \left( S(x)^{-1} \int_C \sum_{i=0}^\infty K^i(x,dy) e^{-\alpha(y)} v_0(r(y,z)) \indic{r(y,z) \in C} \right)^2 \mu(dz) \nonumber \\
& \le S(x)^2 \cdot \int \left( S(x)^{-1} \int_C \sum_{i=0}^\infty K^i(x,dy) e^{-\alpha(y)} v_0^2(r(y,z)) \indic{r(y,z) \in C} \right) \mu(dz) \label{ifnee-conclusion-0} \\
& = S(x) \cdot \sum_{i=1}^\infty K^i v_0^2(x) < \infty, \label{ifnee-conclusion-1}
\end{align}
where (\ref{ifnee-conclusion-0}) follows from Jensen's inequality, and (\ref{ifnee-conclusion-1}) follows from \hyperref[E2]{E2}.
For the ``terminal reward'' term, we have using similar arguments,
\begin{align}
& \E^{   \mu   } \left[ \left( \sum_{i=0}^\infty K^i \widetilde{K}_{\delta_Z} \abs{f}(x) \right)^2 \right] \nonumber \\
& = S(x)^2 \cdot \int \left( S(x)^{-1} \int_C \sum_{i=0}^\infty K^i(x,dy) e^{-\alpha(y)} \abs{f(r(y,z))} \indic{r(y,z) \in C^c} \right)^2 \mu(dz) \nonumber \\
& \le S(x)^2 \cdot \int \left( S(x)^{-1} \int_C \sum_{i=0}^\infty K^i(x,dy) e^{-\alpha(y)} f(r(y,z))^2 \indic{r(y,z) \in C^c} \right) \mu(dz) \nonumber \\
& = S(x) \cdot \sum_{i=0}^\infty K^i \widetilde{K} f^2(x) \nonumber \\
& \le S(x) \cdot \| \widetilde{K} f^2 \|_{v_0^2} \cdot \sum_{i=0}^\infty K^i v_0^2(x) < \infty. \nonumber
\end{align}

\subsection{Proof of Theorem \ref{T6}} \label{appendix14}

Using \hyperref[F1]{F1}, there exist constants $b_0,b_1 > 0$ such that
\begin{align}
K_\nu v_2(x) & \le v_2(x) - b_0 v^\beta_2(x) \label{uniform3} \\
\widetilde{K}_\nu \abs{f}(x) & \le b_1 v^{\beta'}_2(x) \label{uniform5}
\end{align}
hold with $\nu = \mu$ and with $\nu = \mu_n$, uniformly for all $x \in C$, a.s. for $n$ sufficiently large.
By Lemma \ref{P1} (which is an adaptation of Theorem 3.6 of \cite{jarner_etal2002} to the current setting), (\ref{uniform3}) and (\ref{uniform5}) (with $\nu = \mu$ and $\nu = \mu_n$) along with $\sup_{x \in C} \abs{f(x)}/v_2^{\beta'}(x) < \infty$, imply that there exist constants $\gamma \in (0,1)$ and $\widetilde{b} > 0$ such that
\begin{align}
\sum_{j=0}^{\infty} (j+1)^{1+\gamma} \; K^j_\nu \left(\abs{f} + \widetilde{K}_\nu \abs{f}\right)(x_0) \le \widetilde{b} \nonumber
\end{align}
holds with $\nu = \mu$ and with $\nu = \mu_n$ a.s. for $n$ sufficiently large.
For the tail beyond time horizon $m_n = \floor{\sqrt{n}/\log(n)}$,
\begin{align}
\sqrt{n} \sum_{j = m_n}^{\infty} K^j_\nu\left(\abs{f} + \widetilde{K}_\nu \abs{f}\right)(x_0) \le \widetilde{b} \frac{\sqrt{n}}{m_n^{1+\gamma}} = o(1) \label{tailbound3}
\end{align}
holds with $\nu = \mu$ and with $\nu = \mu_n$ a.s. for $n$ sufficiently large.
Defining
\begin{align}
V_n & = \sum_{j = 0}^{m_n-1} K_{\mu_n}^j\widetilde{f}_{\mu_n}(x_0) + K_{\mu_n}^{m_n}f(x_0), \nonumber
\end{align}
we note that $V_n$ is a V-statistic with kernel order $m_n$.
It has a U-statistic counterpart, which we denote by $U_n$, also with kernel order $m_n$.
We now establish the desired CLT expansion for
\begin{align*}
\sqrt{n} \left( V_n - \sum_{j = 0}^{\infty} K^j_\mu \widetilde{f}_\mu(x_0) \right). 
\end{align*}
Since $m_n = \floor{\sqrt{n}/\log(n)}$, by Lemma \ref{u-v-equivalence-non-equilibrium} in Appendix \ref{appendix5}, 
\begin{align}
\sqrt{n}(V_n - U_n) = o_{\,\P}(1). \nonumber
\end{align}
So, it suffices to establish the CLT expansion for $U_n$, which will then be inherited by $V_n$.
In light of (\ref{tailbound3}) with $\nu = \mu_n$, the CLT expansion is in turn inherited by the plug-in estimator.

For the analysis of $U_n$, we define for each permutation $\rho = (\rho_1,\dots,\rho_n)$ of $[n]$:
\begin{align}
S_{m_n}(\rho) & = f(x_0) + \sum_{k=1}^{m_n} e^{-\sum_{j=0}^{k-1} \alpha((r_{\rho_j} \circ \dots \circ r_{\rho_1})(x_0))} f((r_{\rho_k} \circ \dots \circ r_{\rho_1})(x_0)) \prod_{j=0}^{k-1} \indic{(r_{\rho_j} \circ \dots \circ r_{\rho_1})(x_0) \in C}. \nonumber
\end{align}
Then, $U_n$ can be expressed as:
\begin{align}
U_n = \frac{1}{n!} \sum_\rho S_{m_n}(\rho), \nonumber
\end{align}
where the sum is over all permutations $\rho$ of $[n]$.
We additionally define (with generic driving noise $Z_k \overset{\text{iid}}{\sim} \mu$ and $X_0 = x_0$, $X_{k+1} = r(X_k,Z_{k+1})$):
\begin{align}
S_{m_n} & = f(x_0) + \sum_{k=1}^{m_n} e^{-\sum_{j=0}^{k-1} \alpha(X_j)} f(X_k) \prod_{j=0}^{k-1} \indic{X_j \in C} \nonumber \\
S & = f(x_0) + \sum_{k=1}^{\infty} e^{-\sum_{j=0}^{k-1} \alpha(X_j)} f(X_k) \prod_{j=0}^{k-1} \indic{X_j \in C}, \nonumber
\end{align}
When the $j$-th driving noise variable $Z_j$ is set to the value $z$ in $S_{m_n}$ and $S$, we write $S_{m_n}(j,z)$ and $S(j,z)$, respectively.
Furthermore, we denote various expectations using:
\begin{align}
& u_{m_n}(j,z) = \E^\mu[ S_{m_n}(j,z) ], \qquad u_{m_n} = \E^\mu[ S_{m_n} ] \nonumber \\
& u(j,z) = \E^\mu[ S(j,z) ], \qquad \qquad \,\, u = \E^\mu[ S ]. \nonumber
\end{align}
To establish the CLT expansion for $U_n$, we establish (\ref{rate}) and (\ref{equivalence}) in Lemma \ref{prop3}.

To establish (\ref{rate}) in Lemma \ref{prop3}, we have $\sup_{x \in C} f^2(x)/v_0^2(x) < \infty$ from \hyperref[E1]{E1} and $\sup_{x \in C} \widetilde{K}_\mu f^2(x)/v_0^2(x) < \infty$ as assumed in Theorem \ref{T6}.
Moreover, there exists a constant $\kappa > 0$ such that for all $n$,
\begin{align}
    \text{Var}^\mu\left( S_{m_n} \right) \le \kappa, \label{big-o-1-variance-bound-T6}
\end{align}
and thus,
\begin{align}
    \frac{1}{n} m_n^2 \; \text{Var}^\mu\left( S_{m_n} \right) = o(1). \nonumber
\end{align}
In light of (\ref{tailbound3}) with $\nu = \mu$, to establish (\ref{equivalence}) in Lemma \ref{prop3}, it suffices to show that
\begin{align}
\frac{1}{\sqrt{n}} \sum_{i=1}^n \sum_{j=1}^{m_n} \left( u_{m_n}(j,Z_i) - u_{m_n} \right) - \frac{1}{\sqrt{n}} \sum_{i=1}^n \sum_{j=1}^\infty \left( u(j,Z_i) - u \right) = o_{\,\P}(1), \nonumber
\end{align}
which can be shown by verifying:
\begin{align}
& \lim_{n \to \infty} \E^{   \mu   } \left[ \left( \sum_{j=1}^{m_n} \left( u_{m_n}(j,Z) - u_{m_n} - u(j,Z) + u \right) \right)^2 \right] = 0 \label{var1} \\
& \lim_{n \to \infty} \E^{   \mu   } \left[ \left( \sum_{j = m_n + 1}^\infty \left( u(j,Z) - u \right) \right)^2 \right] = 0. \label{var2}
\end{align}
For the terms inside the expectations in (\ref{var1}) and (\ref{var2}), we have
\begin{align}
    & \sum_{j=1}^{m_n} \left( u_{m_n}(j,Z) - u_{m_n} - u(j,Z) + u \right) = \sum_{j=0}^{m_n - 1} K^j_\mu(K_{\delta_Z} - K_\mu) K^{m_n - j - 1}_\mu \left( \sum_{i=1}^\infty K^i_\mu \widetilde{f}_\mu + \widetilde{K}_\mu f \right) \label{varvar1} \\
    & \sum_{j = m_n + 1}^\infty \left( u(j,Z) - u \right) = \sum_{j = m_n}^\infty K^j_\mu \left( (K_{\delta_Z} - K_\mu) \sum_{i=0}^\infty K^i_\mu \widetilde{f}_\mu + (\widetilde{K}_{\delta_Z} - \widetilde{K}_\mu)f \right). \label{varvar2}
\end{align}
(For notational simplicity below, we will suppress writing the initial state $x_0$.)

Using (\ref{varvar1}), for each $n$, the expectation on the left side of (\ref{var1}) can be upper bounded by
\begin{align}
2 \E^{   \mu   } \left[ \left( \sum_{j=0}^{m_n - 1} K^j_\mu(K_{\delta_Z} - K_\mu) \sum_{i = m_n - j}^\infty K^i_\mu \widetilde{f}_\mu \right)^2 \right] + 2 \E^{   \mu   } \left[ \left( \sum_{j=0}^{m_n - 1} K^j_\mu(K_{\delta_Z} - K_\mu)K^{m_n - 1 - j}_\mu \widetilde{K}_\mu f \right)^2 \right]. \label{var11}
\end{align}
The first term on the right side of (\ref{var11}) can be upper bounded by
\begin{align}
4 \E^{   \mu   } \left[ \left( \sum_{j=0}^{m_n - 1} K^j_\mu K_{\delta_Z} \sum_{i = m_n - j}^\infty K^i_\mu \abs{\widetilde{f}_\mu} \right)^2 \right] + 4 \left({m_n} K^{m_n + 1}_\mu v_0 \right)^2. \label{var12}
\end{align}
And we can upper bound the term inside the expectation in (\ref{var12}):
\begin{align}
\left( \sum_{j=0}^{m_n - 1} K^j_\mu K_{\delta_Z} \sum_{i = m_n - j}^\infty K^i_\mu \abs{\widetilde{f}_\mu} \right)^2 & \le \left( \sum_{j=0}^\infty K^j_\mu K_{\delta_Z} \sum_{i=(m_n - j) \vee 1}^\infty K^i_\mu \abs{\widetilde{f}_\mu} \right)^2 \label{dct1} \\
& \le \left( \sum_{j=0}^\infty K^j_\mu K_{\delta_Z} v_0 \right)^2. \label{dct2}
\end{align}
Using \hyperref[E1]{E1} and \hyperref[E2]{E2} in the argument leading to (\ref{ifnee-conclusion-1}), we have
\begin{align}
\E^{   \mu   } \left[ \left( \sum_{i=0}^\infty K^i_\mu K_{\delta_Z} v_0 \right)^2 \right] < \infty. \label{dct3}
\end{align}
Since for all $j$ and all $x \in C$,
\begin{align}
\sum_{i=({m_n}-j) \vee 1}^\infty K^i_\mu \abs{\widetilde{f}_\mu}(x) \to 0 \nonumber
\end{align}
as $n \to \infty$, using (\ref{dct1}), (\ref{dct2}), (\ref{dct3}) and the Dominated Convergence Theorem, the first term on the right side of (\ref{var12}) vanishes as $n \to \infty$.
The second term on the right side of (\ref{var12}) vanishes as $n \to \infty$ because $\sum_{i=0}^\infty K^i_\mu v_0 < \infty$ and $K^i_\mu v_0(x)$ is monotone decreasing in $i$ for all $x \in C$.
This takes care of the first term on the right side of (\ref{var11}).
We can conclude that the second term on the right side of (\ref{var11}) vanishes as $n \to \infty$ by essentially the same argument, using the fact that $\sum_{i=0}^\infty K^i_\mu \abs{\widetilde{K}_\mu f}(x) \le v_0(x)$ for all $x \in C$.
So, we have established (\ref{var1}).

Using (\ref{varvar2}), for each $n$, the expectation on the left side of (\ref{var2}) can be upper bounded by
\begin{align}
2 \E^{   \mu   } \left[ \left( \sum_{j = m_n}^\infty K^j_\mu (K_{\delta_Z} - K_\mu) \sum_{i=0}^\infty K^i_\mu \widetilde{f}_\mu \right)^2 \right] + 2 \E^{   \mu   } \left[ \left( \sum_{j = m_n}^\infty K^j_\mu(\widetilde{K}_{\delta_Z} - \widetilde{K}_\mu)f \right)^2 \right] \label{var21}
\end{align}
The first term on the right side of (\ref{var21}) can be upper bounded by
\begin{align}
4 \E^{   \mu   } \left[ \left( \sum_{j = m_n}^\infty K^j_\mu K_{\delta_Z} v_0 \right)^2 \right] + 4 \left( \sum_{j = m_n + 1}^\infty K^j_\mu v_0 \right)^2. \label{var22}
\end{align}
Using (\ref{dct3}) together with arguments similar to those above, involving the Dominated Convergence Theorem as $n \to \infty$, (\ref{var22}) can be shown to vanish as $n \to \infty$.
The second term on the right side of (\ref{var22}) can be treated similarly, thereby establishing (\ref{var2}).

\section{Additional Proofs}

\subsection{Proofs for Counterexamples and Structural Results} \label{additional_proofs_counterexamples_structure}

\proof{Proof of Proposition \ref{random-walk-proposition}.}
Let $a = 1 + \| f \|_\infty$.
Let $B = \{0\}$, $v_0(x) = a(\abs{x}+4)^2$ and $v_1(x) = a^2(\abs{x}+4)^6$.
Then, we have for $x \ne 0$:
\begin{align}
    P_\mu v_0(x) & = v_0(x) - 7a \le v_0(x) - (\abs{f(x)} + 1) \nonumber \\
    P_\mu v_1(x) & = v_1(x) - a^2(9(\abs{x}+4)^4 + 65(\abs{x}+4)^2 + 23) \le v_1(x) - v_0^2(x), \nonumber
\end{align}
and for $x = 0$, we can choose $b > 0$ large enough so that altogether, \hyperref[A1]{A1} and \hyperref[A2]{A2} from Theorem \ref{T1} hold.

However, let $g \in L_0^\infty(\mu)$ and suppose that $\int_0^{1/2} g(z) \mu(dz) \ne 0$.
First consider the case that $\int_0^{1/2} g(z) \mu(dz) > 0$, and denote the value of this integral by a constant $c > 0$.
Then, for any $\epsilon > 0$,
\begin{align}
    \int_0^{p_x} \mu_{g,\epsilon}(dz) = \int_0^{p_x} (1 + \epsilon g(z)) \mu(dz) = p_x + \epsilon \int_0^{p_x} g(z) \mu(dz). \nonumber 
\end{align}
Since $\int_0^{p_x} g(z) \mu(dz) > c/2$ for $\abs{x}$ sufficiently large, the transitions from $x$ to $x+1$ will have probability greater than $p_x + \epsilon c/2 > 1/2 + \epsilon c/4$ for all $x$ sufficiently positive.
Thus, for such $g$, the perturbed population chain is transient for any $\epsilon > 0$.

The case that $\int_0^{1/2} g(z) \mu(dz) < 0$ (equivalently, $\int_{1/2}^1 g(z) \mu(dz) > 0$) can be analyzed in a similar way.
Then, we see that the transitions from $x$ to $x-1$ will have probability greater than $1/2 + \delta$ for some fixed $\delta > 0$ (depending on $\epsilon$ and $g$), for all $x$ sufficiently negative.
Thus, for such $g$, the perturbed population chain is transient for any $\epsilon > 0$.
\halmos
\endproof

\vspace{3mm}

\proof{Proof of Proposition \ref{simple_inconsistency_example_recurrence_classification}.} $ $ \\
\noindent \textbf{Recurrence Classification} \\
Let $X_k$ evolve according to the dynamics of Example \ref{simple_inconsistency_example} with population driving noise distribution $\mu$.
Let $\tau = \inf\{ k \ge 1 : X_k = 0 \}$.

First, we consider $\beta \in (1,2)$.
As shorthand, denote $p_k = \P^\mu(Z \ge k)$ for $k \in \mathbb{N}$.
Note that
\begin{align}
    p_k \sim \frac{c(\beta)}{\beta - 1} k^{1 - \beta}. \label{ccdf}
\end{align}
We have
\begin{align}
    \P_0^\mu(\tau > k) = \prod_{t = 1}^k \left(1 - p_t \right) = \exp\left( \sum_{t=1}^k \log \left(1 - p_t \right) \right) & \le \exp\left( - \sum_{t=1}^k p_t \right) \label{simple_example_1} \\
    & \le \exp\left( - (C/2) k^{2 - \beta} + C' \right) \label{simple_example_2}
\end{align} 
for some constants $C, C' > 0$, where in (\ref{simple_example_1}) we use the inequality $\log(1-x) \le -x$ for $x < 1$, and in (\ref{simple_example_2}) we use (\ref{ccdf}) and $\sum_{t=1}^k p_t \sim C k^{2 - \beta}$.
From (\ref{simple_example_2}), we have $\sum_{k=0}^\infty \P_0^\mu(\tau > k) < \infty$, and so the population chain is positive recurrent for $\beta \in (1,2)$.

Next, consider $\beta = 2$.
Note that $c(2) = 6/\pi^2 < 1$ for $\beta = 2$.
Fix any small $\epsilon > 0$ such that $(1+\epsilon)c(2) < 1$.
We have for $k$ sufficiently large:
\begin{align}
    \P_0^\mu(\tau > k) = \prod_{t = 1}^k \left(1 - p_t \right) = \exp\left( \sum_{t=1}^k \log \left(1 - p_t \right) \right) & \ge \exp\left( - \sum_{t=1}^k \frac{p_t}{1 - p_t}  \right) \label{simple_example_3} \\
    & \ge \exp\left( - (1+\epsilon) c(2) \log(k) - \widetilde{C} \right) \label{simple_example_4}
\end{align} 
for some constant $\widetilde{C} > 0$, where in (\ref{simple_example_3}) we use the inequality $\log(1-x) \ge -x/(1-x)$ for $x < 1$, and in (\ref{simple_example_4}) we use the fact that $p_t/(1 - p_t) \sim c(2)/t$.
From (\ref{simple_example_4}), we conclude that
\begin{align}
    \sum_{k=0}^\infty \P_0^\mu(\tau > k) = \infty. \label{simple_example_5}
\end{align}
By similar arguments starting from (\ref{simple_example_1}), we have
\begin{align}
    \P_0^\mu(\tau > k) \le \exp\left( - \sum_{t=1}^k p_t \right) \le \exp\left( - (c(2)/2) \log(k) + \overline{C} \right), \nonumber
\end{align}
for some constant $\overline{C} > 0$.
Therefore, $\P_0^\mu(\tau = \infty) = 0$, and because we have (\ref{simple_example_5}), the population chain is null recurrent for $\beta = 2$.

Lastly, consider $\beta > 2$.
By similar arguments starting from (\ref{simple_example_3}), we have
\begin{align}
    \P_0^\mu(\tau > k) \ge \exp\left( - \sum_{t=1}^k \frac{p_t}{1 - p_t} \right) \ge \exp\left( - 2 \sum_{t=1}^k \frac{c(\beta)}{(\beta - 1)t^{\beta - 1}} - C_0 \right) \nonumber
\end{align}
for some constant $C_0 > 0$, using the fact that
\begin{align}
    \frac{p_t}{1 - p_t} \sim \frac{c(\beta)}{(\beta - 1) t^{\beta - 1}}. \nonumber
\end{align}
Therefore, $\P_0^\mu(\tau = \infty) > 0$, and so the population chain is transient for $\beta > 2$.

\noindent \textbf{Verification of Theorem \ref{T1} Conditions} \\
Denote $q_k = \P^\mu(Z > k)$ and note that for $\beta \in (1,2)$, we have $q_k \ge c' k^{1-\beta}$, where $c' = c(\beta) 3^{1-\beta}/(\beta - 1)$.
Moreover, note that for $x \ge 1$ and $a \ge 1$,
\begin{align}
    (x+1)^a - x^a \le a 2^{a-1} x^{a-1}. \nonumber
\end{align}
Let $v_0(x) = c_0 x^\beta$ and $v_1(x) = c_1 x^{3\beta - 1}$, with constants $c_0, c_1 > 0$ to be chosen later.
We will use a small set $B$ of the form $B := \{0,1,\dots,M\}$, for some $M \in \mathbb{Z}_+$ to be chosen later.

Below, we verify that \hyperref[A1]{A1}, \hyperref[A1p]{A1'} and \hyperref[A2]{A2} from Theorem \ref{T1} hold.
Then, the desired conclusion is obtained from Theorem \ref{T1}.

\noindent \textbf{Verification of \hyperref[A1]{A1}} \\
We have the following for $x > M$, where we choose $c_0$ and $M$ so that (\ref{simple_example_influence_1}) holds for $x > M$.
\begin{align}
    P_\mu v_0(x) - v_0(x) = (1-q_x) c_0 ( (x+1)^\beta - x^\beta ) - c_0 q_x x^\beta & \le (1-q_x) \beta 2^{\beta - 1} c_0 x^{\beta - 1} - c' c_0 x \nonumber \\
    & \le -(x + 1) = -(f(x) + 1) \label{simple_example_influence_1}
\end{align}

\noindent \textbf{Verification of \hyperref[A1p]{A1'}} \\
We have the following for $x > M$, where we choose $c_0$ and $M$ so that (\ref{simple_example_influence_2}) holds for $x > M$.
\begin{align}
    \E^{   \mu   }\bigl[[v_0(r(x,Z)) - v_0(x)]_+\bigr] = (1-q_x) c_0 ( (x+1)^\beta - x^\beta ) & \le (1-q_x) c_0 \beta 2^{\beta - 1} x^{\beta - 1} \nonumber \\
    & \le (x + 1) = (f(x) + 1) \label{simple_example_influence_2}
\end{align}

\noindent \textbf{Verification of \hyperref[A2]{A2}} \\
We have the following for $x > M$, where we choose $c_1$ and $M$ so that (\ref{simple_example_influence_3}) holds for $x > M$.
\begin{align}
    P_\mu v_1(x) - v_1(x) & = (1-q_x) c_1 ( (x+1)^{3\beta - 1} - x^{3\beta - 1} ) - q_x c_1 x^{3\beta - 1} \nonumber \\
    & \le (1-q_x) c_1 (3\beta - 1) 2^{3\beta - 1} x^{3\beta - 2} - c' c_1 x^{2\beta} \nonumber \\
    & \le \left( (1-q_x) (3\beta - 1) 2^{3\beta - 1} x^{\beta - 2} - c' \right) c_1 x^{2\beta} \nonumber \\
    & \le - (c_0 x^\beta)^2 = - v_0^2(x) \label{simple_example_influence_3}
\end{align}
\halmos
\endproof

\vspace{3mm}

\proof{Proof of Proposition \ref{prop11}.}
Let $v_0(y,z) = 2y$, $v_1(y,z) = 10y^2$, and $B = \{2,4\} \times [0,1]$, and recall that $f(y,z) = y$.
Below, we verify that \hyperref[A1]{A1}, \hyperref[A1p]{A1'} and \hyperref[A2]{A2} from Theorem \ref{T1} hold.
Then, the desired conclusions for the population chain are obtained from Theorem \ref{T1}.

\noindent \textbf{Verification of \hyperref[A1]{A1}}
\begin{align}
    P_\mu v_0(y,z) \le \frac{1}{2y^2} 2y^2 + 4\left( 1 - \frac{1}{4y^2} \right) \le v_0(y,z) - (f(y,z) + 1) + 4 \indic{y \le 4} \nonumber
\end{align}

\noindent \textbf{Verification of \hyperref[A1p]{A1'}}
\begin{align}
    \sup_{(y,z) \in \mathcal{S} \, : \, y > 4} \frac{\E^{   \mu   }\bigl[[v_0(r((y,z),Z)) - v_0(y,z)]_+\bigr]}{f(y,z) + 1} \le \sup_{y > 4} \frac{(2y^2 - 2y)/(2y^2)}{y+1} < \infty \nonumber
\end{align}

\noindent \textbf{Verification of \hyperref[A2]{A2}}
\begin{align}
    P_\mu v_1(y,z) \le \frac{1}{2y^2} 10y^4 + 40\left( 1 - \frac{1}{4y^2} \right) \le v_1(y,z) - v_0^2(y,z) + 36 \indic{y \le 4} \nonumber
\end{align}

Separately, for the empirically-driven chain, the existence of $\pi_{\mu_n}$ and $\pi_{\mu_n} f = \infty$, a.s. for $n \ge 2$, are straightforward to establish and omitted here.
\halmos
\endproof

\vspace{3mm}

\proof{Proof of Proposition \ref{dichotomy}.}
Fixing the sample size to be $n$, denote the state space of the empirically-driven chain by $\mathcal{S}_n \subset \mathcal{S}$.
Suppose the empirically-driven chain is $\varphi_n$-irreducible for some measure $\varphi_n$.
Then, Theorem 5.2.2 of \cite{meyn_etal2009} ensures there exists a small set $B_n$, with $\varphi_n(B_n) > 0$.
Specifically, for some integer $m_n \ge 1$ and some non-trivial measure $\nu_n$,
\begin{align}
    P^{m_n}_{\mu_n}(x,dy) \ge \nu_n(dy), \qquad \text{for all } x \in B_n. \label{discreteminorization}
\end{align}
Since for each $x \in \mathcal{S}_n$, $P^{m_n}_{\mu_n}(x,dy)$ is a finitely supported discrete distribution, $\nu_n(dy)$ must also be a finitely supported discrete distribution, putting strictly positive mass on some state $y_n \in \mathcal{S}_n$.
Since $\varphi_n(B_n) > 0$, we have $\sum_{k=1}^\infty P_{\mu_n}^k(x,B_n) > 0$ for all $x \in \mathcal{S}_n$.
So, using (\ref{discreteminorization}), we also have $\sum_{k=1}^\infty P_{\mu_n}^k(x,\{y_n\}) > 0$ for all $x \in \mathcal{S}_n$.
Then, by Proposition 5.1.1 of \cite{meyn_etal2009}, $\{y_n\}$ is an accessible atom for the empirically-driven chain. 
\halmos
\endproof

\vspace{1mm}

\subsection{Additional Proofs for Discrete State Space Chains} \label{additional_proofs_consistency_clt}

\proof{Proof of Proposition \ref{countable-consistency}.}
From \hyperref[B1]{B1} with coercive function $q$ and finite set $L \subset \mathcal{S}$, there exist constants $b_1, b_2 > 0$ such that
\begin{align}
    P_\nu v_2(x) \le v_2(x) - b_1 q(x) + b_2 \indic{x \in L} \label{lyapunov_drift_countable_equilibrium}
\end{align}
holds with $\nu = \mu$ and $\nu = \mu_n$, uniformly for all $x \in \mathcal{S}$, a.s. for $n$ sufficiently large.
Since the population chain is irreducible, $q \ge 1$ and $L$ is finite, by (\ref{lyapunov_drift_countable_equilibrium}) and Theorem 13.0.1 of \cite{meyn_etal2009}, there exist unique equilibrium distributions $\pi_\mu$ and $\pi_{\mu_n}$ for the population and empirically-driven chains, a.s. for $n$ sufficiently large.
From (\ref{lyapunov_drift_countable_equilibrium}), we have $\limsup_{n \to \infty} \pi_{\mu_n} q < \infty$ a.s. for the coercive function $q$, and so $\pi_{\mu_n}$ is a tight sequence of probability measures a.s. by Lemma D.5.3(i) of \cite{meyn_etal2009}.
So, for any subsequence of $\pi_{\mu_n}$, there exists a further subsequence, which we denote using $\pi_{\mu_k}$ (with corresponding empirical driving noise distribution $\mu_k$ and transition kernel $P_{\mu_k}$), that converges weakly to some limit distribution $\pi_*$, a.s. as $k \to \infty$.

We now show that $\pi_\mu = \pi_*$.
We have for each $x \in \mathcal{S}$:
\begin{align}
    \abs{\pi_*(x) - (\pi_* P_\mu)(x)} & \le \abs{\pi_*(x) - \pi_{\mu_k}(x)} + \abs{\pi_{\mu_k}(x) - (\pi_{\mu_k} P_{\mu_k})(x)} \nonumber \\
    & \quad + \abs{(\pi_{\mu_k}P_{\mu_k})(x) - (\pi_{\mu_k}P_\mu)(x)} + \abs{(\pi_{\mu_k}P_\mu)(x) - (\pi_* P_\mu)(x)}. \nonumber
\end{align}
The first and last terms on the right side converge to zero, a.s. as $k \to \infty$, by the weak convergence $\pi_{\mu_k} \Rightarrow \pi_*$.
The second term is identically zero by definition.
The third term converges to zero, a.s. as $k \to \infty$, by tightness of the $\pi_{\mu_k}$ and the convergence of $P_{\mu_k}(x,y) \to P_\mu(x,y)$ for each $x,y \in \mathcal{S}$, a.s. as $k \to \infty$.
Thus, we have established that $\pi_\mu = \pi_*$.

Moreover, because the above holds for any subsequence of $\pi_{\mu_n}$, we have $\pi_{\mu_n} \Rightarrow \pi_\mu$, a.s. as $n \to \infty$.
Because the state space $\mathcal{S}$ is discrete, we have the stronger convergence of $\pi_{\mu_n}$ to $\pi_\mu$ in total variation, a.s. as $n \to \infty$.

Finally, because \hyperref[B1]{B1} holds with $\abs{f}^a + 1$, $a > 1$ in the place of $q$, we have finiteness of $\pi_\mu f$ and $\pi_{\mu_n} f$, a.s. for $n$ sufficiently large.
Moreover, by uniform integrability, we have the desired consistency result $\pi_{\mu_n} f \to \pi_\mu f$, a.s. as $n \to \infty$.
\halmos
\endproof

\vspace{3mm}

\proof{Proof of Proposition \ref{general-consistency}.}
First, because \hyperref[D1]{D1} holds with a small set $B$, the population chain is a positive-recurrent Harris chain with unique equilibrium distribution $\pi_\mu$ by Theorem 13.0.1 of \cite{meyn_etal2009}.
Also, the population and empirically-driven chains are (weak) Feller chains by continuity of $x \mapsto r(x,z)$.
From \hyperref[D2]{D2} with coercive function $q$ and compact set $L \subset \mathcal{S}$, there exist constants $b_1, b_2 > 0$ such that
\begin{align}
    P_\nu v_3(x) \le v_3(x) - b_1 q(x) + b_2 \indic{x \in L} \label{lyapunov_drift_continuous_equilibrium}
\end{align}
holds with $\nu = \mu$ and $\nu = \mu_n$, uniformly for all $x \in \mathcal{S}$, a.s. for $n$ sufficiently large.
Then, by Theorem 12.3.4 of \cite{meyn_etal2009}, an equilibrium distribution $\pi_{\mu_n}$ exists for the empirically-driven chain, a.s. for $n$ sufficiently large.

Note that here, the equilibrium distributions $\pi_{\mu_n}$, corresponding to transition kernels $P_{\mu_n}$ and driving noise distributions $\mu_n$ for the empirically-driven chain, may not be unique.
However, this is not an issue for the purposes of estimating equilibrium expectation $\pi_\mu f$.
We only need the ability to compute/approximate $\pi_{\mu_n} f$, and it suffices to simulate long trajectories of the empirically-driven chain and use the time-average estimator.
The rest of the proof, which we provide for completeness, follows very similarly from the proof of Proposition \ref{countable-consistency}.

From (\ref{lyapunov_drift_continuous_equilibrium}), we have $\limsup_{n \to \infty} \pi_{\mu_n} q < \infty$ a.s. for the coercive function $q$, and so $\pi_{\mu_n}$ is a tight sequence of probability measures a.s. by Lemma D.5.3(i) of \cite{meyn_etal2009}.
So, for any subsequence of $\pi_{\mu_n}$, there exists a further subsequence, which we denote using $\pi_{\mu_k}$ (with corresponding empirical driving noise distribution $\mu_k$ and transition kernel $P_{\mu_k}$), that converges weakly to some limit distribution $\pi_*$, a.s. as $k \to \infty$.

We now show that $\pi_\mu = \pi_*$.
Let $h : \mathcal{S} \to \mathbb{R}$ be any bounded continuous function.
We have
\begin{align}
    \abs{\pi_* h - \pi_* P_\mu h} & \le \abs{\pi_* h - \pi_{\mu_k} h} + \abs{\pi_{\mu_k} h - \pi_{\mu_k} P_{\mu_k} h} \nonumber \\
    & \quad + \abs{\pi_{\mu_k} P_{\mu_k} h - \pi_{\mu_k} P_\mu h} + \abs{\pi_{\mu_k} P_\mu h - \pi_* P_\mu h}. \nonumber
\end{align}
The first and last terms on the right side converge to zero, a.s. as $k \to \infty$, by the weak convergence $\pi_{\mu_k} \Rightarrow \pi_*$.
The second term is identically zero by definition.
The third term converges to zero, a.s. as $k \to \infty$, because $\pi_{\mu_k}$ is a tight sequence and $P_{\mu_k} h(x) \to P_\mu h(x)$ uniformly on compact subsets of $\mathcal{S}$, a.s. as $k \to \infty$.
The uniform convergence on compact subsets is a direct consequence of $z \mapsto h(r(x,z))$ being a Glivenko-Cantelli class of functions when indexed by $x$ in any compact subset of $\mathcal{S}$; see Example 19.8 of \cite{vandervaart_1998}.
Thus, we have established that $\pi_\mu = \pi_*$.

Moreover, because the above holds for any subsequence of $\pi_{\mu_n}$, we have $\pi_{\mu_n} \Rightarrow \pi_\mu$, a.s. as $n \to \infty$.
Finally, because \hyperref[D2]{D2} holds with $\abs{f}^a + 1$, $a > 1$ in the place of $q$, we have finiteness of $\pi_\mu f$ and $\pi_{\mu_n} f$, a.s. for $n$ sufficiently large.
Moreover, by uniform integrability, we have the desired consistency result $\pi_{\mu_n} f \to \pi_\mu f$, a.s. as $n \to \infty$.
\halmos
\endproof

\vspace{1mm}

\subsection{Additional Proofs for Continuous State Space Chains} \label{euclidean-clt-proof}

\proof{Proof of Proposition \ref{euclidean-clt}.}
As notational shorthand, write $P = P_\mu$ and $\pi = \pi_\mu$.
Throughout the proof, $C$ denotes a finite positive constant that may change from one occurrence to another.
We first prove the result under the additional assumption $f \ge v^c$, and remove this assumption at the end.
For now, $v^c \le f \le C v^c$.

Enlarging $\kappa$ if necessary, we may take $\kappa \ge 1$.
By \hyperref[D4]{D4}, $r(\cdot,z)$ is continuous on a common $\mu$-full set of innovations.
We may redefine $r(\cdot,z)$ to be a fixed state on the complementary null set; this leaves the population kernel, the kernels under absolutely continuous perturbations of $\mu$, and a.s. every empirical kernel unchanged.
Define
\begin{align*}
    \xi(z) & := \sup_{x \in B^c} \frac{v^b(r(x,z))-v^b(x)}{v^{b-\delta}(x)} \\
    \Lambda(z) & := \left( 1 + [\xi(z)]_+ + \sup_{x \in B} v^b(r(x,z)) \right)^{1/b},
\end{align*}
where we set $\xi = -1$ if $B = \mathcal{S}$.
If $B^c$ is nonempty, fixing $x_* \in B^c$ gives $\xi(z) \ge -v^\delta(x_*)$.
Consequently, \hyperref[D5]{D5} implies $-\infty < \mu \xi < 0$, $\mu[\xi]_+ < \infty$, and
\begin{align}
    v(r(x,z)) \le \Lambda(z)v(x), \qquad \Lambda(z) \ge 1, \qquad \mu\Lambda^b<\infty. \label{euclidean_clt_growth}
\end{align}
All subsequent bounds involving $z$ hold on a common $\mu$-full set.
For every $\delta \le \beta \le b$, concavity of $t \mapsto t^{\beta/b}$, together with compactness of $B$, gives
\begin{align}
    P v^\beta(x) & \le v^\beta(x) - \lambda_\beta v^{\beta-\delta}(x) + C_\beta \indic{x \in B}, \qquad \lambda_\beta := -\frac{\beta}{b} \mu \xi > 0, \label{euclidean_clt_drift}
\end{align}
for some $C_\beta < \infty$.
The inequality with $\beta=\delta$ implies that the mean hitting time of $B$ is finite from every state, so the minorization measure of the small set $B$ is an irreducibility measure for the population chain.
Theorem 2.2 of \cite{glynn_etal1996}, applied to (\ref{euclidean_clt_drift}) with $\beta=b$, therefore gives positive Harris recurrence and a unique equilibrium distribution $\pi$, with $\pi v^{b-\delta}<\infty$.

Taking $v_0 = C_0 v^{c+\delta}$ and $v_1 = C_1 v^{2c + 3 \delta}$ for sufficiently large constants $C_0, C_1 \ge 1$, (\ref{euclidean_clt_drift}) verifies \hyperref[A1]{A1} and \hyperref[A2]{A2}.
Both functions are bounded on $B$, and the required exponents are available because $2c+3\delta<b$.
Also, for $x \in B^c$, concavity gives
\begin{align*}
    [v^{c+\delta}(r(x,z)) - v^{c+\delta}(x)]_+ \le \frac{c+\delta}{b}[\xi(z)]_+v^c(x).
\end{align*}
Since $f \ge v^c$ and $\mu[\xi]_+ < \infty$, this verifies \hyperref[A1p]{A1'}.
Condition \hyperref[D5]{D5} is exactly \hyperref[D2]{D2} with $v_3 = v^b$, $q = w = v^{b-\delta}$ and $L = B$.
Here, $q = w$ is continuous and coercive, and $\|f\|_q < \infty$.
It remains to verify \hyperref[D3]{D3} with this choice of $w$.

Write $\overline{f} = f - \pi f$.
Applying Theorem 2.3 of \cite{glynn_etal1996} to (\ref{euclidean_clt_drift}) with $\beta = c + \delta$ and then with $\beta = c + 2 \delta$ gives globally defined solutions $\hat{f} = \hat{f}_\mu$ and $h$ satisfying
\begin{align}
    \hat{f} - P \hat{f} & = \overline{f},
    & \pi \hat{f} & = 0,
    & \abs{\hat{f}} & \le C v^{c+\delta}, \nonumber \\
    h - P h & = \hat{f},
    & &
    & \abs{h} & \le C v^{c+2\delta}.
    \label{euclidean_clt_poisson}
\end{align}
The centering of $\hat{f}$ is legitimate because $c + \delta < b - \delta$, and it permits the second application of the theorem.
We use these global solutions, without assuming convergence of the infinite series in (\ref{Poisson_equation_solution_1}).

For each integer $k \ge 1$, define the finite average
\begin{align*}
    H_k := \frac{1}{k^2} \sum_{i,j=0}^{k-1}
    \sum_{\ell=0}^{i+j-1} P^\ell \overline{f},
\end{align*}
where an empty inner sum is zero.
Telescoping the two equations in (\ref{euclidean_clt_poisson}) yields
\begin{align*}
    \hat{f} - H_k =\frac{1}{k^2} \sum_{i,j=0}^{k-1} P^{i+j} \hat{f} =\frac{1}{k^2} \left( \sum_{j=0}^{k-1} P^j h - \sum_{j=k}^{2k-1} P^j h \right).
\end{align*}
The first expression, together with $P^j v^{c+\delta} \le v^{c+\delta} + Cj$, gives the first bound below.
For the second, sum (\ref{euclidean_clt_drift}) with $\beta=c+3\delta$ to obtain $\sum_{j=0}^{2k-1} P^j v^{c+2\delta} \le C(v^{c+3\delta} + k)$.
Thus,
\begin{align}
    \abs{\hat{f} - H_k} \le C(v^{c+\delta} + k), \quad \abs{\hat{f} - H_k} \le C(k^{-2} v^{c+3\delta} + k^{-1}). \nonumber
\end{align}
Set $\tau := \min(1, (b/2 - c - \delta)/\delta) > 1/2$.
Using the first bound when $v^\delta(x) \ge k$ and the second otherwise gives
\begin{align}
    \abs{\hat{f}(x) - H_k(x)}
    &\le C v^{c+\delta}(x)
    \min\left\{1,\left(\frac{v^\delta(x)}{k}\right)^2\right\}
    +\frac{C}{k} \nonumber \\
    &\le Ck^{-\tau}v^{b/2}(x).
    \label{euclidean_clt_approximation}
\end{align}
The last inequality follows from $\tau \le 1$, $c + \delta + \tau \delta \le b/2$, and $v \ge 1$.

Choose $\alpha \in (0,1)$ sufficiently small that
\begin{align}
    \frac{2c}{b} + \frac{2\alpha}{\eta} < 1, \qquad c + \alpha(a-1) \le b - \delta, \label{euclidean_clt_alpha}
\end{align}
and define $F(z) := \Lambda^{b/2}(z) + \Lambda^c(z) \kappa^\alpha(z)$.
By H\"older's inequality, (\ref{euclidean_clt_growth}), and \hyperref[D4]{D4}, we have $\mu F^2 < \infty$.
The growth and Lipschitz bounds on $f$ imply
\begin{align*}
    \abs{f(x)-f(y)} \le C\bigl(v^c(x) + v^c(y)\bigr) \widetilde{d}_a(x,y)^\alpha.
\end{align*}
Indeed, use the Lipschitz bound when $\widetilde{d}_a(x,y) \le 1$ and the growth bound otherwise.
Driving two recursions by the same innovations and using (\ref{euclidean_clt_growth}) and \hyperref[D4]{D4}, we obtain
\begin{align*}
    \abs{P^\ell f(x)-P^\ell f(y)} \le C\bigl[\mu(\Lambda^c \kappa^\alpha)\bigr]^\ell \bigl(v^c(x) + v^c(y)\bigr) \widetilde{d}_a(x,y)^\alpha.
\end{align*}
Since $H_k$ is a linear combination of the $P^\ell \overline{f}$, $\ell < 2k$, with coefficients in $[0,1]$, there exists $K > 1$ such that
\begin{align}
    \abs{H_k(x)-H_k(y)} \le C K^k \bigl(v^c(x) + v^c(y)\bigr) \widetilde{d}_a(x,y)^\alpha. \label{euclidean_clt_sensitivity}
\end{align}
In particular, each $H_k$ is continuous, and (\ref{euclidean_clt_approximation}) gives locally uniform convergence to $\hat{f}$.
Thus, $\hat{f}$ is continuous.

Consider the class $\mathcal{G} := \{g_x : x \in \mathcal{S}\}$, where $g_x(z):=\hat{f}(r(x,z)) / v^{b-\delta}(x)$.
Since $c + \delta < b/2$, (\ref{euclidean_clt_growth}) and (\ref{euclidean_clt_poisson}) give
\begin{align}
    \abs{g_x(z)} \le C F(z) v(x)^{-(b-c-2\delta)}. \label{euclidean_clt_tail}
\end{align}
To bound differences, order $x,y$ so that $R := v(x) \le T := v(y)$, and write
\begin{align*}
    g_x(z) - g_y(z) =\frac{\hat{f}(r(x,z)) - \hat{f}(r(y,z))}{T^{b-\delta}} + \hat{f}(r(x,z)) \bigl(R^{-(b-\delta)} - T^{-(b-\delta)}\bigr).
\end{align*}
Replace $\hat{f}$ by $H_k$ in the first numerator.
By (\ref{euclidean_clt_approximation}), the resulting approximation error is bounded by
\begin{align}
    C k^{-\tau} \Lambda^{b/2}(z) (R^{b/2} + T^{b/2}) / T^{b-\delta} \le C F(z) k^{-\tau}. \nonumber
\end{align}
By (\ref{euclidean_clt_sensitivity}) and \hyperref[D4]{D4}, the difference of the $H_k$ terms is bounded by 
\begin{align}
    C K^k \Lambda^c(z) \kappa^\alpha(z) T^{c+\alpha(a-1) - (b-\delta)} d(x,y)^\alpha. \nonumber
\end{align}
Finally, the second term in the preceding display is bounded by
\begin{align}
    C \Lambda^{c+\delta}(z) R^{c+2\delta-b-1} d(x,y). \nonumber
\end{align}
Using (\ref{euclidean_clt_alpha}), we conclude that, uniformly for $d(x,y) \le 1$ and integers $k \ge 1$,
\begin{align}
    \abs{g_x(z) - g_y(z)} \le C F(z)\bigl(k^{-\tau} + K^k d(x,y)^\alpha\bigr). \label{euclidean_clt_increment}
\end{align}

We now bound the $L^2(\mu)$ bracketing numbers of $\mathcal{G}$, denoted by $N_{[]}(\epsilon,\mathcal{G},L^2(\mu))$.
For $\epsilon \in (0,1)$, take
\begin{align*}
    k_\epsilon = \left\lceil \epsilon^{-1/\tau} \right\rceil, \qquad \ell_\epsilon = \left(\epsilon K^{-k_\epsilon}\right)^{1/\alpha}, \qquad R_\epsilon = \epsilon^{-1/(b-c-2\delta)}.
\end{align*}
The set $\{x \in \mathcal{S} : v(x) \le R_\epsilon\}$ has an $\ell_\epsilon$-net with centers $x_1,\ldots,x_N$ in this set and $N \le C(1 + R_\epsilon / \ell_\epsilon)^m$.
By (\ref{euclidean_clt_increment}), the brackets
\begin{align*}
    [g_{x_i} - C \epsilon F, \; g_{x_i} + C \epsilon F], \qquad i = 1,\ldots,N,
\end{align*}
cover the functions indexed by this set.
By (\ref{euclidean_clt_tail}), the single bracket $[-C \epsilon F, C \epsilon F]$ covers all remaining functions.
Each bracket has $L^2(\mu)$ width at most $C \epsilon$ because $\mu F^2 < \infty$.
Consequently, after rescaling $\epsilon$ by a fixed constant,
\begin{align*}
    \log N_{[]}(\epsilon,\mathcal{G},L^2(\mu)) \le C \epsilon^{-1/\tau}, \qquad 0 < \epsilon \le 1,
\end{align*}
because $\log(1 + R_\epsilon / \ell_\epsilon) \le C \epsilon^{-1/\tau}$.
It follows that
\begin{align*}
    \int_0^1 \sqrt{\log N_{[]}(\epsilon,\mathcal{G},L^2(\mu))} \, d \epsilon
    \le C \int_0^1 \epsilon^{-1/(2\tau)} \, d \epsilon < \infty.
\end{align*}
Theorem 19.5 of \cite{vandervaart_1998} therefore implies that $\mathcal{G}$ is $\mu$-Donsker.

The continuity of $\hat{f}$ and $r(\cdot,z)$, together with (\ref{euclidean_clt_tail}), shows that $x\mapsto g_x(z)$ belongs to $C_0(\mathcal{S})$, with supremum norm at most $C F(z)$, for $\mu$-a.e. $z$.
Dominated convergence gives the same conclusion for $x \mapsto \mu g_x$.
A countable dense subset of $\mathcal{S}$ makes $\mathcal{G}$ pointwise separable; measurable evaluations on this subset and separability of $C_0(\mathcal{S})$ imply that
\begin{align*}
    \left( \sqrt{n}(\mu_n - \mu) g_x : x \in \mathcal{S} \right) = \left( \frac{\sqrt{n}(P_{\mu_n} - P) \hat{f}(x)}{w(x)}: x \in \mathcal{S} \right)
\end{align*}
is a measurable $C_0(\mathcal{S})$-valued random element.
Reindexing the Donsker convergence by $x$ preserves the supremum norm, and $C_0(\mathcal{S})$ is closed in $\ell^\infty(\mathcal{S})$.
Thus, the displayed process is asymptotically tight in $C_0(\mathcal{S})$, which proves \hyperref[D3]{D3}.
All the hypotheses of Theorem \ref{general-clt} now hold under the additional assumption $f\ge v^c$.

Finally, for the original $f$, set $M_f := 1 + \|f\|_{v^c}$, $f_1 := f + M_f v^c$ and $f_2 := M_f v^c$.
Since $a \ge \max(1,c)$, the mean-value inequality gives
$\abs{v^c(x) - v^c(y)} \le C \widetilde{d}_a(x,y)$.
Thus, $f_1, f_2 \in \textnormal{Lip}(\mathcal{S},\widetilde{d}_a)$ and $v^c \le f_i \le C v^c$ for $i=1,2$.
Apply the result just proved to both functions, using the same arbitrary sequence of empirical equilibrium distributions $\pi_{\mu_n}$.
If $\hat{f}_{i,\mu}$ denotes the centered global Poisson solution for $f_i$, then $\hat{f}_\mu := \hat{f}_{1,\mu} - \hat{f}_{2,\mu}$ is a centered global Poisson solution for $f$.
By linearity of the directional derivatives and (\ref{ifee}), the influence function for $\pi_\mu f$ is $\dot{\psi}_\mu = \dot{\psi}_{1,\mu}-\dot{\psi}_{2,\mu}\in L^2(\mu)$.
Subtracting the two expansions gives
\begin{align*}
    \sqrt{n}(\pi_{\mu_n} f - \pi_\mu f) = \frac{1}{\sqrt{n}} \sum_{j=1}^n \dot{\psi}_\mu(Z_j) + o_{\,\P}(1).
\end{align*}
The expansion establishes statistical efficiency and regularity by the \hyperref[regularitylemma]{Regularity Lemma}, and completes the proof.
\halmos
\endproof

\vspace{1mm}

\subsection{Additional Proofs for Influence Function Theory} \label{additional_proofs_influence_function}

\proof{Proof of Proposition \ref{T2}.}
Let $\mu_{g,\epsilon}(dz) = (1+\epsilon g(z)) \mu(dz)$ as in (\ref{submodelparam}), with $\epsilon \in [0,\| g \|_\infty^{-1})$ and $g \in L^\infty_0(\mu)$ as in (\ref{score_functions_g}).
As notational shorthand, for the perturbed population chain, we will write $P_\epsilon = P_{\mu_{g,\epsilon}}$, $\pi_\epsilon = \pi_{\mu_{g,\epsilon}}$.
For the population chain, we will write $P = P_\mu$, $\pi = \pi_\mu$, $\hat{f} = \hat{f}_\mu$.

Under \hyperref[A3]{A3}, for any $x \in \mathcal{S}$,
\begin{align}
P_\epsilon v_0(x) & = Pv_0(x) + \epsilon \E^{   \mu   }[v_0(r(x,Z)) g(Z)] \nonumber \\
& \le (1 + \epsilon \|g\|_\infty) Pv_0(x) \nonumber \\
& \le (1 + \epsilon \|g\|_\infty) (\gamma v_0(x) + b \indic{x \in B}), \label{S2S2E2}
\end{align}
where we can always take $\epsilon \in (0,\| g \|_\infty^{-1})$ to be sufficiently small so that $(1 + \epsilon \|g\|_\infty)\gamma \in (0,1)$.
By using $(1 + \epsilon \|g\|_\infty) \gamma$ in the place of $\gamma$ and $(1 + \epsilon \|g\|_\infty)b$ in the place of $b$, we see from (\ref{S2S2E2}) that \hyperref[A3]{A3} holds for the transition kernel $P_\epsilon$ for $\epsilon \in (0,\| g \|_\infty^{-1})$ sufficiently small.
Moreover, the minorization condition for the small set $B$ also holds for each $P_\epsilon$ by the same arguments as in the proof of Theorem \ref{T1}.
So, by Theorem 15.0.1 of \cite{meyn_etal2009}, the perturbed population chain with transition kernel $P_\epsilon$ for $\epsilon \in (0,\| g \|_\infty^{-1})$ sufficiently small is positive Harris-recurrent with equilibrium distribution $\pi_\epsilon$ and $\abs{\pi_\epsilon f} < \infty$.
The same holds for the population chain with equilibrium distribution $\pi$.

From (\ref{S2S2E2}), we obtain:
\begin{align}
\pi_\epsilon v_0 \le \frac{(1 + \epsilon \|g\|_\infty)b}{1-(1 + \epsilon \|g\|_\infty)\gamma}, \nonumber
\end{align} 
and thus also 
\begin{align}
\norm{\pi_\epsilon}_{v_0} \le \frac{(1 + \epsilon \|g\|_\infty)b}{1-(1 + \epsilon \|g\|_\infty)\gamma}. \label{S2S2E3}
\end{align}

From (\ref{S2S2E2}), $\norm{P_\epsilon}_{v_0} < \infty$.
By Theorem 2.3 of \cite{glynn_etal1996}, $I - P + \Pi$ is invertible in $\mathcal{L}_{v_0}$, where $\Pi$ is the operator in $\mathcal{L}_{v_0}$ corresponding to $\pi$.
Thus, 
\begin{align}
\norm{(I - P + \Pi)^{-1}}_{v_0} < \infty, \label{operator_norm_finite_equilibrium}
\end{align}
and consequently, 
\begin{align}
\pi_\epsilon - \pi = \pi_\epsilon(P_\epsilon - P)(I - P + \Pi)^{-1}. \label{operator_equation_equilibrium}
\end{align}
Using the linear structure of $\mu_{g,\epsilon}(dz) = (1 + \epsilon g(z)) \mu(dz)$, we have as $\epsilon \downarrow 0$,
\begin{align}
\norm{P_\epsilon - P}_{v_0} \to 0. \label{P_epsilon_convergence}
\end{align}
Therefore, from (\ref{operator_equation_equilibrium}), using (\ref{S2S2E3}), (\ref{operator_norm_finite_equilibrium}) and (\ref{P_epsilon_convergence}), we have as $\epsilon \downarrow 0$,
\begin{align}
\norm{\pi_\epsilon - \pi}_{v_0} \le \norm{\pi_\epsilon}_{v_0}\norm{P_\epsilon - P}_{v_0}\norm{(I - P + \Pi)^{-1}}_{v_0} \to 0. \label{S2S2E4}
\end{align}

Now, for any function $f : \mathcal{S} \to \mathbb{R}$ such that $\norm{f}_{v_0} < \infty$, by Theorem 2.3 of \cite{glynn_etal1996}, there is a solution $\hat{f}$ to the Poisson equation (for the population chain):
\begin{align}
f - \pi f = \hat{f} - P\hat{f}, \nonumber
\end{align}
and furthermore, $\norm{\hat{f}}_{v_0} < \infty$.
Recall that 
\begin{align}
\frac{(P_\epsilon - P)\hat{f}(x)}{\epsilon} = \E^{   \mu   }[\hat{f}(r(x,Z)) g(Z)]. \label{ifee11}
\end{align}
Then, for any $x \in \mathcal{S}$,
\begin{align}
\abs{\E^{   \mu   }[\hat{f}(r(x,Z)) g(Z)]} \le \E^{   \mu   }\left[\frac{\abs{\hat{f}(r(x,Z))}}{v_0(r(x,Z))} v_0(r(x,Z)) \abs{g(Z)}\right] & \le \norm{\hat{f}}_{v_0} \|g\|_\infty \E^{   \mu   }[v_0(r(x,Z))] \nonumber \\
& \le \norm{\hat{f}}_{v_0} \|g\|_\infty (\gamma v_0(x) + b), \label{geometric_ergodicity_bound}
\end{align}
where (\ref{geometric_ergodicity_bound}) follows from \hyperref[A3]{A3}.
Thus,
\begin{align}
\norm{\E^{   \mu   }[\hat{f}(r(\cdot,Z)) g(Z)]}_{v_0} < \infty. \label{S2S2E7}
\end{align}
We then have
\begin{align}
\lim_{\epsilon \downarrow 0} \frac{\psi(\mu_{g,\epsilon}) - \psi(\mu)}{\epsilon} = \lim_{\epsilon \downarrow 0} \frac{\pi_\epsilon f - \pi f}{\epsilon} & = \lim_{\epsilon \downarrow 0} \pi_\epsilon \frac{P_\epsilon - P}{\epsilon} \hat{f} \nonumber \\
& = \lim_{\epsilon \downarrow 0} \int \E^{   \mu   }[\hat{f}(r(x,Z)) g(Z)] \pi_\epsilon(dx) \label{ifee111} \\ 
& = \E^{   \mu   }\left[ \int \hat{f}(r(x,Z)) g(Z) \pi(dx) \right], \label{S2S2E8}
\end{align}
where (\ref{ifee111}) follows from (\ref{ifee11}), and (\ref{S2S2E8}) follows from (\ref{S2S2E4}) and (\ref{S2S2E7}).
We can now identify the efficient influence function $\dot{\psi}_\mu$ to be (\ref{ifee}).
The verification of $\mu \dot{\psi}_\mu = 0$ and $\mu \dot{\psi}_\mu^2 < \infty$ follow from the proof of Theorem \ref{T1}, under \hyperref[A2]{A2}.
\halmos
\endproof

\vspace{3mm}

\proof{Proof of Proposition \ref{T4}.}
Let $\mu_{g,\epsilon}(dz) = (1+\epsilon g(z)) \mu(dz)$ as in (\ref{submodelparam}), with $\epsilon \in [0,\| g \|_\infty^{-1})$ and $g \in L^\infty_0(\mu)$ as in (\ref{score_functions_g}).
As notational shorthand, for the perturbed population chain, we will write $K_\epsilon = K_{\mu_{g,\epsilon}}$, $\widetilde{K}_\epsilon = \widetilde{K}_{\mu_{g,\epsilon}}$, $\widetilde{f}_\epsilon = \widetilde{f}_{\mu_{g,\epsilon}}$.
Also, let $u_\epsilon$ be as defined in (\ref{ut}) in the proof of Theorem \ref{T3}.
For the population chain, we will write $K = K_\mu$, $\widetilde{K} = \widetilde{K}_\mu$, $\widetilde{f} = \widetilde{f}_\mu$.

Assumption \hyperref[E3]{E3} ensures that $I-K$ is invertible in $\mathcal{L}_{v_0}$.
By taking $\epsilon' \in (0,\| g \|_\infty^{-1})$ sufficiently small and using \hyperref[E3]{E3}, we have $\sup_{\epsilon \in [0,\epsilon')} \norm{K_\epsilon^\ell}_{v_0} < 1$ and $\sup_{\epsilon \in [0,\epsilon')} \norm{K_\epsilon}_{v_0} < \infty$.
Hence, $I-K_\epsilon$ is invertible in $\mathcal{L}_{v_0}$ for $\epsilon \in [0,\epsilon')$, and 
\begin{align}
\sup_{\epsilon \in [0,\epsilon')} \norm{(I-K_\epsilon)^{-1}}_{v_0} < \infty. \label{Neumann_series_invertibility}
\end{align}
Therefore, for any $x \in C$,
\begin{align}
u_\epsilon(x) & = (I-K_\epsilon)^{-1} \widetilde{f}_\epsilon(x) \label{S2S1E5} \\
u(x) & = (I-K)^{-1} \widetilde{f}(x). \label{S2S1E6}
\end{align}

We first derive a few supporting results.
Note that
\begin{align}
\left((I-K_\epsilon)^{-1} - (I-K)^{-1}\right)(I-K) = (I-K_\epsilon)^{-1}\left((I-K) - (I-K_\epsilon)\right) = (I-K_\epsilon)^{-1}(K_\epsilon-K). \nonumber
\end{align}
So,
\begin{align}
(I-K_\epsilon)^{-1} - (I-K)^{-1} = (I-K_\epsilon)^{-1}(K_\epsilon - K)(I-K)^{-1}. \label{S2S1E3}
\end{align}
Using the linear structure of $\mu_{g,\epsilon}(dz) = (1 + \epsilon g(z)) \mu(dz)$, we have $\norm{K_\epsilon - K}_{v_0} \to 0$ as $\epsilon \downarrow 0$.
Thus, using (\ref{S2S1E3}) and (\ref{Neumann_series_invertibility}), we have as $\epsilon \downarrow 0$,
\begin{align} 
\norm{(I-K_\epsilon)^{-1} - (I-K)^{-1}}_{v_0} \le \norm{(I-K_\epsilon)^{-1}}_{v_0} \norm{K_\epsilon - K}_{v_0} \norm{(I-K)^{-1}}_{v_0} \to 0. \label{S2S1E4}
\end{align}
Moreover,
\begin{align}
    \abs{\widetilde{f}_\epsilon(x) - \widetilde{f}(x)} = \abs{(\widetilde{K}_\epsilon - \widetilde{K})f(x)} \le \epsilon \|g\|_\infty \widetilde{K}\abs{f}(x) \le \epsilon \|g\|_\infty \|\widetilde{K} f^2\|_{v_0^2}^{1/2} v_0(x), \nonumber
\end{align}
and thus as $\epsilon \downarrow 0$,
\begin{align}
    \norm{\widetilde{f}_\epsilon - \widetilde{f}}_{v_0} \to 0. \label{widetilde_f_epsilon_convergence}
\end{align}

Throughout the rest of the proof, the statements are valid for all initial states $x \in C$, which we will not write for notational simplicity.
We have as $\epsilon \downarrow 0$,
\begin{align}
\frac{\psi(\mu_{g,\epsilon}) - \psi(\mu)}{\epsilon} = \frac{u_\epsilon - u}{\epsilon} & = \frac{1}{\epsilon}\left((I-K_\epsilon)^{-1} \widetilde{f}_\epsilon - (I-K)^{-1} \widetilde{f}\right) \label{S2S1E11} \\
& = \frac{(I-K_\epsilon)^{-1} - (I-K)^{-1}}{\epsilon}\widetilde{f}_\epsilon + (I-K)^{-1}\frac{\widetilde{f}_\epsilon - \widetilde{f}}{\epsilon} \nonumber \\
& = (I-K_\epsilon)^{-1}\frac{K_\epsilon - K}{\epsilon}(I-K)^{-1}\widetilde{f}_\epsilon + (I-K)^{-1}\frac{\widetilde{f}_\epsilon - \widetilde{f}}{\epsilon} \label{S2S1E12} \\
& = (I-K_\epsilon)^{-1} G (I-K)^{-1}\widetilde{f}_\epsilon + (I-K)^{-1} \widetilde{G} f \label{S2S1E13} \\
& \to (I-K)^{-1} G (I-K)^{-1}\widetilde{f} + (I-K)^{-1} \widetilde{G} f \label{S2S1E14} \\
& = \sum_{i=0}^\infty K^i  G \sum_{j=0}^\infty K^j \widetilde{f} + \sum_{i=0}^\infty K^i \widetilde{G} f. \label{S2S1E14p}
\end{align}
In the above, (\ref{S2S1E11}) follows from (\ref{S2S1E5})-(\ref{S2S1E6}), (\ref{S2S1E12}) follows from (\ref{S2S1E3}), and (\ref{S2S1E13}) follows from the definitions of $G$ and $\widetilde{G}$ in (\ref{Gkernel})-(\ref{widetildeGkernel}) from the proof of Theorem \ref{T3}.
Moreover, (\ref{S2S1E14}) follows from (\ref{S2S1E4}), (\ref{Neumann_series_invertibility}) and (\ref{widetilde_f_epsilon_convergence}).

The right side of (\ref{S2S1E14p}) is exactly the same as that of (\ref{S2S1E35}) from the proof of Theorem \ref{T3}.
So, as in Theorem \ref{T3}, the efficient influence function $\dot{\psi}_\mu$ can be identified to be (\ref{ifnee}).
The verification of $\mu \dot{\psi}_\mu = 0$ and $\mu \dot{\psi}_\mu^2 < \infty$ follow from the same arguments as in the proof of Theorem \ref{T3} (with \hyperref[E3]{E3} instead of \hyperref[E1]{E1}).
\halmos
\endproof

\vspace{1mm}

\section{Supporting Results}

\subsection{Technical Tools for U-Statistics} \label{tech-u}

For a driving noise sample $Z_1,\dots,Z_n$, let $U_n$ be a U-statistic with arbitrary (not necessarily symmetric) kernel function $\phi_{m_n}$ of order $m_n$:
\begin{align}
U_n = {n \choose m_n}^{-1} \sum_{s \subset [n] \; : \; |s|=m_n} H_{m_n}(s), \label{ious}
\end{align}
where
\begin{align}
    H_{m_n}(s) = \frac{1}{m_n!} \sum_{\rho} \phi_{m_n}(Z_{\rho_1},\dots,Z_{\rho_{m_n}}), \label{ious-kernel}
\end{align}
with the sum in (\ref{ious-kernel}) taken over all permutations $\rho$ of the given subset $s$.
Using the idea of Hoeffding/ANOVA decomposition (see \cite{efron_etal1981}) and using the fact that $H_{m_n}$ is a symmetric function of its $m_n$ inputs, we have
\begin{align}
    H_{m_n}(s) = \E[H_{m_n}(s)] + \sum_{i=1}^{m_n} h_1(Z_{s_i}) + \sum_{i < j} h_2(Z_{s_i},Z_{s_j}) + \dots + h_{m_n}(Z_{s_1},\dots,Z_{s_{m_n}}), \label{anova-hoeffding1}
\end{align}
where 
\begin{align}
    h_1(y) & = \E\left[ H_{m_n}(s) \mid Z_{s_1} = y \right] - \E\left[H_{m_n}(s)\right] \nonumber \\
    h_2(y,y') & = \E\left[ H_{m_n}(s) \mid Z_{s_1} = y, Z_{s_2} = y' \right] - \E\left[ H_{m_n}(s) \mid Z_{s_1} = y \right] - \E\left[ H_{m_n}(s) \mid Z_{s_2} = y' \right] + \E\left[H_{m_n}(s)\right], \nonumber
\end{align}
and $h_3,\dots,h_{m_n}$ are defined analogously.
The decomposition (\ref{anova-hoeffding1}) is useful because all of its terms (within each sum and across sums) are uncorrelated.
Furthermore, each of its terms (besides possibly $\E[H_{m_n}(s)]$) has mean zero.
The decomposition extends to $U_n$ via:
\begin{align}
    U_n & = \E[U_n] + {n \choose m_n}^{-1} \Biggl[ {n-1 \choose m_n-1} \sum_{i=1}^n h_1(Z_i) + {n-2 \choose m_n-2} \sum_{i < j} h_2(Z_i,Z_j) \nonumber \\
    & \qquad \qquad \qquad \qquad \qquad \qquad + \dots + \sum_{s \subset [n] \; : \; |s|=m_n} h_{m_n}(Z_{s_1},\dots,Z_{s_{m_n}}) \Biggr]. \label{anova-hoeffding2}
\end{align}
The H\'{a}jek ($L^2$) projection $\mathring{U}_n$ of $U_n$ consists of the first two terms in its Hoeffding/ANOVA decomposition in (\ref{anova-hoeffding2}):
\begin{align}
    \mathring{U}_n = \E[U_n] + \frac{m_n}{n} \sum_{i=1}^n h_1(Z_i). \label{hajek}
\end{align}
Often, $\mathring{U}_n$ determines the asymptotic distribution of $U_n$.
Having defined the relevant quantities, we prove the following CLT for U-statistic estimators.

\vspace{3mm}

\begin{lemma} \label{prop3}
Let $U_n$ be a U-statistic estimator of the form (\ref{ious}), with kernel function $\phi_{m_n}$ of order $m_n$, and H\'{a}jek projection $\mathring{U}_n$ as defined in (\ref{hajek}).
Suppose that
\begin{align}
    \frac{1}{n} m_n^2 \text{Var}\left( \phi_{m_n}(Z_1,\dots,Z_{m_n}) \right) = o(1). \label{rate}
\end{align}
For some $\theta_*$ and $\dot{\theta}(z)$, suppose also that
\begin{align}
    \sqrt{n}\left(\mathring{U}_n - \theta_* - \frac{1}{n} \sum_{i=1}^n \dot{\theta}(Z_i) \right) = o_{\,\P}(1). \label{equivalence}
\end{align}
Then, $U_n$ satisfies:
\begin{align}
    \sqrt{n}\left( U_n - \theta_* \right) = \frac{1}{\sqrt{n}} \sum_{i=1}^n \dot{\theta}(Z_i) + o_{\,\P}(1). \label{ious-clt}
\end{align}
\end{lemma}

\proof{Proof of Lemma \ref{prop3}.}
In light of (\ref{equivalence}), it suffices to show that $\sqrt{n}(U_n - \mathring{U}_n) = o_{\,\P}(1)$.
Following \cite{wager_etal2018}, we have the following bounds:
\begin{align}
    n \cdot \E\left[ \left( U_n - \mathring{U}_n \right)^2 \right] & = n \cdot \text{Var}\left( U_n - \mathring{U}_n \right) \nonumber \\
    & = n \cdot \sum_{j=2}^{m_n} \left( \frac{m_n (m_n-1) \dots (m_n-j+1)}{n (n-1) \dots (n-j+1)} \right)^2 {n \choose j} \text{Var}\left( h_j(Z_1,\dots,Z_j) \right) \nonumber \\
    & \le \frac{m_n (m_n-1)}{n-1} \sum_{j=2}^{m_n} {m_n \choose j} \text{Var}\left( h_j(Z_1,\dots,Z_j) \right) \nonumber \\
    & \le \frac{m_n (m_n-1)}{n-1} \text{Var}\left( H_{m_n}([m_n]) \right) \label{ineq1} \\
    & \le \frac{m_n (m_n-1)}{n-1} \text{Var}\left( \phi_{m_n}(Z_1,\dots,Z_{m_n}) \right). \label{ineq2}
\end{align}
Here, (\ref{ineq1}) follows from the terms in the decomposition (\ref{anova-hoeffding1}) all being uncorrelated, and (\ref{ineq2}) follows from (\ref{ious-kernel}) being an average over identically distributed random variables.
The desired conclusion (\ref{ious-clt}) then follows from (\ref{ineq2}) and (\ref{rate}).
\halmos
\endproof

\vspace{1mm}

\subsection{Technical Results for Theorem \ref{T5}} \label{appendix4}

\begin{lemma} \label{u-v-equivalence-equilibrium}
    In the proof of Theorem \ref{T5}, $\sqrt{n}(V_n - U_n) = o_{\, \P}(1)$, where the V-statistics $V_n$ and U-statistics $U_n$ have kernel order $O(m_n)$ with $m_n = \lfloor n^{1/2} / \log(n) \rfloor$.
\end{lemma}
\proof{Proof of Lemma \ref{u-v-equivalence-equilibrium}.}
It suffices to consider $U_n$ and $V_n$ corresponding to
\begin{align}
    S_{m_n} = \sum_{k=1}^{m_n \wedge \tau_A} (\abs{f(X_k)} + 1). \nonumber
\end{align}
We can couple the trajectories comprising $U_n$ and $V_n$ as follows.
Each trajectory of $U_n$ is driven by a sequence of driving noise variables with indices $(I_1,\dots,I_{m_n})$, consisting of a uniform random permutation of $m_n$ distinct indices drawn uniformly from $\{1,\dots,n\}$.
We construct a sequence of driving noise variables with indices $(J_1,\dots,J_{m_n})$ for a corresponding trajectory of $V_n$ as follows.
Set $J_1 = I_1$.
For $k \ge 2$, if there are no repeats among $J_1,\dots,J_{k-1}$, set $J_k = I_k$ with probability $1-(k-1)/n$.
Otherwise, choose $R$ uniformly from $\{1,\dots,k-1\}$ and set $J_k = I_R$, and denote this first repeat time by $N = k$.
For $k > N$, choose the remaining $J_k$ independently and uniformly from $\{1,\dots,n\}$.
The corresponding trajectory of $V_n$ is then driven by the sequence of driving noise variables with indices $(J_1,\dots,J_{m_n})$.

For any $i,j$, let $E_{ij} := \{N = j, R = i\}$, and note that the probability of $E_{ij}$ is at most $1/n$.
For $S_{m_n}$, denote the randomly generated trajectory of $U_n$ constructed above by $S_{m_n}^U$ and the corresponding randomly generated trajectory of $V_n$ constructed above by $S_{m_n}^V$.
(By design, they are the same until time $N$.)
Then, we have $U_n = \E^{\text{ind}}[ S_{m_n}^U \mid Z_1,\dots,Z_n ]$ and $V_n = \E^{\text{ind}}[ S_{m_n}^V \mid Z_1,\dots,Z_n ]$, where the expectations $\E^{\text{ind}}[ \, \cdot \, ]$ are taken with respect to the random indices used to construct $S_{m_n}^U$ and $S_{m_n}^V$.

The following arguments hold for $\nu = \mu$ and for $\nu = \mu_n$, a.s. for $n$ sufficiently large.
We first note that $\inf_{x \in B} P_\nu^t(x,A) \ge p$ for some fixed $p > 0$.
Thus,
\begin{align}
    p \E^\nu_x \left[\sum_{k=0}^{\tau_A - 1} \indic{X_k \in B} \right] \le \E^\nu_x \left[ \sum_{k=0}^{\tau_A - 1} P^t_\nu(X_k,A) \right] = \E^\nu_x \left[ \sum_{k=0}^{\tau_A - 1} \indic{X_{k+t} \in A} \right] \le t. \label{small-set-atom-bound}
\end{align}
For any $\ell \ge 0$, we then have
\begin{align}
    \E_x^\nu [v_2(X_{\ell \wedge \tau_A})] + b_1 \E_x^\nu \left[ \sum_{k=0}^{(\ell \wedge \tau_A) - 1} v_2^\beta(X_k) \right] & \le v_2(x) + b_2 \E_x^\nu \left[ \sum_{k=0}^{(\ell \wedge \tau_A) - 1} \indic{X_k \in B} \right] \nonumber \\
    & \le v_2(x) + b_2 t/p, \label{comparison-theorem-bound}
\end{align}
where the first inequality follows from iteratively applying (\ref{uniform2}) from the proof of Theorem \ref{T5}, and the second inequality from (\ref{small-set-atom-bound}).
From (\ref{comparison-theorem-bound}) and Jensen's inequality, we have for some constant $c_0 > 0$,
\begin{align}
    \E_x^\nu[v_2^{\beta'}(X_{\ell \wedge \tau_A})] \le c_0 v_2^{\beta'}(x). \label{crude-bound}
\end{align}
Given (\ref{uniform2}) from the proof of Theorem \ref{T5} with $\nu = \mu$, by Lemma 3.5 of \cite{jarner_etal2002}, we have for $\eta = \beta' + 1 - \beta$ and constants $c_1, c_2 > 0$,
\begin{align}
    P_\mu v_2^\eta(x) \le v_2^\eta(x) - c_1 v_2^{\beta'}(x) + c_2 \indic{x \in B}. \nonumber
\end{align}
So, by similar arguments as in (\ref{comparison-theorem-bound}), we have for any $\ell \ge 0$,
\begin{align}
    \E_x^\nu [v_2^\eta(X_{\ell \wedge \tau_A})] + c_1 \E_x^\nu \left[ \sum_{k=0}^{(\ell \wedge \tau_A) - 1} v_2^{\beta'}(X_k) \right] \le v_2^\eta(x) + c_2 t/p. \label{comparison-theorem-bound-refined}
\end{align}
Let $G_n$ denote the event that (\ref{uniform2}) from the proof of Theorem \ref{T5} and $\inf_{x \in B} P_\nu^t(x,A) \ge p$ hold, a.s. with $\nu = \mu_n$.
Note that $\P(G_n) \to 1$ as $n \to \infty$.

We then have
\begin{align}
    \E^\mu\left[ \indic{G_n} \abs{V_n - U_n} \right] & \le \E^\mu\left[ \indic{G_n} \E^{\text{ind}}\left[\abs{S_{m_n}^V - S_{m_n}^U} \bigl| \, Z_1,\dots,Z_n\right] \right] \nonumber \\
    & \le \frac{c m_n}{n} \sum_{1 \le i < j \le m_n} \E_{x_0}^\mu\left[ (L^{\beta'}(Z_i) + 1)v_2^{\beta'}(X_{j-1}) \, ; \, \tau_A \ge j \right] \label{complex-bound-u-v-equivalence}
\end{align}
for some constant $c > 0$, where $x_0 \in A$ and $L(z) := 1 \vee \sup_{x \in \mathcal{S}} v_2(r(x,z))/v_2(x)$.
To see why (\ref{complex-bound-u-v-equivalence}) holds, note that we can decompose using the events $E_{ij}$ for $1 \le i < j \le m_n$.
Recall that $\P(E_{ij}) \le 1/n$, and the terms of $S_{m_n}^V$ and $S_{m_n}^U$ cancel up to time $j-1$.
So, we only need to worry about the ``continuation'' terms starting at time $j$ for $j \le \tau_A$.
Using (\ref{crude-bound}) and the fact that $\| f \|_{v_2^{\beta'}} < \infty$, we see that on $G_n \cap E_{ij}$ and starting in state $x$, those continuation terms for $S_{m_n}^V$ can be upper bounded a.s. by
\begin{align}
    c^V m_n v_2^{\beta'}(r(x,Z_{J_i})) \le c^V m_n L^{\beta'}(Z_{J_i}) v_2^{\beta'}(x) \nonumber
\end{align}
for some $c^V > 0$.
Similarly, on $E_{ij}$ and starting in state $x$, the expectation of those continuation terms for $S_{m_n}^U$ can be upper bounded by $c^U m_n v_2^{\beta'}(x)$, for some constant $c^U > 0$.
Moreover, on the right side of (\ref{complex-bound-u-v-equivalence}), we can index the iid driving noise using $i$ instead of $J_i$, without loss of generality.

Then, for some constants $c',\widetilde{c} > 0$, the right side of (\ref{complex-bound-u-v-equivalence}) can be upper bounded via:
\begin{align}
    (\ref{complex-bound-u-v-equivalence}) & \le \frac{c' m_n}{n} \sum_{i=1}^\infty \E_{x_0}^\mu[ L^{\beta'}(Z_i) v_2^\eta(X_i) \, ; \, \tau_A > i] \label{complex-bound-u-v-equivalence-0} \\
    & \le \frac{c' m_n}{n} \sum_{i=1}^\infty \E_{x_0}^\mu[ L^{\beta' + \eta}(Z_i) v_2^\eta(X_{i-1}) \, ; \, \tau_A \ge i] \label{complex-bound-u-v-equivalence-1} \\
    & \le \frac{\widetilde{c} m_n}{n} \mu(L^{\beta' + \eta}) v_2(x_0). \label{complex-bound-u-v-equivalence-2}
\end{align}
In the above, we use (\ref{comparison-theorem-bound-refined}) to obtain (\ref{complex-bound-u-v-equivalence-0}), we use the definition of $L$ to obtain (\ref{complex-bound-u-v-equivalence-1}), and we use (\ref{comparison-theorem-bound}) together with $v_2^\eta \le v_2^\beta$ to obtain (\ref{complex-bound-u-v-equivalence-2}).
(We have $v_2^\eta \le v_2^\beta$ because $\eta \le \beta$, which follows from $\eta = \beta' + 1 - \beta$ and $\beta' \le 2 \beta - 1$.)
By \hyperref[C2]{C2}, $\mu(L^{\beta' + \eta}) < \infty$, and so the right side of (\ref{complex-bound-u-v-equivalence-2}) is $O(1/(\log(n)\sqrt{n}))$.
Finally, by Markov's inequality, for any $\epsilon > 0$, as $n \to \infty$,
\begin{align}
    \P(\sqrt{n} \abs{V_n - U_n} > \epsilon) \le \P(G_n^c) + \widetilde{c}/(\epsilon \log(n)) \to 0. \nonumber
\end{align}
\halmos
\endproof

\vspace{3mm}

\begin{lemma} \label{P0}
For a positive Harris chain with an accessible strong atom $A$, the influence function $\dot{\psi}_\mu$ in (\ref{ifee}) (associated with the estimation of equilibrium expectations) has the representation:
\begin{align}
\dot{\psi}_\mu(z) = \frac{1}{\E_A[S^{(2)}]^2} \left(\sum_{j=1}^\infty \Bigl( \E_A[S^{(1)}(j,z)] - \E_A[S^{(1)}] \Bigr) \E_A[S^{(2)}] - \sum_{j=1}^\infty \Bigl( \E_A[S^{(2)}(j,z)] - \E_A[S^{(2)}] \Bigr) \E_A[S^{(1)}] \right), \nonumber
\end{align}
where $S^{(1)}$, $S^{(1)}(j,z)$, $S^{(2)}$, $S^{(2)}(j,z)$ are as defined in (\ref{kernel1})-(\ref{kernel6}) in the proof of Theorem \ref{T5}.
(Note that $S^{(2)} = \tau_A$, where $\tau_A = \inf\{k \ge 1 : X_k \in A\}$ is the first return time to $A$.)
\end{lemma}

\proof{Proof of Lemma \ref{P0}.}
From \cite{glynn_etal1996}, we know that when there is an accessible atom $A$, a solution $\hat{f}$ to the Poisson equation is given by
\begin{align}
\hat{f}(x) = \E_x\left[ \sum_{i=0}^{\sigma_A} (f(X_i) - \pi f) \right], \nonumber
\end{align}
where $\sigma_A$ is the first hitting time of the $A$.
Denote $\mathcal{F}_k := \sigma(X_0,\dots,X_k)$.
Using the representation of equilibrium expectations as a ratio of regenerative cycles defined by successive visits to $A$, we have the following.
\begin{align}
\dot{\psi}(z) 
& = \frac{\E_A[\sum_{i=0}^{\tau_A - 1} \E_{r(X_i,z)}[\sum_{j=0}^{\sigma_A} (f(X_j) - \pi f)]]}{\E_A[\tau_A]} - \frac{\E_A[\sum_{i=0}^{\tau_A - 1} \E_{X_{i+1}}[\sum_{j=0}^{\sigma_A} (f(X_j) - \pi f)]]}{\E_A[\tau_A]} \nonumber \\
& = \frac{\sum_{i=0}^\infty \E_A[ \E_{r(X_i,z)}[\sum_{j=0}^{\sigma_A} f(X_j)] - \E_{X_{i+1}}[\sum_{j=0}^{\sigma_A} f(X_j)] \; ; \; \tau_A > i]}{\E_A[\tau_A]} \nonumber \\
& \qquad - \frac{\sum_{i=0}^\infty\E_A[ \E_{r(X_i,z)}[\sigma_A] - \E_{X_{i+1}}[\sigma_A] \; ; \; \tau_A > i]}{\E_A[\tau_A]} \cdot \pi f \nonumber \\
& = \frac{\sum_{i=0}^\infty \E_A[ \E_A[S^{(1)}(i+1,z) - \sum_{j=0}^i f(X_j) \mid \mathcal{F}_i ] - \E_A[ S^{(1)} - \sum_{j=0}^i f(X_j) \mid \mathcal{F}_i ] \; ; \; \tau_A > i]}{\E_A[\tau_A]} \nonumber \\
& \qquad - \frac{\sum_{i=0}^\infty\E_A[ \E_A[ S^{(2)}(i+1,z) - (i+1) \mid \mathcal{F}_i ] - \E_A[ S^{(2)} - (i+1) \mid \mathcal{F}_i ] \; ; \; \tau_A > i]}{\E_A[\tau_A]} \cdot \pi f \nonumber \\
& = \frac{\sum_{i=0}^\infty \E_A[ S^{(1)}(i+1,z) - S^{(1)} \; ; \; \tau_A > i]}{\E_A[\tau_A]} - \frac{\sum_{i=0}^\infty \E_A[ S^{(2)}(i+1,z) - S^{(2)} \; ; \; \tau_A > i]}{\E_A[\tau_A]} \cdot \pi f \nonumber
\end{align}
Finally, using the fact that $S^{(1)}(i+1,z) = S^{(1)}$ and $S^{(2)}(i+1,z) = S^{(2)}$ on the event $\tau_A \le i$, and $\pi f = \E_A[S^{(1)}]/\E_A[S^{(2)}]$, we have
\begin{align}
\dot{\psi}(z) = \frac{\sum_{i=1}^\infty (\E_A[S^{(1)}(i,z)] - \E_A[S^{(1)}])}{\E_A[S^{(2)}]} - \frac{\sum_{i=1}^\infty (\E_A[S^{(2)}(i,z)] - \E_A[S^{(2)}])}{\E_A[S^{(2)}]} \cdot \frac{\E_A[S^{(1)}]}{\E_A[S^{(2)}]}, \nonumber
\end{align}
and the desired expression follows.
\halmos
\endproof

\vspace{1mm}

\subsection{Technical Results for Theorem \ref{T8}} \label{appendix-contractive}

\begin{lemma} \label{u-v-equivalence-contractive}
    In the proof of Theorem \ref{T8}, $\sqrt{n}(V_n - U_n) = o_{\, \P}(1)$, where the V-statistics $V_n$ and U-statistics $U_n$ have kernel order $O(m_n)$ with $m_n = \lfloor n^{1/3} / \log(n) \rfloor$.
\end{lemma}
\proof{Proof of Lemma \ref{u-v-equivalence-contractive}.}
As shorthand, denote $g_k^n(x) := (P_{\mu_n}^{m_n-k} f)(x)$.
As in the proof of Lemma \ref{u-v-equivalence-equilibrium}, let $(I_1,\dots,I_{m_n})$ be a uniform random permutation of $m_n$ distinct indices drawn uniformly from $\{1,\dots,n\}$.
Define $X_0^I = x_0$ and $X_k^I = r(X_{k-1}^I,Z_{I_k})$ for $k = 1,\dots,m_n$.
Define
\begin{align}
    H_k := \E^{\text{ind}}\left[ g_k^n(X_k^I) \mid Z_1, \dots, Z_n \right], \nonumber
\end{align}
where the expectation $\E^{\text{ind}}[ \, \cdot \, ]$ is only taken over the randomness of the indices $(I_1,\dots,I_{m_n})$, which affects $X_k^I$.
(The function $g_k^n(\cdot)$ is unaffected, conditional on $Z_1,\dots,Z_n$.)
Then, note that $V_n = H_0$ and $U_n = H_{m_n}$, with
\begin{align}
    V_n - U_n = \sum_{k=1}^{m_n} (H_{k-1} - H_k). \label{telescope-bound-1}
\end{align}
Moreover,
\begin{align}
    H_{k-1} - H_k = \frac{1}{n} \sum_{j=1}^{k-1} \E^{\text{ind}}\left[ g_k^n(r(X_{k-1}^I,Z_{I_j})) - g_k^n(r(X_{k-1}^I,Z_{I_k})) \mid Z_1,\dots,Z_n \right]. \label{telescope-bound-2}
\end{align}

Note that \hyperref[D8]{D8} implies that $v_0^2(x) \le c_0 v_1(x)$ for some constant $c_0 > 0$.
Iterating the drift provided by \hyperref[D8]{D8} for $\nu = \mu$, we obtain for some constant $c_1 > 0$ and all $k \ge 1$:
\begin{align}
    P_\mu^k v_1(x_0) \le v_1(x_0) + k c_1. \label{iterated_condition_D8}
\end{align}
Also, define 
\begin{align}
    A(z) & := \sup_{x \in \mathcal{S} : v_0^2(x) > b} \frac{v_1(r(x,Z)) - v_1(x)}{v_0^2(x)} \nonumber \\
    B(z) & := \sup_{x \in \mathcal{S} : v_0^2(x) \le b} v_1(r(x,Z)). \nonumber
\end{align}
Then, when $v_0^2(x) > b$, we have
\begin{align}
    v_1(r(x,z)) \le v_1(x) + A_+(z) v_0^2(x) \le (1 + c_0 A_+(z)) v_1(x). \nonumber
\end{align}
When $v_0^2(x) \le b$, we have $v_1(r(x,z)) \le B(z) \le B(z) v_1(x)$.
So, together we have
\begin{align}
    v_1(r(x,z)) \le L(z) v_1(x), \label{v_1_L_bound}
\end{align}
where $L(z) := 1 + c_0 A_+(z) + B(z)$ and $\mu L < \infty$.
Then, for some constant $c_2 > 0$, we have
\begin{align}
    \E^\mu_{x_0}[ v_0(r(X_{k-1},Z_i))] & \le \sqrt{c_0} \,\, \E^\mu_{x_0}[\sqrt{L(Z_i)} \sqrt{v_1(X_{k-1})}] \nonumber \\
    & \le \sqrt{c_0 (\mu L) \E^\mu_{x_0}[v_1(X_{k-1})]} \nonumber \\ 
    & \le \sqrt{c_0 (\mu L) (v_1(x_0) + (k-1) c_1)} \nonumber \\
    & \le c_2 \sqrt{k}, \label{square-root-time-bound}
\end{align}
where the first inequality follows from (\ref{v_1_L_bound}), the second from Cauchy-Schwarz, and the third from (\ref{iterated_condition_D8}).
Here, the expectation $\E^\mu_{x_0}[ \, \cdot \, ]$ is taken over the driving noise that $X_{k-1}$ depends on and also $Z_i$, with $Z_i$ possibly being a driving noise contributing to $X_{k-1}$.

Let $\eta \in (\mu \kappa, 1)$, $G_n := \{ \mu_n \kappa \le \eta \}$, and $\|f\|_{\text{Lip}} = \|f\|_{\text{Lip}(\mathcal{S},\widetilde{d})}$ be the Lipschitz constant of $f$.
Note that $\P(G_n) \to 1$ as $n \to \infty$.
We then have
\begin{align}
    \E^\mu\left[ \indic{G_n} \abs{V_n - U_n} \right] & \le \frac{1}{n} \sum_{k=1}^{m_n} \sum_{j=1}^{k-1} \E^\mu\left[ \indic{G_n} \E^{\text{ind}}\left[ \abs{g_k^n(r(X_{k-1}^I,Z_{I_j})) - g_k^n(r(X_{k-1}^I,Z_{I_k}))} \mid Z_1,\dots,Z_n \right] \right] \label{telescope-bound-3} \\
    & \le \|f\|_{\text{Lip}} \frac{1}{n} \sum_{k=1}^{m_n} \eta^{m_n - k} \sum_{j=1}^{k-1} \E^\mu\left[ \widetilde{d}(r(X_{k-1}^I,Z_{I_j}),r(X_{k-1}^I,Z_{I_k})) \right] \label{telescope-bound-4} \\
    & \le \|f\|_{\text{Lip}} \frac{1}{n} \sum_{k=1}^{m_n} \eta^{m_n - k} \sum_{j=1}^{k-1} \E^\mu\left[ v_0(r(X_{k-1}^I,Z_{I_j})) + v_0(r(X_{k-1}^I,Z_{I_k})) \right] \label{telescope-bound-5} \\
    & \le \frac{c_2 \|f\|_{\text{Lip}}}{1-\eta} \frac{m_n^{3/2}}{n}. \label{telescope-bound-6}
\end{align}
Here, (\ref{telescope-bound-3}) follows from (\ref{telescope-bound-1}) and (\ref{telescope-bound-2}), (\ref{telescope-bound-4}) follows from \hyperref[D6]{D6}, (\ref{telescope-bound-5}) follows from the fact that $\widetilde{d}(x,y) \le v_0(x) + v_0(y)$, and (\ref{telescope-bound-6}) follows from (\ref{square-root-time-bound}) and upper-bounding $k$ by $m_n$.

Finally, by Markov's inequality, we have for any $\epsilon > 0$, as $n \to \infty$,
\begin{align}
    \P(\sqrt{n}\abs{V_n - U_n} > \epsilon) \le \P(G_n^c) + \frac{c_2 \|f\|_{\text{Lip}}}{\epsilon(1-\eta)} \frac{m_n^{3/2}}{\sqrt{n}} = o(1). \nonumber
\end{align}
\halmos
\endproof

\vspace{1mm}

\subsection{Technical Results for Theorem \ref{T6}} \label{appendix5}

\begin{lemma} \label{u-v-equivalence-non-equilibrium}
    In the proof of Theorem \ref{T6}, $\sqrt{n}(V_n - U_n) = o_{\, \P}(1)$, where the V-statistics $V_n$ and U-statistics $U_n$ have kernel order $O(m_n)$ with $m_n = \lfloor n^{1/2} / \log(n) \rfloor$.
\end{lemma}
\proof{Proof of Lemma \ref{u-v-equivalence-non-equilibrium}.}
The proof is very similar to that of Lemma \ref{u-v-equivalence-equilibrium}.
We highlight the differences below.

It suffices to consider $U_n$ and $V_n$ corresponding to 
\begin{align}
 S_{m_n} = \sum_{k=0}^{m_n \wedge T} e^{-\sum_{j=0}^{k-1} \alpha(X_j)} \abs{f(X_k)}, \nonumber   
\end{align}
with $X_0 = x_0$.
For $U_n$ and $V_n$, we use an analogous coupling setup as in the proof of Lemma \ref{u-v-equivalence-equilibrium}, with $E_{ij}$ defined in the same way and $\P(E_{ij}) \le 1/n$ for any $1 \le i < j \le m_n$.
As in the proof of Lemma \ref{u-v-equivalence-equilibrium}, for $S_{m_n}$, denote the randomly generated trajectory of $U_n$ by $S_{m_n}^U$ and the corresponding randomly generated trajectory of $V_n$ by $S_{m_n}^V$.
Recall that on $E_{ij}$, the terms of $S_{m_n}^V$ and $S_{m_n}^U$ cancel up to time $j-1$. 

Instead of (\ref{uniform2}) from the proof of Theorem \ref{T5}, we use (\ref{uniform3}) and (\ref{uniform5}) from the proof of Theorem \ref{T6}.
Also, instead of Lemma 3.5 of \cite{jarner_etal2002}, we use Lemma \ref{L2} below.
The following arguments hold for $\nu = \mu$ and for $\nu = \mu_n$, a.s. for $n$ sufficiently large.
From (\ref{uniform3}), we have for $x \in C$,
\begin{align}
    K_\nu v_2^{\beta'}(x) \le v_2^{\beta'}(x). \label{non-equilibrium-non-expansive}
\end{align}
Additionally, from Lemma \ref{L2} and (\ref{uniform3}) from the proof of Theorem \ref{T6}, there exists a constant $b > 0$ such that for $x \in C$ and $\eta = \beta' + 1 - \beta$,
\begin{align}
    \sum_{j=0}^\infty K^j_\nu v_2^{\beta'}(x) & \le b v_2^\eta(x). \label{non-equilibrium-potential-bound-1}
\end{align}
Then, from Lemma \ref{P1} (with $\gamma = 1$), using the fact that $\eta \le \beta$ and so $v_2^\eta \le v_2^\beta$, there exists a constant $b' > 0$ such that for $x \in C$,
\begin{align}
    \sum_{j=0}^\infty K^j_\nu v_2^\eta(x) & \le b' v_2(x). \label{non-equilibrium-potential-bound-2}
\end{align}

Define the following quantities:
\begin{align}
    Q^\nu_\ell(x) & = \sum_{j=0}^{\ell - 1} K_\nu^j (\abs{f} + \widetilde{K}_\nu \abs{f})(x) + K_\nu^\ell \abs{f}(x) \nonumber \\
    L(z) & = 1 \vee \sup_{x \in C} K_{\delta_z} v_2(x)/v_2(x) \nonumber \\
    \widetilde{L}(z) & = \sup_{x \in C} \widetilde{K}_{\delta_z} \abs{f}(x)/v_2^{\beta'}(x) \nonumber \\
    W_k & = e^{-\sum_{j=0}^{k-1} \alpha(X_j)}. \nonumber
\end{align}
We will always set $X_0 = x_0$.
Also, let $G_n$ denote the event that (\ref{uniform3}) and (\ref{uniform5}) from the proof of Theorem \ref{T6} hold, a.s. with $\nu = \mu_n$.
Note that $G_n$ implies $\max_{1 \le i \le n} \widetilde{L}(Z_i) \le b_2 n$, and that $\P(G_n) \to 1$ as $n \to \infty$.

We then have
\begin{align}
    & \E^\mu\left[ \indic{G_n} \abs{V_n - U_n} \right] \nonumber \\
    & \le \E^\mu\left[ \indic{G_n} \E^{\text{ind}}\left[\abs{S_{m_n}^V - S_{m_n}^U} \bigl| \, Z_1,\dots,Z_n\right] \right] \nonumber \\
    & \le \frac{c}{n} \sum_{1 \le i < j \le m_n} \E_{x_0}^\mu\left[ W_{j-1} v_2^{\beta'}(X_{j-1}) \left( m_n L^{\beta'}(Z_i) + \widetilde{L}(Z_i) \indic{\widetilde{L}(Z_i) \le b_2 n} \right) ; \, T \ge j \right] \label{complex-bound-u-v-equivalence-ne}
\end{align}
for some constant $c > 0$.
To see why (\ref{complex-bound-u-v-equivalence-ne}) holds, note that we can decompose using the events $E_{ij}$ for $1 \le i < j \le m_n$.
Recall that $\P(E_{ij}) \le 1/n$, and the terms of $S_{m_n}^V$ and $S_{m_n}^U$ cancel up to time $j-1$.
So, we only need to worry about the ``continuation'' terms starting at time $j$ for $j \le T$.
Using (\ref{uniform5}), (\ref{non-equilibrium-non-expansive}) and the fact that $\| f \|_{v_2^{\beta'}} < \infty$, on $G_n \cap E_{ij}$ and starting in state $x$, the continuation terms (neglecting discounting) for $S_{m_n}^V$ can be upper bounded a.s. by 
\begin{align}
    \widetilde{K}_{\delta_z} \abs{f}(x) + K_{\delta_z} Q_{m_n - j}^{\mu_n}(x) \le ( c^V m_n L^{\beta'}(z) + \widetilde{L}(z) ) v_2^{\beta'}(x), \nonumber
\end{align} 
with $z = Z_{J_i}$ and for some $c^V > 0$.
Similarly, on $E_{ij}$ and starting in state $x$, the expectation of those continuation terms (neglecting discounting) for $S_{m_n}^U$ can be upper bounded by $c^U m_n v_2^{\beta'}(x)$, for some constant $c^U > 0$.
Moreover, on the right side of (\ref{complex-bound-u-v-equivalence-ne}), we can index the iid driving noise using $i$ instead of $J_i$, without loss of generality.

Then, for some constants $c',\widetilde{c} > 0$, the right side of (\ref{complex-bound-u-v-equivalence-ne}) can be upper bounded via:
\begin{align}
    (\ref{complex-bound-u-v-equivalence-ne}) & \le \frac{c'}{n} \sum_{i=1}^{m_n} \E_{x_0}^\mu\left[ W_i v_2^\eta(X_i) \left( m_n L^{\beta'}(Z_i) + \widetilde{L}(Z_i) \indic{\widetilde{L}(Z_i) \le b_2 n} \right) ; \, T > i \right] \label{complex-bound-u-v-equivalence-ne-0} \\
    & \le \frac{c'}{n} \sum_{i=1}^{m_n} \E_{x_0}^\mu\left[ W_{i-1} v_2^\eta(X_{i-1}) \left( m_n L^{\beta' + \eta}(Z_i) + L^\eta(Z_i) \widetilde{L}(Z_i) \indic{\widetilde{L}(Z_i) \le b_2 n} \right) ; \, T \ge i \right] \label{complex-bound-u-v-equivalence-ne-1} \\
    & = \frac{c'}{n} \sum_{i=1}^{m_n} \E_{x_0}^\mu\left[ W_{i-1} v_2^\eta(X_{i-1}) \, ; \, T \ge i \right] \left( m_n \E^\mu\left[ L^{\beta' + \eta}(Z) \right] + \E^\mu\left[ L^\eta(Z) \widetilde{L}(Z) \indic{\widetilde{L}(Z) \le b_2 n} \right] \right)  \label{complex-bound-u-v-equivalence-ne-2} \\
    & \le \frac{\widetilde{c}}{n} v_2(x_0) \left( m_n \E^\mu\left[ L^{\beta' + \eta}(Z) \right] + \E^\mu\left[ L^\eta(Z) \widetilde{L}(Z) \indic{\widetilde{L}(Z) \le b_2 n} \right] \right).  \label{complex-bound-u-v-equivalence-ne-3}
\end{align}
In the above, we sum over $j$ and use (\ref{non-equilibrium-potential-bound-1}) to obtain (\ref{complex-bound-u-v-equivalence-ne-0}).
We then use the definition of $L$ and the fact that
\begin{align}
    W_i v_2^\eta(X_i) \indic{T > i} \le W_{i-1} L^\eta(Z_i) v_2^\eta(X_{i-1}) \indic{T \ge i} \nonumber
\end{align}
to obtain (\ref{complex-bound-u-v-equivalence-ne-1}).
The expectations can be separated in (\ref{complex-bound-u-v-equivalence-ne-2}) because $Z_i$ is independent of $X_{i-1}$ and the event $\{T \ge i\}$ (which are both determined by the driving noise $Z_1,\dots,Z_{i-1}$).
To obtain (\ref{complex-bound-u-v-equivalence-ne-3}), we sum over $i$ and use (\ref{non-equilibrium-potential-bound-2}).

In (\ref{complex-bound-u-v-equivalence-ne-3}), $\E^\mu [ L^{\beta' + \eta}(Z) ] < \infty$ because of \hyperref[F2]{F2}, and by Cauchy-Schwarz,
\begin{align}
    \E^\mu\left[ L^\eta(Z) \widetilde{L}(Z) \indic{\widetilde{L}(Z) \le b_2 n} \right] \le \E^\mu\left[ L^{2\eta}(Z) \right]^{1/2} \E^\mu\left[ \widetilde{L}^2(Z) \indic{\widetilde{L}(Z) \le b_2 n} \right]^{1/2}. \label{complex-bound-u-v-equivalence-ne-4}
\end{align}
In (\ref{complex-bound-u-v-equivalence-ne-4}), $\E^\mu\left[ L^{2\eta}(Z) \right] < \infty$ because of \hyperref[F2]{F2}, and $\E^\mu\left[ \widetilde{L}^2(Z) \indic{\widetilde{L}(Z) \le b_2 n} \right]^{1/2} = o(\sqrt{n})$ using \hyperref[F1]{F1} and the Dominated Convergence Theorem.
Therefore, by Markov's inequality, we have for any $\epsilon > 0$, as $n \to \infty$,
\begin{align}
    \P(\sqrt{n} \abs{V_n - U_n} > \epsilon) \le \P(G_n^c) + O(1/\log(n)) + o(1) = o(1). \nonumber
\end{align}
\halmos
\endproof

\vspace{3mm}

Below, we provide technical lemmas for the development of Theorem \ref{T6}.
The proofs of Lemma \ref{P1}, Lemma \ref{P2} and Lemma \ref{L2} below are straightforward adaptations of the proofs of Theorem 3.6, Theorem 3.2 and Lemma 3.5, respectively, of \cite{jarner_etal2002}; we thus omit the proofs.
Parallel to the dependence structure in \cite{jarner_etal2002}, Lemma \ref{P1} depends on Lemma \ref{P2} and Lemma \ref{L2}.
For these results, $K(x,dy) := e^{-\alpha(x)} P(x,dy)$ is a positive kernel on $C \subset \mathcal{S}$ with $\alpha : \mathcal{S} \to [0,\infty)$.

\vspace{3mm}

\begin{lemma} \label{P1}
Suppose there exists a function $v : \mathcal{S} \to [1,\infty)$ and constants $b \in (0,1)$ and $c > 0$ such that for all $x \in C$,
\begin{align}
K v(x) \le v(x) - c v^b(x). \nonumber
\end{align}
Then, for each $\gamma \ge 0$ such that $1+ \gamma \le (1-b)^{-1}$, there is a constant $c_\gamma > 0$ such that for all $x \in C$,
\begin{align}
\sum_{j=0}^{\infty} (j+1)^\gamma K^j v^{1-(1+\gamma)(1-b)}(x) \le c_\gamma v(x). \nonumber
\end{align}
\end{lemma}

\vspace{3mm}

\begin{lemma} \label{P2}
Suppose there exist functions $v_i : \mathcal{S} \to [1,\infty)$ for $i=0,\dots,\ell$ and constants $c_1,\dots,c_\ell > 0$ such that for all $x \in C$,
\begin{align}
Kv_{i-1}(x) \le v_{i-1}(x) - c_i v_i(x), \qquad i = 1,\dots,\ell. \nonumber
\end{align}
Then, for each $i=1,\dots,\ell$, there exists a constant $\widetilde{c}_i > 0$ such that for all $x \in C$,
\begin{align}
\sum_{j=0}^{\infty} (j+1)^{i-1} K^j v_i(x) \le \widetilde{c}_i v_0(x). \nonumber
\end{align}
\end{lemma}

\vspace{3mm}

\begin{lemma} \label{L2}
Suppose there exists a function $v : \mathcal{S} \to [1,\infty)$ and constants $b \in (0,1)$ and $c > 0$ such that for all $x \in C$,
\begin{align*}
K v(x) \le v(x) - c v^b(x).
\end{align*}
Then, for every $q \in (0,1]$, there is a constant $\widetilde{c} > 0$ such that for all $x \in C$,
\begin{align*}
Kv^q(x) \le v^q(x) - \widetilde{c} v^{b + q - 1}(x).
\end{align*}
\end{lemma}

\vspace{1mm}

\section{Plug-in Estimators of Asymptotic Variance} \label{appendix18}

In this appendix section, we establish consistency of plug-in estimators $\mu_n \dot{\psi}_{\mu_n}^2$ of asymptotic variance $\mu \dot{\psi}_\mu^2$ in Proposition \ref{prop1}, Proposition \ref{prop0}, and Proposition \ref{prop2}.
In each of these cases, we use the decomposition:
\begin{align}
    \mu_n \dot{\psi}_{\mu_n}^2 - \mu \dot{\psi}_\mu^2 = (\mu_n \dot{\psi}_{\mu_n}^2 - V_n^\ell) + (V_n^\ell - U_n^\ell) + (U_n^\ell - \theta^\ell) + (\theta^\ell - \mu \dot{\psi}_\mu^2). \label{plug-in_asymptotic_variance_decomposition}
\end{align}
Here, $U_n^\ell$ and $V_n^\ell$ are U- and V-statistics with kernel order $\ell$, constructed from $n$ iid driving noise samples.
The $V_n^\ell$ are V-statistics constructed explicitly for Proposition \ref{prop1} in Appendix \ref{v-statistic_prop1}, Proposition \ref{prop0} in Appendix \ref{v-statistic_prop0}, and for Proposition \ref{prop2} in Appendix \ref{v-statistic_prop2}.
The $U_n^\ell$ are defined to be the U-statistics directly corresponding to the V-statistics $V_n^\ell$.
In each of these settings, $\ell$ is equal to $4m + 2$ or $4m + 4$ for positive integers $m$.
Note that $V_n^\ell$ is a ``truncated'' version of the plug-in estimator $\mu_n \dot{\psi}_{\mu_n}^2$, as described in the appendix sections listed above.
In the exact same way, $\theta^\ell$ is the ``truncated'' version of the asymptotic variance $\mu \dot{\psi}_{\mu}^2$; $\theta^\ell$ is the population version of $V_n^\ell$ with $\mu_n$ replaced by $\mu$ everywhere.
In the setting of Proposition \ref{prop1}, the $U_n^\ell$ and $V_n^\ell$ involve $\pi_{\mu_n} f$ terms, which can be treated as multiplicative factors, as described in Appendix \ref{v-statistic_prop1}.
Correspondingly, in the setting of Proposition \ref{prop1}, the $\theta^\ell$ involve $\pi_\mu f$ terms.

In the appendix sections listed above for each of the settings, we show that there exists a monotone decreasing function $h : (0,\infty) \to (0,\infty)$ satisfying $h(y) \downarrow 0$ as $y \uparrow \infty$, such that
\begin{align}
    \abs{\mu_n \dot{\psi}_{\mu_n}^2 - V_n^\ell} \le h(\ell) \label{first_term_plugin_variance}
\end{align}
a.s. for $n$ sufficiently large.
The same arguments with $\mu$ in the place of $\mu_n$ establish that
\begin{align}
    \abs{\theta^\ell - \mu \dot{\psi}_\mu^2} \le h(\ell). \label{fourth_term_plugin_variance}
\end{align}
We also have as $n \to \infty$,
\begin{align}
    V_n^\ell - U_n^\ell = o_{\,\P}(1), \label{second_term_plugin_variance}
\end{align}
which can be established using the approaches of Lemmas \ref{u-v-equivalence-equilibrium}, \ref{u-v-equivalence-contractive} and \ref{u-v-equivalence-non-equilibrium}.
By Theorem A from Chapter 5.4 of \cite{serfling_1980} and the fact that $\pi_{\mu_n}f \overset{\P}{\to} \pi_\mu f$, we have as $n \to \infty$,
\begin{align}
    U_n^\ell \overset{\P}{\to} \theta^\ell. \label{third_term_plugin_variance}
\end{align}
For both (\ref{second_term_plugin_variance}) and (\ref{third_term_plugin_variance}), the first moment condition required for the cited results from \cite{serfling_1980} is evident in the appendix sections listed above for each of the settings.
Combining (\ref{first_term_plugin_variance}), (\ref{fourth_term_plugin_variance}), (\ref{second_term_plugin_variance}) and (\ref{third_term_plugin_variance}) together in (\ref{plug-in_asymptotic_variance_decomposition}), we have for some constant $c > 0$,
\begin{align}
    \lim_{n \to \infty} \P^\mu\left( \abs{\mu_n \dot{\psi}_{\mu_n}^2 - \mu \dot{\psi}_\mu^2} > c h(\ell) \right) = 0, \nonumber
\end{align}
and because $\ell$ can be taken to be arbitrarily large, we obtain the desired result:
\begin{align}
    \mu_n \dot{\psi}_{\mu_n}^2 \overset{\P}{\to} \mu \dot{\psi}_\mu^2. \nonumber
\end{align}

\subsection{Verification for Proposition \ref{prop1}} \label{v-statistic_prop1}

Here, we verify (\ref{first_term_plugin_variance}) for Proposition \ref{prop1}.
Fix some $x_0 \in A$.
In the current proof, without loss of generality, we can use any fixed $x_0 \in A$ as the starting state.
Define
\begin{align}
    V_n^{(1)} & = \frac{1}{n} \sum_{i=1}^n \E_{x_0}^{\mu_n} \left[ \sum_{j=0}^{m \wedge (\tau_A - 1)} \E_{r(X_j,Z_i)}^{\mu_n}\left[ \sum_{k=0}^{m \wedge \sigma_A} (f(X_k') - \pi_{\mu_n} f) \right] \right]^2 \label{vn1} \\
    V_n^{(2)} & = \E_{x_0}^{\mu_n} \left[ \sum_{j=0}^{m \wedge (\tau_A - 1)} \frac{1}{n} \sum_{i=1}^n \E_{r(X_j,Z_i)}^{\mu_n}\left[ \sum_{k=0}^{m \wedge \sigma_A} (f(X_k') - \pi_{\mu_n} f) \right] \right]^2, \label{vn2}
\end{align}
where $\tau_A = \inf\{k \ge 1 : X_k \in A\}$ and $\sigma_A = \inf\{k \ge 0 : X_k' \in A\}$.
Defining $V_n^{4m+2} := V_n^{(1)} - V_n^{(2)}$, we see that $V_n^{4m+2}$ is a V-statistic approximation to $\mu \dot{\psi}_\mu^2 \cdot \E_{x_0}[\tau_A]^2$ with kernel order $4m + 2$, and with certain components multiplied by $\pi_{\mu_n} f$ or $(\pi_{\mu_n} f)^2$.
It is straightforward to handle $\E_{x_0}^{\mu_n}[\tau_A]$ by the same techniques we discuss here, so we only focus on $\mu_n \dot{\psi}_{\mu_n}^2 \cdot \E_{x_0}^{\mu_n}[\tau_A]^2$.

We can treat $\pi_{\mu_n} f$ in $V_n^{(1)}$ and $V_n^{(2)}$ as a separate sequence of multiplicative factors that are not part of the V-statistic kernel function.
Indeed, to bound the tails beyond $m$ of the inner and outer sums in (\ref{vn1}) and (\ref{vn2}), it suffices to work with $\abs{f(X_k')} + 1$ in place of $f(X_k') - \pi_{\mu_n} f$.
This is due to the fact that
\begin{align}
    \abs{f(X_k') - \pi_{\mu_n} f} \le (\abs{\pi_{\mu_n} f} + 1) (\abs{f(X_k')} + 1), \nonumber
\end{align}
and we can upper bound $\abs{\pi_{\mu_n} f}$ a.s. for $n$ sufficiently large using, e.g., (\ref{jarner-roberts-main-bound}) from the proof of Theorem \ref{T5}.

Our goal here is to provide an upper bound, depending on $m$, on the absolute difference between $V_n^{4m+2}$ and $\mu_n \dot{\psi}_{\mu_n}^2 \cdot \E_{x_0}^{\mu_n}[\tau_A]^2$ that is valid a.s. for $n$ sufficiently large.
We perform the analysis for $V_n^{(1)}$ in (\ref{vn1}), omitting the analysis for $V_n^{(2)}$ in (\ref{vn2}) as it is similar.
With $\beta$ and $\beta'$ from Theorem \ref{T5}, here we focus on the (polynomial rate) case with $\beta < 1$. 
The analysis of the (geometric rate) case with $\beta' = \beta = 1$, which we omit here, is straightforward to handle.

We first establish some useful bounds.
Let $\eta = \beta' + 1 - \beta$.
Define
\begin{align}
    L(z) := \sup_{x \in \mathcal{S}} \frac{v_2(r(x,z))}{v_2(x)}, \nonumber
\end{align}
and note that $L(z) \ge 1$ for all $z$.
Using \hyperref[C1]{C1} from Theorem \ref{T5}, there exist constants $b_0, b_1 > 0$ such that a.s. for $n$ sufficiently large, uniformly for all $x \in \mathcal{S}$,
\begin{align}
    P_{\mu_n} v_2(x) \le v_2(x) - b_0 v_2^\beta(x) + b_1 \indic{x \in B}. \label{asymptotic_variance_atomic_01}
\end{align}
Then, using (\ref{asymptotic_variance_atomic_01}) and Lemma 3.5 of \cite{jarner_etal2002}, there exist constants $b_2,b_3 > 0$ such that a.s. for $n$ sufficiently large, uniformly for all $x \in \mathcal{S}$,
\begin{align}
    P_{\mu_n} v_2^\beta(x) \le v_2^\beta(x) - b_2 v_2^{2 \beta - 1}(x) + b_3 \indic{x \in B}. \label{asymptotic_variance_atomic_1}
\end{align}
Set $\delta = ((\beta - \beta')/(1 - \beta)) - 1 > 0$, and note that $1 < 1 + \delta < \beta/(1-\beta)$ and $\beta - (1+\delta)(1-\beta) = \beta'$.
So, using (\ref{asymptotic_variance_atomic_1}) and Theorem 3.6 and Equation 37 of \cite{jarner_etal2002}, noting that $v_2 \ge 1$ is bounded on $A$, there exists a constant $c_0 > 0$ such that a.s. for $n$ sufficiently large, uniformly for all $x \in \mathcal{S}$,
\begin{align}
    \E_{x}^{\mu_n}\left[ \sum_{k=0}^{\sigma_A} (k+1)^\delta v_2^{\beta'}(X_k') \right] \le c_0 v_2^\beta(x). \nonumber
\end{align}
Therefore, because $\| f \|_{v_2^{\beta'}} < \infty$, we have
\begin{align}
    \E_{x}^{\mu_n}\left[ \sum_{k=m}^{\sigma_A} (\abs{f(X_k')} + 1) \; ; \; \sigma_A \ge m \right] \le \frac{c_0}{(m+1)^{\delta}} v_2^\beta(x). \label{asymptotic_variance_atomic_2} 
\end{align}
Using (\ref{comparison-theorem-bound}) from the proof of Lemma \ref{u-v-equivalence-equilibrium}, there exists a constant $c_1 > 0$ such that a.s. for $n$ sufficiently large,
\begin{align}
    \E_{x_0}^{\mu_n}\left[ \sum_{j=0}^{\tau_A - 1} v_2^\beta(X_j) \right] \le c_1. \label{asymptotic_variance_atomic_0}
\end{align}
Also, using (\ref{comparison-theorem-bound-refined}) from the proof of Lemma \ref{u-v-equivalence-equilibrium} along with $\|f\|_{v_2^{\beta'}} < \infty$, there exists a constant $c_2 > 0$ such that a.s. for $n$ sufficiently large, uniformly for all $x \in \mathcal{S}$,
\begin{align}
    \E_x^{\mu_n}\left[ \sum_{k=0}^{\sigma_A} (\abs{f(X_k')} + 1) \right] \le c_2 v_2^\eta(x). \label{asymptotic_variance_atomic_3}
\end{align}
Additionally, set $\epsilon = (\beta - \eta)/(1-\beta)$, and note that $1 < 1 + \epsilon < 1/(1-\beta)$ and $1-(1+\epsilon)(1-\beta) = \eta$.
Then, using (\ref{asymptotic_variance_atomic_01}) and Theorem 3.6 and Equation 37 of \cite{jarner_etal2002}, there exists a constant $c_3 > 0$ such that a.s. for $n$ sufficiently large,
\begin{align}
    \E_{x_0}^{\mu_n}\left[ \sum_{j=0}^{\tau_A - 1} (j+1)^\epsilon v_2^\eta(X_j) \right] \le c_3. \label{asymptotic_variance_atomic_4}
\end{align}

First, we analyze the outer sum of $V_n^{(1)}$ in (\ref{vn1}).
We have:
\begin{align}
    (m+1)^{2\epsilon} \cdot \frac{1}{n} \sum_{i=1}^n \E_{x_0}^{\mu_n} \left[ \sum_{j=m}^{\tau_A - 1} v_2^\eta(r(X_j,Z_i)) \; ; \; \tau_A > m \right]^2 & \le \frac{1}{n} \sum_{i=1}^n \E_{x_0}^{\mu_n} \left[ \sum_{j=0}^{\tau_A - 1} (j+1)^{\epsilon} v_2^\eta(r(X_j,Z_i)) \right]^2 \nonumber \\
    & \le (\mu_n L^{2\eta}) \E_{x_0}^{\mu_n} \left[ \sum_{j=0}^{\tau_A - 1} (j+1)^{\epsilon} v_2^\eta(X_j) \right]^2, \label{asymptotic_variance_atomic_5}
\end{align}
where to obtain (\ref{asymptotic_variance_atomic_5}), we use the definition of $L$.
Using \hyperref[C2p]{C2'} and the SLLN, we have $\mu_n L^{2\eta} \overset{\text{a.s.}}{\to} \mu L^{2\eta} < \infty$ as $n \to \infty$.
Therefore, putting together (\ref{asymptotic_variance_atomic_3}), (\ref{asymptotic_variance_atomic_4}) and (\ref{asymptotic_variance_atomic_5}), we have a.s. for $n$ sufficiently large,
\begin{align}
    \frac{1}{n} \sum_{i=1}^n \E_{x_0}^{\mu_n} \left[ \sum_{j=m}^{\tau_A - 1} \E_{r(X_j,Z_i)}^{\mu_n}\left[ \sum_{k=0}^{\sigma_A} (\abs{f(X_k')} + 1) \right] \; ; \; \tau_A > m \right]^2 \le 2 (\mu L^{2\eta}) \frac{c_2^2 c_3^2}{(m+1)^{2\epsilon}}. \nonumber
\end{align}
This establishes the truncation bound for the outer sum of $V_n^{(1)}$ in (\ref{vn1}).

Next, we analyze the inner sum of $V_n^{(1)}$ in (\ref{vn1}).
From (\ref{asymptotic_variance_atomic_2}) and (\ref{asymptotic_variance_atomic_3}), we have
\begin{align}
    \E_{x}^{\mu_n}\left[ \sum_{k=m}^{\sigma_A} (\abs{f(X_k')} + 1) \; ; \; \sigma_A \ge m \right] \le \min\left( c_2 v_2^\eta(x), \frac{c_0}{(m+1)^{\delta}} v_2^\beta(x) \right). \label{asymptotic_variance_atomic_6} 
\end{align}
We have for $a = \beta$ and $a = \eta$:
\begin{align}
    \E_{x_0}^{\mu_n} \left[ \sum_{j=0}^{\tau_A - 1} v_2^a(r(X_j,z)) \right] & \le L^a(z) \E_{x_0}^{\mu_n} \left[ \sum_{j=0}^{\tau_A - 1} v_2^a(X_j) \right]. \label{asymptotic_variance_atomic_7}
\end{align}
Denote 
\begin{align}
    \widetilde{L}_m(z) := \min\left( L^\eta(z), \frac{1}{(m+1)^\delta} L^\beta(z) \right). \nonumber
\end{align}
Putting together (\ref{asymptotic_variance_atomic_0}), (\ref{asymptotic_variance_atomic_4}), (\ref{asymptotic_variance_atomic_6}) and (\ref{asymptotic_variance_atomic_7}), there exists a constant $c > 0$ such that a.s. for $n$ sufficiently large,
\begin{align}
    \frac{1}{n} \sum_{i=1}^n \E_{x_0}^{\mu_n} \left[ \sum_{j=0}^{\tau_A - 1} \E_{r(X_j,Z_i)}^{\mu_n} \left[ \sum_{k = m}^{\sigma_A} (\abs{f(X'_k)} + 1) \; ; \; \sigma_A \ge m \right] \right]^2 \le c \cdot \mu_n \widetilde{L}_m^2. \label{asymptotic_variance_atomic_8}
\end{align}
For any fixed positive integer $m$, $\widetilde{L}_m(z) \le L^\eta(z)$ and $\mu L^{2\eta} < \infty$, and so by the SLLN, $\mu_n \widetilde{L}_m^2 \overset{\text{a.s.}}{\to} \mu \widetilde{L}_m^2$ as $n \to \infty$.
Also, $\widetilde{L}_m(z) \downarrow 0$ pointwise for each $z$ as $m \to \infty$.
So, by the Dominated Convergence Theorem, $\mu \widetilde{L}_m^2$ can be made arbitrarily small by choosing $m$ sufficiently large.
Thus, a.s. for $n$ sufficiently large, the right side of (\ref{asymptotic_variance_atomic_8}) can be made arbitrarily small by choosing $m$ sufficiently large.
This establishes the truncation bound for the inner sum of $V_n^{(1)}$ in (\ref{vn1}).

After performing similar analysis for $V_n^{(2)}$ in (\ref{vn2}), we obtain an upper bound, that decays to zero as $m \to \infty$, on the absolute difference between $V_n^{4m+2}$ and $\mu_n \dot{\psi}_{\mu_n}^2 \cdot \E_{x_0}^{\mu_n}[\tau_A]^2$ that is valid a.s. for $n$ sufficiently large.

\subsection{Verification for Proposition \ref{prop0}} \label{v-statistic_prop0}

Here, we verify (\ref{first_term_plugin_variance}) for Proposition \ref{prop0}.
As shorthand, we write $\norm{h}_{\textnormal{Lip}} = \norm{h}_{\textnormal{Lip}(\mathcal{S},\widetilde{d})}$.
Denote
\begin{align}
    \hat{f}_{\mu_n}^{m}(x) = \sum_{k=0}^{m} P_{\mu_n}^k (f - \pi_{\mu_n} f)(x), \nonumber
\end{align}
and define
\begin{align}
    V_n^{(1)} & = \frac{1}{n} \sum_{i=1}^n \left( P_{\mu_n}^{m} P_{\delta_{Z_i}} \hat{f}_{\mu_n}^{m}(x_0) \right)^2 \label{vn5} \\
    V_n^{(2)} & = \left( P_{\mu_n}^{m + 1} \hat{f}_{\mu_n}^{m}(x_0) \right)^2. \label{vn6}
\end{align}
Defining $V_n^{4m+2} := V_n^{(1)} - V_n^{(2)}$, we see that $V_n^{4m+2}$ is a V-statistic approximation to $\mu \dot{\psi}_\mu^2$ with kernel order $4m + 2$.
Note that the $\pi_{\mu_n} f$ terms in $V_n^{(1)}$ and $V_n^{(2)}$ cancel out so that algebraically,
\begin{align}
    V_n^{4m+2} & = V_n^{(1)} - V_n^{(2)} \nonumber \\
    & = \frac{1}{2 n^2} \sum_{i=1}^n \sum_{j=1}^n \left( \Bigl(P_{\mu_n}^{m} P_{\delta_{Z_i}} \sum_{k=0}^{m} P_{\mu_n}^k f \Bigr)(x_0) - \Bigl(P_{\mu_n}^{m} P_{\delta_{Z_j}} \sum_{k=0}^{m} P_{\mu_n}^k f \Bigr)(x_0) \right)^2. \label{pairwise_difference_representation}
\end{align}

Our goal here is to provide an upper bound, depending on $m$, on the absolute difference between $V_n^{4m+2}$ and $\mu_n \dot{\psi}_{\mu_n}^2$ that is valid a.s. for $n$ sufficiently large.
In other words, we provide an upper bound on the absolute difference due to the $m$-truncation.
We perform the analysis for $V_n^{(1)}$ in (\ref{vn5}), omitting the analysis for $V_n^{(2)}$ in (\ref{vn6}) as it is similar.

Recall from (\ref{A5''n}) that there exist constants $b_0, b_1 > 0$ such that
 \begin{align}
    P_{\mu_n} v_1(x) \le v_1(x) - b_0 v_0^2(x) + b_1, \label{v0_second_moment_bound}
\end{align}
a.s. for $n$ sufficiently large, uniformly for all $x \in \mathcal{S}$.
Therefore, 
\begin{align}
    \pi_{\mu_n} v_0^2 \le b_1/b_0, \label{easy_moment_bound_0}
\end{align}
and moreover, there exists a constant $b_2 > 0$ such that
\begin{align}
	(P_{\mu_n}^{m+1} v_0^2)(x_0) \le (m+1) b_2, \label{easy_moment_bound_1}
\end{align}
a.s. for $n$ sufficiently large.
Also, recall (\ref{contractive_roc_plugin}) from the proof of Theorem \ref{T8}, which ensures that there exist constants $b_3 > 0$ and $\gamma \in (0,1)$ such that for all $k \ge 0$,
\begin{align}
    & \abs{ P_{\nu}^k (f - \pi_{\nu} f)(x) } \le b_3 (1-\gamma)^k (v_0(x) + \pi_\nu v_0) \label{poisson_equation_bound_contractive_0} \\
    & \abs{\hat{f}_{\nu}(x)} = \abs{\sum_{k=0}^\infty P_{\nu}^k (f - \pi_{\nu} f)(x)} \le \frac{b_3}{\gamma} ( v_0(x) + \pi_{\nu} v_0 ) \label{poisson_equation_bound_contractive_1}
\end{align}
hold with $\nu = \mu$ and with $\nu = \mu_n$, a.s. for $n$ sufficiently large, uniformly for all $x \in \mathcal{S}$.
Moreover, $\pi_\mu v_0 < \infty$, and there exists a constant $b_4 > 0$ such that $\pi_{\mu_n} v_0 \le b_4$, a.s. for $n$ sufficiently large.
Note that a.s. for $n$ sufficiently large, using Proposition 20.3.3 of \cite{douc_etal2018},
\begin{align}
    \norm{P_{\mu_n}^k (f - \pi_{\mu_n}f)}_{\textnormal{Lip}} \le (1-\gamma)^k \norm{f}_{\textnormal{Lip}} \nonumber
\end{align}
holds for all $k \ge 0$, and thus,
\begin{align}
    \norm{\hat{f}_{\mu_n}}_{\textnormal{Lip}} \le \gamma^{-1} \norm{f}_{\textnormal{Lip}}. \label{poisson_equation_bound_Lipschitz}
\end{align}

For $V_n^{(1)}$ in (\ref{vn5}), we have
\begin{align}
    & \abs{\frac{1}{n} \sum_{i=1}^n \left( P_{\mu_n}^{m} P_{\delta_{Z_i}} \hat{f}_{\mu_n}^{m}(x_0) \right)^2 - \frac{1}{n} \sum_{i=1}^n \left( \pi_{\mu_n} P_{\delta_{Z_i}} \hat{f}_{\mu_n} \right)^2} \label{difference_to_be_bounded_prop0} \\
    & \le \left( \sqrt{\frac{1}{n} \sum_{i=1}^n \left( P_{\mu_n}^{m} P_{\delta_{Z_i}} \hat{f}_{\mu_n}^{m}(x_0) \right)^2} + \sqrt{\frac{1}{n} \sum_{i=1}^n \left( \pi_{\mu_n} P_{\delta_{Z_i}} \hat{f}_{\mu_n} \right)^2} \right) \label{easy_upper_bound_prop0} \\
    & \quad \cdot \sqrt{ \frac{1}{n} \sum_{i=1}^n \left( P_{\mu_n}^{m} P_{\delta_{Z_i}} \hat{f}_{\mu_n}^{m}(x_0) - \pi_{\mu_n}P_{\delta_{Z_i}} \hat{f}_{\mu_n} \right)^2 }. \label{key_upper_bound_prop0}
\end{align}
For the two terms in (\ref{easy_upper_bound_prop0}), we have using (\ref{poisson_equation_bound_contractive_1}):
\begin{align}
    & \sqrt{\frac{1}{n} \sum_{i=1}^n \left( P_{\mu_n}^{m} P_{\delta_{Z_i}} \hat{f}_{\mu_n}^{m}(x_0) \right)^2} \le \sqrt{2} \frac{b_3}{\gamma} \sqrt{ (P_{\mu_n}^{m + 1} v_0^2)(x_0) + (\pi_{\mu_n} v_0)^2 } \label{easy_moment_bound_2} \\
    & \sqrt{\frac{1}{n} \sum_{i=1}^n \left( \pi_{\mu_n} P_{\delta_{Z_i}} \hat{f}_{\mu_n} \right)^2} \le \sqrt{2} \frac{b_3}{\gamma} \sqrt{ \pi_{\mu_n} v_0^2 + (\pi_{\mu_n} v_0)^2 }. \label{easy_moment_bound_3}
\end{align}
For the term in (\ref{key_upper_bound_prop0}), by the triangle inequality,
\begin{align}
    & \sqrt{ \frac{1}{n} \sum_{i=1}^n \left( P_{\mu_n}^{m} P_{\delta_{Z_i}} \hat{f}_{\mu_n}^{m}(x_0) - \pi_{\mu_n}P_{\delta_{Z_i}} \hat{f}_{\mu_n} \right)^2 } \nonumber \\
    & \le \sqrt{ \frac{1}{n} \sum_{i=1}^n \left( P_{\mu_n}^{m} P_{\delta_{Z_i}} (\hat{f}_{\mu_n}^{m} - \hat{f}_{\mu_n})(x_0) \right)^2 } + \sqrt{ \frac{1}{n} \sum_{i=1}^n \left( P_{\mu_n}^{m} P_{\delta_{Z_i}} \hat{f}_{\mu_n}(x_0) - \pi_{\mu_n}P_{\delta_{Z_i}} \hat{f}_{\mu_n} \right)^2 }. \label{key_upper_bound_prop1}
\end{align}

For the first term on the right side of (\ref{key_upper_bound_prop1}), we have
\begin{align}
    \frac{1}{n} \sum_{i=1}^n \left( P_{\mu_n}^{m} P_{\delta_{Z_i}} (\hat{f}_{\mu_n}^{m} - \hat{f}_{\mu_n})(x_0) \right)^2 & = \frac{1}{n} \sum_{i=1}^n \left( P_{\mu_n}^{m} P_{\delta_{Z_i}} \sum_{k=m+1}^{\infty} (P_{\mu_n}^k f - \pi_{\mu_n} f)(x_0) \right)^2 \nonumber \\
    & \le P_{\mu_n}^{m+1} \left( \sum_{k=m+1}^{\infty} (P_{\mu_n}^k f - \pi_{\mu_n} f) \right)^2(x_0) \label{prop0_bound1} \\
    & \le P_{\mu_n}^{m+1} \left( \sum_{k=m+1}^{\infty} \abs{ P_{\mu_n}^k f - \pi_{\mu_n} f} \right)^2(x_0) \nonumber \\
    & \le P_{\mu_n}^{m+1} \left( \sum_{k=m+1}^{\infty} b_3 (1-\gamma)^k (v_0 + \pi_{\mu_n} v_0) \right)^2(x_0) \label{prop0_bound2} \\
    & \le 2 b_3^2 \frac{(1-\gamma)^{2(m+1)}}{\gamma^2} \left(P_{\mu_n}^{m+1} v_0^2(x_0) + (\pi_{\mu_n} v_0)^2\right) \label{prop0_bound3}
\end{align}
a.s. for $n$ sufficiently large, where (\ref{prop0_bound1}) follows from Jensen's inequality and (\ref{prop0_bound2}) follows from (\ref{poisson_equation_bound_contractive_0}).

For the second term on the right side of (\ref{key_upper_bound_prop1}), we have for some constant $c > 0$, 
\begin{align}
	\abs{ P_{\mu_n}^{m} P_{\delta_{Z_i}} \hat{f}_{\mu_n}(x_0) - \pi_{\mu_n}P_{\delta_{Z_i}} \hat{f}_{\mu_n} } \le \kappa(Z_i) \norm{\hat{f}_{\mu_n}}_{\textnormal{Lip}} c (1-\gamma)^{m} (v_0(x_0) + \pi_{\mu_n} v_0) \nonumber
\end{align}
a.s. for $n$ sufficiently large.
So, because $\E^{   \mu   }[\kappa^2(Z)] < \infty$, we have for the second term on the right side of (\ref{key_upper_bound_prop1}),
\begin{align}
	& \frac{1}{n} \sum_{i=1}^n \left( P_{\mu_n}^{m} P_{\delta_{Z_i}} \hat{f}_{\mu_n}(x_0) - \pi_{\mu_n}P_{\delta_{Z_i}} \hat{f}_{\mu_n} \right)^2 \nonumber \\
	& \le \left( \frac{1}{n} \sum_{i=1}^n \kappa^2(Z_i) \right) \norm{\hat{f}_{\mu_n}}^2_{\textnormal{Lip}} c^2 (1-\gamma)^{2m} (v_0(x_0) + \pi_{\mu_n} v_0)^2 \label{prop0_bound4}
\end{align}
a.s. for $n$ sufficiently large.

Finally, we put together (\ref{easy_upper_bound_prop0})-(\ref{key_upper_bound_prop0}), (\ref{easy_moment_bound_2})-(\ref{easy_moment_bound_3}), (\ref{key_upper_bound_prop1}), (\ref{prop0_bound3}) and (\ref{prop0_bound4}), and using (\ref{easy_moment_bound_0})-(\ref{easy_moment_bound_1}), (\ref{poisson_equation_bound_Lipschitz}), and the fact that $\pi_{\mu_n} v_0 \le b_4$ a.s. for $n$ sufficiently large.
After performing similar analysis for $V_n^{(2)}$ in (\ref{vn6}), we obtain an upper bound, that decays geometrically in $m$, on the absolute difference between $V_n^{4m+2}$ and $\mu_n \dot{\psi}_{\mu_n}^2$ that is valid a.s. for $n$ sufficiently large.

\subsection{Verification for Proposition \ref{prop2}} \label{v-statistic_prop2}

Here, we verify (\ref{first_term_plugin_variance}) for Proposition \ref{prop2}.
Define
\begin{align}
    V_n^{(1)} & = \frac{1}{n} \sum_{i=1}^n \left( \sum_{j=0}^{m} K_{\mu_n}^j \left( K_{\delta_{Z_i}} \sum_{\ell=0}^{m} K_{\mu_n}^\ell \widetilde{f}_{\mu_n}(x_0) + \widetilde{K}_{\delta_{Z_i}}f(x_0) \right) \right)^2 \label{vn3} \\
    V_n^{(2)} & = \left( \sum_{j=0}^{m} K_{\mu_n}^j \left( K_{\mu_n} \sum_{\ell=0}^{m} K_{\mu_n}^\ell \widetilde{f}_{\mu_n}(x_0) + \widetilde{K}_{\mu_n} f(x_0) \right) \right)^2. \label{vn4}
\end{align}
Defining $V_n^{4m+4} := V_n^{(1)} - V_n^{(2)}$, we see that $V_n^{4m+4}$ is a V-statistic approximation to $\mu \dot{\psi}_\mu^2$ with kernel order $4m+4$.
In particular, $V_n^{4m+4}$ is a truncated version of the plug-in estimator $\mu_n \dot{\psi}_{\mu_n}^2$.

Our goal here is to provide an upper bound, depending on $m$, on the absolute difference between $V_n^{4m+4}$ and $\mu_n \dot{\psi}_{\mu_n}^2$ that is valid a.s. for $n$ sufficiently large.
We perform the analysis for $V_n^{(1)}$ in (\ref{vn3}), omitting the analysis for $V_n^{(2)}$ in (\ref{vn4}) as it is similar.
With $\beta$ and $\beta'$ from Theorem \ref{T6}, here we focus on the (polynomial rate) case with $\beta < 1$.
The analysis of the (geometric rate) case with $\beta' = \beta = 1$, which we omit here, is straightforward to handle.

We first establish some useful bounds.
Let $\eta = \beta' + 1 - \beta$. 
Define
\begin{align}
    & L(z) := 1 \vee \sup_{x \in C} \frac{K_{\delta_z}v_2(x)}{v_2(x)} \nonumber \\
    & \widetilde{L}(z) := \sup_{x \in C} \frac{\widetilde{K}_{\delta_z}\abs{f}(x)}{v_2^{\beta'}(x)}. \nonumber
\end{align} 
Using \hyperref[F1]{F1} from Theorem \ref{T6}, there exists a constant $b_0 > 0$ such that a.s. for $n$ sufficiently large, uniformly for all $x \in C$,
\begin{align}
    K_{\mu_n} v_2(x) \le v_2(x) - b_0 v_2^\beta(x). \label{slight_rate_of_convergence_0}
\end{align}
Then, using (\ref{slight_rate_of_convergence_0}) and Lemma \ref{L2}, there exists a constant $b_1 > 0$ such that a.s. for $n$ sufficiently large, uniformly for all $x \in C$,
\begin{align}
    K_{\mu_n} v_2^\beta(x) \le v_2^\beta(x) - b_1 v_2^{2\beta - 1}(x). \label{slight_rate_of_convergence_1}
\end{align}
Set $\delta = (2\beta - 1 - \beta')/(1-\beta) > 0$, and note that $1 < 1 + \delta < \beta/(1-\beta)$ and $\beta - (1+\delta)(1-\beta) = \beta'$.
So, using (\ref{slight_rate_of_convergence_1}) and Lemma \ref{P1}, there exists a constant $c_0 > 0$ such that a.s. for $n$ sufficiently large, uniformly for all $x \in C$,
\begin{align}
    \sum_{\ell=0}^\infty (\ell+1)^\delta K_{\mu_n}^\ell v_2^{\beta'}(x) \le c_0 v_2^\beta(x), \nonumber
\end{align}
and from \hyperref[F1]{F1} and $\|f\|_{v_2^{\beta'}} < \infty$,
\begin{align}
    \sup_{x \in C} \frac{\abs{\widetilde{f}_{\mu_n}(x)}}{v_2^{\beta'}(x)} \le \sup_{x \in C} \frac{\abs{f(x)} + \widetilde{K}_{\mu_n}\abs{f}(x)}{v_2^{\beta'}(x)} < \infty. \nonumber
\end{align}
Thus, there exists constants $c_1,c_2 > 0$ such that a.s. for $n$ sufficiently large, uniformly for all $x \in C$,
\begin{align}
    & \sum_{\ell=0}^\infty K_{\mu_n}^\ell 
    \abs{\widetilde{f}_{\mu_n}}(x) \le c_1 v_2^\eta(x) \label{slight_rate_of_convergence_3} \\
    & \sum_{\ell=m}^\infty K_{\mu_n}^\ell 
    \abs{\widetilde{f}_{\mu_n}}(x) \le \frac{c_2}{(m+1)^\delta} v_2^\beta(x). \label{slight_rate_of_convergence_4}
\end{align}
Additionally, set $\epsilon = \delta$, and note that $1 < 1 + \epsilon < 1/(1-\beta)$ and $1 - (1+\epsilon)(1-\beta) = \eta$.
So, using (\ref{slight_rate_of_convergence_0}) and Lemma \ref{P1}, there exist constants $c_3,c_4 > 0$ such that a.s. for $n$ sufficiently large,
\begin{align}
    \sum_{j=0}^\infty K_{\mu_n}^j v_2^\beta(x_0) \le c_3 \label{slight_rate_of_convergence_5} \\
    \sum_{j=0}^\infty (j+1)^\epsilon K_{\mu_n}^j v_2^\eta(x_0) \le c_4. \label{slight_rate_of_convergence_6}
\end{align}

First, we analyze the outer sum of $V_n^{(1)}$ in (\ref{vn3}).
We have:
\begin{align}
    & (m+1)^{2\epsilon} \cdot \frac{1}{n} \sum_{i=1}^n \left( \sum_{j=m}^\infty K^j_{\mu_n} \left( K_{\delta_{Z_i}}v_2^\eta + \widetilde{K}_{\delta_{Z_i}}\abs{f} \right)(x_0) \right)^2 \nonumber \\
    & \le \frac{1}{n} \sum_{i=1}^n \left(\sum_{j=0}^\infty (j+1)^\epsilon K_{\mu_n}^j \left( K_{\delta_{Z_i}}v_2^\eta + \widetilde{K}_{\delta_{Z_i}}\abs{f} \right)(x_0) \right)^2 \nonumber \\
    & \le 2 \mu_n(L^{2\eta} + \widetilde{L}^2) \left( \sum_{j=0}^\infty (j+1)^\epsilon K_{\mu_n}^j v_2^\eta(x_0) \right)^2, \label{slight_rate_of_convergence_7}
\end{align}
where to obtain (\ref{slight_rate_of_convergence_7}), we use the definitions of $L$ and $\widetilde{L}$, together with $v_2^{\beta'} \le v_2^\eta$ (because $\beta' < \eta$ and $v_2 \ge 1$).
Using \hyperref[F2]{F2}, \hyperref[F3]{F3} and the SLLN, we have $\mu_n (L^{2\eta} + \widetilde{L}^2) \overset{\text{a.s.}}{\to} \mu (L^{2\eta} + \widetilde{L}^2) < \infty$ as $n \to \infty$.
Putting together (\ref{slight_rate_of_convergence_3}),(\ref{slight_rate_of_convergence_6}) and (\ref{slight_rate_of_convergence_7}), we have a.s. for $n$ sufficiently large,
\begin{align}
    \frac{1}{n} \sum_{i=1}^n \left( \sum_{j=m}^\infty K_{\mu_n}^j \left( K_{\delta_{Z_i}} \sum_{\ell=0}^\infty K_{\mu_n}^\ell \abs{\widetilde{f}_{\mu_n}} + \widetilde{K}_{\delta_{Z_i}}\abs{f} \right)(x_0) \right)^2 \le 3 \mu(L^{2\eta} + \widetilde{L}^2) \frac{(c_1+1)^2 c_4^2}{(m+1)^{2\epsilon}}. \nonumber
\end{align}
This establishes the truncation bound for the outer sum of $V_n^{(1)}$ in (\ref{vn3}).

Next, we analyze the inner sum of $V_n^{(1)}$ in (\ref{vn3}). 
From (\ref{slight_rate_of_convergence_3}) and (\ref{slight_rate_of_convergence_4}), we have
\begin{align}
    \sum_{\ell=m}^\infty K_{\mu_n}^\ell 
    \abs{\widetilde{f}_{\mu_n}}(x) \le \min\left( c_1 v_2^\eta(x), \frac{c_2}{(m+1)^\delta} v_2^\beta(x) \right). \label{slight_rate_of_convergence_8}
\end{align}
We have for $a = \beta$ and $a = \eta$:
\begin{align}
    \sum_{j=0}^\infty K_{\mu_n}^j K_{\delta_z} v_2^a(x_0) \le L^a(z) \sum_{j=0}^\infty K_{\mu_n}^j v_2^a(x_0). \label{slight_rate_of_convergence_9}
\end{align}
Denote
\begin{align}
    \widetilde{L}_m(z) := \min\left( L^\eta(z), \frac{1}{(m+1)^\delta} L^\beta(z) \right). \nonumber
\end{align}
Putting together (\ref{slight_rate_of_convergence_5}), (\ref{slight_rate_of_convergence_6}), (\ref{slight_rate_of_convergence_8}) and (\ref{slight_rate_of_convergence_9}), there exists a constant $c > 0$ such that a.s. for $n$ sufficiently large,
\begin{align}
    \frac{1}{n} \sum_{i=1}^n \left( \sum_{j=0}^\infty K_{\mu_n}^j \left( K_{\delta_{Z_i}} \sum_{\ell=m}^\infty K_{\mu_n}^\ell \abs{\widetilde{f}_{\mu_n}} \right)(x_0) \right)^2 \le c \cdot \mu_n \widetilde{L}_m^2. \label{slight_rate_of_convergence_10}
\end{align}
For any fixed positive integer $m$, $\widetilde{L}_m(z) \le L^\eta(z)$ and $\mu L^{2\eta} < \infty$, and so by the SLLN, $\mu_n \widetilde{L}_m^2 \overset{\text{a.s.}}{\to} \mu \widetilde{L}_m^2$ as $n \to \infty$.
Also, $\widetilde{L}_m(z) \downarrow 0$ pointwise for each $z$ as $m \to \infty$.
So, by the Dominated Convergence Theorem, $\mu \widetilde{L}_m^2$ can be made arbitrarily small by choosing $m$ sufficiently large.
Thus, a.s. for $n$ sufficiently large, the right side of (\ref{slight_rate_of_convergence_10}) can be made arbitrarily small by choosing $m$ sufficiently large.
This establishes the truncation bound for the inner sum of $V_n^{(1)}$ in (\ref{vn3}).

After performing similar analysis for $V_n^{(2)}$ in (\ref{vn4}), we obtain an upper bound, that decays polynomially in $m$, on the absolute difference between $V_n^{4m+4}$ and $\mu_n \dot{\psi}_{\mu_n}^2$ that is valid a.s. for $n$ sufficiently large.

\section{Analysis of Illustrative Examples} \label{appendix19}

\proof{Proof of Proposition \ref{prop_single_server_queue_inference}.}
Write $Y = S - T$, so that $\E^\mu[Y]<0$, $[Y]_+ \le S$ and $[Y]_- \le T$.
Let $A = \{0\}$, which is a strong atom for the Lindley recursion.

For any $a \in (1,p]$ and fixed $y \in \mathbb{R}$, we have
\begin{align}
    \lim_{M \to \infty} \sup_{x>M} \frac{(1+[x+y]_+)^a - (1+x)^a}{(1+x)^{a-1}} = a y. \label{polynomial_estimate_1}
\end{align}
For any $M > 0$, the absolute value of the supremum in (\ref{polynomial_estimate_1}) is dominated by
\begin{align}
    a [y]_- + a [y]_+ (1+[y]_+)^{a-1}. \label{polynomial_estimate_2}
\end{align}
This bound has finite expectation because $[Y]_+ \le S$, $\E^\mu[S^a] < \infty$, $[Y]_- \le T$ and $\E^\mu[T] < \infty$. 
Hence, by the Dominated Convergence Theorem,
\begin{align}
\lim_{M \to \infty}
\E^\mu\left[
\sup_{x > M}
\frac{(1+[x+Y]_+)^a - (1+x)^a}{(1+x)^{a-1}}
\right]
= a \E^\mu[Y].
\label{queue_uniform_drift}
\end{align}
We may therefore fix $M > 0$ sufficiently large that the expectation
in (\ref{queue_uniform_drift}) is negative for both $a = 2$ and $a = p$,
and set $B = [0,M]$.

\noindent \textbf{Verification of \hyperref[A1]{A1}} \\
Let $v_0(x) = c_0 (1+x)^2$ and $v_1(x) = c_1 (1+x)^p$ for some $c_0, c_1 > 0$.
Clearly we have boundedness of $P_\mu v_0(x)$ for $x \in B$.
For $x \in B^c$, choosing $c_0 > 0$ sufficiently large, we have using (\ref{queue_uniform_drift}),
\begin{align}
    P_\mu v_0(x) - v_0(x) \le \E^{\mu}[S-T] c_0 (1+x) \le -(\abs{f(x)} + 1). \nonumber
\end{align}

\noindent \textbf{Verification of \hyperref[A1p]{A1'}} \\
An increase in the waiting time occurs exactly when $S > T$, and also $[S-T]_+ \le S$.
Therefore, for $x \in B^c$,
\begin{align}
    \frac{\E^\mu\bigl[[v_0(r(x,Z)) - v_0(x)]_+\bigr]}{1+x} = c_0 \left(2 \E^\mu\bigl[[S-T]_+\bigr] + \frac{\E^\mu\bigl[[S-T]_+^2\bigr]}{1+x} \right) \le c_0 \E^\mu[2S + S^2]. \nonumber
\end{align}

\noindent \textbf{Verification of \hyperref[A2]{A2}} \\
Clearly we have boundedness of $P_\mu v_1(x)$ and $v_0^2(x)$ for $x \in B$.
Choose $c_1 \ge 2 c_0^2 / (p \E^{\mu}[T-S])$.
Then, for $x \in B^c$,
\begin{align}
    P_\mu v_1(x) - v_1(x) \le \frac{p}{2} \E^{\mu}[S-T] c_1 (1+x)^{p-1} \le - v_0^2(x). \nonumber
\end{align}

\noindent \textbf{Verification of \hyperref[C1]{C1}} \\
Set $v_2(x) = (1+x)^p$ with $\beta = 1 - 1/p$ and $\beta' = 1/p$.
Then, $\beta \in (1/2,1)$, $v_2$ is bounded on $A \cup B$, and
$v_2^\beta(x) = (1+x)^{p-1}$. 
Thus, (\ref{queue_uniform_drift}) with $a = p$ gives the first inequality in \hyperref[C1]{C1}. 
Also, because $r(x,Z) \le x+S$,
\begin{align}
    \E^\mu\left[ \sup_{x\in B} v_2(r(x,Z)) \right] \le \E^\mu\left[ (1+M+S)^p \right] < \infty. \nonumber
\end{align}

\noindent \textbf{Verification of \hyperref[C1p]{C1'}} \\
Since $\E^\mu[T-S] > 0$, there exist $\delta,\epsilon > 0$ such that $\epsilon := \P^\mu(T - S \ge \delta) > 0$.
Choose an integer $t$ such that $t \delta \ge M$. 
On the event that $T_i - S_i \ge \delta$ for each of the first $t$ driving noise draws, the Lindley recursion decreases by at least $\delta$ in every period until it reaches zero, and then remains at zero. 
Therefore, starting from any $x \in B$, we have $(r_t \circ r_{t-1} \circ \cdots \circ r_1)(x) = 0$ after $t$ periods, and so
\begin{align}
\E^\mu\left[
\inf_{x \in B} \indic{(r_t \circ r_{t-1} \circ \cdots \circ r_1)(x) \in A} \right] \ge \epsilon^t > 0. \nonumber
\end{align}


\noindent \textbf{Verification of \hyperref[C2p]{C2'}} \\
Recall that \hyperref[C2p]{C2'} is a stronger version of \hyperref[C2]{C2}, and so it suffices to verify \hyperref[C2p]{C2'}.
We have $2(\beta' + 1 - \beta) = 4/p$.
Also, $1 + r(x,Z) \le 1 + x + S \le (1+x)(1+S)$.
Therefore, 
\begin{align}
    \E^\mu\left[ \left( \sup_{x \ge 0} \frac{v_2(r(x,Z))}{v_2(x)} \right)^{4/p} \right] \le \E^\mu\left[ (1+S)^4 \right] < \infty. \nonumber
\end{align}
\halmos
\endproof

\vspace{3mm}

\proof{Proof of Proposition \ref{prop_inventory_backordering_inference}.}
For a state $x = (i,(a_1,\ldots,a_L))$, let
\begin{align}
    i^P(x) := i + \sum_{\ell = 1}^L a_\ell \nonumber
\end{align}
for its inventory position. From the inventory dynamics and the $(s,S)$ policy, after a demand realization $d$ the inventory position satisfies
\begin{align}
    i^P(r(x,d)) =
    \begin{cases}
        i^P(x)-d, & i^P(x) > s, \\
        S-d,      & i^P(x) \le s.
    \end{cases}
    \label{inventory_position_recursion_proof}
\end{align}

Define
\begin{align}
v_0(x) = 1 + [S - i^P(x)]_+ + \sum_{\ell=1}^L 2^{-(L - \ell + 1)} a_\ell + \exp\left( [i^P(x) - S]_+\right). \label{inventory_backordering_v0}
\end{align}
The different terms in $v_0$ reflect the two ways in which the state can be large. 
The term $[S-i^P(x)]_+$ controls a large inventory-position shortfall, while the weighted pipeline term decreases geometrically as orders move closer to arrival.
The exponential term controls an inventory position above $S$.

As established in Lemma \ref{lem_inventory_backordering_inference} (stated and proved after the current proof), there exists a constant $C > 0$ such that, for every state $x$ and every $d \ge 0$,
\begin{align}
    v_0(r(x,d)) \le \kappa(d) v_0(x) + C(1+d), \qquad \kappa(d) := \max\{2^{-1}, e^{-d}\}. \label{inventory_backordering_drift_bound}
\end{align}
Since $\P^\mu(D \ge 0) = 1$ and $\P^\mu(D > 0) > 0$, we have $\E^\mu[\kappa(D)] < 1$ and $\E^\mu[\kappa^2(D)] < \infty$.

\noindent\textbf{Verification of \hyperref[C1]{C1}} \\
Set $v_2 = v_0$, $\beta = \beta' = 1$, and
\begin{align}
    B = \{x : v_0(x) \le M\}, \label{inventory_backordering_Bdef}
\end{align}
where $M > 0$ will be chosen sufficiently large. 
(Because $v_2 = v_0$, verifying \hyperref[C1]{C1} is sufficient, and we do not need to verify \hyperref[A1]{A1} and \hyperref[A1p]{A1'}.)
With $\beta = 1$, the bound (\ref{inventory_backordering_drift_bound}) gives
\begin{align}
\E^\mu\left[ \sup_{x \in B^c} \frac{v_0(r(x,D)) - v_0(x)}{v_0(x)} \right] \le \E^\mu[\kappa(D) - 1] + \frac{C (1+\E^\mu[D])}{M}. \nonumber
\end{align}
Because $\E^\mu[D^2] < \infty$, the right side is finite and is strictly negative for $M$ sufficiently large. 
Also,
\begin{align}
    \E^\mu\left[ \sup_{x \in B} v_0(r(x,D)) \right] \le M + C(1+\E^\mu[D]) < \infty. \nonumber
\end{align}

\noindent\textbf{Verification of \hyperref[C1p]{C1'}} \\
Since $D$ is non-negative integer-valued and $\P^\mu(D \ge S-s) > 0$, choose an integer $d_* \ge S-s$ such that
\begin{align}
p_* := \P^\mu(D = d_*) > 0. \nonumber
\end{align}
Let $q_* := S - d_* \le s$ and define
\begin{align}
x_* = \left(S-(L+1)d_*,(d_*,\cdots,d_*)\right), \qquad A = \{x_*\}. \nonumber
\end{align}
The inventory position of $x_*$ is $q_*$, and so $a(q_*) = d_*$. Consequently, for every $d \ge 0$,
\begin{align}
r(x_*,d) = \left(S-Ld_*-d,(d_*,\ldots,d_*)\right). \nonumber
\end{align}
Moreover, $r(x_*,d_*) = x_*$.
Let $j^P_B := \sup_{x \in B} i^P(x) < \infty$ and $k = \lceil [j^P_B - s]_+/d_* \rceil + L + 1$.
On the event $\{D_1 = \cdots = D_k = d_*\}$, the recursion (\ref{inventory_position_recursion_proof}) first sends the inventory position of every $x \in B$ to a value at most $s$, and then one period later to $q_* = S - d_*$. 
Thereafter, the order in every period is $d_*$.
After $L$ such periods, the old pipeline has been completely replaced by $(d_*,\cdots,d_*)$ and the inventory level is $q_* - L d_* = S - (L+1)d_*$.
Hence, for every $x \in B$, $(r_k \circ r_{k-1} \circ \cdots \circ r_1)(x) = x_*$.
It follows that
\begin{align}
\E^\mu\left[ \inf_{x\in B} \indic{(r_k \circ r_{k-1} \circ \cdots \circ r_1)(x) \in A} \right] \ge p_*^k > 0. \nonumber
\end{align}
The same constant demand argument, with a state-dependent initial number of downward steps, can be used to establish accessibility of $A$ from every state.

\noindent\textbf{Verification of \hyperref[C2p]{C2'}} \\
In this setting, \hyperref[C2p]{C2'} and \hyperref[C2]{C2} are the same because $\beta' = \beta = 1$, and so $2(\beta' + 1 - \beta) = 2 = 2\beta' + 1 - \beta$.
Also, recall that $v_2 = v_0$, and we have (\ref{inventory_backordering_drift_bound}).
Therefore,
\begin{align}
    \E^\mu\left[ \left(\sup_{x \in \mathcal{S}} \frac{v_2(r(x,D))}{v_2(x)} \right)^2 \right] \le \E^\mu\left[ \left( 1 + C(1+D) \right)^2 \right] < \infty. \nonumber
\end{align}

\noindent \textbf{Norm bound for $f$} \\
Recall that $\beta' = \beta = 1$.
Let $f(x) := c_f \indic{a_L > 0} + c_p a_L + c_o [i]_+ + c_u [i]_-$ so that the equilibrium expectation $\pi_\mu f$ is precisely the long-run average expected combined cost in (\ref{equilibrium_inventory_cost_1}).
With $v_0$ as in (\ref{inventory_backordering_v0}), we have $\norm{f}_{v_0} < \infty$ because the weighted pipeline term in $v_0$ controls $\sum_{\ell = 1}^L a_\ell$, while the two inventory position terms in $v_0$ control $\abs{i^P(x)}$ using the fact that $i = i^P(x) - \sum_{\ell = 1}^L a_\ell$.
\halmos
\endproof

\vspace{3mm}

\begin{lemma} \label{lem_inventory_backordering_inference}
    In the proof of Proposition \ref{prop_inventory_backordering_inference}, with $v_0(x)$ given in (\ref{inventory_backordering_v0}), there exists a constant $C > 0$ such that, for every state $x = (i,(a_1,\ldots,a_L))$ and every $d \ge 0$,
    \begin{align}
        v_0(r(x,d)) \le \kappa(d) v_0(x) + C(1+d), \qquad \kappa(d) := \max\{2^{-1}, e^{-d}\}. \nonumber
    \end{align}
\end{lemma}

\proof{Proof of Lemma \ref{lem_inventory_backordering_inference}.}
Recall from (\ref{inventory_backordering_v0}) that
\begin{align}
v_0(x) = 1 + [S - i^P(x)]_+ + \sum_{\ell=1}^L 2^{-(L - \ell + 1)} a_\ell + \exp\left([i^P(x) - S]_+\right). \nonumber
\end{align}
Write $q = i^P(x) = i + \sum_{\ell=1}^L a_\ell$ and $q' = i^P(r(x,d))$.
Let $w(x) = \sum_{\ell=1}^L 2^{-(L-\ell+1)} a_\ell$ and note that
\begin{align}
    w(r(x,d)) = \sum_{\ell=1}^{L-1} 2^{-(L-\ell+1)} a_{\ell+1} + 2^{-1} a(q) & = 2^{-1} w(x) - 2^{-(L+1)} a_1 + 2^{-1} a(q) \nonumber \\
    & \le 2^{-1} w(x) + 2^{-1} [S-q]_+ \indic{q \le s}. \nonumber
\end{align}
There are three cases.

Case 1: $q \le s$. 
Here, $q' = S - d$, so $[S - q']_+ = d$.
We have
\begin{align}
    v_0(r(x,d)) \le 2 + d + 2^{-1} (w(x) + [S - q]_+) \le \kappa(d) v_0(x) + 2 + d, \nonumber
\end{align}
where the second inequality uses $\kappa(d) \ge 2^{-1}$.

Case 2: $s < q \le S$.
Here, no order is placed, and so $w(r(x,d)) \le 2^{-1} w(x)$ and $[S-q']_+ = S - q + d \le S - s + d$.
Then, we can choose some constant $C > 2$ such that
\begin{align}
    v_0(r(x,d)) \le 2 + S - s + d + 2^{-1} w(x) \le \kappa(d) v_0(x) + C(1+d). \nonumber
\end{align}

Case 3: $q > S$.
Again, no order is placed, and so $w(r(x,d)) \le 2^{-1} w(x)$.
If $d \le q - S$, then $q' = q - d \ge S$ and so $\exp([q' - S]_+) = \exp(-d) \exp((q - S))$.
So,
\begin{align}
    v_0(r(x,d)) \le 1 + 2^{-1} w(x) + \exp(-d) \exp((q - S)) \le \kappa(d) v_0(x) + 1. \nonumber
\end{align}
If $d > q - S$, then inventory position drops below $S$ and $[S - q']_+ = S - q + d \le d$.
So,
\begin{align}
    v_0(r(x,d)) \le \kappa(d) v_0(x) + 2 + d. \nonumber
\end{align}
\halmos
\endproof

\vspace{3mm}

\begin{proposition} \label{random_yield_proposition}
    Consider the Markov chain for $I$ in the production/inventory system with random yield and LIR ordering policy with fixed parameters $(\beta,\theta)$ from Section \ref{random_yield}, where the recursive map $r$ is given by (\ref{random_yield_contractive}) and the driving noise is $Z_k = (Y_k,D_k) \overset{\textnormal{iid}}{\sim} \mu$.
    Suppose there exists a symmetric, lower semi-continuous function $v : \mathbb{R}^2 \to [1,\infty)$ and a function $v_0 : \mathbb{R} \to [1,\infty)$ such that $\{ (x,x') \in \mathbb{R}^2 : v(x,x') \le \ell\} \subset B$ for some $\ell > 0$ and subset $B \subset (-\infty,\theta]^2$, and also $d(x,x') := \abs{x-x'} \le v_0(x) + v_0(x')$ for all $x,x' \in \mathbb{R}$.
    Additionally, suppose that the following condition is satisfied, along with \hyperref[D8]{D8} for some function $v_1 : \mathbb{R} \to [1,\infty)$ and $b > 0$.
    \vspace{3mm} 
\begin{enumerate}
\item[G1] \label{G1} \hspace{2mm} $\E^{   \mu   } \Biggl[ \underset{(x,x') \in B^c}{\sup} \; \dfrac{v(r(x,Z),r(x',Z)) - v(x,x')}{v(x,x')} \Biggr] < 0, \quad \E^{   \mu   }\Biggl[ \underset{(x,x') \in B}{\sup} \; v(r(x,Z),r(x',Z)) \Biggr] < \infty$ \vspace{3mm}
\end{enumerate}
Then, the conclusions of Proposition \ref{random_yield_proposition_simple} hold.
\end{proposition}

\proof{Proof of Proposition \ref{random_yield_proposition}.}
The proof is a straightforward adaptation of the proofs of Theorem \ref{T7}, Theorem \ref{T8} and Proposition \ref{prop0}.
We use Proposition 20.4.2 of \cite{douc_etal2018} (which is for locally contractive chains) in the place of Proposition 20.3.3 and Theorem 20.3.4 of \cite{douc_etal2018} (which is for globally contractive chains).

We check that the conditions of Proposition 20.4.2 are satisfied.
Note that \hyperref[G1]{G1} satisfies the geometric drift condition required by Proposition 20.4.2, and there is a sublevel set of $v$, $\{ (x,x') \in \mathbb{R}^2 : v(x,x') \le \ell\}$ for some $\ell > 0$, that is contained in the locally contractive region $(-\infty,\theta]^2$.
Then, it suffices to check that the dynamics in (\ref{random_yield_contractive}) are globally non-expansive and locally contractive.
Clearly if $I_{k-1}, I_{k-1}' > \theta$, then we have non-expansion.
Next, if $I_{k-1}, I_{k-1}' \le \theta$, then $I_k - I_k' = (1 - Y_k \beta)(I_{k-1} - I_{k-1}')$, and because $\abs{1 - Y_k \beta} < 1$, we have strict contraction.
Lastly, if $I_{k-1} \le \theta$ and $I_{k-1}' > \theta$, then
\begin{align}
    I_k - I_k' = I_{k-1} - I_{k-1}' + Y_k \beta (\theta - I_{k-1}) & \le I_{k-1} - I_{k-1}' + Y_k \beta (I_{k-1}' - I_{k-1}) \nonumber \\
    & = (1 - Y_k \beta)(I_{k-1} - I_{k-1}') < -(I_{k-1} - I_{k-1}') \nonumber
\end{align}
and
\begin{align}
    I_k - I_k' = I_{k-1} - I_{k-1}' + Y_k \beta (\theta - I_{k-1}) \ge I_{k-1} - I_{k-1}', \nonumber
\end{align}
and thus we have non-expansion: $\abs{I_k - I_k'} \le \abs{I_{k-1} - I_{k-1}'}$.
\halmos
\endproof

\vspace{3mm}

\proof{Proof of Proposition \ref{random_yield_proposition_simple}.}
Let $a \in (0,1)$ such that $\abs{1 - Y \beta} \le a$ a.s. 
Let $\lambda \in (a,1)$ and let $\rho = a/\lambda \in (0,1)$.
Also, define $\phi(x) := [x-\theta]_+ + \lambda[\theta-x]_+$.
For $x \le \theta$, from the dynamics in (\ref{random_yield_contractive}), we have
\begin{align}
    \phi(r(x,(y,d))) & = [(1 - y \beta)(x-\theta) - d]_+ + \lambda [(1 - y \beta)(\theta - x) + d]_+ \nonumber \\
    & \le [(1 - y \beta)(x-\theta)]_+ + [(1 - y \beta)(\theta - x)]_+ + \lambda d \nonumber \\
    & \le \abs{1 - y \beta} (\theta - x) + \lambda d \nonumber \\
    & \le a (\theta - x) + \lambda d \nonumber \\
    & = \frac{a}{\lambda} \left( \lambda [x - \theta]_+ + \lambda [\theta - x]_+ \right) + \lambda d \nonumber \\
    & \le \rho \phi(x) + \lambda d. \label{random_yield_phi_bound_1}
\end{align}
For $x > \theta$, from the dynamics in (\ref{random_yield_contractive}), we have $r(x,(y,d)) = x - d$.
So, by straightforward algebra,
\begin{align}
    \phi(r(x,(y,d))) - \phi(x) =
    \begin{cases}
        -d, & d \le x - \theta, \\
        \lambda d - (1 + \lambda) (x - \theta), & d > x - \theta.
    \end{cases}
    \label{random_yield_phi_bound_2}
\end{align}

Let $\alpha > 0$ such that $2 \alpha \lambda < \eta$. 
For constants $\ell,m > 0$ to be chosen below, set $B = [\theta - \ell, \theta]^2$ and define:
\begin{align}
    \Phi(x,x') & := \phi(x) + \phi(x') + m \indic{\max(x,x') > \theta} \nonumber \\
    v(x,x') & := \exp\bigl(\alpha \Phi(x,x')\bigr). \nonumber
\end{align}
The function $v$ is symmetric and lower semi-continuous, and
\begin{align}
    \left\{ (x,x') \, : \, v(x,x') \le \exp\Bigl(\alpha \bigl( (m/2) \wedge \ell \bigr)\Bigr) \right\} \subset B \subset(-\infty, \theta]^2. \nonumber
\end{align}
As established in Lemma \ref{random_yield_lemma} below (stated and proved after the current proof), when $\max(x,x') > \theta$,
\begin{align}
    \Phi(r(x,(y,d)),r(x',(y,d))) - \Phi(x,x') \le F_m(d), \label{random_yield_Fm}
\end{align}
where $F_m(d) := \max(-(1-\lambda) d, \, 2 \lambda d - m)$.
Also, when $\max(x,x') \le \theta$ and $(x,x') \in B^c$,
\begin{align}
    \Phi(r(x,(y,d)),r(x',(y,d))) - \Phi(x,x') \le \widetilde{F}_m(d), \label{random_yield_tildeFm}
\end{align}
where $\widetilde{F}_m(d) := -(1-\rho)\lambda \ell + 2 \lambda d + m$.

\noindent\textbf{Verification of \hyperref[G1]{G1}} \\
Define $G_{\ell,m}(d) := \max(F_m(d), \widetilde{F}_m(d))$.
For each $d \ge 0$,
\begin{align}
    & \exp( \alpha F_m(d)) \le \exp( 2 \alpha \lambda d) \nonumber \\
    & \E^\mu[ \exp(2 \alpha \lambda D) ] \le \E^\mu[ \exp(\eta D) ] < \infty \nonumber \\
    & \lim_{m \to \infty} \exp( \alpha F_m(d)) = \exp(- \alpha (1-\lambda) d). \nonumber
\end{align}
Thus, by the Dominated Convergence Theorem,
\begin{align}
    \lim_{m \to \infty} \E^\mu\left[ \exp\bigl( \alpha F_m(D) \bigr) \right] = \E^\mu\left[ \exp\bigl( -\alpha (1-\lambda) D \bigr) \right] < 1. \nonumber
\end{align} 
Choose $m$ sufficiently large so that $\E^\mu\left[ \exp\bigl( \alpha F_m(D) \bigr) \right] < 1$.
Then, with $m$ fixed, we have for each $d \ge 0$,
\begin{align}
    & \exp(\alpha G_{\ell,m}(d)) \le \exp(2 \alpha \lambda d + \alpha m) \nonumber \\
    & \E^\mu[ \exp(2 \alpha \lambda D + \alpha m) ] \le \exp(\alpha m) \E^\mu[ \exp(\eta D) ] < \infty \nonumber \\
    & \lim_{\ell \to \infty} \exp(\alpha G_{\ell,m}(d)) = \exp(\alpha F_m(d)). \nonumber
\end{align}
Thus, by the Dominated Convergence Theorem, $\ell$ can be chosen sufficiently large so that $\E^\mu\left[ \exp\bigl( \alpha G_{\ell,m}(D) \bigr) \right] < 1$.
It follows that
\begin{align}
    \E^\mu\left[ \sup_{(x,x') \in B^c} \frac{v(r(x,Z),r(x',Z))-v(x,x')}{v(x,x')} \right] \le \E^\mu\left[ \exp\bigl( \alpha G_{\ell,m}(D) \bigr) \right] - 1 < 0. \nonumber
\end{align}
Moreover, for $(x,x') \in B$, we have from (\ref{random_yield_phi_bound_1}),
\begin{align}
    \Phi(r(x,(y,d)),r(x',(y,d))) \le 2 \rho \lambda \ell + 2 \lambda d + m, \nonumber
\end{align}
so
\begin{align}
    \E^\mu\left[ \sup_{(x,x') \in B} v(r(x,Z),r(x',Z)) \right] \le \exp\bigl( \alpha (2 \rho \lambda \ell + m)\bigr) \cdot \E^\mu\left[\exp\bigl( 2 \alpha \lambda D \bigr)\right] < \infty. \nonumber
\end{align}
Thus, \hyperref[G1]{G1} holds.

\noindent\textbf{Verification of \hyperref[D8]{D8}} \\
For $q > 0$, (\ref{random_yield_phi_bound_1}) and (\ref{random_yield_phi_bound_2}) imply that, whenever $\phi(x) > q$,
\begin{align}
    \phi(r(x,(y,d))) - \phi(x) \le H_q(d), \label{random_yield_Hq_1}
\end{align}
where $H_q(d) = \max\left( -(1-\rho)q + \lambda d, \, -d, \, \lambda d-(1+\lambda)q \right)$.
For each $d \ge 0$,
\begin{align}
    & \exp(\alpha H_q(d)) \le \exp(\alpha \lambda d) \nonumber \\
    & \E^\mu[ \exp(\alpha \lambda D) ] \le \E^\mu[ \exp(\eta D) ] < \infty \nonumber \\
    & \lim_{q \to \infty} \exp(\alpha H_q(d)) = \exp(- \alpha d). \nonumber
\end{align}
Therefore, by the Dominated Convergence Theorem, $q$ can be chosen sufficiently large so that
\begin{align}
    \E^\mu\left[\exp\bigl( \alpha H_q(D) \bigr)\right] < 1. \label{random_yield_Hq_2}
\end{align}

Fix any $c \ge 2/(\alpha \lambda e)$ so that
\begin{align}
    \lambda^{-1} t \le c \exp(\alpha t/2), \qquad t \ge 0, \label{expo_lin_bound}
\end{align}
and set $b = c^2 \exp(\alpha q)$.
Let $v_0(x) := c \exp( \alpha \phi(x)/2 )$ and $v_1(x) := \exp( \alpha \phi(x) )$.
Since $\abs{x-\theta} \le \lambda^{-1} \phi(x)$, we have $\abs{x-x'} \le v_0(x) + v_0(x')$ for $x,x' \in \mathbb{R}$ using (\ref{expo_lin_bound}).
Also, $v_0^2(x) > b$ is equivalent to $\phi(x) > q$, and hence (\ref{random_yield_Hq_1}) and (\ref{random_yield_Hq_2}) give
\begin{align}
    \E^\mu\left[ \sup_{x : \, v_0^2(x) > b} \frac{v_1(r(x,Z)) - v_1(x)}{v_0^2(x)} \right] \le c^{-2} \left( \E^\mu\left[\exp\bigl( \alpha H_q(D) \bigr)\right] - 1 \right) < 0. \nonumber
\end{align}
Finally, if $v_0^2(x) \le b$, then $\phi(x) \le q$, and (\ref{random_yield_phi_bound_1}) and (\ref{random_yield_phi_bound_2}) yield $\phi(r(x,(y,d))) \le q + \lambda d$.
Consequently,
\begin{align}
    \E^\mu\left[ \sup_{x : \, v_0^2(x) \le b} v_1(r(x,Z)) \right] \le \exp(\alpha q) \E^\mu\left[\exp\bigl( \alpha \lambda D \bigr)\right] < \infty. \nonumber
\end{align}
Thus, \hyperref[D8]{D8} holds.
\halmos
\endproof

\vspace{3mm}

\begin{lemma} \label{random_yield_lemma}
In the above proof of Proposition \ref{random_yield_proposition_simple}, when $\max(x,x') > \theta$, (\ref{random_yield_Fm}) holds:
\begin{align}
    \Phi(r(x,(y,d)),r(x',(y,d))) - \Phi(x,x') \le \max(-(1-\lambda) d, \, 2 \lambda d - m). \nonumber
\end{align}
Also, when $\max(x,x') \le \theta$ and $(x,x') \in B^c$, (\ref{random_yield_tildeFm}) holds:
\begin{align}
    \Phi(r(x,(y,d)),r(x',(y,d))) - \Phi(x,x') \le -(1-\rho)\lambda \ell + 2 \lambda d + m. \nonumber
\end{align}
\end{lemma}

\proof{Proof of Lemma \ref{random_yield_lemma}.}  
Consider any $y$ such that $\abs{1 - y \beta} \le a < \lambda < 1$ and any $d \ge 0$.
We write $r(x) := r(x,(y,d))$ for brevity throughout the proof.
We first record two elementary bounds for the one-state increment of
$\phi$.
First, using (\ref{random_yield_phi_bound_1}) and (\ref{random_yield_phi_bound_2}), we have for all $x \in \mathbb{R}$,
\begin{align}
    \phi(r(x))-\phi(x) \le \lambda d. \label{random_yield_phi_increment_upper}
\end{align}
Second, whenever $r(x) > \theta$,
\begin{align}
    \phi(r(x))-\phi(x) \le -d. \label{random_yield_phi_increment_above}
\end{align}
If $x > \theta$, then $r(x) = x - d > \theta$, and so
\begin{align}
    \phi(r(x)) - \phi(x) = (x - d - \theta) - (x - \theta) = -d. \nonumber
\end{align}
If $x \le \theta$, then because $r(x) > \theta$,
\begin{align}
    \phi(r(x)) - \phi(x) = r(x) - \theta - \lambda(\theta - x) & = (1 - y \beta)(x - \theta) - d - \lambda(\theta - x) \nonumber \\
    & = -\bigl(\lambda + 1 - y \beta\bigr)(\theta - x) - d \le -d. \nonumber
\end{align}
This shows (\ref{random_yield_phi_increment_above}).

We now verify (\ref{random_yield_Fm}).  
Suppose that $\max(x,x') > \theta$ and $\max(r(x),r(x')) > \theta$.
By symmetry, suppose that $r(x) > \theta$.  
Applying (\ref{random_yield_phi_increment_above}) to $x$ and (\ref{random_yield_phi_increment_upper}) to $x'$ yields
\begin{align}
    \Phi(r(x),r(x')) - \Phi(x,x') = \bigl(\phi(r(x)) - \phi(x)\bigr) + \bigl(\phi(r(x')) - \phi(x')\bigr) \le -d+\lambda d = -(1-\lambda)d. \nonumber
\end{align}
Alternatively, if $\max(x,x') > \theta$ and $\max(r(x),r(x')) \le \theta$, then applying (\ref{random_yield_phi_increment_upper}) to both $x$ and $x'$ yields
\begin{align}
    \Phi(r(x),r(x')) - \Phi(x,x') = \bigl(\phi(r(x)) - \phi(x)\bigr) + \bigl(\phi(r(x')) - \phi(x')\bigr) - m \le 2 \lambda d - m. \nonumber
\end{align}
Combining the two cases yields (\ref{random_yield_Fm}).

It remains to verify (\ref{random_yield_tildeFm}).  
Suppose that $\max(x,x') \le \theta$ and $(x,x') \in B^c$.  
Because $B = [\theta - \ell, \theta]^2$, the conditions $x,x' \le \theta$ and $(x,x') \in B^c$ imply that at least one of $x,x'$ is strictly less than $\theta - \ell$. 
Consequently,
\begin{align}
    \phi(x) + \phi(x') = \lambda(\theta - x) + \lambda(\theta - x') > \lambda \ell. \nonumber
\end{align}
Then, applying (\ref{random_yield_phi_bound_1}) to both $x$ and $x'$ yields
\begin{align}
    \Phi(r(x),r(x')) - \Phi(x,x') & \le \rho \phi(x) + \rho \phi(x') + 2 \lambda d - \phi(x) - \phi(x') + m \nonumber \\
    & = -(1-\rho)\bigl(\phi(x) + \phi(x')\bigr) + 2 \lambda d + m \nonumber \\
    & < -(1-\rho) \lambda \ell + 2 \lambda d + m. \nonumber
\end{align}
This establishes (\ref{random_yield_tildeFm}).
\halmos
\endproof

\end{APPENDICES}





\end{document}